%% file: HMSviaTT.tex
\documentclass[11pt]{amsart}

\usepackage{amsmath}
\usepackage{amsfonts}
\usepackage{amssymb}
\usepackage{bbold}
\usepackage{graphicx}
\usepackage{mathrsfs}
\usepackage{pb-diagram}
\usepackage{amsmath,amsfonts,amsthm,enumerate,amscd,latexsym}
\allowdisplaybreaks
\usepackage{bbm}
\usepackage[mathscr]{eucal}
\usepackage{epsfig,epsf,epic}
\usepackage{caption}
\usepackage[font=small]{subcaption}
\usepackage{multirow}
\usepackage{color}
\usepackage[all]{xy}
\usepackage{tikz}
\usepackage{tikz-cd}
\usetikzlibrary{fit,matrix}
\usetikzlibrary{matrix,decorations.pathreplacing,calc,positioning}

\usepackage{calc}
\usepackage{float}
\usepackage{comment}
\usepackage{longtable}
\usepackage{adjustbox}
\usepackage{enumitem}
\usepackage{systeme}
\usepackage{mathtools}
\usepackage{array,booktabs,colortbl} %
\usepackage{collcell}
\usepackage{xcolor}
\usepackage{cancel}
\usepackage{lipsum}
\usepackage{arydshln}
\usepackage[linktocpage]{hyperref}
\hypersetup{
    colorlinks=true,
    linkcolor=blue,
    filecolor=magenta,
    urlcolor=cyan,
}
\usepackage{rotating}
\usepackage{bm}
\usepackage{stmaryrd} %
\usepackage{blkarray} %
\usepackage{stackrel}
\usetikzlibrary{decorations.pathmorphing}
\usepackage[percent]{overpic}
\usetikzlibrary{decorations.markings}
\usepackage{footnote}

\usetikzlibrary{angles,quotes,calc}
\pgfdeclarelayer{bg}
\pgfsetlayers{bg,main}
\usepackage{indentfirst}

\graphicspath{ {images/} }

\definecolor{colorG}{rgb}{0, 0.5, 0.0} %
\definecolor{colorH}{rgb}{0.7, 0.7, 0.0} %
\definecolor{colorF}{rgb}{1.0, 0.5, 0.0} %
\definecolor{colorR}{rgb}{0.4, 0.5, 0.13} %
\definecolor{colorT}{rgb}{0.7, 0.5, 0.13} %
\definecolor{colorQ}{rgb}{0.6, 0.3, 0} %
\definecolor{rosepink}{rgb}{1.0, 0.4, 0.8}

\definecolor{darkgreen}{rgb}{0.0, 0.4, 0.0}
\definecolor{Lightgray}{rgb}{0.7, 0.7, 0.7}
\definecolor{LLightgray}{rgb}{0.9, 0.9, 0.9}

\definecolor{yellow2}{rgb}{0.9, 0.9, 0.0}
\definecolor{yellow3}{rgb}{0.8, 0.8, 0.0}
\definecolor{yellow4}{rgb}{0.7, 0.7, 0.0}

\definecolor{blue2}{rgb}{0.0, 0.6, 1.0}
\definecolor{blue3}{rgb}{0.0, 0.8, 1.0}

\definecolor{mygreen1}{RGB}{0,110,44}   %
\definecolor{mygreen2}{rgb}{0.33,0.42,0.18} %
\definecolor{mygreencite}{RGB}{0,180,0} %

\newtheorem{thm}{Theorem}[section]
\newtheorem{lemma}[thm]{Lemma}

\newtheorem{cor}[thm]{Corollary}
\newtheorem{prop}[thm]{Proposition}
\newtheorem{defn}[thm]{Definition}
\newtheorem{ex}[thm]{Example}
\newtheorem{remark}[thm]{Remark}

\newtheorem{notation}[thm]{Notation}

\numberwithin{equation}{section}

\newcommand{\AI}{A_\infty}
\newcommand{\Ob}{\operatorname{Ob}}
\newcommand{\Hom}{{\rm Hom}}

\newcommand{\Fuk}{\operatorname{Fuk}}

\newcommand{\Coh}{\operatorname{Coh}}
\newcommand{\Perf}{\operatorname{Perf}}

\newcommand{\field}{\mathbb{k}}
\newcommand{\objectL}{L}
\newcommand{\supp}{\operatorname{supp}}

\newcommand{\dg}{\operatorname{dg}}
\newcommand{\Tw}{\operatorname{Tw}}
\newcommand{\res}{\operatorname{res}}

\newcommand{\Fun}{\operatorname{Fun}}
\newcommand{\AIFun}{A_\infty\operatorname{-Fun}}
\newcommand{\comp}{\ \vcenter{\hbox{\scalebox{0.65}{$\bullet$}}}\ }

\newcommand{\sign}{\operatorname{sign}}

\newcommand{\x}{\operatorname{x}}
\newcommand{\y}{\operatorname{y}}

\newcommand{\End}{\operatorname{End}}

\newcommand{\im}{\operatorname{im}}

\newcommand{\id}{\operatorname{id}}

\newcommand{\tensorunit}{\mathbb{1}}

\newcommand{\D}{\operatorname{Perf}}
\newcommand{\Span}{\operatorname{Span}}
\newcommand{\Gm}{\mathbb{G}_{\operatorname{m}}}

\newcommand{\Spec}{\mathrm{Spec}}
\newcommand{\Spc}{\mathrm{Spc}}

\newcommand{\Cone}{\mathrm{Cone}}

\begingroup\lccode`~=`& \lowercase{\endgroup
\newcommand{\smat}[1]{%
  \let~=&
  \begin{smallmatrix}#1\end{smallmatrix}
}}

\begingroup\lccode`~=`& \lowercase{\endgroup
\newcommand{\spmat}[1]{%
  \left(
  \let~=&
  \begin{smallmatrix}#1\end{smallmatrix}
  \right)
}}

\newcommand{\operatorm}{\mathfrak{m}}
\newcommand{\operatorn}{\mathfrak{n}}
\makeatletter
\def\mathunderbar#1{\underline{\sbox\tw@{$#1$}\dp\tw@\z@\box\tw@}}
\makeatother
\usepackage[normalem]{ulem}

  {\renewcommand\thickspace{\kern#1}\smallmatrix}
  {\endsmallmatrix}

\begin{document}

\setlength{\headheight}{14pt}
\title[Homological Mirror Symmetry via Tensor-Triangular Geometry]
{Homological Mirror Symmetry via Tensor-Triangular Geometry}
\author[Rho]{Kyungmin Rho}
\address{Max-Planck Institute for Mathematics in Bonn\\Bonn \\ Germany}
\email{rho@mpim-bonn.mpg.de}

\begin{abstract}

We discuss a tensor-triangular geometric approach to the homological mirror symmetry program.
In particular, we present a necessary and sufficient condition
(the \emph{mirror condition})
for a Fukaya category to be equivalent to the perfect derived category of a separated Noetherian scheme.
Under this condition,
the mirror scheme can be obtained as
the Balmer spectrum of the Fukaya category with a rigid tensor-triangulated structure on its homotopy category.
As applications, we give new proofs of homological
mirror symmetry for elliptic curves and for nodal chains/cycles of affine and projective lines.
\end{abstract}

\maketitle
\tableofcontents

\section{Introduction}\label{sec:Introduction}

\textnormal{\textbf{Homological mirror symmetry}}
(HMS)
program was initiated by \emph{Kontsevich}
in 1994 ICM in an attempt to give
a mathematically precise meaning for the duality
between type IIA and type IIB string theories \cite{kontsevich94}.
It conjectured a categorical equivalence involving
two Calabi-Yau manifolds,
in terms of their Fukaya categories
and the bounded derived categories of coherent sheaves.
Later,
it has been generalized in several ways,
and one version is
an equivalence
\begin{equation}\label{eqn:HMSequivalence}
\color{blue}
D^{\pi}\Fuk(\check{X})
\ \simeq \
\Perf(X)
\end{equation}
between
the derived (wrapped) Fukaya category
of a symplectic manifold
(possibly with boundary)
$\check{X}$ (A-side),
and
the perfect derived category of coherent sheaves
on a (possibly singular) scheme
$X$ (B-side).
In this case,
we call $\check{X}$ and $X$
as a \emph{mirror pair}.

Suppose that we are given  only the A-side of (\ref{eqn:HMSequivalence}).
How can we find the mirror scheme $X$
and prove the equivalence at the same time?

One advantage of considering $\Perf(X)$ instead of $D^b\Coh(X)$
for a singular scheme $X$
on the B-side
is that
$\Perf(X)$ comes with a natural symmetric monoidal structure
$\otimes:=\overset{\rm{L}}{\otimes}$,
which makes
$(\Perf(X),\otimes)$
into a rigid
\textnormal{\textbf{tensor-triangulated category}}
with a tensor unit $\tensorunit:=\mathcal{O}_X$
(concentrated in degree $0$).
Moreover,
one can reconstruct the original scheme $X$
from these tensor-triangular geometric data
$\mathcal{T}:=(\Perf(X),\otimes,\tensorunit)$
when
$X$ is
quasi-compact and quasi-separated (qcqs).

More precisely,
the
\emph{Balmer spectrum}
$$
\Spc(\mathcal{T})
:=
\left\{\mathfrak{p}\subseteq\mathcal{T}
\text{ prime thick $\otimes$-ideals in $\mathcal{T}$}
\right\}
$$
is a collection of thick\footnote{
closed under cone, shift, and direct summands}
subcategories $\mathfrak{p}$ in $\mathcal{T}$
satisfying the following:
$$
\text{
$A\in\mathfrak{p}$, $B\in\mathcal{T}$
$\Rightarrow$
$A\otimes B\in\mathfrak{p}$\ \
($\otimes$-ideal),
\quad
and
$A\otimes B\in\mathfrak{p}$
$\Rightarrow$
$A\in\mathfrak{p}$ or $B\in\mathfrak{p}$\ \
(prime).
}
$$
It forms a set
(note that $\Perf(X)$ is essentially small),
which gives the notion of \emph{points}.
For each object $T\in\mathcal{T}$,
consider the subset
$U(T):=\left\{\mathfrak{p}\in\Spc(\mathcal{T})|T\in\mathfrak{p}\right\}$
of $\Spc(\mathcal{T})$.
We equip $\Spc(\mathcal{T})$
with a topology having the collection of $U(T)$ for all $T\in\mathcal{T}$
as basis open sets.
Finally,
define the structure sheaf $\mathcal{O}_{\mathcal{T}}$
of rings on the topological space $\Spc(\mathcal{T})$
determined by the assignment
$U(T)\mapsto \End_{\mathcal{T}/(T)_{\otimes}}(\tensorunit)$,
where
$(T)_{\otimes}$ denotes the thick $\otimes$-ideal in $\mathcal{T}$
generated by $T\in\mathcal{T}$,
and
$\mathcal{T}/(T)_{\otimes}$
denotes the Verdier quotient of triangulated categories.
Therefore,
the Balmer spectrum
together with the structure sheaf
$(\Spc(\mathcal{T}),\mathcal{O}_{\mathcal{T}})$
becomes a ringed space.
\enlargethispage{2pt}

By Balmer's celebrated reconstruction theorem
\cite{Balmer02,Balmer04}
and its generalization
by Buan, Krause and Solberg
\cite[Theorem~9.5]{BKS07}
(see also \cite[Theorem~54]{Balmer10}),
for a qcqs scheme $X$,
the Balmer spectrum
$(\Spc(\mathcal{T}),\mathcal{O}_{\mathcal{T}})$
is isomorphic to the original scheme $(X,\mathcal{O}_X)$
as a ringed space.
In general, however,
\uline{the Balmer spectrum of an arbitrary
tensor-triangulated category $\mathcal{T}$
is a locally ringed space
but need not be a scheme}
\cite[Construction~29 and Remark~52]{Balmer10}.

On the other hand,
the HMS equivalence
(\ref{eqn:HMSequivalence})
induces a rigid tensor-triangulated structure
on $D^{\pi}\Fuk(\check{X})$
via the derived tensor product on $\Perf(X)$.
In the SYZ picture \cite{SYZ96},
fiberwise addition of Lagrangian sections
suggests a geometric construction
of such a tensor product directly on the A-side.
In certain sheaf-theoretic models of Fukaya categories, the convolution product of
constructible sheaves suggests a closely related approach
(see \emph{Further questions} below).

As Balmer pointed out in \cite[Remark~65 and Section~4.2]{Balmer10},
once we know which tensor product on $D^{\pi}\Fuk(\check{X})$
should correspond to the derived tensor product on $\Perf(X)$,
we know what the mirror scheme $X$ must be.
It must be the \textnormal{\textbf{Balmer spectrum of
the derived Fukaya category}}
$D^{\pi}\Fuk(\check{X})$
equipped with this tensor product.
It remains to show that this spectrum is indeed a scheme
and that the HMS equivalence
(\ref{eqn:HMSequivalence}) holds.
This leads to the following question.

\noindent
\textbf{Question 1}
Under which categorical conditions on $\big(D^\pi \Fuk(\check{X}),\otimes,\mathbb{1}\big)$ does its Balmer spectrum
$$X:=\Spc\big(D^\pi \Fuk(\check{X}),\otimes,\mathbb{1}\big)$$
become a scheme,
such that the HMS\ equivalence
(\ref{eqn:HMSequivalence}) holds?

In the present paper,
we answer Question 1
by proposing the \textbf{mirror condition}
for an $\AI$-category
$\mathcal{A}$
to be (derived-)equivalent to the
perfect derived category of a separated Noetherian scheme $X$
over a field $\field$.
In particular,
if $\mathcal{A}$ satisfies the mirror condition,
the mirror scheme $X$ is obtained by the Balmer spectrum of
$(D^{\pi}\mathcal{A},\otimes,\tensorunit)$.

We state the result for an
essentially small, cohomologically unital, pre-triangulated and split-closed
$\AI$-category $\mathcal{A}$ over $\field$.
In the case of a Fukaya category,
we first take its twisted completion and split-closure.

\noindent
\textbf{Main Theorem} (Theorem~\ref{thm:MirrorCondition}).
\emph{The following are equivalent.}
\begin{enumerate}[label=(\alph*),
                  leftmargin=*,
                  nosep
                  ]
\item
\emph{$H^0(\mathcal{A})$ is equivalent, as a $\field$-linear triangulated category,
to $\Perf(X)$ for some separated Noetherian scheme $X$ over $\field$.}
\item
\emph{$\mathcal{A}$ satisfies the mirror condition
(Definition~\ref{defn:MirrorCondition}).}
\item
\emph{$\mathcal{A}$ satisfies the Zariski mirror condition
(Definition~\ref{defn:ZariskiMirrorCondition}).}
\end{enumerate}

In the \emph{mirror condition},
we require a rigid tensor-triangulated structure
$(\otimes,\tensorunit)$ on $H^0(\mathcal{A})$
and finitely many objects $T_1,\dots,T_n$
such that $T_1\otimes \cdots \otimes T_n=0$,
satisfying certain conditions on the localizations
$\mathcal{A}/(T_i)_{\otimes}$
by the thick $\otimes$-ideals generated by $T_i$.
Under these conditions,
one can take $X$ to be the Balmer spectrum $\Spc(D^{\pi}\mathcal{A})$.

The \emph{Zariski mirror condition} applies to the cases
when it is difficult to construct an explicit tensor-triangulated structure on $H^0(\mathcal{A})$.
It requires an object $\mathbb{L}$
and thick subcategories $\mathfrak{t}_1,\dots,\mathfrak{t}_n$
such that
$\mathfrak{t}_1\cap\cdots\cap\mathfrak{t}_n=0$,
satisfying the analogous conditions
on $\mathcal{A}/\mathfrak{t}_i$
together with
additional conditions on the thick subcategories themselves.
The object $\mathbb{L}$ plays the role of the tensor unit $\tensorunit$,
and each $\mathfrak{t}_i$ that of $(T_i)_{\otimes}$.

The endomorphism ring of (the image of) $\mathbb{L}$ in each localization
$\mathcal{A}/\mathfrak{t}_i$
gives the coordinate ring of an affine
chart of $X$.
To recover the intersection of two such charts, we take the endomorphism ring in the
common localization $\mathcal{A}/\left<\mathfrak{t}_i,\mathfrak{t}_j\right>$.
We then glue the local equivalences by Zariski descent
(Section \ref{sec:AICategoriesAndZariskiDescent}).

As applications,
we give new proofs of homological mirror symmetry
for nodal chains and cycles of affine and projective lines
(Section~\ref{sec:NodalCurves})
and for elliptic curves
(Section~\ref{sec:EllipticCurves})
within a common framework.
In each case,
we verify the (Zariski) mirror condition
by explicitly computing the localized endomorphism algebras.
This is useful in particular for cycles of projective lines and
elliptic curves, which admit no tilting objects.

Note also that Morimura, Sibilla and Zhou \cite{MSZ23}
used Zariski descent for matrix factorizations
in their proof of HMS for complete intersections
in algebraic tori.
Pascaleff \cite{Pas26} applied their approach
to open Riemann surfaces and exact log Calabi--Yau surfaces.

\noindent
\textbf{Related works and further questions.}
Suppose that $\check{X}$ admits a Lagrangian torus fibration with a Lagrangian section,
as in the SYZ picture \cite{SYZ96}.
Taking the section as the origin on each smooth fiber,
one can add Lagrangian sections fiberwise.
For a nonsingular fibration over a compact connected base,
Suboti\'c \cite{Subotic}
constructed a symmetric monoidal structure on the generalized Donaldson--Fukaya category
and studied its compatibility with HMS for $T^2$.
More recently,
Niu \cite{Niu25} studied the construction
of a monoidal product on the Fukaya category
of a generic elliptic K3 surface,
using the Lagrangian correspondence
constructed with Abouzaid and Bottman \cite{ABN24}.
In their work on HMS for projective K3 surfaces,
Hacking and Keating
\cite
{HK25}
showed that tensoring with a line bundle
is mirror to fiberwise translation
by the corresponding Lagrangian section.

In the toric setting,
Fang, Liu, Treumann and Zaslow
\cite{FLTZ11,FLTZ12}
described a monoidal product on the Fukaya side
via convolution of constructible sheaves,
corresponding to the derived tensor product
on the B-side.
See also Kuwagaki \cite{Kuw20}
for the non-equivariant coherent-constructible correspondence.
For the relation between fiberwise addition
and the tensor product of constructible sheaves
in the cotangent bundle setting,
see Pascaleff
\cite[Proposition~4.2.1]{Pas24}.

\noindent
\textbf{Question 2}
Can one construct a rigid tensor-triangulated structure
$\big(D^\pi \Fuk(\check{X}),\otimes,\mathbb{1}\big)$
satisfying the mirror condition
directly from the symplectic geometry of the fibration?

In joint work with Si-Yang Liu \cite{LR26},
we constructed mirrors to projective bundles
using symplectic mapping cylinders
whose monodromies are mirror to tensoring with line bundles.
It would be interesting to understand
how the mirror condition behaves under this construction.

For symmetric monoidal stable
$\infty$-categories,
Kuwagaki \cite[Section~2.2]{Kuw26}
constructed a canonical functor
to the category of sheaves of modules
on the Balmer spectrum.

The proof of our main theorem suggests
an explicit $\AI$-categorical realization
of Kuwagaki's canonical functor.
Namely,
one can construct
a dg-enhancement of $\Perf(X)$
directly in terms of sheaves of $\AI$-modules
on the Balmer spectrum,
and define a natural $\AI$-functor
from $\Fuk(\check{X})$ to this dg-enhancement
by associating to each object $M$
(the sheafification of) the presheaf of $\AI$-modules
$U(T)\mapsto
\hom_{\mathcal{A}/(T)_{\otimes}}(\tensorunit,M)$
over the presheaf of $\AI$-algebras
$U(T)\mapsto
\operatorname{end}_{\mathcal{A}/(T)_{\otimes}}(\tensorunit)$.
Here the tensor-triangulated structure
determines the localization ideals
for all basic open sets $U(T)$,
making it possible to give
an intrinsic description
of both the dg-enhancement and the functor
without choosing an affine open cover.

Our broader aim is to understand
how such a functor arises from the geometry
of an SYZ torus fibration.
This would provide a tensor-triangular approach to HMS
complementary to family Floer theory
\cite{Fuk02,Abo14,Abo17,Abo21}.
For the expected compatibility
between these two approaches,
see also Kuwagaki \cite[Section~1.1]{Kuw26}.

\noindent
\textbf{Question 3}
Can one use a tensor-triangulated structure
as in Question~2
to construct a dg-enhancement
$\widetilde{\Perf}(X)_{\dg}$ of $\Perf(X)$
directly in terms of sheaves of $\AI$-modules
on the Balmer spectrum,
so that the above assignment on objects
extends to an explicit $\AI$-functor
$$
\Fuk(\check{X})\xrightarrow{\simeq} \widetilde{\Perf}(X)_{\dg}
$$
that induces the equivalence (\ref{eqn:HMSequivalence})
on the split-derived categories?

Very recently,
Gao and Varolgunes \cite{GV26}
gave a description of the stable $\infty$-category
of perfect complexes on a scheme in terms of local perfect $\AI$-modules
via Zariski descent.
For a given affine open cover
with affine intersections,
their dg model is obtained by totalizing
a diagram of dg-categories of perfect complexes
over the corresponding coordinate rings
\cite[Corollary~3.22 and (4.8)]{GV26}.
In an almost toric example,
they constructed
a mirror functor at the level of module categories
by gluing local Yoneda modules
associated to a reference Lagrangian section
via Viterbo restriction
\cite[Proposition~5.7]{GV26}.
It would be interesting to see whether
the mirror functor they construct via Zariski descent,
when restricted to perfect modules,
can be recovered from
a tensor-triangulated structure as in Question~3,
with the reference Lagrangian section
as its tensor unit.

\noindent
\textbf{Question 4}
When $X$ is singular,
can one enlarge the Fukaya category $\Fuk(\check{X})$
so that the equivalence (\ref{eqn:HMSequivalence})
extends to an equivalence
$
D^\pi \widetilde{\Fuk(\check{X})}\xrightarrow{\simeq} D^b\Coh(X)
$?

For instances of such an extension
in the case of the nodal cubic
and the standard $n$-gon,
see \cite[Theorem~A(iii)--(iv)]{LP12}
and \cite[Theorem~B]{LP17}, respectively.

\noindent

\noindent
\textbf{Structure of the paper.}
In Section~\ref{sec:TheMirrorCondition}, we introduce the two mirror conditions
and prove the main theorem (Theorem~\ref{thm:MirrorCondition}),
using the gluing result proved in Section~\ref{sec:AICategoriesAndZariskiDescent}
(Proposition~\ref{prop:GluingAICategories}).
In Section~\ref{sec:ComputationOfAILocalization}, we explain how to compute localized morphism spaces
in terms of paths in a graded quiver.
We apply this computation to nodal curves in Section~\ref{sec:NodalCurves}
and to elliptic curves in Section~\ref{sec:EllipticCurves}.
Appendices~\ref{sec:AICategories}--\ref{sec:HomotopyFiberProductsOfAICategories} discuss the $\AI$-categorical constructions
used in the paper.
In Appendix~\ref{sec:MayerVietorisGluingOfAICategories}, we prove a Mayer--Vietoris gluing theorem
for $\AI$-categories (Theorem~\ref{thm:MayerVietoris}).

\newpage

\section{The mirror condition}
\label{sec:TheMirrorCondition}

Suppose that $\mathcal{A}$
is an essentially small, cohomologically unital,
pre-triangulated and split-closed
$\AI$-category
over a field $\field$.
(For instance,
usual Fukaya categories satisfy these assumptions
after taking
the twisted completion and split-closure.)
We investigate criteria for $\mathcal A$
to be derived-equivalent
to the perfect derived category $\Perf(X)$
of a separated Noetherian scheme $X$ over $\field$.

\begin{defn}[Mirror condition]
\label{defn:MirrorCondition}
We say that $\mathcal{A}$ satisfies the \textnormal{\textbf{mirror condition}}
if
its homotopy category $H^0(\mathcal{A})$
admits a rigid tensor-triangulated category structure
$(\otimes,\tensorunit)$,
where $\tensorunit$ denotes the tensor unit,
and
there exist finitely many objects
$T_1,\dots,T_n\in\mathcal{A}$
such that
$
T_1\otimes \cdots \otimes T_n=0,
$
and the following conditions hold:

\begin{enumerate}
\renewcommand{\labelenumi}{(\roman{enumi})}
\item
For each $i\in\left\{1,\dots,n\right\}$,
the $\AI$-localization $\mathcal{A}/(T_i)_{\otimes}$
of $\mathcal{A}$
by the thick $\otimes$-ideal $(T_i)_{\otimes}$
is split-generated by the image $\overline{\tensorunit}$ of $\tensorunit$.

\item
For each $i\in\left\{1,\dots,n\right\}$,
the cohomology algebra
$
R_i
:=
H^*\big(
\operatorname{end}_{
\mathcal{A}/(T_i)_{\otimes}
}
(\overline{\tensorunit})
\big)
$
is a Noetherian ring concentrated in degree $0$.\footnote{
In particular,
the $\AI$-algebra
$\operatorname{end}_{\mathcal{A}/(T_i)_{\otimes}}(\overline{\tensorunit})$
is formal.
}

\item
For each $i,j\in\{1,\dots,n\}$,
the canonical map
$
R_i\underset{\field}{\otimes}R_j
\rightarrow
R_{ij}
:=
H^*\big(
\operatorname{end}_{\mathcal{A}/(T_i\oplus T_j)_\otimes}
\left(\overline{\mathbb{1}}\right)
\big)
$
is surjective.\footnote{
In particular,
$R_{ij}$ is concentrated in degree $0$.
As we will see below,
condition (iii) guarantees that the resulting scheme is separated.
}

\end{enumerate}
\end{defn}

In some cases, a rigid tensor-triangulated structure
arises naturally from the geometry.
In general, however,
it may be difficult to construct one explicitly.
We therefore give an alternative formulation
of the mirror condition which does not require
a tensor-triangulated structure on $H^0(\mathcal{A})$.
This requires additional assumptions
on the thick subcategories involved.

We say that two thick subcategories
$\mathfrak{t}_1$, $\mathfrak{t}_2$
of a triangulated category $\mathcal{T}$
\emph{commute} if every morphism between
an object of $\mathfrak{t}_1$ and an object of $\mathfrak{t}_2$,
in either direction, factors through an object of
$\mathfrak{t}_1\cap\mathfrak{t}_2$
\cite[Definition 3.2]{Krause23}.
We call a thick subcategory \emph{principal}
if it is generated by a single object.

\begin{defn}[Zariski mirror condition]
\label{defn:ZariskiMirrorCondition}
We say that $\mathcal{A}$ satisfies the
\textnormal{\textbf{Zariski mirror condition}}
if there exist an object $\mathbb{L}\in\mathcal{A}$
and finitely many thick subcategories
$\mathfrak{t}_1,\dots,\mathfrak{t}_n$
of $H^0(\mathcal{A})$
such that
$\mathfrak{t}_1\cap\cdots\cap\mathfrak{t}_n=0$,
satisfying the following conditions:

\begin{enumerate}
\renewcommand{\labelenumi}{(\roman{enumi})}
\item
For each $i\in\left\{1,\dots,n\right\}$,
the $\AI$-localization $\mathcal{A}/\mathfrak{t}_i$
of $\mathcal{A}$ by $\mathfrak{t}_i$
is split-generated by the image
$\overline{\mathbb{L}}$ of $\mathbb{L}$.

\item
For each $i\in\left\{1,\dots,n\right\}$,
the cohomology algebra
$
R_i
:=
H^*\big(
\operatorname{end}_{
\mathcal{A}/\mathfrak{t}_i
}
(\overline{\mathbb{L}})
\big)
$
is a commutative Noetherian ring concentrated in degree $0$.

\item
For each $i,j\in\{1,\dots,n\}$,
the canonical map
$
R_i\underset{\field}{\otimes}R_j
\rightarrow
R_{ij}
:=
H^*\big(
\operatorname{end}_{\mathcal{A}/\left<\mathfrak{t}_i\cup\mathfrak{t}_j\right>}
(\overline{\mathbb{L}})
\big)
$
is surjective.

\item
For each $1\leq r<j\leq n$,
$
\mathfrak{t}_{\left<r\right>}:=
\mathfrak{t}_1\cap\cdots\cap\mathfrak{t}_r
$
and
$\mathfrak{t}_j$
commute.

\item
For each $i,j\in\{1,\dots,n\}$
with $i\ne j$,
the thick subcategory of
$H^0\big(\Pi(\mathcal{A}/\mathfrak{t}_i)\big)$
generated by the image of $\mathfrak{t}_j$ is principal.
\end{enumerate}

\end{defn}

\begin{thm}[Main Theorem]
\label{thm:MirrorCondition}
The following are equivalent.

\begin{enumerate}
\renewcommand{\labelenumi}
{(\alph{enumi})}
\item
The homotopy category
$H^0(\mathcal{A})$
of $\mathcal{A}$
is equivalent,
as a $\field$-linear triangulated category,
to $\Perf(X)$
for some
\textnormal{\textbf{separated Noetherian scheme}} $X$
over $\field$
(or equivalently,
$\mathcal{A}$ is quasi-equivalent,
as an $\AI$-category,
to a dg-enhancement $\Perf(X)_{\dg}$).

\item
$\mathcal{A}$ satisfies the
\textnormal{\textbf{mirror condition}}.

\item
$\mathcal{A}$ satisfies the
\textnormal{\textbf{Zariski mirror condition}}.
\end{enumerate}

Moreover, given the data in (b),
one can take the mirror scheme $X$ of $\mathcal{A}$
to be the \textnormal{\textbf{Balmer spectrum}}
$\Spc(D^\pi\mathcal{A})$
with respect to the given tensor-triangulated structure.
Given the data in (c),
one can take $X$ to be the scheme obtained by gluing
$\Spec(R_1),\dots,\Spec(R_n)$
along the open immersions
$\Spec(R_{ij})\hookrightarrow\Spec(R_i)$
induced by the localization functors.
\end{thm}

\begin{proof}[Proof of (a) $\Rightarrow$ (b)]
Assume
that we have an equivalence of triangulated categories
\begin{equation}\label{eqn:Equivalence}
H^0(\mathcal{A})
\simeq
\Perf(X)
\end{equation}
for some separated Noetherian scheme $X$.

The natural derived tensor product
$\underset{\mathcal{O}_X}{\overset{\bold{L}}{\otimes}}$
on $\Perf(X)$ with the tensor unit $\mathcal{O}_X$
implies
that there is
a rigid tensor-triangulated structure
$(\otimes, \tensorunit)$ on $D^\pi(\mathcal{A})$,
where $\tensorunit$ is an object of $\mathcal{A}$ corresponding to
the structure sheaf $\mathcal{O}_X\in\Perf(X)$
(as a complex concentrated in degree $0$)
under the equivalence.

As $X$ is Noetherian,
it has a finite affine open cover
$\left(U_1,\mathcal{O}_{U_1}\right),\dots,\left(U_n,\mathcal{O}_{U_n}\right)$.
For each $i \in \{1,\dots,n\}$, set $Z_i := X \setminus U_i$ and let
$\Perf_{Z_i}(X)$ denote the category of perfect complexes on $X$
whose support is contained in $Z_i$.
It is a thick $\otimes$-ideal of $\Perf(X)$ generated by a single object $\mathcal F_i$,
namely a perfect complex on $X$ with support exactly $Z_i$,
so that
$\Perf_{Z_i}(X)=\left(\mathcal{F}_i\right)_{\otimes}$
(see \cite[Lemma 3.14]{Thomason97}, \cite[Theorem 4.6]{Rouquier10}).

Let $T_i$ be an object in $\mathcal{A}$
corresponding to $\mathcal{F}_i$
under the equivalence (\ref{eqn:Equivalence}).
By \cite[Theorem 2.13]{Balmer02},
we have equivalences of triangulated categories
\begin{equation}\label{eqn:Localization}
\begin{aligned}
\bold{\Pi}\left(H^0(\mathcal{A})/(T_i)_\otimes\right)
&\simeq
\bold{\Pi}\left(\Perf(X)/\Perf_{Z_i}(X)\right)
\simeq
\Perf(U_i),
\end{aligned}
\end{equation}
under which $\overline{\tensorunit}$
corresponds to $\mathcal{O}_{U_i}$.
As $U_i$ is affine,
$\mathcal{O}_{U_i}$ split-generates $\Perf(U_i)$
and
$
R_i
\cong H^*(U_i,\mathcal{O}_{U_i})
=\mathcal{O}_X(U_i)
$
is a Noetherian ring concentrated in degree $0$.
This proves (i) and (ii).

Similarly,
for each $i,j\in\{1,\dots,n\}$,
as $\supp(\mathcal{F}_i\oplus\mathcal{F}_j)=Z_i\cup Z_j$,
we have
\begin{align*}
\bold{\Pi}\left(
H^0(\mathcal{A})/(T_i\oplus T_j)_\otimes
\right)
&\simeq
\bold{\Pi}\left(
\Perf(X)/\Perf_{Z_i\cup Z_j}(X)
\right)
\simeq
\Perf(U_i\cap U_j).
\end{align*}
Since $X$ is separated,
$U_i\cap U_j$ is affine
and the canonical map in (iii)
is identified with the surjective map
$$
\mathcal{O}_X(U_i)
\underset{\field}{\otimes}
\mathcal{O}_X(U_j)
\longrightarrow
\mathcal{O}_X(U_i\cap U_j)
$$
induced by restriction and multiplication
\cite[Lemma 26.21.7]{stacks}.
This proves (iii).

Finally,
the condition
$
T_1\otimes \cdots\otimes T_n=0
$
follows from
the observation
\begin{equation*}
\supp\big(
\mathcal{F}_1{\overset{\bold{L}}{\otimes}}\cdots{\overset{\bold{L}}{\otimes}}\mathcal{F}_n
\big)
=
\bigcap_{i=1}^n \supp(\mathcal{F}_i)
=
\bigcap_{i=1}^n Z_i
=
\emptyset.
\qedhere
\end{equation*}
\end{proof}

To prove (b) $\Rightarrow$ (c),
we recall some elementary properties of
tensor-triangulated categories.

\begin{lemma}\label{lem:RigidTT}
Let $(\mathcal{T},\otimes,\tensorunit)$
be a tensor-triangulated category.

\noindent
(1)
For any two thick $\otimes$-ideals
$\mathfrak{t}_1$, $\mathfrak{t}_2$ in $\mathcal{T}$,
the thick subcategory
$\left<\mathfrak{t}_1\cup\mathfrak{t}_2\right>$
is a $\otimes$-ideal.

\noindent
(2)
If $\mathcal{T}$ is split-generated by its tensor unit
$\tensorunit$,
then every thick subcategory of $\mathcal{T}$
is a $\otimes$-ideal.

Assume further that $\mathcal{T}$ is rigid.

\noindent
(3)
For any thick $\otimes$-ideal $\mathfrak{t}$ in $\mathcal{T}$,
if $T_1\otimes T_2\in\mathfrak{t}$,
then $T_1^\vee\otimes T_2\in\mathfrak{t}$.

\noindent
(4)
For any two objects $L,M$ in $\mathcal{T}$,
we have
$
(L\otimes M)_{\otimes}
=
(L)_{\otimes}\cap(M)_{\otimes}.
$

\noindent
(5)
Any two thick $\otimes$-ideals in $\mathcal{T}$
commute.
\end{lemma}

\begin{proof}
Note that,
for any object $X$
and any thick subcategory $\mathfrak{t}$ of $\mathcal{T}$,
the full subcategory
$$
\left\{
T\in\mathcal{T}
\left|
X\otimes T\in\mathfrak{t}
\right.
\right\}
$$
is thick,
as $X\otimes -$ is an exact functor.
Moreover,
it is a $\otimes$-ideal
if $\mathfrak{t}$ is a $\otimes$-ideal.

\noindent
(1)
Let $\mathfrak{t}:=
\left<\mathfrak{t}_1\cup\mathfrak{t}_2\right>$.
For any $X\in\mathcal{T}$,
the above thick subcategory contains
both $\mathfrak{t}_1$ and $\mathfrak{t}_2$,
and hence $\mathfrak{t}$.

\noindent
(2)
Let $\mathfrak{t}$ be a thick subcategory of $\mathcal{T}$.
For any $X\in\mathfrak{t}$,
the above thick subcategory contains $\tensorunit$,
and hence coincides with $\mathcal{T}$.

\noindent
(3)
As (the image of)
$T_1\otimes T_2$
is a zero object
in the localization $\mathcal{T}/\mathfrak{t}$,
we have
\begin{align*}
\End_{\mathcal{T}/\mathfrak{t}}(T_1^\vee\otimes T_2)
\cong
\Hom_{\mathcal{T}/\mathfrak{t}}
(T_2,T_1\otimes (T_1^\vee\otimes T_2))
\cong
\Hom_{\mathcal{T}/\mathfrak{t}}
(T_2,(T_1\otimes T_2)\otimes T_1^\vee)
\cong
0.
\end{align*}
Therefore,
(the image of)
$T_1^{\vee}\otimes T_2$
is also a zero object in $\mathcal{T}/\mathfrak{t}$,
and hence
$T_1^{\vee}\otimes T_2\in\mathfrak{t}$.

\noindent
(4)
The inclusion $\subseteq$ is clear.
Conversely,
suppose that $N\in(L)_{\otimes}\cap(M)_{\otimes}$.
As $L\otimes M\in(L\otimes M)_{\otimes}$
and $N\in(M)_{\otimes}$,
the observation at the beginning of the proof
implies $L\otimes N\in(L\otimes M)_{\otimes}$.
Similarly,
as $N\in(L)_{\otimes}$,
we obtain $N\otimes N\in(L\otimes M)_{\otimes}$.
By (3),
it follows that $N^\vee\otimes N\in(L\otimes M)_{\otimes}$.
Therefore,
$$
\End_{\mathcal{T}/(L\otimes M)_{\otimes}}(N)
\cong
\Hom_{\mathcal{T}/(L\otimes M)_{\otimes}}
(\tensorunit,N^\vee\otimes N)
\cong
0,
$$
which implies $N\in(L\otimes M)_{\otimes}$.

\noindent
(5)
(cf. \cite[Proposition 4.2]{Krause23})
Let $\mathfrak{t}_1$, $\mathfrak{t}_2$
be thick $\otimes$-ideals in $\mathcal{T}$,
and let $L\in\mathfrak{t}_1$, $M\in\mathfrak{t}_2$.
As $L\otimes M\in\mathfrak{t}_1\cap\mathfrak{t}_2$,
we have $L^\vee\otimes M\in\mathfrak{t}_1\cap\mathfrak{t}_2$
by (3), and hence
$$
\Hom_{\mathcal{T}/(\mathfrak{t}_1\cap\mathfrak{t}_2)}(L,M)
\cong
\Hom_{\mathcal{T}/(\mathfrak{t}_1\cap\mathfrak{t}_2)}
(\tensorunit,L^\vee\otimes M)
\cong
0.
$$
It follows that any morphism $L\rightarrow M$
factors through an object of
$\mathfrak{t}_1\cap\mathfrak{t}_2$.
The same holds for any morphism $M\rightarrow L$.
\end{proof}

\begin{proof}[Proof of (b) $\Rightarrow$ (c)]
Suppose that $\mathcal{A}$ satisfies the mirror condition
with respect to a rigid tensor-triangulated structure
$(\otimes,\tensorunit)$ on $H^0(\mathcal{A})$
and objects $T_1,\dots,T_n$ in $\mathcal{A}$.
Set
$$
\mathbb{L}:=\tensorunit,
\qquad
\mathfrak{t}_i:=(T_i)_{\otimes}
$$
for each $i\in\{1,\dots,n\}$.
By Lemma \ref{lem:RigidTT}.(4),
we have
$$
\bigcap_{i=1}^n\mathfrak{t}_i
=
\bigcap_{i=1}^n(T_i)_{\otimes}
=
(T_1\otimes\cdots\otimes T_n)_{\otimes}
=
0.
$$

We now verify the conditions in
Definition \ref{defn:ZariskiMirrorCondition}.
Clearly, (i) holds.

As $\mathfrak{t}_i$ is a thick $\otimes$-ideal,
the tensor-triangulated structure on $H^0(\mathcal{A})$
induces one on $H^0(\mathcal{A})/\mathfrak{t}_i$
and its split-closure
$$
\bm{\Pi}\big(H^0(\mathcal{A})/\mathfrak{t}_i\big)
\simeq
H^0\big(\Pi(\mathcal{A}/\mathfrak{t}_i)\big)
$$
with tensor unit $\overline{\tensorunit}$
(see \cite[Remarks 3.10 and 3.12]{Balmer04}).
In particular,
$R_i$ is commutative,
as it is concentrated in degree $0$
and
$$
R_i
\cong
\End_{H^0(\Pi(\mathcal{A}/\mathfrak{t}_i))}
(\overline{\tensorunit})
$$
(see \cite[Lemma 9.6]{Balmer02}).
This proves (ii).

By Lemma \ref{lem:RigidTT}.(1),
$\left<\mathfrak{t}_i\cup\mathfrak{t}_j\right>$
is the smallest thick $\otimes$-ideal containing both
$T_i$ and $T_j$,
and hence
$$
\left<\mathfrak{t}_i\cup\mathfrak{t}_j\right>
=
(T_i\oplus T_j)_{\otimes}.
$$
Therefore, (iii) follows from
Definition \ref{defn:MirrorCondition}.(iii).

As the intersection of thick $\otimes$-ideals
is again a thick $\otimes$-ideal,
(iv) follows from Lemma \ref{lem:RigidTT}.(5).

Finally, for $i\ne j$,
consider the thick subcategory
$\left<\overline{T_j}\right>$
of $H^0\big(\Pi(\mathcal{A}/\mathfrak{t}_i)\big)$.
By (i) and Lemma \ref{lem:RigidTT}.(2),
it is a $\otimes$-ideal.
Therefore,
its inverse image under the canonical tensor-triangulated functor
$$
H^0(\mathcal{A})
\rightarrow
H^0\big(\Pi(\mathcal{A}/\mathfrak{t}_i)\big)
$$
is a thick $\otimes$-ideal containing $T_j$,
and hence contains $\mathfrak{t}_j$.
As $T_j\in\mathfrak{t}_j$,
it follows that the thick subcategory generated by
the image of $\mathfrak{t}_j$
is precisely $\left<\overline{T_j}\right>$.
This proves (v).
\end{proof}

In the proof of (c) $\Rightarrow$ (a),
we will use two results on localization and gluing
of $\AI$-categories,
namely Propositions \ref{prop:PerfLocalization}
and \ref{prop:GluingAICategories},
which will be proved in the next section.

\begin{proof}[Proof of (c) $\Rightarrow$ (a)]
Suppose that $\mathcal{A}$ satisfies the Zariski mirror condition
with $\mathbb{L}$ and $\mathfrak{t}_1,\dots,\mathfrak{t}_n$
as in Definition \ref{defn:ZariskiMirrorCondition}.
We may work with a small strictly unital $\AI$-category
quasi-equivalent to $\mathcal{A}$.
Indeed, a quasi-equivalence and its quasi-inverse
induce quasi-inverse functors on the corresponding localizations
by Proposition \ref{prop:LocalizationUniversalProperty}.

For each $i\in\{1,\dots,n\}$,
set $U_i:=\Spec(R_i)$.
By (ii), the full $\AI$-subcategory of
$\Pi(\mathcal{A}/\mathfrak{t}_i)$
consisting of $\overline{\mathbb{L}}$
and that of $\Perf(U_i)_{\dg}$
consisting of $\mathcal{O}_{U_i}$
have the same minimal model $R_i$
concentrated in degree $0$
\cite[Lemma I.1.7, Proposition I.1.12 and Remark I.1.13]{S08}.
Choose a quasi-equivalence between these full $\AI$-subcategories
inducing the identity on $R_i$.

By (i) and the affineness of $U_i$,
$\overline{\mathbb{L}}$ and $\mathcal{O}_{U_i}$
split-generate the respective $\AI$-categories.
Hence the quasi-equivalence and its quasi-inverse
extend to $\AI$-functors between the ambient $\AI$-categories
by Lemma \ref{lem:RestrictionToSplitGeneratingSubcategory}.
Their compositions are $\AI$-naturally isomorphic
to the respective identity functors by the same lemma,
as this is the case after restriction
to the split-generating full $\AI$-subcategories.
Thus we obtain a quasi-equivalence
\begin{equation}\label{eqn:LocalEquivalence}
\Phi_i:
\Pi\big(\mathcal{A}/\mathfrak{t}_i\big)
\xrightarrow{\simeq}
\Perf(U_i)_{\dg}
\end{equation}
such that $\Phi_i(\overline{\mathbb{L}})\cong\mathcal{O}_{U_i}$.

For $i\ne j$, by (v),
there is a perfect complex $\mathcal{F}_{ij}$ on $U_i$ such that
$$
\left<\Phi_i(\overline{T})\mid T\in\mathfrak{t}_j\right>
=
\left<\mathcal{F}_{ij}\right>
$$
in $\Perf(U_i)$.
Set $Z_{ij}:=\supp(\mathcal{F}_{ij})$
and $V_{ij}:=U_i\setminus Z_{ij}$.
As $\mathcal{O}_{U_i}$ split-generates $\Perf(U_i)$,
every thick subcategory of $\Perf(U_i)$ is a $\otimes$-ideal
by Lemma \ref{lem:RigidTT}.(2).
Therefore,
$\left<\mathcal{F}_{ij}\right>=\Perf_{Z_{ij}}(U_i)$
by \cite[Corollary 2.8]{Balmer02}.

For each nonempty $I\subseteq\{1,\dots,n\}$
and $i\in I$, set
$$
\mathfrak{t}_I:=
\left<\bigcup_{j\in I}\mathfrak{t}_j\right>,
\qquad
R_I:=H^*\big(
\operatorname{end}_{\mathcal{A}/\mathfrak{t}_I}
(\overline{\mathbb{L}})
\big),
\qquad
V_{i,I}:=\bigcap_{j\in I\setminus\{i\}}V_{ij},
$$
where $V_{i,\{i\}}:=U_i$.
As the support of
$\bigoplus_{j\in I\setminus\{i\}}\mathcal{F}_{ij}$
is $U_i\setminus V_{i,I}$,
the same argument gives
$$
\left<
\Phi_i(\overline{T})\mid T\in\mathfrak{t}_I
\right>
=
\Perf_{U_i\setminus V_{i,I}}(U_i).
$$

We claim that the composition
$$
\mathcal{A}
\longrightarrow
\Pi\big(\mathcal{A}/\mathfrak{t}_i\big)
\xrightarrow{\Phi_i}
\Perf(U_i)_{\dg}
\xrightarrow{\res}
\Perf(V_{i,I})_{\dg}
$$
induces a quasi-equivalence
$$
\Phi_{i,I}:
\Pi\big(\mathcal{A}/\mathfrak{t}_I\big)
\xrightarrow{\simeq}
\Perf(V_{i,I})_{\dg}.
$$

Indeed, let $\mathcal{B}$ be a cohomologically unital,
pre-triangulated and split-closed $\AI$-category.
By the universal properties
of localizations
(Proposition \ref{prop:LocalizationUniversalProperty})
and split-closures
(Corollary \ref{cor:SplitClosureUniversalProperty}),
any cohomologically unital $\AI$-functor
$\mathcal{A}\rightarrow\mathcal{B}$
which maps $\mathfrak{t}_I$ to zero
factors through $\Pi(\mathcal{A}/\mathfrak{t}_i)$
uniquely up to an $\AI$-natural isomorphism,
as $\mathfrak{t}_i\subseteq\mathfrak{t}_I$.
Under the quasi-equivalence (\ref{eqn:LocalEquivalence}),
the induced functor maps $\Phi_i(\overline{T})$ to zero
for all $T\in\mathfrak{t}_I$,
and hence maps
$\Perf_{U_i\setminus V_{i,I}}(U_i)_{\dg}$
to zero,
as its kernel on the homotopy category is thick.
By Proposition \ref{prop:PerfLocalization}
and the same universal properties,
it factors through the restriction to $V_{i,I}$
uniquely up to an $\AI$-natural isomorphism.
Thus the above composition and the canonical functor
$\mathcal{A}\rightarrow\Pi(\mathcal{A}/\mathfrak{t}_I)$
satisfy the same universal property.
Therefore,
we obtain the claimed quasi-equivalence.

As $\Phi_{i,I}(\overline{\mathbb{L}})\cong\mathcal{O}_{V_{i,I}}$,
we have an isomorphism of graded $R_i$-algebras
$$
R_I\cong H^*(V_{i,I},\mathcal{O}_{V_{i,I}}).
$$
For $i\in I\subseteq J$,
localizing further by $\mathfrak{t}_J$
and applying $\Phi_{i,J}$
gives the same functor up to an $\AI$-natural isomorphism
as applying $\Phi_{i,I}$ and restricting to $V_{i,J}$.
Indeed, the two functors agree up to an $\AI$-natural isomorphism
after pre-composition with
$\mathcal{A}\rightarrow\Pi(\mathcal{A}/\mathfrak{t}_I)$,
so the assertion follows from the uniqueness above.
In particular, in degree $0$
the map $R_I\rightarrow R_J$ induced by localization
corresponds to the restriction map,
as conjugation by a unit of
$\mathcal{O}_{V_{i,J}}(V_{i,J})$
is trivial.

For $i\ne j$,
as $R_i$ and $R_j$ are concentrated in degree $0$,
condition (iii) implies that
$
R_{ij}\cong H^*(V_{ij},\mathcal{O}_{V_{ij}})
$
is concentrated in degree $0$.
As $V_{ij}$ is quasi-affine,
it is affine by \cite[Lemma 30.17.8]{stacks}.
Thus the map $\Spec(R_{ij})\rightarrow U_i$
induced by localization is an open immersion
with image $V_{ij}$.
Since $U_i$ is affine,
any finite intersection of affine open subschemes of $U_i$
is affine.
Hence $V_{i,I}$ is affine for each $i\in I$,
and we have $\Spec(R_I)\cong V_{i,I}$ over $U_i$.

We glue the affine schemes $U_1,\dots,U_n$
along the isomorphisms
$$
V_{ij}\cong\Spec(R_{ij})\cong V_{ji}.
$$
To see that these isomorphisms satisfy the cocycle condition,
note that for distinct $i,j,l$,
$$
V_{ij}\cap V_{il}
\cong\Spec(R_{\{i,j,l\}})
\cong V_{ji}\cap V_{jl}.
$$
Under these identifications,
the inclusions into $V_{ij}$ and $V_{ji}$, respectively,
are both induced by $R_{ij}\rightarrow R_{\{i,j,l\}}$.
Thus the transition maps on the triple intersection
are all identified with the identity on $\Spec(R_{\{i,j,l\}})$.
We obtain a scheme $X$ over $\field$
with a finite affine open cover $U_1,\dots,U_n$
\cite[Lemmas 26.14.1 and 26.14.2]{stacks}.
Thus, for $U_I:=\bigcap_{i\in I}U_i$,
we have $U_I\cong\Spec(R_I)$,
and the isomorphisms $R_I\cong\mathcal{O}_X(U_I)$
are compatible with restrictions.

As each $R_i$ is Noetherian and the cover is finite,
$X$ is Noetherian.
Moreover, the canonical map
$$
\mathcal{O}_X(U_i)
\underset{\field}{\otimes}
\mathcal{O}_X(U_j)
\rightarrow
\mathcal{O}_X(U_i\cap U_j)
$$
is surjective by (iii).
Therefore, $X$ is separated
by \cite[Lemma 26.21.7]{stacks}.

For each nonempty $I\subseteq\{1,\dots,n\}$,
choose $i\in I$ and identify $V_{i,I}$ with $U_I$.
Then $\Phi_{i,I}$ gives a quasi-equivalence
$$
\Phi_I:
\Pi\big(\mathcal{A}/\mathfrak{t}_I\big)
\xrightarrow{\simeq}
\Perf(U_I)_{\dg}
$$
such that
$\Phi_I(\overline{\mathbb{L}})\cong\mathcal{O}_{U_I}$.

For nonempty $I\subseteq J\subseteq\{1,\dots,n\}$,
the two compositions in the diagram
(\ref{eqn:CommutingSquareAICategories})
send $\overline{\mathbb{L}}$ to $\mathcal{O}_{U_J}$
up to isomorphism,
and induce the same map
$
\mathcal{O}_X(U_I)
\rightarrow
\mathcal{O}_X(U_J),
$
namely the restriction map.
Since $\overline{\mathbb{L}}$ split-generates
$\Pi(\mathcal{A}/\mathfrak{t}_I)$,
$R_I$ is concentrated in degree $0$
and $H^r(U_J,\mathcal{O}_{U_J})=0$ for $r<0$,
the diagram commutes up to an $\AI$-natural isomorphism
by Lemma \ref{lem:EvaluationAtL}.

Finally, condition (iv) gives the commutativity of
$\mathfrak{t}_{\left<r\right>}$ and $\mathfrak{t}_j$
for each $1\leq r<j\leq n$.
As $\bigcap_{i=1}^n\mathfrak{t}_i=0$
and $\mathcal{A}$ is split-closed,
Proposition \ref{prop:GluingAICategories}
yields a quasi-equivalence
$$
\Phi:\mathcal{A}\xrightarrow{\simeq}\Perf(X)_{\dg}
$$
such that $\Phi(\mathbb{L})\cong\mathcal{O}_X$.
\end{proof}

\begin{proof}
[Proof of the last assertion of Theorem~\ref{thm:MirrorCondition} (the mirror scheme as the Balmer spectrum)]
Suppose that $\mathcal{A}$ satisfies (b).
Let $X$ be the scheme obtained in the proof of (c) $\Rightarrow$ (a)
by taking $\mathbb{L}=\tensorunit$
and $\mathfrak{t}_i=(T_i)_\otimes$.

For each object $T$ in $D^\pi(\mathcal{A})$,
let
$U(T):=\{\mathfrak{p}\in\Spc(D^\pi(\mathcal{A}))\mid T\in\mathfrak{p}\}$.
As $T_1\otimes\cdots\otimes T_n=0$,
every prime thick $\otimes$-ideal contains at least one of
$T_1,\dots,T_n$.
Hence $U(T_1),\dots,U(T_n)$ form an open cover of
$\Spc(D^\pi(\mathcal{A}))$.

For each nonempty $I\subseteq\{1,\dots,n\}$,
set $T_I:=\bigoplus_{i\in I}T_i$.
Then $U(T_I)=\bigcap_{i\in I}U(T_i)$
and $\mathfrak{t}_I=(T_I)_\otimes$
by Lemma \ref{lem:RigidTT}.(1).
The localization by $\mathfrak{t}_I$
induces an isomorphism of ringed spaces
$$
U(T_I)
\cong
\Spc\left(H^0\big(\Pi(\mathcal{A}/\mathfrak{t}_I)\big)\right)
$$
(see \cite[Theorem 18.(a),(b) and Constructions 24 and 29]{Balmer10}).

We claim that the equivalence of triangulated categories
$$
H^0(\Phi_I):
H^0\big(\Pi(\mathcal{A}/\mathfrak{t}_I)\big)
\xrightarrow{\simeq}
\Perf(U_I)
$$
obtained in the proof of (c) $\Rightarrow$ (a)
induces an isomorphism of Balmer spectra as ringed spaces.
Indeed, as both categories are split-generated
by their tensor units,
every thick subcategory is a $\otimes$-ideal
by Lemma \ref{lem:RigidTT}.(2).
Moreover, as both categories are rigid,
for any two objects $L,M$ in either category,
we have
$$
\left<L\otimes M\right>
=
\left<L\right>\cap\left<M\right>
$$
by Lemma \ref{lem:RigidTT}.(4).
Thus, a proper thick subcategory $\mathfrak{p}$ is prime
if and only if
$\left<L\right>\cap\left<M\right>\subseteq\mathfrak{p}$
implies $L\in\mathfrak{p}$ or $M\in\mathfrak{p}$
for any two objects $L,M$.
It follows that $H^0(\Phi_I)$
induces a bijection between the prime thick $\otimes$-ideals,
which is a homeomorphism by definition of the topology.

Moreover,
for corresponding quasi-compact open subsets of the two spectra,
$H^0(\Phi_I)$ identifies the thick subcategories
of objects supported outside the respective open subsets.
Hence it induces an equivalence between the Verdier quotients
by these thick subcategories.
As the tensor units correspond to each other,
so do their endomorphism rings in the Verdier quotients.
These isomorphisms are compatible with further localization,
and hence induce an isomorphism of the structure sheaves
\cite[Construction 29]{Balmer10}.

Combining these with Balmer's reconstruction theorem
\cite[Theorem 6.3.(a)]{Balmer04},
we obtain an isomorphism of ringed spaces
\begin{equation}\label{eqn:AffineScheme}
U(T_I)\cong U_I.
\end{equation}

Recall that the presheaf defining the structure sheaf
of $\Spc(D^\pi(\mathcal{A}))$
assigns to $U(T_I)$ the ring
$$
\End_{D^\pi(\mathcal{A})/\mathfrak{t}_I}
(\overline{\tensorunit})
=
R_I.
$$
By construction,
the pullback of functions under (\ref{eqn:AffineScheme})
is the composition
$$
\mathcal{O}_X(U_I)
\xrightarrow{\cong}
R_I
\longrightarrow
\mathcal{O}_{\Spc(D^\pi(\mathcal{A}))}(U(T_I)),
$$
where the first map is the inverse of the isomorphism
induced by $\Phi_I$
and the second is the canonical map
from the presheaf to its sheafification
\cite[Construction 29 and Remark 55]{Balmer10}.

For nonempty $I\subseteq J\subseteq\{1,\dots,n\}$,
the restriction maps on both sides of (\ref{eqn:AffineScheme})
are therefore identified with the map $R_I\rightarrow R_J$
induced by the localization functor.
As $U_I$ is affine,
the isomorphism (\ref{eqn:AffineScheme}) for $I$
restricts to that for $J$ on $U(T_J)$.
Hence the isomorphisms $U(T_i)\cong U_i$
glue to an isomorphism
$\Spc(D^\pi(\mathcal{A}))\cong X$.
\end{proof}

\pagebreak
\section{\texorpdfstring{$\AI$}{A-infinity}-categories and Zariski descent}
\label{sec:AICategoriesAndZariskiDescent}

In the proof of (c) $\Rightarrow$ (a)
of Theorem \ref{thm:MirrorCondition},
we constructed a scheme $X$ with a finite affine open cover
$U_1,\dots,U_n$
and compatible quasi-equivalences $\Phi_I$
over the intersections $U_I$.
The main purpose of this section is to explain
how to glue these local quasi-equivalences
to obtain a global quasi-equivalence
$\Phi:\mathcal{A}\xrightarrow{\simeq}\Perf(X)_{\dg}$
(Proposition \ref{prop:GluingAICategories}).

We recall the following two well-known results
on localization and Zariski descent for perfect complexes
(see
\cite[Theorem 2.13]{Balmer02}
and
\cite[Example 7.3 and Lemma 7.7]{CanonacoNeemanStellari}).
They also follow from the results in our appendices.

\begin{prop}\label{prop:PerfLocalization}
Let $X$ be a Noetherian scheme,
$U$ an open subscheme of $X$,
and
$Z:=X\setminus U$
its complement in $X$.
Then there is a quasi-equivalence of $\AI$-categories
$$
\Pi\big(\Perf(X)_{\dg}\big/\Perf_Z(X)_{\dg}\big)
\xrightarrow{\simeq}
\Perf(U)_{\dg}.
$$
\end{prop}
\begin{proof}
The inclusion
$j:U\hookrightarrow X$
induces a restriction dg-functor
$j^*:\Perf(X)_{\dg}\rightarrow\Perf(U)_{\dg}$,
which maps $\Perf_Z(X)_{\dg}$ to zero.
By Proposition \ref{prop:LocalizationUniversalProperty},
therefore,
it induces an $\AI$-functor
$$
\overline{j^*}
\ :\
\Perf(X)_{\dg}\big/\Perf_Z(X)_{\dg}
\xrightarrow{}
\Perf(U)_{\dg}.
$$
As the target is pre-triangulated and split-closed,
Corollary \ref{cor:SplitClosureUniversalProperty}
yields an $\AI$-functor
\begin{equation}\label{eqn:PerfLocalization}
\Pi\overline{j^*}
\ :\
\Pi(\Perf(X)_{\dg}\big/\Perf_Z(X)_{\dg})
\xrightarrow{}
\Perf(U)_{\dg}.
\end{equation}
Taking the homotopy category,
we get a functor
between
triangulated categories
$$
H^0(\Pi\overline{j^*})
\ :\
\bm{\Pi}\big(\Perf(X)\big/\Perf_Z(X)\big)
\xrightarrow{}
\Perf(U),
$$
which is well-known to be an equivalence
(see
\cite{ThomasonTrobaugh},
\cite[Theorem 2.13]{Balmer02}).
Since the involved dg-categories are pre-triangulated,
we conclude that
the $\AI$-functor (\ref{eqn:PerfLocalization})
is a quasi-equivalence.
\end{proof}

\begin{prop}\label{prop:PerfDescent}
Let $X$ be a Noetherian scheme,
and
$U_1$, $U_2$ open subschemes of $X$.
Then there is a quasi-equivalence of $\AI$-categories
$$
\Perf(U_1\cup U_2)_{\dg}
\ \xrightarrow{\simeq} \
\Perf(U_1)_{\dg}
\hspace{-6mm}
\overset{\textnormal{h}}{\underset{\Perf(U_1\cap U_2)_{\dg}}{\begin{matrix}\times\end{matrix}}}
\hspace{-6mm}
\Perf(U_2)_{\dg}.
$$
\end{prop}
\begin{proof}

Set $Y:=U_1 \cup U_2$.
From Proposition \ref{prop:PerfLocalization},
we have quasi-equivalences
\begin{align*}
\Pi(\Perf(Y)_{\dg}/\Perf_{Z_i}(Y)_{\dg})
&\xrightarrow{\simeq}
\Perf(U_i)_{\dg}
\quad
(i\in\left\{1,2\right\}),
\\[1mm]
\Pi(\Perf(Y)_{\dg}/\Perf_{Z_1\cup Z_2}(Y)_{\dg})
&\xrightarrow{\simeq}
\Perf(U_1\cap U_2)_{\dg},
\end{align*}
where
$
Z_i
:=
Y\setminus U_i.
$
Setting
$
\mathcal{A}
:=
\Perf(Y)_{\dg}
$
and
$
\mathfrak{t}_i
:=
\Perf_{Z_i}(Y)_{\dg}
$
($i\in\left\{1,2\right\}$)
and
using
Theorem \ref{thm:MayerVietoris}
and
the fact
$
\Perf_{Z_1\cup Z_2}(Y)_{\dg}
=
\left<
\Perf_{Z_1}(Y)_{\dg},
\Perf_{Z_2}(Y)_{\dg}
\right>,
$
we get the desired quasi-equivalence.
\end{proof}

\begin{lemma}\label{lem:CommutingThickSubcategories}
Let $\mathfrak{a}$, $\mathfrak{b}$ and $\mathfrak{c}$
be thick subcategories of a triangulated category $\mathcal{T}$.
Suppose that $\mathfrak{a}$ commutes with both
$\mathfrak{b}$ and $\mathfrak{c}$.

\noindent
(1)
The images of $\mathfrak{a}$ and $\mathfrak{b}$
in $\mathcal{T}/(\mathfrak{a}\cap\mathfrak{b})$
are mutually orthogonal.

\noindent
(2)
$\mathfrak{a}$ commutes with
$\left<\mathfrak{b}\cup\mathfrak{c}\right>$ and
$$
\mathfrak{a}\cap\left<\mathfrak{b}\cup\mathfrak{c}\right>
=
\left<(\mathfrak{a}\cap\mathfrak{b})
\cup(\mathfrak{a}\cap\mathfrak{c})\right>.
$$

\noindent
(3)
$\left<\mathfrak{a}\cup\mathfrak{c}\right>$
and $\left<\mathfrak{b}\cup\mathfrak{c}\right>$ commute and
$$
\left<\mathfrak{a}\cup\mathfrak{c}\right>
\cap\left<\mathfrak{b}\cup\mathfrak{c}\right>
=
\left<(\mathfrak{a}\cap\mathfrak{b})\cup\mathfrak{c}\right>.
$$
\end{lemma}

\begin{proof}
Let $\mathfrak{d}$ be a thick subcategory of $\mathcal{T}$
such that
$\mathfrak{a}\cap\mathfrak{b}\subseteq\mathfrak{d}
\subseteq\mathfrak{a}$.
For $L\in\mathfrak{a}$ and $M\in\mathfrak{b}$,
any morphism from $L$ to $M$ in $\mathcal{T}/\mathfrak{d}$
is represented by a roof
$L\leftarrow N\rightarrow M$
where the cone of $N\rightarrow L$ belongs to $\mathfrak{d}$.
As $\mathfrak{d}\subseteq\mathfrak{a}$,
we have $N\in\mathfrak{a}$.
Thus $N\rightarrow M$ factors through an object of
$\mathfrak{a}\cap\mathfrak{b}\subseteq\mathfrak{d}$,
and hence the morphism is zero.
The same holds in the opposite direction
by considering a roof $M\rightarrow N\leftarrow L$.
Taking $\mathfrak{d}=\mathfrak{a}\cap\mathfrak{b}$
proves (1).

\noindent
(2)
Set
$\mathfrak{d}:=
\left<(\mathfrak{a}\cap\mathfrak{b})
\cup(\mathfrak{a}\cap\mathfrak{c})\right>$.
By the above argument,
the image of $\mathfrak{a}$ in $\mathcal{T}/\mathfrak{d}$
is orthogonal to the images of both
$\mathfrak{b}$ and $\mathfrak{c}$ in either direction.
As the left and right orthogonals are thick,
the same holds for
$\left<\mathfrak{b}\cup\mathfrak{c}\right>$.
Thus, for each
$L\in\mathfrak{a}\cap\left<\mathfrak{b}\cup\mathfrak{c}\right>$,
the identity of $L$ is zero in $\mathcal{T}/\mathfrak{d}$,
so that $L\in\mathfrak{d}$.
The reverse inclusion is clear.
Moreover, any morphism which becomes zero in $\mathcal{T}/\mathfrak{d}$
factors through an object of $\mathfrak{d}$,
proving (2).

\noindent
(3)
By (2), $\left<\mathfrak{b}\cup\mathfrak{c}\right>$
commutes with $\mathfrak{a}$.
It also commutes with $\mathfrak{c}$,
as it contains $\mathfrak{c}$.
Hence it commutes with $\left<\mathfrak{a}\cup\mathfrak{c}\right>$
by (2).
Applying the equality in (2) twice, we get
\begin{equation*}
\left<\mathfrak{a}\cup\mathfrak{c}\right>
\cap\left<\mathfrak{b}\cup\mathfrak{c}\right>
=
\left<\big(\mathfrak{a}\cap
\left<\mathfrak{b}\cup\mathfrak{c}\right>\big)
\cup\mathfrak{c}\right>
=
\left<(\mathfrak{a}\cap\mathfrak{b})\cup\mathfrak{c}\right>.
\qedhere
\end{equation*}
\end{proof}

\begin{prop}\label{prop:GluingAICategories}
Let $\mathcal{A}$ be an essentially small, cohomologically unital,
pre-triangulated $\AI$-category,
$\mathbb{L}$ an object of $\mathcal{A}$,
and $X$ a Noetherian scheme.
Let $\mathfrak{t}_1,\dots,\mathfrak{t}_k$
be thick subcategories of $H^0(\mathcal{A})$
and $U_1,\dots,U_k$ open subschemes of $X$.
We use the same notation for a thick subcategory of $H^0(\mathcal{A})$
and the corresponding full $\AI$-subcategory of $\mathcal{A}$.
For nonempty $I\subseteq\{1,\dots,k\}$ and $1\leq r\leq k$, set
$$
\mathfrak{t}_I:=
\bigg<\bigcup_{i\in I}\mathfrak{t}_i\bigg>,
\qquad
U_I:=\bigcap_{i\in I}U_i,
\qquad
\mathfrak{t}_{\left<r\right>}:=
\bigcap_{i=1}^r\mathfrak{t}_i.
$$
Assume that, for each $1\leq r<j\leq k$,
$\mathfrak{t}_{\left<r\right>}$ and $\mathfrak{t}_j$ commute.

Assume also that
$U_I$ is affine for each nonempty $I\subseteq\{1,\dots,k\}$,
and that
there are quasi-equivalences of $\AI$-categories
$$
\Phi_I:
\Pi\big(
\mathcal{A}/\mathfrak{t}_I
\big)
\xrightarrow{\simeq}
\D(U_I)_{\dg}
$$
such that
$
\Phi_I(\overline{\mathbb{L}})
\cong
\mathcal{O}_{U_I}
$
for each nonempty $I\subseteq\left\{1,\dots,k\right\}$.
Assume further that
these quasi-equivalences are
compatible with respect to inclusion of index sets,
i.e.,
for nonempty $I \subseteq J\subseteq\left\{1,\dots,k\right\}$,
the following diagram of $\AI$-categories and $\AI$-functors
commutes up to an $\AI$-natural isomorphism.
\begin{equation}\label{eqn:CommutingSquareAICategories}
\begin{tikzcd}[arrow style=tikz,>=stealth,row sep=2.5em,column sep=3.5em]
\Pi\big(
\mathcal{A}/\mathfrak{t}_I
\big)
  \arrow[r,"\Phi_I","\simeq"'] \arrow[d,""']
& \D(U_I)_{\dg}
  \arrow[d,""] \\
\Pi\big(
\mathcal{A}/\mathfrak{t}_J
\big)
  \arrow[r,"\Phi_J","\simeq"']
& \D(U_J)_{\dg}
\end{tikzcd}
\end{equation}

Then there is a quasi-equivalence of $\AI$-categories
$$
\Phi_{\left<k\right>}:
\Pi\big(
\mathcal{A}/\mathfrak{t}_{\left<k\right>}
\big)
\xrightarrow{\simeq}
\D(U_1\cup\cdots\cup U_k)_{\dg}
$$
such that
$
\Phi_{\left<k\right>}
(\overline{\mathbb{L}})
\cong
\mathcal{O}_{U_1\cup\cdots\cup U_k}
$
and such that,
for each nonempty $I \subseteq\left\{1,\dots,k\right\}$,
the following diagram of $\AI$-categories and $\AI$-functors
commutes up to an $\AI$-natural isomorphism.
$$
\begin{tikzcd}[arrow style=tikz,>=stealth,row sep=2.5em,column sep=3.5em]
\Pi\big(
\mathcal{A}/\mathfrak{t}_{\left<k\right>}
\big)
  \arrow[r,"\Phi_{\left<k\right>}","\simeq"'] \arrow[d,""']
& \D(U_1\cup\cdots\cup U_k)_{\dg}
  \arrow[d,""] \\
\Pi\big(
\mathcal{A}/\mathfrak{t}_I
\big)
  \arrow[r,"\Phi_I","\simeq"']
& \D(U_I)_{\dg}
\end{tikzcd}
$$

\end{prop}

\pagebreak
\begin{proof}
As in the proof of Lemma \ref{lem:RestrictionToSplitGeneratingSubcategory},
we may work with a small strictly unital $\AI$-category
quasi-equivalent to $\mathcal{A}$.
Indeed, a quasi-equivalence and its quasi-inverse
induce quasi-inverse functors on the corresponding localizations
by Proposition \ref{prop:LocalizationUniversalProperty}.

We use an induction on $k$.
For $k=1$,
there is nothing to prove.
Suppose that the proposition holds for some $k\in\mathbb{Z}_{\ge1}$.
Let $\mathfrak{t}_1,\dots,\mathfrak{t}_{k+1}$
and $U_1,\dots,U_{k+1}$ satisfy the assumptions of the proposition.
Consider the thick subcategories
$$
\mathfrak{t}_i'
:=
\left<\mathfrak{t}_i\cup\mathfrak{t}_{k+1}\right>,
\qquad
\mathfrak{t}_I'
:=
\bigg<\bigcup_{i\in I}\mathfrak{t}_i'\bigg>
=
\mathfrak{t}_{I\cup\{k+1\}},
$$
and the open subschemes
$$
U_i':=U_i\cap U_{k+1},
\qquad
U_I':=\bigcap_{i\in I}U_i'=U_{I\cup\{k+1\}}
$$
for $i\in\{1,\dots,k\}$ and nonempty $I\subseteq\{1,\dots,k\}$.

We claim that
$$
\mathfrak{t}_{\left<r\right>}'
:=
\bigcap_{i=1}^r\mathfrak{t}_i'
=
\left<\mathfrak{t}_{\left<r\right>}\cup\mathfrak{t}_{k+1}\right>
\quad (1\leq r\leq k)
$$
and that $\mathfrak{t}_{\left<r\right>}'$ commutes with
$\mathfrak{t}_j'$ for $1\leq r<j\leq k$.
For $r=1$, the equality holds by definition.
Suppose that the equality holds for some $r<k$.
As $\mathfrak{t}_{\left<r\right>}$ commutes with both
$\mathfrak{t}_j$ and $\mathfrak{t}_{k+1}$ for $r<j\leq k$,
Lemma \ref{lem:CommutingThickSubcategories}.(3) shows that
$\mathfrak{t}_{\left<r\right>}'$ commutes with $\mathfrak{t}_j'$ and
$$
\mathfrak{t}_{\left<r\right>}'\cap\mathfrak{t}_j'
=
\left<(\mathfrak{t}_{\left<r\right>}\cap\mathfrak{t}_j)
\cup\mathfrak{t}_{k+1}\right>.
$$
Taking $j=r+1$ gives the equality for $r+1$.
This proves the claim.

Our assumption yields quasi-equivalences
$
\Phi_{I'}:=\Phi_{I\cup\{k+1\}}:
\Pi\big(
\mathcal{A}/\mathfrak{t}_I'
\big)
\xrightarrow{\simeq}
\D(U_I')_{\dg}
$
such that $\Phi_{I'}(\overline{\mathbb{L}})\cong\mathcal{O}_{U_I'}$.
These quasi-equivalences satisfy the compatibility condition.
Therefore, by the induction hypothesis applied to the first $k$
thick subcategories and to the primed ones,
we have quasi-equivalences
$$
\Phi_{\left<k\right>}:
\Pi\big(\mathcal{A}/\mathfrak{t}_{\left<k\right>}\big)
\xrightarrow{\simeq}
\D(U_1\cup\cdots\cup U_k)_{\dg},
$$
and
$$
\Phi_{\left<k\right>'}:
\Pi\big(
\mathcal{A}/\mathfrak{t}_{\left<k\right>}'
\big)
\xrightarrow{\simeq}
\D(U_1'\cup\cdots\cup U_k')_{\dg}
$$
sending $\overline{\mathbb{L}}$ to the respective structure sheaves
up to isomorphism and satisfying the compatibility condition.
In particular,
the following diagram commutes
($
\Phi_{\left<k\right>'}
\comp
\pi_{I'}^{\left<k\right>'}
\cong
\rho_{I'}^{\left<k\right>'}
\comp
\Phi_{I'}
$).
\begin{equation}\label{eqn:Commuting1}
\begin{tikzcd}[arrow style=tikz,>=stealth,row sep=2.5em,column sep=3.5em]
\Pi\big(
\mathcal{A}/\mathfrak{t}_{\left<k\right>}'
\big)
  \arrow[r,"\Phi_{\left<k\right>'}","\simeq"'] \arrow[d,"\rho_{I'}^{\left<k\right>'}"']
& \D(U_1'\cup\cdots\cup U_k')_{\dg}
  \arrow[d,"\pi_{I'}^{\left<k\right>'}"] \\
\Pi\big(
\mathcal{A}/\mathfrak{t}_I'
\big)
  \arrow[r,"\Phi_{I'}","\simeq"']
& \D(U_I')_{\dg}
\end{tikzcd}
\end{equation}

Consider the following diagram.
\begin{equation}\label{eqn:Commuting4}
\begin{tikzcd}[arrow style=tikz,>=stealth,row sep=2.5em,column sep=-2.45em]
&
\Pi\big(
\mathcal{A}/\mathfrak{t}_{\left<k+1\right>}
\big)
  \arrow[ld, swap, "\rho^{\left<k+1\right>}_{\left<k\right>}"]
  \arrow[rd, "\rho^{\left<k+1\right>}_{k+1}"]
  \arrow[rrrr, red, bend left= 10, dashed, "^{\exists}\Phi_{\left<k+1\right>}", "\simeq"']
&
&&
&
\D(U_1\cup\cdots\cup U_{k+1})_{\dg}
  \arrow[ld, swap, "\pi^{\left<k+1\right>}_{\left<k\right>}"]
  \arrow[rd, "\pi^{\left<k+1\right>}_{k+1}"]
&
\\
\Pi\big(
\mathcal{A}/\mathfrak{t}_{\left<k\right>}
\big)
  \arrow[rd, swap, "\rho_{\left<k\right>'}^{\left<k\right>}"]
  \arrow[rrrr, red, bend left=18, "\Phi_{\left<k\right>}"{pos=.73}, "\simeq"{swap,pos=.81}]
&
&
\Pi\big(
\mathcal{A}/\mathfrak{t}_{k+1}
\big)
  \arrow[ld, "\rho^{k+1}_{\left<k\right>'}"]
  \arrow[rrrr, red, bend left=-10, "\simeq"{pos=.28}, "\Phi_{k+1}"{swap,pos=.37}]
&\hspace{25mm}&
\D(U_1\cup\cdots\cup U_k)_{\dg}
  \arrow[rd, crossing over, swap, "\pi_{\left<k\right>'}^{\left<k\right>}"]
&
&
\D(U_{k+1})_{\dg}
  \arrow[ld, "\pi^{k+1}_{\left<k\right>'}"]
\\
&
\Pi\big(
\mathcal{A}/\mathfrak{t}_{\left<k\right>}'
\big)
  \arrow[rrrr, red, bend left= -10, "\simeq", "\Phi_{\left<k\right>'}"']
&
&&
&
\D(U_1'\cup\cdots\cup U_k')_{\dg}
&
\end{tikzcd}
\end{equation}
We claim that the following hold.
\begin{enumerate}[label=(\roman*)]
\item
The left diamond is a homotopy fiber product square.
\item
The right diamond is a homotopy fiber product square.
\item
The bottom left rectangle commutes, i.e.,
$
\Phi_{\left<k\right>}
\comp
\pi_{\left<k\right>'}^{\left<k\right>}
\cong
\rho_{\left<k\right>'}^{\left<k\right>}
\comp
\Phi_{\left<k\right>'}
$.
\item
The bottom right rectangle commutes, i.e.,
$
\Phi_{k+1}
\comp
\pi^{k+1}_{\left<k\right>'}
\cong
\rho^{k+1}_{\left<k\right>'}
\comp
\Phi_{\left<k\right>'}
$.
\end{enumerate}

Once we establish (i), (ii), (iii) and (iv),
fix isomorphisms
$$
\Phi_{\left<k\right>}(\overline{\mathbb{L}})
\cong\mathcal{O}_{U_1\cup\cdots\cup U_k},
\qquad
\Phi_{k+1}(\overline{\mathbb{L}})
\cong\mathcal{O}_{U_{k+1}},
\qquad
\Phi_{\left<k\right>'}(\overline{\mathbb{L}})
\cong\mathcal{O}_{U_1'\cup\cdots\cup U_k'}.
$$
Having chosen the $\AI$-natural isomorphism in (iii),
we choose the one in (iv) so that their components at
$\overline{\mathbb{L}}$ agree in the homotopy category
under these identifications.
This is possible by the proof of (iv).
Applying Corollary \ref{cor:FiberProductPreserving}
with these choices, we obtain a quasi-equivalence
$$
\Phi_{\left<k+1\right>}:
\Pi\big(
\mathcal{A}/\mathfrak{t}_{\left<k+1\right>}
\big)
\xrightarrow{\simeq}
\D(U_1\cup\cdots\cup U_{k+1})_{\dg}
$$
satisfying
$
\Phi_{\left<k+1\right>}
\comp
\pi^{\left<k+1\right>}_{\left<k\right>}
\cong
\rho^{\left<k+1\right>}_{\left<k\right>}
\comp
\Phi_{\left<k\right>}
$
and
$
\Phi_{\left<k+1\right>}
\comp
\pi^{\left<k+1\right>}_{k+1}
\cong
\rho^{\left<k+1\right>}_{k+1}
\comp
\Phi_{k+1}
$
in the diagram (\ref{eqn:Commuting4}).
By our choice of the two $\AI$-natural isomorphisms,
the gluing isomorphism on $\overline{\mathbb{L}}$
is the identity in the homotopy category
under the above identifications.
Thus, the third component in the homotopy fiber product
represents $-\id$ as in
\eqref{eqn:LocalizationToFiberProductFunctor}.
By Proposition \ref{prop:QuasiIsomorphismOfObjects}, we have
$
\Phi_{\left<k+1\right>}(\overline{\mathbb{L}})
\cong\mathcal{O}_{U_1\cup\cdots\cup U_{k+1}}.
$

For each nonempty $I\subseteq\{1,\dots,k+1\}$,
choose $i\in I$.
The required compatibility for $\Phi_{\left<k+1\right>}$
and $\Phi_I$ follows by first restricting to $U_i$
and then to $U_I$,
using the induction hypothesis if $i\leq k$
and the compatibility of $\Phi_i$ and $\Phi_I$.

We now prove (i), (ii), (iii) and (iv) one by one.

\noindent
(i)
We use the identification
$H^0(\mathcal{A}/\mathfrak{t}_{\left<k+1\right>})
\simeq H^0(\mathcal{A})/\mathfrak{t}_{\left<k+1\right>}$
with the Verdier quotient.
Consider the images of $\mathfrak{t}_{\left<k\right>}$
and $\mathfrak{t}_{k+1}$ in
$\mathcal{A}/\mathfrak{t}_{\left<k+1\right>}$.
Since $\mathfrak{t}_{\left<k\right>}$ and $\mathfrak{t}_{k+1}$
commute and
$\mathfrak{t}_{\left<k+1\right>}
=\mathfrak{t}_{\left<k\right>}\cap\mathfrak{t}_{k+1}$,
their images are mutually orthogonal
in the homotopy category by Lemma \ref{lem:CommutingThickSubcategories}.(1).
As both subcategories are closed under shifts,
the same holds in the cohomology category.

Moreover, we have shown that
$
\left<\mathfrak{t}_{\left<k\right>}\cup\mathfrak{t}_{k+1}\right>
=
\mathfrak{t}_{\left<k\right>}'.
$
By Proposition \ref{prop:LocalizationUniversalProperty},
localizing $\mathcal{A}/\mathfrak{t}_{\left<k+1\right>}$
further by the image of $\mathfrak{t}_{\left<k\right>}$
or $\mathfrak{t}_{k+1}$
gives $\mathcal{A}/\mathfrak{t}_{\left<k\right>}$
or $\mathcal{A}/\mathfrak{t}_{k+1}$, respectively,
up to quasi-equivalence.
Similarly, by Proposition \ref{prop:LocalizationByThickClosure},
localizing by the thick subcategory
generated by both images gives
$\mathcal{A}/\mathfrak{t}_{\left<k\right>}'$.
Therefore, applying Theorem \ref{thm:MayerVietoris}
to the two full $\AI$-subcategories of
$\mathcal{A}/\mathfrak{t}_{\left<k+1\right>}$
consisting of these images,
we see that the left diamond is a homotopy fiber product square.

\noindent
(ii)
We need to show that
$\D(U_1\cup\cdots\cup U_{k+1})_{\dg}$
is quasi-equivalent to the homotopy fiber product of
$\D(U_1\cup\cdots\cup U_k)_{\dg}$
and
$\D(U_{k+1})_{\dg}$
over
$\D(U_1'\cup\cdots\cup U_k')_{\dg}$.
This is a direct consequence of
Proposition \ref{prop:PerfDescent}.

\noindent
(iii)
We need to show the commuting of the top square in the following
($
\Phi_{\left<k\right>}
\comp
\pi_{\left<k\right>'}^{\left<k\right>}
\cong
\rho_{\left<k\right>'}^{\left<k\right>}
\comp
\Phi_{\left<k\right>'}
$).
\begin{equation*}\label{eqn:Commuting2}
\begin{tikzcd}[arrow style=tikz,>=stealth,row sep=2.5em,column sep=3.5em]
\Pi\big(
\mathcal{A}/\mathfrak{t}_{\left<k\right>}
\big)
  \arrow[r,"\Phi_{\left<k\right>}","\simeq"'] \arrow[d,"\rho_{\left<k\right>'}^{\left<k\right>}"']
& \D(U_1\cup\cdots\cup U_k)_{\dg}
  \arrow[d,"\pi_{\left<k\right>'}^{\left<k\right>}"] \\
\Pi\big(
\mathcal{A}/\mathfrak{t}_{\left<k\right>}'
\big)
  \arrow[r,"\Phi_{\left<k\right>'}","\simeq"'] \arrow[d,"\rho_{i'}^{\left<k\right>'}"']
& \D(U_1'\cup\cdots\cup U_k')_{\dg}
  \arrow[d,"\pi_{i'}^{\left<k\right>'}"] \\
\Pi\big(
\mathcal{A}/\mathfrak{t}_i'
\big)
  \arrow[r,"\Phi_{i'}","\simeq"']
& \D(U_i')_{\dg}
\end{tikzcd}
\end{equation*}

For each $i\in\left\{1,\dots,k\right\}$,
the total square commutes
($
\Phi_{\left<k\right>}
\comp
\pi_{\left<k\right>'}^{\left<k\right>}
\comp
\pi_{i'}^{\left<k\right>'}
\cong
\rho_{\left<k\right>'}^{\left<k\right>}
\comp
\rho_{i'}^{\left<k\right>'}
\comp
\Phi_{i'}
$)
by the original assumption
and the induction hypothesis.
The bottom square commutes
($
\Phi_{\left<k\right>'}
\comp
\pi_{i'}^{\left<k\right>'}
\cong
\rho_{i'}^{\left<k\right>'}
\comp
\Phi_{i'}
$)
by (\ref{eqn:Commuting1}).
Therefore,
we have $\AI$-natural isomorphisms of $\AI$-functors
\begin{equation}\label{eqn:IsomorphicFunctors}
\left(
\Phi_{\left<k\right>}
\comp
\pi_{\left<k\right>'}^{\left<k\right>}
\right)
\comp
\pi_{i'}^{\left<k\right>'}
\cong
\rho_{\left<k\right>'}^{\left<k\right>}
\comp
\left(
\rho_{i'}^{\left<k\right>'}
\comp
\Phi_{i'}
\right)
\cong
\rho_{\left<k\right>'}^{\left<k\right>}
\comp
\left(
\Phi_{\left<k\right>'}
\comp
\pi_{i'}^{\left<k\right>'}
\right)
\cong
\left(
\rho_{\left<k\right>'}^{\left<k\right>}
\comp
\Phi_{\left<k\right>'}
\right)
\comp
\pi_{i'}^{\left<k\right>'}
\end{equation}

By \eqref{eqn:IsomorphicFunctors}, we have
$$
\ker\big(
\Phi_{\left<k\right>}
\comp\pi_{\left<k\right>'}^{\left<k\right>}
\big)
=
\ker\big(
\rho_{\left<k\right>'}^{\left<k\right>}
\comp\Phi_{\left<k\right>'}
\big),
$$
since a perfect complex on $U_1'\cup\cdots\cup U_k'$
is zero if and only if its restriction to each $U_i'$ is zero.

Now let $\Psi$ be a quasi-inverse of $\Phi_{\left<k\right>}$.
Then the above equality implies
$$
\ker\big(\pi_{\left<k\right>'}^{\left<k\right>}\big)
=
\ker\big(
\Psi\comp\rho_{\left<k\right>'}^{\left<k\right>}
\comp\Phi_{\left<k\right>'}
\big).
$$

Recall from the proof of Proposition \ref{prop:PerfLocalization}
that, for an open immersion $j:U\hookrightarrow Y$ of Noetherian schemes
with $Z:=Y\setminus U$,
$j^*$ is $\AI$-naturally isomorphic to the composition
$$
\D(Y)_{\dg}
\xrightarrow{\rho}
\D(Y)_{\dg}\big/\D_Z(Y)_{\dg}
\xrightarrow{\imath}
\Pi\big(\D(Y)_{\dg}\big/\D_Z(Y)_{\dg}\big)
\xrightarrow{\Pi\overline{j^*}}
\D(U)_{\dg}.
$$
Let $\mathcal{F}:\D(Y)_{\dg}\rightarrow\mathcal{B}$
be a cohomologically unital $\AI$-functor
which maps $\D_Z(Y)_{\dg}$ to zero,
where $\mathcal{B}$ is cohomologically unital,
pre-triangulated and split-closed.
By Proposition \ref{prop:LocalizationUniversalProperty},
there is an $\AI$-functor $\overline{\mathcal{F}}$
such that $\mathcal{F}\cong\rho\comp\overline{\mathcal{F}}$.
Since $\rho$ is cohomologically unital and is the identity on objects,
$\overline{\mathcal{F}}$ is cohomologically unital.
By Corollary \ref{cor:SplitClosureUniversalProperty},
there is an $\AI$-functor $\widetilde{\mathcal{F}}$
such that $\overline{\mathcal{F}}\cong\imath\comp\widetilde{\mathcal{F}}$.
Pre-composing $\widetilde{\mathcal{F}}$
with a quasi-inverse of \eqref{eqn:PerfLocalization},
we get an $\AI$-functor $\mathcal{G}:\D(U)_{\dg}\rightarrow\mathcal{B}$
such that
$$
\mathcal{F}
\cong\rho\comp\overline{\mathcal{F}}
\cong\rho\comp\imath\comp\widetilde{\mathcal{F}}
\cong j^*\comp\mathcal{G}.
$$
If $\mathcal{F}\cong j^*\comp\mathcal{G}'$
for another $\AI$-functor $\mathcal{G}'$,
then
$
\imath\comp\Pi\overline{j^*}\comp\mathcal{G}'
\cong\overline{\mathcal{F}}
$
by Proposition \ref{prop:LocalizationUniversalProperty},
and hence
$
\Pi\overline{j^*}\comp\mathcal{G}'
\cong\widetilde{\mathcal{F}}
\cong\Pi\overline{j^*}\comp\mathcal{G}
$
by Corollary \ref{cor:SplitClosureUniversalProperty}.
Thus $\mathcal{G}'\cong\mathcal{G}$
since $\Pi\overline{j^*}$ is a quasi-equivalence.

Applying this to the restriction functor $\pi_{\left<k\right>'}^{\left<k\right>}$
and the $\AI$-functor
$\Psi\comp\rho_{\left<k\right>'}^{\left<k\right>}\comp\Phi_{\left<k\right>'}$,
we obtain an $\AI$-functor $\mathcal{H}$
making the following diagram commute
up to an $\AI$-natural isomorphism.
$$
\begin{tikzcd}[arrow style=tikz,>=stealth,row sep=3em,column sep=5em]
\D(U_1\cup\cdots\cup U_k)_{\dg}
  \arrow[r,"\pi_{\left<k\right>'}^{\left<k\right>}"]
  \arrow[d,"\Psi"']
&
\D(U_1'\cup\cdots\cup U_k')_{\dg}
  \arrow[d,dashed,"\mathcal{H}"]
\\
\Pi\big(\mathcal{A}/\mathfrak{t}_{\left<k\right>}\big)
  \arrow[r,"\rho_{\left<k\right>'}^{\left<k\right>}\comp\Phi_{\left<k\right>'}"']
&
\D(U_1'\cup\cdots\cup U_k')_{\dg}
\end{tikzcd}
$$
Pre-composing with $\Phi_{\left<k\right>}$, we get
$$
\rho_{\left<k\right>'}^{\left<k\right>}
\comp\Phi_{\left<k\right>'}
\cong
\Phi_{\left<k\right>}
\comp\pi_{\left<k\right>'}^{\left<k\right>}
\comp\mathcal{H}.
$$
Evaluating at $\overline{\mathbb{L}}$, we get
$
\mathcal{H}_0(\mathcal{O}_{U_1'\cup\cdots\cup U_k'})
\cong\mathcal{O}_{U_1'\cup\cdots\cup U_k'}
$
by the induction hypothesis.
Also, by \eqref{eqn:IsomorphicFunctors},
$$
\Phi_{\left<k\right>}
\comp\pi_{\left<k\right>'}^{\left<k\right>}
\comp\mathcal{H}\comp\pi_{i'}^{\left<k\right>'}
\cong
\Phi_{\left<k\right>}
\comp\pi_{\left<k\right>'}^{\left<k\right>}
\comp\pi_{i'}^{\left<k\right>'}.
$$
Pre-composing with $\Psi$, we get
$$
\pi_{\left<k\right>'}^{\left<k\right>}
\comp\mathcal{H}\comp\pi_{i'}^{\left<k\right>'}
\cong
\pi_{\left<k\right>'}^{\left<k\right>}
\comp\pi_{i'}^{\left<k\right>'}.
$$
Thus, by the uniqueness of the factorization
through $\pi_{\left<k\right>'}^{\left<k\right>}$, we have
$
\mathcal{H}\comp\pi_{i'}^{\left<k\right>'}
\cong\pi_{i'}^{\left<k\right>'}
$
for each $i\in\left\{1,\dots,k\right\}$.

Now consider the two $\AI$-functors
$$
\pi^{k+1}_{\left<k\right>'},
\quad
\pi^{k+1}_{\left<k\right>'}\comp\mathcal{H}
:
\D(U_{k+1})_{\dg}
\rightarrow
\D(U_1'\cup\cdots\cup U_k')_{\dg}.
$$
They are $\AI$-naturally isomorphic
after restriction to each $U_i'$.
Hence the two ring homomorphisms
$$
\mathcal{O}_X(U_{k+1})
\rightarrow
\mathcal{O}_X(U_1'\cup\cdots\cup U_k')
$$
induced by these functors agree after restriction to each $U_i'$,
as conjugation by a unit in $\mathcal{O}_X(U_i')$ is trivial.
Thus they agree by the sheaf property of $\mathcal{O}_X$.

Since $U_{k+1}$ is affine,
$\mathcal{O}_{U_{k+1}}$ split-generates $\D(U_{k+1})_{\dg}$
and its endomorphism cohomology is concentrated in degree $0$.
Also,
$
H^r\big(
\operatorname{end}_{\D(U_1'\cup\cdots\cup U_k')_{\dg}}
(\mathcal{O}_{U_1'\cup\cdots\cup U_k'})
\big)=0
$
for $r<0$.
Therefore, by Lemma \ref{lem:EvaluationAtL}, we have
$$
\pi^{k+1}_{\left<k\right>'}
\cong
\pi^{k+1}_{\left<k\right>'}\comp\mathcal{H}.
$$
Thus $\id\cong\mathcal{H}$
by the uniqueness of the factorization through $\pi^{k+1}_{\left<k\right>'}$,
proving~(iii).

\noindent
(iv)
We need to show the commuting of the top square in the following
($
\Phi_{k+1}
\comp
\pi^{k+1}_{\left<k\right>'}
\cong
\rho^{k+1}_{\left<k\right>'}
\comp
\Phi_{\left<k\right>'}
$).
\begin{equation}\label{eqn:Commuting3}
\begin{tikzcd}[arrow style=tikz,>=stealth,row sep=2.5em,column sep=3.5em]
\Pi\big(
\mathcal{A}/\mathfrak{t}_{k+1}
\big)
  \arrow[r,"\Phi_{k+1}","\simeq"'] \arrow[d,"\rho^{k+1}_{\left<k\right>'}"']
& \D(U_{k+1})_{\dg}
  \arrow[d,"\pi^{k+1}_{\left<k\right>'}"] \\
\Pi\big(
\mathcal{A}/\mathfrak{t}_{\left<k\right>}'
\big)
  \arrow[r,"\Phi_{\left<k\right>'}","\simeq"'] \arrow[d,"\rho_{i'}^{\left<k\right>'}"']
& \D(U_1'\cup\cdots\cup U_k')_{\dg}
  \arrow[d,"\pi_{i'}^{\left<k\right>'}"] \\
\Pi\big(
\mathcal{A}/\mathfrak{t}_i'
\big)
  \arrow[r,"\Phi_{i'}","\simeq"']
& \D(U_i')_{\dg}
\end{tikzcd}
\end{equation}
As in \eqref{eqn:IsomorphicFunctors},
the two compositions in the top square are
$\AI$-naturally isomorphic
after restriction to each $U_i'$.
Both send $\overline{\mathbb{L}}$ to
$\mathcal{O}_{U_1'\cup\cdots\cup U_k'}$
up to isomorphism.
By the same argument as in (iii),
they induce the same ring homomorphism
on the endomorphisms of $\overline{\mathbb{L}}$
in the homotopy category.

Since $\Phi_{k+1}$ is a quasi-equivalence sending
$\overline{\mathbb{L}}$ to $\mathcal{O}_{U_{k+1}}$
and $U_{k+1}$ is affine,
$\overline{\mathbb{L}}$ split-generates
$\Pi\big(\mathcal{A}/\mathfrak{t}_{k+1}\big)$
and its endomorphism cohomology is concentrated in degree $0$.
As in (iii), the structure sheaf of $U_1'\cup\cdots\cup U_k'$
has no negative self-extensions.
Thus, by Lemma \ref{lem:EvaluationAtL},
any isomorphism between the images of $\overline{\mathbb{L}}$
extends to an $\AI$-natural isomorphism
between the two compositions,
proving (iv).
\end{proof}

\section{Computation of \texorpdfstring{$\AI$}{A-infinity}-localization}
\label{sec:ComputationOfAILocalization}

To apply Theorem~\ref{thm:MirrorCondition} in Sections~5 and~6,
we need to compute certain localized endomorphism algebras.
In this section, we explain how to find a basis for their cohomology
in terms of paths in a graded quiver
(Proposition~\ref{prop:MonomialCaseBasis}).

Let $\mathcal{A}$ be an additive $\AI$-category,
and $T$, $L_0$, $L_1$ objects in $\mathcal{A}$
such that
$L_0$, $L_1$ are indecomposable,
$L_0=L_1$ whenever $L_0$ and $L_1$ are quasi-isomorphic,
and
$T=T_1\oplus \cdots \oplus T_{\nu}$
is a finite direct sum of pairwise non-quasi-isomorphic indecomposable objects
$T_1,\dots,T_{\nu}$,
none of which is quasi-isomorphic to
$L_0$ or $L_1$.
Assume that the full $\AI$-subcategory of $\mathcal{A}$
containing
$L_0$, $L_1$, $T_1,\dots,T_{\nu}$
is minimal.
Then the $\AI$-algebra
$$
A
:=
\begin{cases}
\operatorname{end}_{\mathcal{A}}(L_0\oplus L_1\oplus T)
&
\text{if $L_0$ and $L_1$ are not quasi-isomorphic}
\\
\operatorname{end}_{\mathcal{A}}(L\oplus T)
&
\text{if }
L:=L_0=L_1
\end{cases}
$$
is minimal,
and
$A$
together with the multiplication
$a\cdot b:=(-1)^{|a|}\operatorm_2^{\mathcal{A}}(a,b)$
is a graded algebra.
We assume that
there is a graded quiver
$
\vec{Q}:=
(\vec{Q}_0,\vec{Q}_1,s,t:\vec{Q}_1\rightarrow \vec{Q}_0,|\cdot|:\vec{Q}_1\rightarrow \mathbb{Z})
$
together with
a two-sided homogeneous ideal
$\mathcal{I}$
of the path algebra $\field\vec{Q}$
contained in the arrow ideal\footnote{
The \emph{arrow ideal} $R_{\vec{Q}}$
is the two-sided ideal of $\field\vec{Q}$ generated by the arrows (=length $1$ paths) of $\vec{Q}$.
}
$R_{\vec{Q}}$,
such that
there is an isomorphism of graded $\field$-algebras
$A\cong\field\vec{Q}/\mathcal{I}$
under which each vertex in $\vec{Q}_0$
corresponds to
$L_0$, $L_1$,
or
a direct summand of $T$.

As
$\mathcal{A}/\left<T\right>\simeq \mathcal{A}/\left\{T_1,\dots, T_{\nu}\right\}$
by
Proposition \ref{prop:LocalizationByThickClosure},
there is a canonical isomorphism of graded $\field$-vector spaces
(graded $\field$-algebras when $L_0=L_1$)
\adjustbox{scale=0.925}{$
H^*\left(\hom_{\mathcal{A}/\left<T\right>}(L_0,L_1)\right)
\cong
H^*\left(\hom_{\mathcal{A}/\left\{T_1,\dots,T_{\nu}\right\}}(L_0,L_1)\right).
$}
In this section,
we will give some combinatorial methods to find a basis of
$H^*(C,\operatorm_1^{C})$,
where
\begin{center}
$
C
:=
\hom_{\mathcal{A}/\left\{T_1,\dots,T_{\nu}\right\}}(L_0,L_1)
$
and
$\operatorm_1^C$
is
$\operatorm_1^{\mathcal{A}/\left\{T_1,\dots,T_{\nu}\right\}}$
restricted to $C$.
\end{center}

Note that
$C$ is decomposed into
$C=\bigoplus_{l\ge1} C_l$,
where
$C_1:=\hom_{\mathcal{A}}(L_0,L_1)$
and
$$
C_l
:=
\bigoplus_{
\substack{
i_1,\dots,i_{l-1}
\\
\in
\left\{1,\dots,\nu\right\}
}}
\hom_{\mathcal{A}}(L_0,T_{i_1})
\otimes
\hom_{\mathcal{A}}(T_{i_1},T_{i_2})
\otimes
\cdots
\otimes
\hom_{\mathcal{A}}(T_{i_{l-2}},T_{i_{l-1}})
\otimes
\hom_{\mathcal{A}}(T_{i_{l-1}},L_1)
$$
for $l\ge2$.
We write $a_1\bullet \cdots\bullet a_l$
for the element of $C_l$ corresponding to the simple tensor
$a_1\otimes\cdots\otimes a_l$,
and call it a \emph{word} of length $l$.
If $a_1,\dots,a_l$ are homogeneous,
then its cohomological degree is
$
|a_1\bullet\cdots\bullet a_l|
:=
|a_1|+\cdots+|a_l|-l+1
$.
We have
$
\operatorm_1^{C}
=
\sum_{r\ge1} d_r,
$
where
$d_r:C_l\rightarrow C_{l-r+1}$
is defined by
$$
d_r(a_1\bullet\cdots\bullet a_l)
:=
\sum_{p=0}^{l-r}
(-1)^{|a_1|+\cdots+|a_p|-p}
a_1\bullet\cdots\bullet a_p
\bullet
\operatorm_r^{\mathcal{A}}(a_{p+1},\dots,a_{p+r})
\bullet
a_{p+r+1}\bullet\cdots\bullet a_l
$$
for $l\ge1$ and $r\ge1$.
The
$C_l\rightarrow C_{l-2}$
component of
$\left(\operatorm_1^C\right)^2=0$
is
$d_1\comp d_3 + d_2^2 + d_3 \comp d_1=0$,
and
the minimality assumption on $A$
implies $d_1=0$,
and therefore
$d_2^2=0$.

If $w\in C_l$ satisfies $\operatorm_1^C(w)=0$,
then its $C_{l-1}$-component gives
$d_2(w)=0$,
and hence $w$ defines cohomology classes
$[w]\in H^*(C,\operatorm_1^C)$
and
$[w]_{d_2}\in H^*(C,d_2)$.
In the following lemma,
we show that a certain basis of $H^*(C,d_2)$
yields a basis of $H^*(C,\operatorm_1^C)$.

\begin{lemma}\label{lem:ReducingToD2}
Let $\beta$ be a subset of $C$
such that every element $w\in \beta$
is homogeneous in cohomological degree,
belongs to $C_l$ for some $l\ge1$,
and
satisfies
$\operatorm_1^C(w)=0$.
If
$
[\beta]_{d_2}
:=
\left([w]_{d_2}\right)_{w\in\beta}
$
is a basis of
$H^*(C,d_2)$,
then
$
[\beta]
:=
\left([w]\right)_{w\in\beta}
$
is a basis of
$H^*(C,\operatorm_1^C)$.
In particular,
the assignment
$[w]\mapsto[w]_{d_2}$
for every $w\in\beta$
linearly extends to an isomorphism of graded $\field$-vector spaces
$
\Phi_\beta
:
H^*(C,\operatorm_1^C)\xrightarrow{\cong} H^*(C,d_2).
$

\end{lemma}

\begin{proof}
We have
$
H^*(C,d_2)
=
\Span_{\field}\left([\beta]_{d_2}\right)
$.
To prove
$
H^*(C,\operatorm_1^C)
=
\Span_{\field}([\beta]),
$
we will show the following using an induction on $p\in\mathbb{Z}_{\ge0}$:
\begin{equation}\label{eqn:SpanInductionHypothesis}
[x]\in\Span_{\field}([\beta])\subseteq H^*(C,\operatorm_1^C)
\text{ for any }
x\in C_{\le p}
:=
\bigoplus_{1\le l\le p}C_l
\text{ with }
\operatorm_1^C(x)=0.
\end{equation}
The assertion is clear for $p=0$,
as $C_{\le 0}=C_0=0$.
Assume that
(\ref{eqn:SpanInductionHypothesis})
holds for some $p\ge0$.
Take
$x
=
x_1+\cdots+x_{p+1}
\in C_{\le p+1}$
with
$x_l\in C_l$
for
$1\le l \le p+1$
and
$\operatorm_1^C(x)=0$.
The $C_{p}$-component of $\operatorm_1^C(x)=0$
gives $d_2(x_{p+1})=0$.
Therefore,
$
[x_{p+1}]_{d_2}\in H^*(C,d_2)
=
\Span_{\field}([\beta]_{d_2}),
$
and hence there is
$
b_{p+1}\in \Span_{\field}(\beta)
\cap
C_{p+1}
$
and
$y_{p+2}\in C_{p+2}$
such that
$x_{p+1}=b_{p+1}+ d_2(y_{p+2})\in C_{p+1}$.
It follows that
$x-b_{p+1}-\operatorm_1^C(y_{p+2})\in C_{\le p}$
satisfies
$\operatorm_1^C(x-b_{p+1}-\operatorm_1^C(y_{p+2}))=0$.
Therefore,
by the induction hypothesis
(\ref{eqn:SpanInductionHypothesis}),
we have
$
[x-b_{p+1}]
=
[x-b_{p+1}-\operatorm_1^C(y_{p+2})]
\in
\Span_{\field}([\beta]).
$
As
$[b_{p+1}]\in\Span_{\field}([\beta])$,
we obtain
$[x]\in\Span_{\field}([\beta])$,
concluding the induction.

Note that the linear independence of $[\beta]_{d_2}$ in $H^*(C,d_2)$
is equivalent to
$\Span_{\field}(\beta)\cap \im d_2=\left\{0\right\}$,
following from the observation that
$\sum_{j}\lambda_j [w_j]_{d_2}=0$
if and only if
$\sum_j\lambda_jw_j=d_2(z)$ for some $z\in C$,
for any finite index set $J$ and
$w_j\in \beta$, $\lambda_j\in\field$ for $j\in J$,
and the fact that elements in $\beta$
are linearly independent in $C$.
We will show that elements in $[\beta]$
are linearly independent in $H^*(C,\operatorm_1^C)$,
or equivalently,
$\Span_{\field}(\beta)\cap\im \operatorm_1^C=\left\{0\right\}$.

Assume that
there is
$0\ne b\in\Span_{\field}(\beta)\cap\im\operatorm_1^C$,
and choose
$
y
=
y_1+\cdots +y_q
\in C_{\le q}$
with $y_l\in C_l$
for $1\le l \le q$
and
$b=\operatorm_1^C(y)$,
such that $q$ is minimal.
Write $b=b_1+\cdots+b_q$
for $b_l\in \Span_{\field}(\beta)\cap C_l$, $1\le l\le q$.
Then the $C_{q-1}$-component of $b=\operatorm_1^C(y)$
gives
$
b_{q-1}=d_2(y_q)\in\Span_{\field}(\beta)\cap \im d_2
=
\left\{0\right\}.
$
Therefore,
$d_2(y_q)=0$
and
$[y_q]_{d_2}\in H^*(C,d_2)=\Span_{\field}([\beta]_{d_2})$,
and hence
$
y_q=b_q'+d_2(z_{q+1})
$
for some
$b_q'\in\Span_{\field}(\beta)\cap C_q$
and
$z_{q+1}\in C_{q+1}$.
It follows that
$y-b_q'-\operatorm_1^C(z_{q+1})\in C_{\le q-1}$
satisfies
$
\operatorm_1^C\left(
y-b_q'-\operatorm_1^C(z_{q+1})
\right)
=
b
$,
contradicting the minimality of $q$.
Therefore,
$\Span_{\field}(\beta)\cap\im \operatorm_1^C=\left\{0\right\}$.
\end{proof}

We will show that we can exclude words containing $e_{T_v}$
when computing $H^*(C,d_2)$.
Let
$\gamma$ be the set of words
$a_1\bullet\cdots\bullet a_l$ in $C$
such that $a_q=e_{T_v}$ for some $2\le q\le l-1$
and $1\le v\le \nu$,
and consider its span
$\left<\gamma\right>:=\Span_{\field}(\gamma)\subseteq C$.

\begin{lemma}\label{lem:ExcludeUnits}
The span $\left<\gamma\right>$
defines an acyclic subcomplex of $(C,d_2)$,
that is,
$H^*(\left<\gamma\right>,d_2)=0$.
In particular,
the quotient map induces an isomorphism of graded $\field$-vector spaces
$
H^*(C,d_2)
\xrightarrow{\cong}
H^*(C/\left<\gamma\right>,d_2)
$.

\end{lemma}

\begin{proof}

For
$
w
=
a_1\bullet \cdots\bullet a_{q-1}\bullet e_{T_v}\bullet a_{q+1}\bullet\cdots\bullet a_l
\in
\gamma
$,
where $a_q:=e_{T_v}$,
we have
\begin{align*}
d_2(w)
=&
\sum_{p=0}^{q-3}
(-1)^{|a_1|+\cdots+|a_p|-p}
a_1\bullet \cdots
\bullet a_{p}\bullet
\operatorm_2^{\mathcal{A}}(a_{p+1},a_{p+2})
\bullet a_{p+3}\bullet\cdots
\bullet a_{q-1}\bullet e_{T_v}\bullet a_{q+1}\bullet\cdots\bullet a_l
\\
&+
(-1)^{|a_1|+\cdots+|a_{q-2}|-q+2}
a_1\bullet\cdots\bullet a_{q-2}\bullet
\operatorm_2^{\mathcal{A}}(a_{q-1},e_{T_v})
\bullet a_{q+1}\bullet\cdots\bullet a_l
\\
&+
(-1)^{|a_1|+\cdots+|a_{q-1}|-q+1}
a_1\bullet\cdots\bullet a_{q-1}\bullet
\operatorm_2^{\mathcal{A}}(e_{T_v},a_{q+1})
\bullet a_{q+2}\bullet\cdots\bullet a_l
\\
&+
\sum_{p=q}^{l-2}
(-1)^{|a_1|+\cdots+|a_p|-p}
a_1\bullet \cdots\bullet a_{q-1}\bullet e_{T_v}\bullet a_{q+1}\bullet
\cdots
\bullet a_{p}\bullet
\operatorm_2^{\mathcal{A}}(a_{p+1},a_{p+2})
\bullet a_{p+3}\bullet\cdots\bullet a_l.
\end{align*}
The terms in the second and third lines cancel each other,
since
$
\operatorm_2^{\mathcal{A}}(a_{q-1},e_{T_v})
=
(-1)^{|a_{q-1}|}
a_{q-1}$
and
$
\operatorm_2^{\mathcal{A}}(e_{T_v},a_{q+1})
=
a_{q+1}
$,
and therefore,
we have
$d_2(w)\in\left<\gamma\right>$.
It follows that
$d_2(\left<\gamma\right>)\subseteq\left<\gamma\right>$,
and hence $d_2$ restricts to a differential
$d_2:\left<\gamma\right>\rightarrow\left<\gamma\right>$
on $\left<\gamma\right>$.
That is,
$(\left<\gamma\right>,d_2)$
defines a subcomplex of $(C,d_2)$.

For each
$X$, $Y\in\left\{L_0,L_1,T_1,\dots,T_{\nu}\right\}$,
choose a basis of
$\hom_{\mathcal{A}}(X,Y)$
consisting of images of paths
in $\vec{Q}$
from the vertex corresponding to $X$
to the vertex corresponding to $Y$.
Since $\mathcal{I}\subseteq R_{\vec{Q}}$,
the chosen basis of $\hom_{\mathcal{A}}(X,X)$ contains the unit $e_X$,
and all basis elements other than the units belong to $R_{\vec{Q}}/\mathcal{I}$.
Therefore,
words in $\gamma$ of the form
$w=a_1\bullet \cdots\bullet a_{q-1}\bullet e_{T_v}\bullet a_{q+1}\bullet\cdots\bullet a_l$,
where each $a_p$ is a basis element
and
$a_q=e_{T_v}$ is its first unit factor,
form a basis of $\left<\gamma\right>$.

For
those basis words $w$,
define
$$
w^+:=a_1\bullet \cdots\bullet a_{q-1}\bullet e_{T_v}\bullet e_{T_v}\bullet a_{q+1}\bullet\cdots\bullet a_l\in \gamma.
$$
The assignment
$w\mapsto (-1)^{|a_1|+\cdots+|a_{q-1}|-q+2}\ w^+$
for those words
linearly extends to a map
$h:\left<\gamma\right>\rightarrow\left<\gamma\right>$.
One can check that the identity
$$
d_2\comp h + h\comp d_2=\id_{\left<\gamma\right>}
$$
holds on
$\left<\gamma\right>$.
Therefore,
$H^*(\left<\gamma\right>,d_2)=0$,
and hence
$
H^*(C,d_2)
\cong
H^*(C/\left<\gamma\right>,d_2)
$.
\end{proof}

Let $\mathcal{P}$
be the set of
all paths
$P:=\alpha^1\cdots\alpha^n$
of length $n\in\mathbb{Z}_{\ge0}$
in $\vec{Q}$
from the vertex corresponding to $L_0$
to the vertex corresponding to $L_1$.
More precisely,
when $n\ge1$,
$\alpha^i\in\vec{Q}_1$
for $i\in\left\{1,\dots,n\right\}$,
$s(\alpha^1)\in\vec{Q}_0$ corresponds to $L_0$,
and
$t(\alpha^n)\in\vec{Q}_0$ corresponds to $L_1$.
(Its image in $A\cong \field\vec{Q}/\mathcal{I}$ may be zero.)
When $L:=L_0=L_1$ and $n=0$,
we include $P=e_L$.
For a fixed path $P\in\mathcal{P}$
of length $n\ge1$
and
any subset
$
J_{\bullet}
:=
\left\{j_1,\dots,j_{l-1}\right\}
$
of
$
\left\{1,\dots,n-1\right\}
$
with
$1\le l\le n$
and
$1\le j_1<\cdots<j_{l-1}\le n-1,$
we put
$$
w_{(P,J_{\bullet})}
:=
\underbrace{\alpha^1\cdots \alpha^{j_1}}_{a_1}
\hspace{1mm}\bullet\hspace{1mm}
\underbrace{\alpha^{j_1+1}\cdots \alpha^{j_2}}_{a_2}
\hspace{1mm}\bullet\hspace{1mm}
\cdots
\hspace{1mm}\bullet\hspace{1mm}
\underbrace{\alpha^{j_{l-1}+1}\cdots \alpha^n}_{a_l}.
$$
In particular,
$w_{(P,\emptyset)}=P$.
We put $w_{(e_L,\emptyset)}:=e_L$.

Let $\delta_P$ be
the set of nonzero images of the words $w_{(P,J_{\bullet})}$ in $C/\left<\gamma\right>$.
(We identify each word in $C$ having no internal unit factors $e_{T_{v}}$ with its image in $C/\left<\gamma\right>$)
Note that
$
w_{(P,J_{\bullet})}
$
belongs to $\delta_P$
if and only if
it satisfies
the following two conditions:
\begin{itemize}
\item
It is divided by $\bullet$ only at vertices corresponding to direct summands of $T$,
equivalently,
$J_{\bullet}\subseteq I_P$,
where
$$
I_P
:=
\left\{i\in\left\{1,\dots,n-1\right\}
|\
t(\alpha^i)
\text{ corresponds to  a direct summand of $T$}
\right\}.
$$
\item
Each divided factor $a_i$ has nonzero image in
$A\cong\field\vec{Q}/\mathcal{I}$,
equivalently,
$a_p\notin \mathcal{I}$
for every $p\in\left\{1,\dots,l\right\}$.
\end{itemize}
Therefore,
we have
$$
\delta_P
=
\left\{
w_{(P,J_{\bullet})}
\left|\
J_{\bullet}\subseteq I_P,\ \text{and }
a_p\notin\mathcal{I}
\text{ for every }
p\in\left\{1,\dots,l\right\}
\right.
\right\}
\subseteq
C/\left<\gamma\right>.
$$

We set $\delta:=\bigcup_{P\in\mathcal{P}}\delta_P$,
then one can check that
$
\left<\delta\right>
:=
\Span_{\field}(\delta)
=
C/\left<\gamma\right>.
$
Since
\begin{align}\label{eqn:d2formula}
\begin{split}
d_2(w_{(P,J_{\bullet})})
&=
\sum_{k=1}^{l-1}
(-1)^{|a_1|+\cdots+|a_{k-1}|-k+1}
a_1\bullet\cdots\bullet a_{k-1}\bullet
\operatorm_2^{\mathcal{A}}(a_k,a_{k+1})
\bullet a_{k+2}\bullet\cdots\bullet a_l
\\
&=
\sum_{k=1}^{l-1}
(-1)^{|a_1|+\cdots+|a_{k}|-k+1}
a_1\bullet\cdots\bullet a_{k-1}\bullet
a_k a_{k+1}
\bullet a_{k+2}\bullet\cdots\bullet a_l
\\
&=
\sum_{k=1}^{l-1}
(-1)^{|a_1|+\cdots+|a_{k}|-k+1}
w_{(P,J_{\bullet}\setminus\left\{j_k\right\})},
\end{split}
\end{align}
it follows that
$d_2(\left<\delta_P\right>)\subseteq\left<\delta_P\right>$,
and hence we can define
$H^*(\left<\delta_P\right>,d_2)$.

Let $\beta_P$
be the subset of $\delta_P$
consisting of words
$
w_{(P,J_{\bullet})}=
a_1\bullet\cdots\bullet a_l
$
in
$
C
$
satisfying the following:
$$
\setlength{\arraycolsep}{0pt}
\renewcommand{\arraystretch}{1.2}
w_{(P,J_{\bullet})}=
\begin{matrix}
\begin{array}{c}
{\color{red}\scriptstyle L_0}\\
\vphantom{a_1^{n_1}}
\end{array}
&
\underbrace{
  \begin{array}{ccc}
  {\color{red}\scriptstyle \rightarrow}
  &
  {\color{red}\scriptstyle L_{\bullet}\rightarrow\cdots\rightarrow L_{\bullet}}
  &
  {\color{red}\scriptstyle \rightarrow}
  \\
  \alpha^1 & \cdots & \alpha^{j_1}
  \end{array}
}_{a_1}
&
\begin{array}{c}
{\color{red}\scriptstyle T}\\
\hspace*{1mm}\bullet\hspace*{1mm}
\end{array}
&
\underbrace{
  \begin{array}{ccc}
  {\color{red}\scriptstyle \rightarrow}
  &
  {\color{red}\scriptstyle L_{\bullet}\rightarrow\cdots\rightarrow L_{\bullet}}
  &
  {\color{red}\scriptstyle \rightarrow}
  \\
  \alpha^{j_1+1} & \cdots & \alpha^{j_2}
  \end{array}
}_{a_2}
&
\begin{array}{c}
{\color{red}\scriptstyle T}\\
\hspace*{1mm}\bullet\hspace*{1mm}
\end{array}
&
\begin{array}{c}
{\color{red}\scriptstyle \rightarrow\cdots\rightarrow}\\
\cdots
\end{array}
&
\begin{array}{c}
{\color{red}\scriptstyle T}\\
\hspace*{1mm}\bullet\hspace*{1mm}
\end{array}
&
\underbrace{
  \begin{array}{ccc}
  {\color{red}\scriptstyle \rightarrow}
  &
  {\color{red}\scriptstyle L_{\bullet}\rightarrow\cdots\rightarrow L_{\bullet}}
  &
  {\color{red}\scriptstyle \rightarrow}
  \\
  \alpha^{j_{l-1}+1} & \cdots & \alpha^n
  \end{array}
}_{a_l}
&
\begin{array}{c}
{\color{red}\scriptstyle L_1}\\
\vphantom{a_l^{n_l}}
\end{array}
\end{matrix}
$$
\begin{itemize}

\item
$t(\alpha^j)=s(\alpha^{j+1})\in\vec{Q}_0$
does not correspond to a direct summand of $T$
for each
$j\in\left\{1,\dots,n-1\right\}\setminus J_{\bullet}$
(hence corresponds to a direct summand of $L_{\bullet}:=L_0\oplus L_1$),

\item
$\operatorm_2^{\mathcal{A}}(a_i,a_{i+1})=0$
in
$A\cong\field\vec{Q}/\mathcal{I}$
for all
$i\in\left\{1,\dots,l-1\right\}$.
\end{itemize}
We set
$\beta:=\bigcup_{P\in\mathcal{P}}\beta_P$.
By the second condition,
we have $d_2(w)=0$ for every $w\in\beta$.

\begin{prop}\label{prop:MonomialCaseBasis}

Suppose that
$\mathcal{I}$
is \emph{monomial},
that is,
$\mathcal{I}$
is generated by a set $I$
of some paths
$b^1\cdots b^m$ in $\vec{Q}$ of length $m\ge2$
(i.e.,
$b^j\in\vec{Q}_1$ with
$t(b^j)=s(b^{j+1})$
for $1\le j\le m-1$)\footnote{
In particular,
this implies that $A\cong \field\vec{Q}/\mathcal{I}$ is a \emph{monomial algebra}.
},
such that there is at most one
$j\in\left\{1,\dots,m-1\right\}$
such that
$t(b^j)=s(b^{j+1})$
corresponds to a direct summand of $T$.

Then there is an isomorphism of $\field$-vector spaces
\begin{equation*}
H^*(C/\left<\gamma\right>,d_2)
\cong
\bigoplus_{P\in\mathcal{P}}
H^*(\left<\delta_P\right>,d_2).
\end{equation*}
Moreover,
$
[\beta_P]_{d_2}
:=
\left([w]_{d_2}\right)_{w\in\beta_P}
$
is a basis of
$H^*(\left<\delta_P\right>,d_2)$
for each $P\in\mathcal{P}$,
and therefore
$
[\beta]_{d_2}
:=
\left([w]_{d_2}\right)_{w\in\beta}
$
is a basis of
$
H^*\left(
C,d_2
\right).
$
If we further assume that
every element
$a_1\bullet\cdots\bullet a_l$
in $\beta$
satisfies
$$
\operatorm_r^{\mathcal{A}}(a_i,a_{i+1},\dots,a_{i+r-1})=0
\text{ in }
A\cong\field\vec{Q}/\mathcal{I}
\text{ for all }
3\le r \le l
\text{ and }
1\le i \le l-r+1,
$$
then $[\beta]:=\left([w]\right)_{w\in\beta}$ is a basis of $H^*(C,\operatorm_1^C)$.

\end{prop}

\begin{proof}

Since $\mathcal{I}$ is monomial,
the nonzero images of paths form a basis of
$A\cong\field\vec{Q}/\mathcal{I}$.
Thus every basis word in $C/\left<\gamma\right>$
belongs to exactly one $\delta_P$,
where $P$ is obtained by concatenating its factors.
This
together with the fact
$d_2(\left<\delta_P\right>)\subseteq\left<\delta_P\right>$
yields an
isomorphism of cochain complexes
$
(C/\left<\gamma\right>,d_2)
\cong
\bigoplus_{P\in\mathcal{P}}
(\left<\delta_P\right>,d_2),
$
and hence
an isomorphism of $\field$-vector spaces
\begin{equation*}\label{eqn:DecompositionIntoDeltaP}
H^*(C/\left<\gamma\right>,d_2)
\cong
\bigoplus_{P\in\mathcal{P}}
H^*(\left<\delta_P\right>,d_2).
\end{equation*}

Now we show the following
for each $P\in\mathcal{P}$:
\begin{equation}\label{eqn:ToShowForEachP}
[\beta_P]_{d_2}
:=
\left([w]_{d_2}\right)_{w\in\beta_P}
\text{ is a basis of }
H^*(\left<\delta_P\right>,d_2).
\end{equation}
If $L:=L_0=L_1$ and $P=e_L$,
then $\delta_{e_L}=\left\{e_L\right\}$,
$e_L\in\beta$,
$d_2(e_L)=0$,
and
$
H^*(\left<\delta_{e_L}\right>,d_2)
=
\left<[e_L]_{d_2}\right>,
$
and thus (\ref{eqn:ToShowForEachP}) holds.
If $\delta_P=\emptyset$,
then
(\ref{eqn:ToShowForEachP})
is trivially satisfied.
Thus we may assume
$n\ge1$ and $\delta_P\ne \emptyset$.
Note that
\begin{align*}
\delta_P
=&
\big\{
w_{(P,J_{\bullet})}
|\
J_{\bullet}\subseteq I_P,\ \text{and }
J_{\bullet}\cap\left\{s,\dots,s+m-2\right\}
\ne\emptyset
\text{ whenever }
\alpha^s\cdots\alpha^{s+m-1}=b^1\cdots b^{m}
\\
&
\hspace{66mm}
\text{ for some }b^1\cdots b^m\in I\text{ and }1\le s\le n-m+1
\big\}.
\end{align*}
For each occurrence
$\alpha^s\cdots \alpha^{s+m-1}=b^1\cdots b^m$
of a generating relation in $P$,
by hypothesis on $I$,
$
I_P\cap \left\{s,\dots,s+m-2\right\}
$
has at most one element.
Indeed,
it
has exactly one element
since
$$
\emptyset
\ne
J_{\bullet}
\cap
\left\{s,\dots,s+m-2\right\}
\subseteq
I_P\cap \left\{s,\dots,s+m-2\right\}
$$
for each
$w_{(P,J_{\bullet})}\in\delta_P\ne\emptyset$.
Therefore,
$$
\delta_P
=
\left\{w_{(P,J_{\bullet})}
|\
K_P\subseteq J_{\bullet}\subseteq I_P\right\}
\ \text{where}\
K_P
:=
\bigcup_{\substack{
b^1\cdots b^m\in I,\ 1\le s\le n-m+1
\\
\alpha^s\cdots\alpha^{s+m-1}=b^1\cdots b^{m}
}}
(I_P\cap \left\{s,\dots,s+m-2\right\}).
$$

Note that an element
$w_{(P,J_{\bullet})}\in\delta_P$
belongs to $\beta_P$
if and only if:
\begin{itemize}
\item
$t(\alpha^j)=s(\alpha^{j+1})\in\vec{Q}_0$
does not correspond to a summand of $T$
for each
$j\in\left\{1,\dots,n-1\right\}\setminus J_{\bullet}$,
equivalently,
$J_{\bullet}=I_P$,
\item
$\operatorm_2^{\mathcal{A}}(a_i,a_{i+1})=0$
in
$A\cong\field\vec{Q}/\mathcal{I}$
for all
$i\in\left\{1,\dots,l-1\right\}$,
equivalently,
$J_{\bullet}=K_P$.
\end{itemize}
Consequently,
$$
\beta_P
=
\left\{w_{(P,J_{\bullet})}
|\
K_P= J_{\bullet}= I_P\right\}.
$$
We now prove (\ref{eqn:ToShowForEachP})
by dividing into two cases:

\noindent
\textbf{Case 1}: $K_P\subsetneq I_P$.

In this case,
$\beta_P=\emptyset$.
Let
$q:=\min(I_P\setminus K_P)$,
and
define
$h_P:\left<\delta_P\right>\rightarrow\left<\delta_P\right>$
by
$$
h_P\left(w_{(P,J_{\bullet})}\right)
:=
\begin{cases}
(-1)^{|\alpha^1|+\cdots+|\alpha^q|-\#(J_{\bullet}\cap\left\{1,\dots,q-1\right\})}
w_{(P,J_{\bullet}\cup \left\{q\right\})},
&
\text{if }q\notin J_{\bullet},
\\
0,
&
\text{if }q\in J_{\bullet}.
\end{cases}
$$
Together with (\ref{eqn:d2formula}),
this gives
$$
d_2\comp h_P + h_P\comp d_2=\id_{\left<\delta_P\right>}
$$
on
$\left<\delta_P\right>$.
Therefore,
$H^*(\left<\delta_P\right>,d_2)=0$
and hence
$[\beta_P]_{d_2}=\emptyset$
is its basis.

\noindent
\textbf{Case 2}: $K_P= I_P$.

In this case,
$\beta_P=\left\{w_{(P,I_P)}\right\}$
is a singleton,
and
$d_2\left(w_{(P,I_P)}\right)=0$.
Therefore,
$H^*(\left<\delta_P\right>,d_2)=\left<[w_{(P,I_P)}]_{d_2}\right>$
is one-dimensional,
having
$[\beta_P]_{d_2}=\left\{[w_{(P,I_P)}]_{d_2}\right\}$
as its basis.

Therefore,
by Lemma \ref{lem:ExcludeUnits},
we conclude that $[\beta]_{d_2}$ is a basis of $H^*(C,d_2)$.
Under the additional assumption on the higher products,
every $w\in\beta$ satisfies
$\operatorm_1^C(w)=0$.
Lemma \ref{lem:ReducingToD2}
therefore shows that $[\beta]$ is a basis of $H^*(C,\operatorm_1^C)$.
\end{proof}

\section{HMS for nodal chains/cycles of projective lines}
\label{sec:NodalCurves}

\begingroup
\linespread{0.94}\selectfont
\setlength{\parskip}{3pt}
Lekili and Perutz \cite[Theorem~A(iii)]{LP12}
established homological mirror symmetry
between the once-punctured torus and the nodal cubic.
Keating \cite[Proposition~4.4]{Kea18} treated the case of three punctures by a covering argument.
Lekili and Polishchuk \cite[Theorem~B(i)]{LP17}
extended this result to $n$-punctured tori
and cycles of $n$ projective lines.
Building on the work of Burban and Drozd \cite{BD11}
on Auslander orders,
they subsequently established homological mirror symmetry
for a more general class of nodal stacky curves,
including chains and cycles of projective lines
\cite[Theorem~B]{LP18}.
(Note that for the cycles,
their perfect derived categories admit no tilting objects.)
For chains with affine components,
see also \cite[Theorem~A and Propositions~3.2.2,
4.1.3 and 4.2.1]{LP18}.
In particular, the case where both ends are affine lines
is explicitly discussed by Evans and Lekili
\cite[Section~1.2]{EL19}.

In this section,
we revisit these examples
from the viewpoint of $\AI$-localization.
In all examples below,
one can either construct a rigid tensor-triangulated structure
on the derived Fukaya category
and verify the mirror condition,
or verify the Zariski mirror condition directly.
Here we focus on the computation of
the localized endomorphism algebras
and leave the remaining verifications to the reader.
This gives new proofs of HMS for chains and cycles within a common framework.

We assume that the reader is familiar with computations in
the partially wrapped Fukaya categories of graded marked surfaces.
There are several references with different conventions
(see, for example, \cite{HKK,LP18,LP20}).
Here we follow the present author's lecture notes
\cite{Rho25}.\footnote{
The lecture notes, together with the software
used for the computations,
are available on the author's webpage.
}
\par\endgroup

\begin{ex}[Mirror of $\mathbb{P}^1$]
Let $\Sigma$ be a cylinder with the horizontal line field,
and one stop on each boundary.
Denote by
$\mathcal{A}:=W\Fuk(\Sigma)$
the partially wrapped Fukaya category of $\Sigma$.
\newsavebox{\quiverlabelbox}
\newcommand{\quiverlabel}[1]{\mathpalette\quiverlabelsize{#1}}
\newcommand{\quiverlabelsize}[2]{
  \begingroup
  \sbox{\quiverlabelbox}{$#1#2$}
  \makebox[\wd\quiverlabelbox][c]{\raisebox{0pt}[\ht\quiverlabelbox][\dp\quiverlabelbox]{\scalebox{1.732}{\usebox{\quiverlabelbox}}}}
  \endgroup
}
$$
\begin{tabular}{@{}c@{\quad}c@{\quad}c@{}}
$\Sigma=$\hspace{-7mm}
  \begin{tabular}[t]{@{}c@{}}
    \begin{tikzpicture}[x=4.8mm,y=6mm,baseline=0pt,
        thick,line cap=round,line join=round,inner sep=1pt,>=stealth]
      \pgfmathsetmacro{\rimAtStop}{.5*sqrt(1-(.96/2)^2)}

      \draw[yellow!75!orange,semithick,dashed]
        (.16,-2) arc (-90:-180:.5 and 2)
        (.16,2) arc (90:180:.5 and 2);
      \draw[yellow!75!orange,semithick,dashed]
        (3.84,-2) arc (-90:-180:.5 and 2)
        (3.84,2) arc (90:180:.5 and 2);

      \draw[yellow!75!orange,semithick,->]
        (.16,2) arc (90:50:.5 and 2);
      \draw[yellow!75!orange,semithick,->]
        (.652,.347) arc (10:-26:.5 and 2);
      \draw[yellow!75!orange,semithick]
        (.575,-1.118) arc (-34:-90:.5 and 2);

      \draw[yellow!75!orange,semithick,->]
        (4.289,-.877) arc (-26:10:.5 and 2);
      \draw[yellow!75!orange,semithick]
        (4.161,1.532) arc (50:90:.5 and 2);
      \draw[yellow!75!orange,semithick,->]
        (3.84,-2) arc (-90:-34:.5 and 2);

      \draw[black,dashed]
        (4,-2) arc (-90:-180:.5 and 2)
        (4,2) arc (90:180:.5 and 2);

      \draw[mygreen1]
        (.347,1.44) -- ({\rimAtStop+.09},1.44)
        arc (90:-90:.53 and .48) -- (.485,.48);
      \draw[blue]
        (4.347,1.44) -- ({\rimAtStop+3.91},1.44)
        arc (90:270:.53 and .48) -- (4.485,.48);
      \draw[orange] (.433,-1) -- (4.433,-1);

      \draw[black,very thick] (0,0) ellipse (.5 and 2);
      \draw[black,very thick] (0,2) -- (4,2);
      \draw[black,very thick] (0,-2) -- (4,-2) arc (-90:90:.5 and 2);

      \fill[red] (\rimAtStop,.96) circle[radius=2.5pt];
      \fill[red] ({\rimAtStop+4},.96) circle[radius=2.5pt];
      \node[mygreen1,anchor=west] at (1.045,.96) {$T^-$};
      \node[blue,anchor=east] at (3.455,.96) {$T^+$};
      \node[orange,anchor=south] at (2.1,-.93) {$\mathbb{L}$};

      \node[black,right,inner sep=0pt,scale=.8] at (-.255,0) {$a^-$};
      \node[black,right,inner sep=0pt,scale=.8] at (.786,-.25) {$b^-$};
      \node[black,left,inner sep=0pt,scale=.8] at (4.326,-.25) {$a^+$};
      \node[black,left,inner sep=0pt,scale=.8] at (3.19,-.3) {$b^+$};
    \end{tikzpicture}
    \\
    \noalign{\vskip 6mm}
    \llap{$\vec{Q}=\quad$\enspace}\resizebox{31.1mm}{!}{\begin{tikzpicture}[overlay,baseline=0pt,xshift=3.277cm]
      \draw[red,line width=.65pt,line cap=round]
        (-2.121,.291) .. controls (-2.044,.152) and (-2.044,.023)
        .. (-2.121,-.116);
      \draw[red,line width=.65pt,line cap=round]
        (-.434,.4) .. controls (-.207,.651) and (.207,.651)
        .. (.434,.4);
      \draw[red,line width=.65pt,line cap=round]
        (-.434,-.225) .. controls (-.207,-.476) and (.207,-.476)
        .. (.434,-.225);
      \draw[red,line width=.65pt,line cap=round]
        (2.118,.291) .. controls (2.041,.152) and (2.041,.023)
        .. (2.118,-.116);
    \end{tikzpicture}\begin{tikzcd}[ampersand replacement=\&,arrow style=tikz,column sep=22mm,
        arrows={line width=.65pt,>={Stealth[length=4pt,width=3.5pt]}}]
      \mkern-7mu\quiverlabel{T^-}\mkern7mu
        \arrow[r,bend left=25,"\quiverlabel{b^-}"{yshift=2.5pt}]
      \&
      \quiverlabel{\mathbb{L}}
        \arrow[l,bend left=25,"\quiverlabel{a^-}"{yshift=-4.5pt}]
        \arrow[r,bend left=25,"\quiverlabel{a^+}"{yshift=2.5pt}]
      \&
      \mkern7mu\quiverlabel{T^+}\mkern-7mu
        \arrow[l,bend left=25,"\quiverlabel{b^+}"{yshift=-4.5pt}]
    \end{tikzcd}}
    \\
    \noalign{\vskip 3mm}
    $\displaystyle \mathcal{I}=\bigl\langle a^-b^-,\ a^+b^+,\ b^-a^+,\ b^+a^- \bigr\rangle$
  \end{tabular}
  &
  \hspace{-10mm}
  $\longleftrightarrow$
  \hspace{1mm}
  &
  \begin{tikzpicture}[x=6mm,y=6mm,baseline=0pt]
    \draw[black,very thick] (0,0) circle (2);
    \draw[black,very thick] (0,-2) arc (-90:90:.4 and 2);

    \draw[blue,thick,shorten <=2pt,shorten >=2pt]
      (-2,-3.15) -- (2,-3.15);
    \filldraw[blue,thick] (-2,-3.15) circle (2pt);
    \draw[blue,thick] (2,-3.15) circle (2pt);
    \node[blue,above] at (0,-3.15) {$U_1$};

    \draw[mygreen1,thick,shorten <=2pt,shorten >=2pt]
      (-2,-4.15) -- (2,-4.15);
    \draw[mygreen1,thick] (-2,-4.15) circle (2pt);
    \filldraw[mygreen1,thick] (2,-4.15) circle (2pt);
    \node[mygreen1,above] at (0,-4.15) {$U_2$};
  \end{tikzpicture}
\end{tabular}
$$

Let $\mathbb{L}$, $T^+$, $T^-$ be arcs in $\Sigma$ as shown in the picture,
and
$a^{\pm}\in\hom_{\mathcal{A}}(\mathbb{L},T^{\pm})$,
$b^{\pm}\in\hom_{\mathcal{A}}(T^{\pm},\mathbb{L})$
be wrapped morphisms between them
such that
$|a^{\pm}|=0$,
$|b^{\pm}|=1$
(which is possible by an appropriate choice of gradings on the arcs).
Then
$
\operatorname{end}_{\mathcal{A}}(\mathbb{L}\oplus T^+\oplus T^-)
\cong
\field\vec{Q}/\mathcal{I}
$
as graded algebras.
This $\AI$-algebra
is minimal,
and the quadrilateral gives
\begin{equation}\label{eqn:P1HigherOperations}
\operatorm_4^{\mathcal{A}}(a^+,b^+,a^-,b^-)
=
\operatorm_4^{\mathcal{A}}(a^-,b^-,a^+,b^+)
=
e_{\mathbb{L}}.
\end{equation}
Set
$
T_1:=T^+
$
and
$
T_2:=T^-,
$
then
we have
$(T_1)_{\otimes}=\left<T^+\right>$
and
$(T_2)_{\otimes}=\left<T^-\right>$.

By Proposition \ref{prop:MonomialCaseBasis},
we have
\begingroup
\setlength{\jot}{2pt}
\begin{align*}
H^*\left(\operatorname{end}_{\mathcal{A}/\left<T^+\right>}(\mathbb{L})\right)
&=
\left<
e_{\mathbb{L}},\
a^+\bullet b^+,\
a^+\bullet b^+a^+ \bullet b^+,\
a^+\bullet b^+ a^+\bullet b^+ a^+\bullet b^+,\dots
\right>
\\*
&\cong
\field[x]
\quad
\text{where }
x:=a^+\bullet b^+,
\\[2pt]
H^*\left(\operatorname{end}_{\mathcal{A}/\left<T^-\right>}(\mathbb{L})\right)
&=
\left<
e_{\mathbb{L}},\
a^-\bullet b^-,\
a^-\bullet b^-a^- \bullet b^-,\
a^-\bullet b^- a^-\bullet b^- a^-\bullet b^-,\dots
\right>
\\*
&\cong
\field[y]
\quad
\text{where }
y:=a^-\bullet b^-,
\displaybreak[4]\\[2pt]
H^*\left(\operatorname{end}_{\mathcal{A}/\left<T^+,T^-\right>}(\mathbb{L})\right)
&=
\big\langle
e_{\mathbb{L}},\
a^+\bullet b^+,\
a^+\bullet b^+a^+ \bullet b^+,\
a^+\bullet b^+ a^+\bullet b^+ a^+\bullet b^+,\dots,
\\
&
\phantom{
=
\big\langle
e_{\mathbb{L}},\ \
}
a^-\bullet b^-,\
a^-\bullet b^-a^- \bullet b^-,\
a^-\bullet b^- a^-\bullet b^- a^-\bullet b^-,\dots
\big\rangle
\\*
&\cong
\field[x,y]/(xy-1)
\quad
\text{where }
x:=a^+\bullet b^+,\
y:=a^-\bullet b^-,
\end{align*}
\endgroup%
where the relation $xy=yx=1$
comes from
(\ref{eqn:P1HigherOperations}).
They are all formal as all elements have zero degree.
It follows that
$$
U_1
=
\Spec\left(\field[x]\right)
=
\mathbb{A}^1,
\quad
U_2
=
\Spec\left(\field[y]\right)
=
\mathbb{A}^1,
\quad
U_{12}
=
\Spec\left(
\field[x,y]/(xy-1)
\right)
=
\Gm,
$$
and therefore
$
X
=
\mathbb{A}^1
\underset{\Gm}{\cup}
\mathbb{A}^1
=
\mathbb{P}^1.
$
By Theorem \ref{thm:MirrorCondition},
we have
$D^{\pi}W\Fuk(\Sigma)\simeq\Perf(\mathbb{P}^1)$.

\end{ex}

\begin{ex}[Mirror of
$
\mathbb{P}^1
\underset{\operatorname{pt}}{\cup}
\mathbb{P}^1
$]
Let $\Sigma$ be a cylinder with the horizontal line field,
and one stop on each boundary and one interior stop
(=a fully-stopped boundary component).
Denote by
$\mathcal{A}:=W\Fuk(\Sigma)$
the partially wrapped Fukaya category of $\Sigma$.
\providecommand{\quiverlabel}[1]{{#1}}
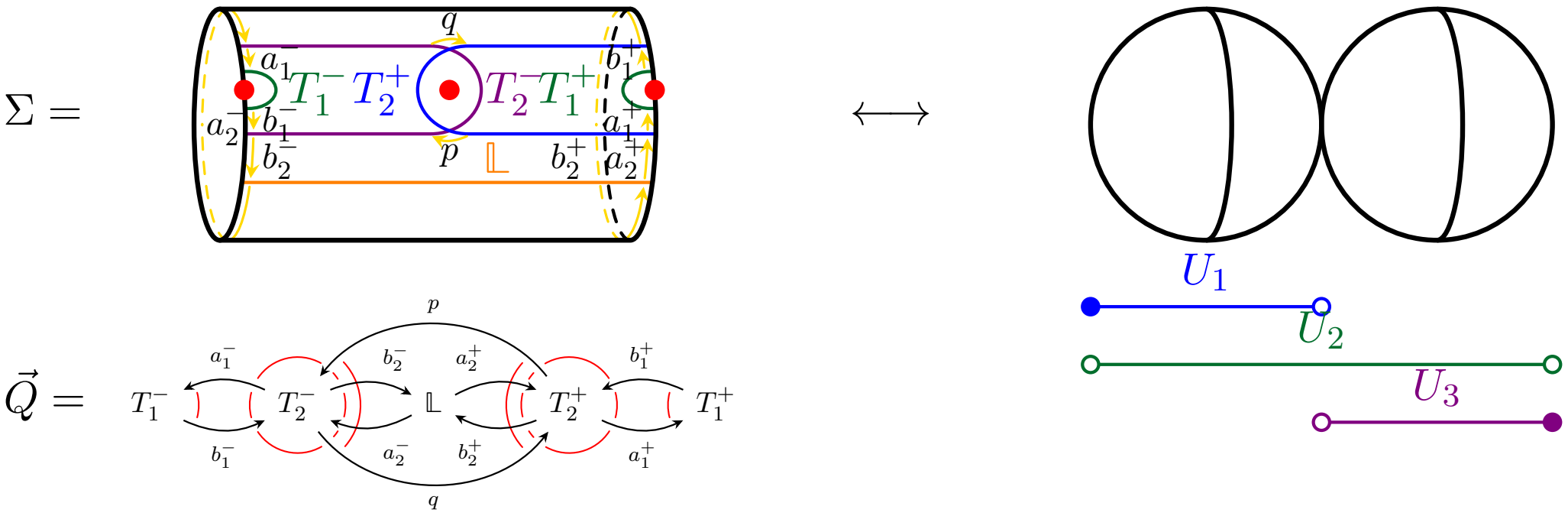
$$
\hspace{-20mm}
\begin{tabular}{@{}c@{\quad}c@{\quad}c@{}}
$\Sigma=$\hspace{-24mm}
  \begin{tabular}[t]{@{}c@{}}
  \begin{tikzpicture}[x=4.44444444mm,y=5mm,baseline=0pt,
      thick,line cap=round,line join=round,inner sep=1pt,>=stealth]
    \pgfmathsetmacro{\rimAtStop}{.5*sqrt(1-(.60/2)^2)}

    \draw[yellow!75!orange,semithick,dashed]
      (.16,-2) arc (-90:-180:.5 and 2)
      (.16,2) arc (90:180:.5 and 2);
    \draw[yellow!75!orange,semithick,dashed]
      (7.84,-2) arc (-90:-180:.5 and 2)
      (7.84,2) arc (90:180:.5 and 2);

    \draw[yellow!75!orange,semithick,->]
      (.16,2) arc (90:45:.5 and 2);
    \draw[yellow!75!orange,semithick,->]
      (.540,1.299) arc (40.5:29.6:.5 and 2);
    \draw[yellow!75!orange,semithick,->]
      (.657,.206) arc (5.9:-2.5:.5 and 2);
    \draw[yellow!75!orange,semithick,->]
      (.656,-.237) arc (-6.8:-27.6:.5 and 2);
    \draw[yellow!75!orange,semithick]
      (.582,-1.075) arc (-32.5:-90:.5 and 2);

    \draw[yellow!75!orange,semithick,->]
      (8.283,-.927) arc (-27.6:-6.8:.5 and 2);
    \draw[yellow!75!orange,semithick,->]
      (8.34,-.087) arc (-2.5:5.9:.5 and 2);
    \draw[yellow!75!orange,semithick,->]
      (8.275,.988) arc (29.6:40.5:.5 and 2);
    \draw[yellow!75!orange,semithick]
      (8.194,1.414) arc (45:90:.5 and 2);
    \draw[yellow!75!orange,semithick,->]
      (7.84,-2) arc (-90:-32.5:.5 and 2);

    \draw[black,dashed]
      (8,-2) arc (-90:-180:.5 and 2)
      (8,2) arc (90:180:.5 and 2);

    \draw[violet]
      (.367,1.36) -- ({\rimAtStop+3.63},1.36)
      arc (90:-90:.99 and .76) -- (.498,-.16);
    \draw[mygreen1]
      (.444,.92) -- ({\rimAtStop+.09},.92)
      arc (90:-90:.53 and .32) -- (.495,.28);
    \draw[blue]
      (8.367,1.36) -- ({\rimAtStop+4.37},1.36)
      arc (90:270:.99 and .76) -- (8.498,-.16);
    \draw[mygreen1]
      (8.444,.92) -- ({\rimAtStop+7.91},.92)
      arc (90:270:.53 and .32) -- (8.495,.28);
    \draw[orange] (.433,-1) -- (8.433,-1);

    \draw[yellow!75!orange,semithick,->]
      ({\rimAtStop+3.66},1.40) to[bend left=24]
      node[midway,above,text=black,scale=.8] {$q$}
      ({\rimAtStop+4.34},1.40);
    \draw[yellow!75!orange,semithick,->]
      ({\rimAtStop+4.34},-.20) to[bend left=24]
      node[midway,below,text=black,scale=.8] {$p$}
      ({\rimAtStop+3.66},-.20);

    \draw[black,very thick] (0,0) ellipse (.5 and 2);
    \draw[black,very thick] (0,2) -- (8,2);
    \draw[black,very thick]
      (0,-2) -- (8,-2) arc (-90:90:.5 and 2);

    \fill[red] ({\rimAtStop},.60) circle[radius=2.5pt];
    \fill[red] ({\rimAtStop+4},.60) circle[radius=2.5pt];
    \fill[red] ({\rimAtStop+8},.60) circle[radius=2.5pt];
    \node[mygreen1,anchor=west] at ({\rimAtStop+.745},.60) {$T_1^-$};
    \node[violet] at (5.77,.6) {$T_2^-$};
    \node[blue] at (3.175,.6) {$T_2^+$};
    \node[mygreen1,anchor=east] at (7.50,.60) {$T_1^+$};
    \node[orange,anchor=south] at (5.4,-.93) {$\mathbb{L}$};

    \node[black,right,inner sep=0pt,scale=.8] at (-.29,0) {$a_2^-$};
    \node[black,right,inner sep=0pt,scale=.8] at (.76,1.14) {$a_1^-$};
    \node[black,right,inner sep=0pt,scale=.8] at (.80,.06) {$b_1^-$};
    \node[black,right,inner sep=0pt,scale=.8] at (.80,-.58) {$b_2^-$};
    \node[black,left,inner sep=0pt,scale=.8] at (8.35,-.58) {$a_2^+$};
    \node[black,left,inner sep=0pt,scale=.8] at (8.30,.06) {$a_1^+$};
    \node[black,left,inner sep=0pt,scale=.8] at (8.29,1.14) {$b_1^+$};
    \node[black,left,inner sep=0pt,scale=.8] at (7.22,-.58) {$b_2^+$};
  \end{tikzpicture}
  \\
  \noalign{\vskip 4mm}
  \llap{$\vec{Q}=$\enspace}\resizebox{55.4mm}{!}{
  \begin{tikzcd}[ampersand replacement=\&,column sep=11mm,arrow style=tikz,
      arrows={line width=.65pt,>={Stealth[length=4pt,width=3.5pt]}},
      labels={inner sep=.85ex},
      execute before arrows={
        \draw[red,semithick,line cap=round] (outerLeft.center)
          ++(-15:6.4mm) arc (-15:15:6.4mm);
        \draw[red,semithick,line cap=round] (innerLeft.center)
          ++(33:6.4mm) arc (33:42:6.4mm);
        \draw[red,semithick,line cap=round] (innerLeft.center)
          ++(61:6.4mm) arc (61:146:6.4mm);
        \draw[red,semithick,line cap=round] (innerLeft.center)
          ++(165:6.4mm) arc (165:195:6.4mm);
        \draw[red,semithick,line cap=round] (innerLeft.center)
          ++(-146:6.4mm) arc (-146:-60:6.4mm);
        \draw[red,semithick,line cap=round] (innerLeft.center)
          ++(-41:6.4mm) arc (-41:-33:6.4mm);
        \draw[red,semithick,line cap=round] (innerLeft.center)
          ++(-14:6.4mm) arc (-14:14:6.4mm);
        \draw[red,semithick,line cap=round] (innerLeft.center)
          ++(-41:8.4mm) arc (-41:43:8.4mm);
        \draw[red,semithick,line cap=round] (innerRight.center)
          ++(34:6.4mm) arc (34:120:6.4mm);
        \draw[red,semithick,line cap=round] (innerRight.center)
          ++(138:6.4mm) arc (138:147:6.4mm);
        \draw[red,semithick,line cap=round] (innerRight.center)
          ++(166:6.4mm) arc (166:194:6.4mm);
        \draw[red,semithick,line cap=round] (innerRight.center)
          ++(-147:6.4mm) arc (-147:-138:6.4mm);
        \draw[red,semithick,line cap=round] (innerRight.center)
          ++(-119:6.4mm) arc (-119:-33:6.4mm);
        \draw[red,semithick,line cap=round] (innerRight.center)
          ++(-15:6.4mm) arc (-15:15:6.4mm);
        \draw[red,semithick,line cap=round] (innerRight.center)
          ++(138:8.4mm) arc (138:222:8.4mm);
        \draw[red,semithick,line cap=round] (outerRight.center)
          ++(165:6.4mm) arc (165:195:6.4mm);
      }]
    |[alias=outerLeft]| \quiverlabel{T_1^-}
      \arrow[r,bend right=25,"\quiverlabel{b_1^-}"']
    \&
    |[alias=innerLeft]| \quiverlabel{T_2^-}
      \arrow[l,bend right=25,"\quiverlabel{a_1^-}"']
      \arrow[r,bend left=25,"\quiverlabel{b_2^-}"]
      \arrow[rr,bend right=52,"\quiverlabel{q}"']
    \&
    \quiverlabel{\mathbb{L}}
      \arrow[l,bend left=25,"\quiverlabel{a_2^-}"]
      \arrow[r,bend left=25,"\quiverlabel{a_2^+}"]
    \&
    |[alias=innerRight]| \quiverlabel{T_2^+}
      \arrow[l,bend left=25,"\quiverlabel{b_2^+}"]
      \arrow[r,bend right=25,"\quiverlabel{a_1^+}"']
      \arrow[ll,bend right=52,"\quiverlabel{p}"']
    \&
    |[alias=outerRight]| \quiverlabel{T_1^+}
      \arrow[l,bend right=25,"\quiverlabel{b_1^+}"']
  \end{tikzcd}}
  \\
  \noalign{\vskip 3mm}
  $\displaystyle
  \mathcal{I}=\left<
  \begin{gathered}
    a_2^\varepsilon b_2^\varepsilon,\quad
    a_1^\varepsilon b_1^\varepsilon,\quad
    b_1^\varepsilon a_1^\varepsilon
    \qquad(\varepsilon\in\{+,-\}),\\
    a_2^+p,\ b_1^+p,\ pb_2^-,\ pa_1^-,\quad
    a_2^-q,\ b_1^-q,\ qb_2^+,\ qa_1^+,\quad pq,\ qp,\\
    b_1^+b_2^+a_2^-,\quad b_1^-b_2^-a_2^+,\quad
    b_2^+a_2^-a_1^-,\quad b_2^-a_2^+a_1^+
  \end{gathered}
  \right>$
  \end{tabular}
  &
  \hspace{-29mm}$\longleftrightarrow$\quad
  &
  \begin{tikzpicture}[x=5mm,y=5mm,baseline=0pt]
    \draw[black,very thick] (2,0) circle (2);
    \draw[black,very thick] (2,-2) arc (-90:90:.44444444 and 2);
    \draw[black,very thick] (6,0) circle (2);
    \draw[black,very thick] (6,-2) arc (-90:90:.44444444 and 2);

    \draw[blue,thick,shorten <=2pt,shorten >=2pt]
      (0,-3.15) -- (4,-3.15);
    \filldraw[blue,thick] (0,-3.15) circle (2pt);
    \draw[blue,thick] (4,-3.15) circle (2pt);
    \node[blue,above] at (2,-3.15) {$U_1$};

    \draw[mygreen1,thick,shorten <=2pt,shorten >=2pt]
      (0,-4.15) -- (8,-4.15);
    \draw[mygreen1,thick]
      (0,-4.15) circle (2pt)
      (8,-4.15) circle (2pt);
    \node[mygreen1,above] at (4,-4.15) {$U_2$};

    \draw[violet,thick,shorten <=2pt,shorten >=2pt]
      (4,-5.15) -- (8,-5.15);
    \draw[violet,thick] (4,-5.15) circle (2pt);
    \filldraw[violet,thick] (8,-5.15) circle (2pt);
    \node[violet,above] at (6,-5.15) {$U_3$};
  \end{tikzpicture}
\end{tabular}
$$

Let $\mathbb{L}$, $T_1^+$, $T_2^+$, $T_1^-$, $T_2^-$ be arcs in $\Sigma$ as shown in the picture,
and
$a_1^{\pm}\in\hom_{\mathcal{A}}(T_2^{\pm},T_1^{\pm})$,
$b_1^{\pm}\in\hom_{\mathcal{A}}(T_1^{\pm},T_2^{\pm})$,
$a_2^{\pm}\in\hom_{\mathcal{A}}(\mathbb{L},T_2^{\pm})$,
$b_2^{\pm}\in\hom_{\mathcal{A}}(T_2^{\pm},\mathbb{L})$,
$p\in\hom_{\mathcal{A}}(T_2^+,T_2^-)$,
$q\in\hom_{\mathcal{A}}(T_2^-,T_2^+)$
be wrapped or internal morphisms between them
such that
$|a_1^{\pm}|=|b_1^{\pm}|=|a_2^{\pm}|=|p|=|q|=0$,
$|b_2^{\pm}|=1$
(by an appropriate choice of gradings on the arcs).
Then
$
\operatorname{end}_{\mathcal{A}}(\mathbb{L}\oplus T_1^+\oplus T_2^+\oplus T_1^-\oplus T_2^-)
\cong
\field\vec{Q}/\mathcal{I}
$
as graded algebras.
This $\AI$-algebra
is minimal,
and the polygons give
$
\operatorm_3^{\mathcal{A}}(a_2^+,p,b_2^-)
=
e_{\mathbb{L}},
$
and
\begin{equation}\label{eqn:P1UnionP1HigherOperations}
\begin{aligned}
\operatorm_4^{\mathcal{A}}(a_2^+,b_2^+,a_2^-a_1^-,b_1^-b_2^-)
&=
\operatorm_4^{\mathcal{A}}(a_2^-a_1^-,b_1^-b_2^-,a_2^+,b_2^+)
=
e_{\mathbb{L}},
\\
\operatorm_4^{\mathcal{A}}(a_2^+a_1^+,b_1^+b_2^+,a_2^-,b_2^-)
&=
\operatorm_4^{\mathcal{A}}(a_2^-,b_2^-,a_2^+a_1^+,b_1^+b_2^+)
=
e_{\mathbb{L}}.
\end{aligned}
\end{equation}
Set
$
T_1:=T_2^+,
$
$
T_2:=T_1^+\oplus T_1^-
$
and
$
T_3:=T_2^-,
$
then
we have
$\mathfrak{t}_1:=(T_1)_{\otimes}=\left<T_2^+\oplus T_1^+\right>$,
$\mathfrak{t}_2:=(T_2)_{\otimes}=\left<T_1^+\oplus T_1^-\right>$
and
$\mathfrak{t}_3:=(T_3)_{\otimes}=\left<T_2^-\oplus T_1^-\right>$.
By Proposition \ref{prop:MonomialCaseBasis},
we have
\begingroup
\setlength{\jot}{0pt}
\begin{align*}
H^*\left(\operatorname{end}_{\mathcal{A}/\mathfrak{t}_1}(\mathbb{L})\right)
&=
\big<
e_{\mathbb{L}},\
a_2^+\bullet (b_2^+a_2^+)^{\bullet k} \bullet b_2^+
\ \big| \
k\in\mathbb{Z}_{\ge0}
\big>
\\*
&\cong
\field[x_1^+]
\quad
\text{where }
x_1^+:=a_2^+\bullet b_2^+,
\\[2pt]
H^*\left(\operatorname{end}_{\mathcal{A}/\mathfrak{t}_2}(\mathbb{L})\right)
&=
\big\langle
e_{\mathbb{L}},\
a_2^-a_1^-\bullet (b_1^-b_2^-a_2^-a_1^-)^{\bullet k} \bullet b_1^-b_2^-,\
a_2^+a_1^+\bullet (b_1^+b_2^+a_2^+a_1^+)^{\bullet k} \bullet b_1^+b_2^+
\ \big| \
k\in\mathbb{Z}_{\ge0}
\big\rangle
\\*
&\cong
\field[x_1^-,x_2^+]/(x_1^-x_2^+)
\quad
\text{where }
x_1^-:=a^-_2a^-_1\bullet b^-_1b^-_2,\
x_2^+:=a_2^+a_1^+\bullet b_1^+b_2^+,
\\[2pt]
H^*\left(\operatorname{end}_{\mathcal{A}/\mathfrak{t}_3}(\mathbb{L})\right)
&=
\big\langle
e_{\mathbb{L}},\
a_2^-\bullet (b_2^-a_2^-)^{\bullet k} \bullet b_2^-
\ \big| \
k\in\mathbb{Z}_{\ge0}
\big\rangle
\\*
&\cong
\field[x_2^-]
\quad
\text{where }
x_2^-:=a_2^-\bullet b_2^-,
\\[2pt]
H^*\left(\operatorname{end}_{\mathcal{A}/\left<\mathfrak{t}_1,\mathfrak{t}_2\right>}(\mathbb{L})\right)
&=
\big\langle
e_{\mathbb{L}},\
a_2^+\bullet (b_2^+a_2^+)^{\bullet k} \bullet b_2^+,\
a_2^-a_1^-\bullet (b_1^-b_2^-a_2^-a_1^-)^{\bullet k} \bullet b_1^-b_2^-
\ \big| \
k\in\mathbb{Z}_{\ge0}
\big\rangle
\\*
&\cong
\field[x_1^+,x_1^-]/(x_1^+x_1^- - 1)
\quad
\text{where }
x_1^+:=a_2^+\bullet b_2^+,\
x_1^-:=a^-_2a^-_1\bullet b^-_1b^-_2,
\\[2pt]
H^*\left(\operatorname{end}_{\mathcal{A}/\left<\mathfrak{t}_2,\mathfrak{t}_3\right>}(\mathbb{L})\right)
&=
\big\langle
e_{\mathbb{L}},\
a_2^+a_1^+\bullet (b_1^+b_2^+a_2^+a_1^+)^{\bullet k} \bullet b_1^+b_2^+,\
a_2^-\bullet (b_2^-a_2^-)^{\bullet k} \bullet b_2^-
\ \big| \
k\in\mathbb{Z}_{\ge0}
\big\rangle
\\*
&\cong
\field[x_2^+,x_2^-]/(x_2^+x_2^- - 1)
\quad
\text{where }
x_2^+:=a_2^+a_1^+\bullet b_1^+b_2^+,\
x_2^-:=a_2^-\bullet b_2^-,
\\[2pt]
H^*\left(\operatorname{end}_{\mathcal{A}/\left<\mathfrak{t}_1,\mathfrak{t}_3\right>}(\mathbb{L})\right)
&=
0,
\quad
\text{since }
\operatorm_1^{\mathcal{A}/\left<\mathfrak{t}_1,\mathfrak{t}_3\right>}
\left(
a_2^+\bullet p\bullet b_2^-
\right)
=
\operatorm_3^{\mathcal{A}}
\left(
a_2^+,p,b_2^-
\right)
=
e_{\mathbb{L}},
\end{align*}
\endgroup%
where the relations $x_i^+x_i^-=x_i^-x_i^+=1$ for $i\in\{1,2\}$
come from
(\ref{eqn:P1UnionP1HigherOperations}).
They are all formal as all elements have zero degree.
It follows that
$$
\adjustbox{max width=\linewidth}{$\displaystyle
\begin{gathered}
U_1
=
\Spec\left(\field[x_1^+]\right)
=
\mathbb{A}^1,
\quad
U_2
=
\Spec\left(\field[x_1^-,x_2^+]/(x_1^-x_2^+)\right)
=
\mathbb{A}^1\underset{\operatorname{pt}}{\cup}\mathbb{A}^1,
\quad
U_3
=
\Spec\left(\field[x_2^-]\right)
=
\mathbb{A}^1,
\\
U_{12}
=
\Spec\left(\field[x_1^+,x_1^-]/(x_1^+x_1^- - 1)\right)
=
\Gm,
\quad
U_{23}
=
\Spec\left(\field[x_2^+,x_2^-]/(x_2^+x_2^- - 1)\right)
=
\Gm,
\quad
U_{13}=U_{123}=\emptyset,
\end{gathered}
$}
$$
and thus
$
X
=
\mathbb{A}^1
\underset{\Gm}{\cup}
\left(\mathbb{A}^1\underset{\operatorname{pt}}{\cup}\mathbb{A}^1\right)
\underset{\Gm}{\cup}
\mathbb{A}^1
=
\mathbb{P}^1
\underset{\operatorname{pt}}{\cup}
\mathbb{P}^1.
$
Theorem \ref{thm:MirrorCondition}
yields
$D^{\pi}W\Fuk(\Sigma)\simeq\Perf(\mathbb{P}^1\underset{\operatorname{pt}}{\cup}\mathbb{P}^1)$.
\end{ex}

\begin{ex}[Mirror of $
\mathbb{A}^1
\underset{\operatorname{pt}}{\cup}
\mathbb{P}^1
\underset{\operatorname{pt}}{\cup}
\mathbb{A}^1
$]
Let $\Sigma$ be a cylinder with the horizontal line field,
and two interior stops.
Denote by
$\mathcal{A}:=W\Fuk(\Sigma)$
the partially wrapped Fukaya category of $\Sigma$.
\ifdefined\quiverlabelbox\else\newsavebox{\quiverlabelbox}\fi
\providecommand{\quiverlabel}[1]{\mathpalette\quiverlabelsize{#1}}
\providecommand{\quiverlabelsize}[2]{}
\renewcommand{\quiverlabelsize}[2]{
  \begingroup
  \sbox{\quiverlabelbox}{$#1#2$}
  \makebox[\wd\quiverlabelbox][c]{\raisebox{0pt}[\ht\quiverlabelbox][\dp\quiverlabelbox]{\scalebox{1.4}{\usebox{\quiverlabelbox}}}}
  \endgroup
}
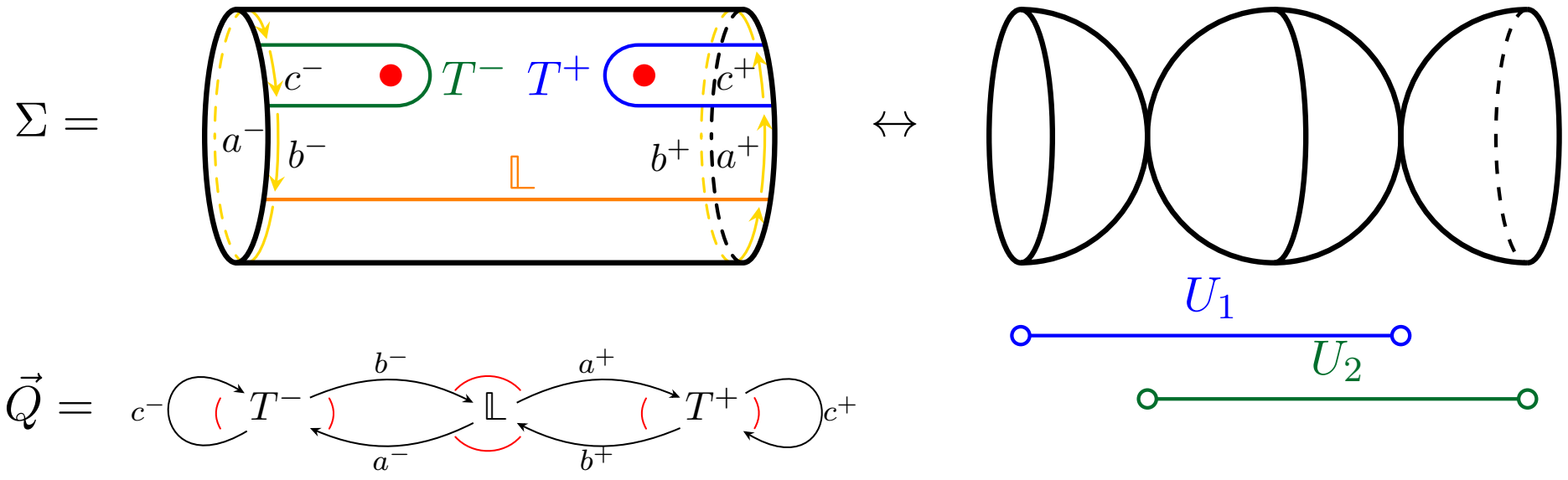
$$
\begin{tabular}{@{}c@{\quad}c@{\quad}c@{}}
$\Sigma=$\hspace{-4mm}
  \begin{tabular}[t]{@{}c@{}}
    \begin{tikzpicture}[x=5mm,y=5mm,baseline=0pt,
        thick,line cap=round,line join=round,inner sep=1pt,>=stealth]
      \pgfmathsetmacro{\rimAtStop}{.5*sqrt(1-(.96/2)^2)}

      \draw[yellow!75!orange,semithick,dashed]
        (.16,-2) arc (-90:-180:.5 and 2)
        (.16,2) arc (90:180:.5 and 2);
      \draw[yellow!75!orange,semithick,dashed]
        (7.84,-2) arc (-90:-180:.5 and 2)
        (7.84,2) arc (90:180:.5 and 2);

      \draw[yellow!75!orange,semithick,->]
        (.532,1.338) arc (42:18:.5 and 2);
      \draw[yellow!75!orange,semithick,->]
        (.652,.347) arc (10:-26:.5 and 2);
      \draw[yellow!75!orange,semithick]
        (.575,-1.118) arc (-34:-90:.5 and 2);
      \draw[yellow!75!orange,semithick,->]
        (.16,2) arc (90:50:.5 and 2);

      \draw[yellow!75!orange,semithick,->]
        (8.289,-.877) arc (-26:10:.5 and 2);
      \draw[yellow!75!orange,semithick,->]
        (8.316,.618) arc (18:42:.5 and 2);
      \draw[yellow!75!orange,semithick]
        (8.161,1.532) arc (50:90:.5 and 2);
      \draw[yellow!75!orange,semithick,->]
        (7.84,-2) arc (-90:-34:.5 and 2);

      \draw[black,dashed]
        (8,-2) arc (-90:-180:.5 and 2)
        (8,2) arc (90:180:.5 and 2);

      \draw[mygreen1]
        (.347,1.44) -- ({\rimAtStop+2.09},1.44)
        arc (90:-90:.53 and .48) -- (.485,.48);
      \draw[blue]
        (8.347,1.44) -- ({\rimAtStop+5.91},1.44)
        arc (90:270:.53 and .48) -- (8.485,.48);
      \draw[orange] (.433,-1) -- (8.433,-1);

      \draw[black,very thick] (0,0) ellipse (.5 and 2);
      \draw[black,very thick] (0,2) -- (8,2);
      \draw[black,very thick]
        (0,-2) -- (8,-2) arc (-90:90:.5 and 2);

      \fill[red] ({\rimAtStop+2},.96) circle[radius=2.5pt];
      \fill[red] ({\rimAtStop+6},.96) circle[radius=2.5pt];
      \node[mygreen1,anchor=west]
        at ({\rimAtStop+2.70},.96) {$T^-$};
      \node[blue,anchor=east]
        at ({\rimAtStop+5.30},.96) {$T^+$};
      \node[orange,anchor=south] at (4.5,-.93) {$\mathbb{L}$};

      \node[black,right,inner sep=0pt,scale=.8] at (-.255,0) {$a^-$};
      \node[black,right,inner sep=0pt,scale=.8] at (.786,-.25) {$b^-$};
      \node[black,right,inner sep=0pt,scale=.8] at (.726,.98) {$c^-$};
      \node[black,left,inner sep=0pt,scale=.8] at (8.32,-.25) {$a^+$};
      \node[black,left,inner sep=0pt,scale=.8] at (7.22,-.3) {$b^+$};
      \node[black,left,inner sep=0pt,scale=.8] at (8.26,.98) {$c^+$};
    \end{tikzpicture}
    \\[14mm]
    \llap{$\vec{Q}=$\enspace}\scalebox{.59}{
    \begin{tikzpicture}[overlay,baseline=0pt,xshift=4.793cm]
      \draw[red,line width=.65pt,line cap=round]
        (-3.578,.292) .. controls (-3.655,.153) and (-3.655,.024)
        .. (-3.578,-.115);
      \draw[red,line width=.65pt,line cap=round]
        (-2.121,.291) .. controls (-2.044,.152) and (-2.044,.023)
        .. (-2.121,-.116);
      \draw[red,line width=.65pt,line cap=round]
        (-.434,.4) .. controls (-.207,.651) and (.207,.651)
        .. (.434,.4);
      \draw[red,line width=.65pt,line cap=round]
        (-.434,-.225) .. controls (-.207,-.476) and (.207,-.476)
        .. (.434,-.225);
      \draw[red,line width=.65pt,line cap=round]
        (2.118,.291) .. controls (2.041,.152) and (2.041,.023)
        .. (2.118,-.116);
      \draw[red,line width=.65pt,line cap=round]
        (3.569,.296) .. controls (3.646,.157) and (3.646,.028)
        .. (3.569,-.111);
    \end{tikzpicture}\begin{tikzcd}[
        ampersand replacement=\&,arrow style=tikz,column sep=22mm,
        arrows={line width=.65pt,>={Stealth[length=4pt,width=3.5pt]}}]
      \quiverlabel{T^-}
        \arrow[loop left,out=211,in=149,distance=16mm,"\quiverlabel{c^-}"]
        \arrow[r,bend left=25,"\quiverlabel{b^-}"]
      \&
      \quiverlabel{\mathbb{L}}
        \arrow[l,bend left=25,"\quiverlabel{a^-}"]
        \arrow[r,bend left=25,"\quiverlabel{a^+}"]
      \&
      \quiverlabel{T^+}
        \arrow[l,bend left=25,"\quiverlabel{b^+}"]
        \arrow[loop right,out=31,in=-31,distance=16mm,"\quiverlabel{c^+}"]
    \end{tikzcd}}
    \\[7mm]
    $\displaystyle
    \hspace{-4mm}
      \mathcal{I}=\bigl\langle
        a^-b^-, a^+b^+, (c^-)^2, (c^+)^2,
        b^-a^+, b^+a^-
      \bigr\rangle$
  \end{tabular}
  &
  \hspace{-10mm}
  $\leftrightarrow$ \quad
  &
  \begin{tikzpicture}[x=5mm,y=5mm,baseline=0pt]
    \draw[black,thick,dashed] (8,2) arc (90:270:.5 and 2);
    \draw[black,very thick] (0,0) ellipse (.5 and 2);
    \draw[black,very thick] (4,-2) arc (-90:90:.5 and 2);
    \draw[black,very thick] (8,-2) arc (-90:90:.5 and 2);
    \draw[black,very thick] (0,-2) arc (-90:90:2);
    \draw[black,very thick] (4,0) circle (2);
    \draw[black,very thick] (8,2) arc (90:270:2);

    \draw[blue,thick,shorten <=2pt,shorten >=2pt]
      (0,-3.15) -- (6,-3.15);
    \draw[blue,thick]
      (0,-3.15) circle (2pt)
      (6,-3.15) circle (2pt);
    \node[blue,above] at (3,-3.15) {$U_1$};

    \draw[mygreen1,thick,shorten <=2pt,shorten >=2pt]
      (2,-4.15) -- (8,-4.15);
    \draw[mygreen1,thick]
      (2,-4.15) circle (2pt)
      (8,-4.15) circle (2pt);
    \node[mygreen1,above] at (5,-4.15) {$U_2$};
  \end{tikzpicture}
\end{tabular}
$$

Let $\mathbb{L}$, $T^+$, $T^-$ be arcs in $\Sigma$ as shown in the picture,
and
$a^{\pm}\in\hom_{\mathcal{A}}(\mathbb{L},T^{\pm})$,
$b^{\pm}\in\hom_{\mathcal{A}}(T^{\pm},\mathbb{L})$,
$c^{\pm}\in\hom_{\mathcal{A}}(T^{\pm},T^{\pm})$
be wrapped morphisms between them
such that
$|a^{\pm}|=0$,
$|b^{\pm}|=1$,
$|c^{\pm}|=-1$
(which is possible by an appropriate choice of gradings on the arcs).
Then
$
\operatorname{end}_{\mathcal{A}}(\mathbb{L}\oplus T^+\oplus T^-)
\cong
\field\vec{Q}/\mathcal{I}
$
as graded algebras.
This $\AI$-algebra
is minimal,
and the quadrilateral gives
\begin{equation}\label{eqn:A1P1A1HigherOperations}
\operatorm_4^{\mathcal{A}}(a^+,b^+,a^-,b^-)
=
\operatorm_4^{\mathcal{A}}(a^-,b^-,a^+,b^+)
=
e_{\mathbb{L}}.
\end{equation}
Set
$
T_1:=T^+
$
and
$
T_2:=T^-,
$
then
we have
$(T_1)_{\otimes}=\left<T^+\right>$
and
$(T_2)_{\otimes}=\left<T^-\right>$.
By Proposition \ref{prop:MonomialCaseBasis},
\begingroup
\setlength{\jot}{0pt}
\begin{align*}
H^*\left(\operatorname{end}_{\mathcal{A}/\left<T^+\right>}(\mathbb{L})\right)
&=
\big<
e_{\mathbb{L}},\
x,\
x^2,\
\dots,
a^+\bullet (b^+a^+)^{\bullet k} \bullet b^+
\ \big| \
k\in\mathbb{Z}_{\ge0}
\big>
\\*
&\cong
\field[x,y^+]/(xy^+)
\quad
\text{where }
x:=a^-c^-b^-,\
y^+:=a^+\bullet b^+,
\\[2pt]
H^*\left(\operatorname{end}_{\mathcal{A}/\left<T^-\right>}(\mathbb{L})\right)
&=
\big<
e_{\mathbb{L}},\
a^-\bullet (b^-a^-)^{\bullet k} \bullet b^-,\
z,\
z^2,\
\dots
\ \big| \
k\in\mathbb{Z}_{\ge0}
\big>
\\*
&\cong
\field[y^-,z]/(y^-z)
\quad
\text{where }
y^-:=a^-\bullet b^-,\
z:=a^+c^+b^+,
\\[2pt]
H^*\left(\operatorname{end}_{\mathcal{A}/\left<T^+,T^-\right>}(\mathbb{L})\right)
&=
\big\langle
e_{\mathbb{L}},\
a^+\bullet (b^+a^+)^{\bullet k} \bullet b^+,\
a^-\bullet (b^-a^-)^{\bullet k} \bullet b^-
\ \big| \
k\in\mathbb{Z}_{\ge0}
\big\rangle
\\*
&\cong
\field[y^+,y^-]/(y^+y^--1)
\quad
\text{where }
y^+:=a^+\bullet b^+,\
y^-:=a^-\bullet b^-,
\end{align*}
\endgroup%
where the relation $y^+y^-=y^-y^+=1$
comes from
(\ref{eqn:A1P1A1HigherOperations}).
They are all formal as all elements have zero degree.
It follows that
$$
\begin{gathered}
U_1
=
\Spec\left(\field[x,y^+]/(xy^+)\right)
=
\mathbb{A}^1\underset{\operatorname{pt}}{\cup}\mathbb{A}^1,
\quad
U_2
=
\Spec\left(\field[y^-,z]/(y^-z)\right)
=
\mathbb{A}^1\underset{\operatorname{pt}}{\cup}\mathbb{A}^1,
\\
U_{12}
=
\Spec\left(\field[y^+,y^-]/(y^+y^--1)\right)
=
\Gm,
\end{gathered}
$$
and therefore
$
X
=
\left(\mathbb{A}^1\underset{\operatorname{pt}}{\cup}\mathbb{A}^1\right)
\underset{\Gm}{\cup}
\left(\mathbb{A}^1\underset{\operatorname{pt}}{\cup}\mathbb{A}^1\right)
=
\mathbb{A}^1
\underset{\operatorname{pt}}{\cup}
\mathbb{P}^1
\underset{\operatorname{pt}}{\cup}
\mathbb{A}^1.
$
By Theorem \ref{thm:MirrorCondition},
we have
$D^{\pi}W\Fuk(\Sigma)\simeq\Perf(\mathbb{A}^1\underset{\operatorname{pt}}{\cup}\mathbb{P}^1\underset{\operatorname{pt}}{\cup}\mathbb{A}^1)$.
\end{ex}

\begin{ex}[Mirror of
$
\mathbb{A}^1
\underset{\operatorname{pt}}{\cup}
\mathbb{P}^1
\underset{\operatorname{pt}}{\cup}
\mathbb{P}^1
\underset{\operatorname{pt}}{\cup}
\mathbb{A}^1
$]
Let $\Sigma$ be a cylinder with the horizontal line field,
and three interior stops.
Denote by
$\mathcal{A}:=W\Fuk(\Sigma)$
the partially wrapped Fukaya category of $\Sigma$.
\ifdefined\quiverlabelbox\else\newsavebox{\quiverlabelbox}\fi
\providecommand{\quiverlabel}[1]{\mathpalette\quiverlabelsize{#1}}
\providecommand{\quiverlabelsize}[2]{}
\renewcommand{\quiverlabelsize}[2]{
  \begingroup
  \sbox{\quiverlabelbox}{$#1#2$}
  \makebox[\wd\quiverlabelbox][c]{\raisebox{0pt}[\ht\quiverlabelbox][\dp\quiverlabelbox]{\scalebox{1.4}{\usebox{\quiverlabelbox}}}}
  \endgroup
}
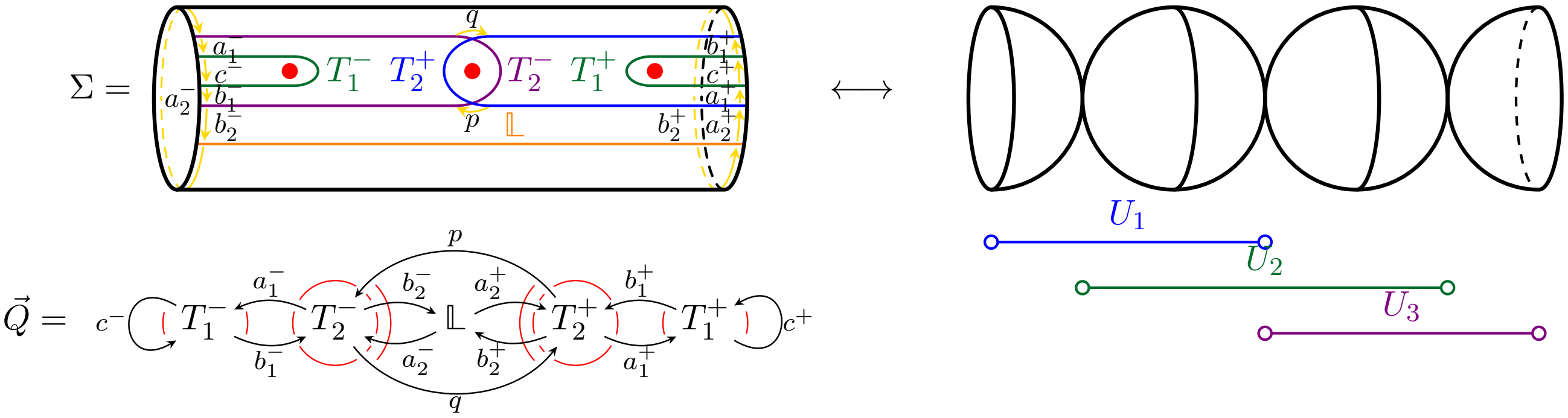
$$
\hspace{0mm}
\begin{tabular}{@{}c@{\quad}c@{\quad}c@{}}
$\Sigma=$\hspace{-19mm}
  \begin{tabular}[t]{@{}c@{}}
  \begin{tikzpicture}[x=5mm,y=5mm,baseline=0pt,
      thick,line cap=round,line join=round,inner sep=1pt,>=stealth]
    \pgfmathsetmacro{\rimAtStop}{.5*sqrt(1-(.60/2)^2)}

    \draw[yellow!75!orange,semithick,dashed]
      (.16,-2) arc (-90:-180:.5 and 2)
      (.16,2) arc (90:180:.5 and 2);
    \draw[yellow!75!orange,semithick,dashed]
      (11.84,-2) arc (-90:-180:.5 and 2)
      (11.84,2) arc (90:180:.5 and 2);

    \draw[yellow!75!orange,semithick,->]
      (.16,2) arc (90:45:.5 and 2);
    \draw[yellow!75!orange,semithick,->]
      (.540,1.299) arc (40.5:29.6:.5 and 2);
    \draw[yellow!75!orange,semithick,->]
      (.613,.845) arc (25:10.25:.5 and 2);
    \draw[yellow!75!orange,semithick,->]
      (.657,.206) arc (5.9:-2.5:.5 and 2);
    \draw[yellow!75!orange,semithick,->]
      (.656,-.237) arc (-6.8:-27.6:.5 and 2);
    \draw[yellow!75!orange,semithick]
      (.582,-1.075) arc (-32.5:-90:.5 and 2);

    \draw[yellow!75!orange,semithick,->]
      (12.283,-.927) arc (-27.6:-6.8:.5 and 2);
    \draw[yellow!75!orange,semithick,->]
      (12.340,-.087) arc (-2.5:5.9:.5 and 2);
    \draw[yellow!75!orange,semithick,->]
      (12.332,.356) arc (10.25:25:.5 and 2);
    \draw[yellow!75!orange,semithick,->]
      (12.275,.988) arc (29.6:40.5:.5 and 2);
    \draw[yellow!75!orange,semithick]
      (12.194,1.414) arc (45:90:.5 and 2);
    \draw[yellow!75!orange,semithick,->]
      (11.84,-2) arc (-90:-32.5:.5 and 2);

    \draw[black,dashed]
      (12,-2) arc (-90:-180:.5 and 2)
      (12,2) arc (90:180:.5 and 2);

    \draw[violet]
      (.367,1.36) -- ({\rimAtStop+5.63},1.36)
      arc (90:-90:.99 and .76) -- (.498,-.16);
    \draw[mygreen1]
      (.444,.92) -- ({\rimAtStop+2.09},.92)
      arc (90:-90:.53 and .32) -- (.495,.28);
    \draw[blue]
      (12.367,1.36) -- ({\rimAtStop+6.37},1.36)
      arc (90:270:.99 and .76) -- (12.498,-.16);
    \draw[mygreen1]
      (12.444,.92) -- ({\rimAtStop+9.91},.92)
      arc (90:270:.53 and .32) -- (12.495,.28);
    \draw[orange] (.433,-1) -- (12.433,-1);

    \draw[yellow!75!orange,semithick,->]
      ({\rimAtStop+5.66},1.40) to[bend left=24]
      node[midway,above,text=black,scale=.8] {$q$}
      ({\rimAtStop+6.34},1.40);
    \draw[yellow!75!orange,semithick,->]
      ({\rimAtStop+6.34},-.20) to[bend left=24]
      node[midway,below,text=black,scale=.8] {$p$}
      ({\rimAtStop+5.66},-.20);

    \draw[black,very thick] (0,0) ellipse (.5 and 2);
    \draw[black,very thick] (0,2) -- (12,2);
    \draw[black,very thick]
      (0,-2) -- (12,-2) arc (-90:90:.5 and 2);

    \fill[red] ({\rimAtStop+2},.60) circle[radius=2.5pt];
    \fill[red] ({\rimAtStop+6},.60) circle[radius=2.5pt];
    \fill[red] ({\rimAtStop+10},.60) circle[radius=2.5pt];
    \node[mygreen1,anchor=west]
      at ({\rimAtStop+2.70},.60) {$T_1^-$};
    \node[violet] at (7.765,.6) {$T_2^-$};
    \node[blue] at (5.19,.6) {$T_2^+$};
    \node[mygreen1,anchor=east]
      at ({\rimAtStop+9.30},.60) {$T_1^+$};
    \node[orange,anchor=south] at (7.4,-.93) {$\mathbb{L}$};

    \node[black,right,inner sep=0pt,scale=.8] at (-.29,0) {$a_2^-$};
    \node[black,right,inner sep=0pt,scale=.8] at (.76,1.14) {$a_1^-$};
    \node[black,right,inner sep=0pt,scale=.8] at (.80,.60) {$c^-$};
    \node[black,right,inner sep=0pt,scale=.8] at (.80,.06) {$b_1^-$};
    \node[black,right,inner sep=0pt,scale=.8] at (.80,-.58) {$b_2^-$};
    \node[black,left,inner sep=0pt,scale=.8] at (12.33,-.58) {$a_2^+$};
    \node[black,left,inner sep=0pt,scale=.8] at (12.32,.06) {$a_1^+$};
    \node[black,left,inner sep=0pt,scale=.8] at (12.29,.60) {$c^+$};
    \node[black,left,inner sep=0pt,scale=.8] at (12.29,1.14) {$b_1^+$};
    \node[black,left,inner sep=0pt,scale=.8] at (11.22,-.58) {$b_2^+$};
  \end{tikzpicture}
  \\
  \noalign{\vskip 4mm}
  \llap{$\vec{Q}=$\enspace}\resizebox{80mm}{!}{
  \begin{tikzcd}[ampersand replacement=\&,column sep=11mm,arrow style=tikz,
      arrows={line width=.65pt,>={Stealth[length=4pt,width=3.5pt]}},
      execute before arrows={
        \draw[red,semithick,line cap=round] (outerLeft.center)
          ++(166:6.4mm) arc (166:195:6.4mm);
        \draw[red,semithick,line cap=round] (outerLeft.center)
          ++(-15:6.4mm) arc (-15:15:6.4mm);
        \draw[red,semithick,line cap=round] (innerLeft.center)
          ++(33:6.4mm) arc (33:42:6.4mm);
        \draw[red,semithick,line cap=round] (innerLeft.center)
          ++(61:6.4mm) arc (61:146:6.4mm);
        \draw[red,semithick,line cap=round] (innerLeft.center)
          ++(165:6.4mm) arc (165:195:6.4mm);
        \draw[red,semithick,line cap=round] (innerLeft.center)
          ++(-146:6.4mm) arc (-146:-60:6.4mm);
        \draw[red,semithick,line cap=round] (innerLeft.center)
          ++(-41:6.4mm) arc (-41:-33:6.4mm);
        \draw[red,semithick,line cap=round] (innerLeft.center)
          ++(-14:6.4mm) arc (-14:14:6.4mm);
        \draw[red,semithick,line cap=round] (innerLeft.center)
          ++(-41:8.4mm) arc (-41:43:8.4mm);
        \draw[red,semithick,line cap=round] (innerRight.center)
          ++(34:6.4mm) arc (34:120:6.4mm);
        \draw[red,semithick,line cap=round] (innerRight.center)
          ++(138:6.4mm) arc (138:147:6.4mm);
        \draw[red,semithick,line cap=round] (innerRight.center)
          ++(166:6.4mm) arc (166:194:6.4mm);
        \draw[red,semithick,line cap=round] (innerRight.center)
          ++(-147:6.4mm) arc (-147:-138:6.4mm);
        \draw[red,semithick,line cap=round] (innerRight.center)
          ++(-119:6.4mm) arc (-119:-33:6.4mm);
        \draw[red,semithick,line cap=round] (innerRight.center)
          ++(-15:6.4mm) arc (-15:15:6.4mm);
        \draw[red,semithick,line cap=round] (innerRight.center)
          ++(138:8.4mm) arc (138:222:8.4mm);
        \draw[red,semithick,line cap=round] (outerRight.center)
          ++(165:6.4mm) arc (165:195:6.4mm);
        \draw[red,semithick,line cap=round] (outerRight.center)
          ++(-14:6.4mm) arc (-14:15:6.4mm);
      }]
    |[alias=outerLeft]| \quiverlabel{T_1^-}
      \arrow[loop left,out=149,in=211,distance=11mm,"\quiverlabel{c^-}"']
      \arrow[r,bend right=25,"\quiverlabel{b_1^-}"']
    \&
    |[alias=innerLeft]| \quiverlabel{T_2^-}
      \arrow[l,bend right=25,"\quiverlabel{a_1^-}"']
      \arrow[r,bend left=25,"\quiverlabel{b_2^-}"]
      \arrow[rr,bend right=52,"\quiverlabel{q}"']
    \&
    \quiverlabel{\mathbb{L}}
      \arrow[l,bend left=25,"\quiverlabel{a_2^-}"]
      \arrow[r,bend left=25,"\quiverlabel{a_2^+}"]
    \&
    |[alias=innerRight]| \quiverlabel{T_2^+}
      \arrow[l,bend left=25,"\quiverlabel{b_2^+}"]
      \arrow[r,bend right=25,"\quiverlabel{a_1^+}"']
      \arrow[ll,bend right=52,"\quiverlabel{p}"']
    \&
    |[alias=outerRight]| \quiverlabel{T_1^+}
      \arrow[l,bend right=25,"\quiverlabel{b_1^+}"']
      \arrow[loop right,out=-31,in=31,distance=11mm,"\quiverlabel{c^+}"']
  \end{tikzcd}}
  \\
  \noalign{\vskip 3mm}
  $\displaystyle
  \mathcal{I}=\left<
  \begin{gathered}
    a_2^\varepsilon b_2^\varepsilon,\quad
    a_1^\varepsilon b_1^\varepsilon,\quad
    b_1^\varepsilon a_1^\varepsilon,\quad
    (c^\varepsilon)^2
    \qquad(\varepsilon\in\{+,-\}),\\
    a_2^+p,\ b_1^+p,\ pb_2^-,\ pa_1^-,\quad
    a_2^-q,\ b_1^-q,\ qb_2^+,\ qa_1^+,\quad pq,\ qp,\\
    b_1^+b_2^+a_2^-,\quad b_1^-b_2^-a_2^+,\quad
    b_2^+a_2^-a_1^-,\quad b_2^-a_2^+a_1^+
  \end{gathered}
  \right>$
  \end{tabular}
  &
  \hspace{-19mm}$\longleftrightarrow$\quad
  &
  \begin{tikzpicture}[x=5mm,y=5mm,baseline=0pt]
    \draw[black,thick,dashed] (12,2) arc (90:270:.5 and 2);
    \draw[black,very thick] (0,0) ellipse (.5 and 2);
    \draw[black,very thick] (4,-2) arc (-90:90:.5 and 2);
    \draw[black,very thick] (8,-2) arc (-90:90:.5 and 2);
    \draw[black,very thick] (12,-2) arc (-90:90:.5 and 2);
    \draw[black,very thick] (0,-2) arc (-90:90:2);
    \draw[black,very thick] (4,0) circle (2);
    \draw[black,very thick] (8,0) circle (2);
    \draw[black,very thick] (12,2) arc (90:270:2);

    \draw[blue,thick,shorten <=2pt,shorten >=2pt]
      (0,-3.15) -- (6,-3.15);
    \draw[blue,thick]
      (0,-3.15) circle (2pt)
      (6,-3.15) circle (2pt);
    \node[blue,above] at (3,-3.15) {$U_1$};

    \draw[mygreen1,thick,shorten <=2pt,shorten >=2pt]
      (2,-4.15) -- (10,-4.15);
    \draw[mygreen1,thick]
      (2,-4.15) circle (2pt)
      (10,-4.15) circle (2pt);
    \node[mygreen1,above] at (6,-4.15) {$U_2$};

    \draw[violet,thick,shorten <=2pt,shorten >=2pt]
      (6,-5.15) -- (12,-5.15);
    \draw[violet,thick]
      (6,-5.15) circle (2pt)
      (12,-5.15) circle (2pt);
    \node[violet,above] at (9,-5.15) {$U_3$};
  \end{tikzpicture}
\end{tabular}
$$

Let $\mathbb{L}$, $T_1^+$, $T_2^+$, $T_1^-$, $T_2^-$ be arcs in $\Sigma$ as shown in the picture,
and
$a_1^{\pm}\in\hom_{\mathcal{A}}(T_2^{\pm},T_1^{\pm})$,
$b_1^{\pm}\in\hom_{\mathcal{A}}(T_1^{\pm},T_2^{\pm})$,
$a_2^{\pm}\in\hom_{\mathcal{A}}(\mathbb{L},T_2^{\pm})$,
$b_2^{\pm}\in\hom_{\mathcal{A}}(T_2^{\pm},\mathbb{L})$,
$c^{\pm}\in\hom_{\mathcal{A}}(T_1^{\pm},T_1^{\pm})$,
$p\in\hom_{\mathcal{A}}(T_2^+,T_2^-)$,
$q\in\hom_{\mathcal{A}}(T_2^-,T_2^+)$
be wrapped or internal morphisms between them
such that
$|a_1^{\pm}|=|b_1^{\pm}|=|a_2^{\pm}|=|p|=|q|=0$,
$|b_2^{\pm}|=1$
(which is possible by an appropriate choice of gradings on the arcs),
and $|c^{\pm}|=-1$.
Then
$
\operatorname{end}_{\mathcal{A}}(\mathbb{L}\oplus T_1^+\oplus T_2^+\oplus T_1^-\oplus T_2^-)
\cong
\field\vec{Q}/\mathcal{I}
$
as graded algebras.
This $\AI$-algebra
is minimal,
and the polygons give
\begin{equation}\label{eqn:A1P1P1A1HigherOperations}
\begin{aligned}
\operatorm_4^{\mathcal{A}}(a_2^+,b_2^+,a_2^-a_1^-,b_1^-b_2^-)
&=
\operatorm_4^{\mathcal{A}}(a_2^-a_1^-,b_1^-b_2^-,a_2^+,b_2^+)
=
e_{\mathbb{L}},
\\
\operatorm_4^{\mathcal{A}}(a_2^+a_1^+,b_1^+b_2^+,a_2^-,b_2^-)
&=
\operatorm_4^{\mathcal{A}}(a_2^-,b_2^-,a_2^+a_1^+,b_1^+b_2^+)
=
e_{\mathbb{L}},
\\
\operatorm_3^{\mathcal{A}}(a_2^+,p,b_2^-)
&=
e_{\mathbb{L}}.
\end{aligned}
\end{equation}
\par
\setlength{\jot}{9pt}
\noindent
Set
$
T_1:=T_2^+,
$
$
T_2:=T_1^+\oplus T_1^-
$
and
$
T_3:=T_2^-,
$
then
we have
$\mathfrak{t}_1:=(T_1)_{\otimes}=\left<T_2^+\oplus T_1^+\right>$,
$\mathfrak{t}_2:=(T_2)_{\otimes}=\left<T_1^+\oplus T_1^-\right>$
and
$\mathfrak{t}_3:=(T_3)_{\otimes}=\left<T_2^-\oplus T_1^-\right>$.

By Proposition \ref{prop:MonomialCaseBasis},
we have
\begingroup
\setlength{\jot}{1pt}
\begin{align*}
H^*\left(\operatorname{end}_{\mathcal{A}/\mathfrak{t}_1}(\mathbb{L})\right)
&=
\big<
e_{\mathbb{L}},\
x_0,\
x_0^2,\
\dots,
a_2^+\bullet (b_2^+a_2^+)^{\bullet k} \bullet b_2^+
\ \big| \
k\in\mathbb{Z}_{\ge0}
\big>
\\*
&\cong
\field[x_0,x_1^+]/(x_0x_1^+),
\quad
\text{where }
x_0:=a^-_2a^-_1c^-b^-_1b^-_2,\
x_1^+:=a_2^+\bullet b_2^+,
\\[1pt]
H^*\left(\operatorname{end}_{\mathcal{A}/\mathfrak{t}_2}(\mathbb{L})\right)
&=
\big\langle
e_{\mathbb{L}},\
a_2^-a_1^-\bullet (b_1^-b_2^-a_2^-a_1^-)^{\bullet k} \bullet b_1^-b_2^-,\
a_2^+a_1^+\bullet (b_1^+b_2^+a_2^+a_1^+)^{\bullet k} \bullet b_1^+b_2^+
\ \big| \
k\in\mathbb{Z}_{\ge0}
\big\rangle
\\*
&\cong
\field[x_1^-,x_2^+]/(x_1^-x_2^+),
\quad
\text{where }
x_1^-:=a^-_2a^-_1\bullet b^-_1b^-_2,\
x_2^+:=a_2^+a_1^+\bullet b_1^+b_2^+,
\\[1pt]
H^*\left(\operatorname{end}_{\mathcal{A}/\mathfrak{t}_3}(\mathbb{L})\right)
&=
\big\langle
e_{\mathbb{L}},\
a_2^-\bullet (b_2^-a_2^-)^{\bullet k} \bullet b_2^-,\
x_3,\
x_3^2,\
\dots
\ \big| \
k\in\mathbb{Z}_{\ge0}
\big\rangle
\\*
&\cong
\field[x_2^-,x_3]/(x_2^-x_3),
\quad
\text{where }
x_2^-:=a_2^-\bullet b_2^-,\
x_3:=a_2^+a_1^+c^+b_1^+b_2^+,
\\[1pt]
H^*\left(\operatorname{end}_{\mathcal{A}/\left<\mathfrak{t}_1,\mathfrak{t}_2\right>}(\mathbb{L})\right)
&=
\big\langle
e_{\mathbb{L}},\
a_2^+\bullet (b_2^+a_2^+)^{\bullet k} \bullet b_2^+,\
a_2^-a_1^-\bullet (b_1^-b_2^-a_2^-a_1^-)^{\bullet k} \bullet b_1^-b_2^-
\ \big| \
k\in\mathbb{Z}_{\ge0}
\big\rangle
\\*
&\cong
\field[x_1^+,x_1^-]/(x_1^+x_1^- - 1),
\quad
\text{where }
x_1^+:=a_2^+\bullet b_2^+,\
x_1^-:=a^-_2a^-_1\bullet b^-_1b^-_2,
\\[1pt]
H^*\left(\operatorname{end}_{\mathcal{A}/\left<\mathfrak{t}_2,\mathfrak{t}_3\right>}(\mathbb{L})\right)
&=
\big\langle
e_{\mathbb{L}},\
a_2^+a_1^+\bullet (b_1^+b_2^+a_2^+a_1^+)^{\bullet k} \bullet b_1^+b_2^+,\
a_2^-\bullet (b_2^-a_2^-)^{\bullet k} \bullet b_2^-
\ \big| \
k\in\mathbb{Z}_{\ge0}
\big\rangle
\\*
&\cong
\field[x_2^+,x_2^-]/(x_2^+x_2^- - 1),
\quad
\text{where }
x_2^+:=a_2^+a_1^+\bullet b_1^+b_2^+,\
x_2^-:=a_2^-\bullet b_2^-,
\\[1pt]
H^*\left(\operatorname{end}_{\mathcal{A}/\left<\mathfrak{t}_1,\mathfrak{t}_3\right>}(\mathbb{L})\right)
&=
0,
\quad
\text{since }
\operatorm_1^{\mathcal{A}/\left<\mathfrak{t}_1,\mathfrak{t}_3\right>}
\left(
a_2^+\bullet p\bullet b_2^-
\right)
=
\operatorm_3^{\mathcal{A}}
\left(
a_2^+,p,b_2^-
\right)
=
e_{\mathbb{L}},
\end{align*}
\endgroup%
where the relations $x_i^+x_i^-=x_i^-x_i^+=1$ for $i\in\{1,2\}$
come from
(\ref{eqn:A1P1P1A1HigherOperations}).
They are all formal as all elements have zero degree.
It follows that
$$
\begin{gathered}
U_1
=
\Spec\left(\field[x_0,x_1^+]/(x_0x_1^+)\right)
=
\mathbb{A}^1\underset{\operatorname{pt}}{\cup}\mathbb{A}^1,
\\
U_2
=
\Spec\left(\field[x_1^-,x_2^+]/(x_1^-x_2^+)\right)
=
\mathbb{A}^1\underset{\operatorname{pt}}{\cup}\mathbb{A}^1,
\\
U_3
=
\Spec\left(\field[x_2^-,x_3]/(x_2^-x_3)\right)
=
\mathbb{A}^1\underset{\operatorname{pt}}{\cup}\mathbb{A}^1,
\\
U_{12}
=
\Spec\left(\field[x_1^+,x_1^-]/(x_1^+x_1^- - 1)\right)
=
\Gm,
\quad
U_{23}
=
\Spec\left(\field[x_2^+,x_2^-]/(x_2^+x_2^- - 1)\right)
=
\Gm,
\\
U_{13}=U_{123}=\emptyset,
\end{gathered}
$$
and therefore
$
X
=
\left(\mathbb{A}^1\underset{\operatorname{pt}}{\cup}\mathbb{A}^1\right)
\underset{\Gm}{\cup}
\left(\mathbb{A}^1\underset{\operatorname{pt}}{\cup}\mathbb{A}^1\right)
\underset{\Gm}{\cup}
\left(\mathbb{A}^1\underset{\operatorname{pt}}{\cup}\mathbb{A}^1\right)
=
\mathbb{A}^1
\underset{\operatorname{pt}}{\cup}
\mathbb{P}^1
\underset{\operatorname{pt}}{\cup}
\mathbb{P}^1
\underset{\operatorname{pt}}{\cup}
\mathbb{A}^1.
$
By Theorem \ref{thm:MirrorCondition},
we have
$D^{\pi}W\Fuk(\Sigma)\simeq\Perf(\mathbb{A}^1\underset{\operatorname{pt}}{\cup}\mathbb{P}^1\underset{\operatorname{pt}}{\cup}\mathbb{P}^1\underset{\operatorname{pt}}{\cup}\mathbb{A}^1)$.
\end{ex}

\begingroup
\setlength{\abovedisplayskip}{7pt plus 1pt minus 1pt}
\setlength{\belowdisplayskip}{\abovedisplayskip}
\setlength{\abovedisplayshortskip}{2pt plus 1pt}
\setlength{\belowdisplayshortskip}{\belowdisplayskip}

The computations in the preceding examples generalize as follows.

\begin{prop}
Let $\Sigma$ be a cylinder with the horizontal line field,
and $n\ge0$ interior stops, with at most one stop on each boundary.

\noindent
(1) If neither boundary contains a stop and $n\ge1$, then
$$
D^{\pi}W\Fuk(\Sigma)
\simeq
\Perf\Bigl(
\mathbb{A}^1\underset{\operatorname{pt}}{\cup}
\underbrace{
\mathbb{P}^1\underset{\operatorname{pt}}{\cup}\cdots
\underset{\operatorname{pt}}{\cup}\mathbb{P}^1
}_{n-1}
\underset{\operatorname{pt}}{\cup}\mathbb{A}^1
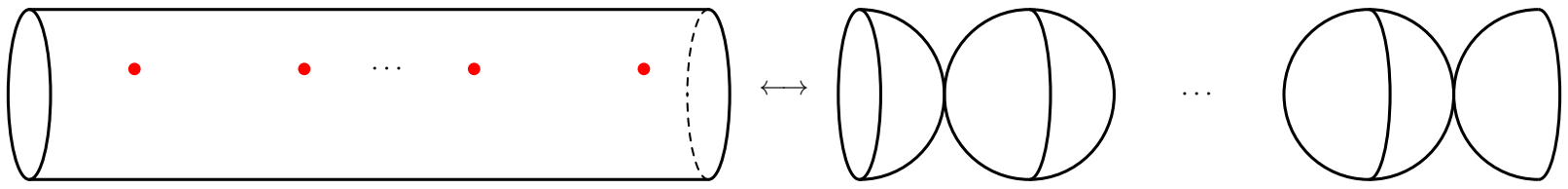
\Bigr).
$$
$$
\noindent\resizebox{.65\linewidth}{!}{\makebox[225mm][c]{%
\begin{tabular}{@{}c@{\quad}c@{\quad}c@{}}
  \begin{tikzpicture}[x=6mm,y=6mm,baseline=0pt,
      thick,line cap=round,line join=round]
    \pgfmathsetmacro{\rimAtStop}{.5*sqrt(1-(.60/2)^2)}

    \draw[black,dashed]
      (16,-2) arc (-90:-180:.5 and 2)
      (16,2) arc (90:180:.5 and 2);

    \draw[black,very thick] (0,0) ellipse (.5 and 2);
    \draw[black,very thick] (0,2) -- (16,2);
    \draw[black,very thick] (0,-2) -- (16,-2) arc (-90:90:.5 and 2);

    \foreach \x in {2,6,10,14} {
      \fill[red] ({\rimAtStop+\x},.60) circle[radius=2.5pt];
    }
    \node[inner sep=0pt] at ({\rimAtStop+8},.60) {$\cdots$};
  \end{tikzpicture}
  & $\longleftrightarrow$ &
  \begin{tikzpicture}[x=6mm,y=6mm,baseline=0pt]
    \draw[black,very thick] (0,0) ellipse (.5 and 2);
    \draw[black,very thick] (0,-2) arc (-90:90:2);

    \foreach \x in {4,12} {
      \draw[black,very thick] (\x,0) circle (2);
      \draw[black,very thick] (\x,-2) arc (-90:90:.5 and 2);
    }
    \node[inner sep=0pt] at (8,0) {$\cdots$};

    \draw[black,very thick] (16,2) arc (90:270:2);
    \draw[black,very thick] (16,-2) arc (-90:90:.5 and 2);
  \end{tikzpicture}
\end{tabular}%
}}
$$

\vspace{7pt}
\noindent
(2) If exactly one boundary contains a stop, then
$$
D^{\pi}W\Fuk(\Sigma)
\simeq
\Perf\Bigl(
\mathbb{A}^1\underset{\operatorname{pt}}{\cup}
\underbrace{
\mathbb{P}^1\underset{\operatorname{pt}}{\cup}\cdots
\underset{\operatorname{pt}}{\cup}\mathbb{P}^1
}_{n}
\Bigr).
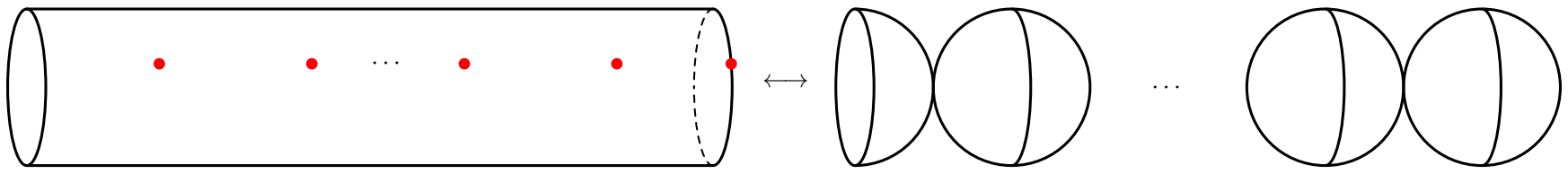
$$
$$
\noindent\resizebox{.65\linewidth}{!}{\makebox[225mm][c]{%
\begin{tabular}{@{}c@{\quad}c@{\quad}c@{}}
  \begin{tikzpicture}[x=5.83783784mm,y=6mm,baseline=0pt,
      thick,line cap=round,line join=round]
    \pgfmathsetmacro{\rimAtStop}{.5*sqrt(1-(.60/2)^2)}

    \draw[black,dashed]
      (18,-2) arc (-90:-180:.5 and 2)
      (18,2) arc (90:180:.5 and 2);

    \draw[black,very thick] (0,0) ellipse (.5 and 2);
    \draw[black,very thick] (0,2) -- (18,2);
    \draw[black,very thick] (0,-2) -- (18,-2) arc (-90:90:.5 and 2);

    \foreach \x in {3,7,11,15,18} {
      \fill[red] ({\rimAtStop+\x},.60) circle[radius=2.5pt];
    }
    \node[inner sep=0pt] at ({\rimAtStop+9},.60) {$\cdots$};
  \end{tikzpicture}
  & $\longleftrightarrow$ &
  \begin{tikzpicture}[x=6mm,y=6mm,baseline=0pt]
    \draw[black,very thick] (0,0) ellipse (.48648649 and 2);
    \draw[black,very thick] (0,-2) arc (-90:90:2);

    \foreach \x in {4,12,16} {
      \draw[black,very thick] (\x,0) circle (2);
      \draw[black,very thick] (\x,-2) arc (-90:90:.48648649 and 2);
    }
    \node[inner sep=0pt] at (8,0) {$\cdots$};
  \end{tikzpicture}
\end{tabular}%
}}
$$

\vspace{7pt}
\noindent
(3) If each boundary contains a stop, then
$$
D^{\pi}W\Fuk(\Sigma)
\simeq
\Perf\Bigl(
\underbrace{
\mathbb{P}^1\underset{\operatorname{pt}}{\cup}\cdots
\underset{\operatorname{pt}}{\cup}\mathbb{P}^1
}_{n+1}
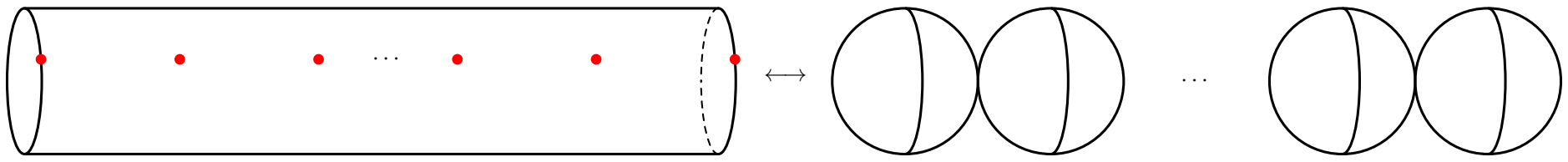
\Bigr).
$$
$$
\noindent\resizebox{.65\linewidth}{!}{\makebox[225mm][c]{%
\begin{tabular}{@{}c@{\quad}c@{\quad}c@{}}
  \begin{tikzpicture}[x=5.71428571mm,y=6mm,baseline=0pt,
      thick,line cap=round,line join=round]
    \pgfmathsetmacro{\rimAtStop}{.5*sqrt(1-(.60/2)^2)}

    \draw[black,dashed]
      (20,-2) arc (-90:-180:.5 and 2)
      (20,2) arc (90:180:.5 and 2);

    \draw[black,very thick] (0,0) ellipse (.5 and 2);
    \draw[black,very thick] (0,2) -- (20,2);
    \draw[black,very thick] (0,-2) -- (20,-2) arc (-90:90:.5 and 2);

    \foreach \x in {0,4,8,12,16,20} {
      \fill[red] ({\rimAtStop+\x},.60) circle[radius=2.5pt];
    }
    \node[inner sep=0pt] at ({\rimAtStop+10},.60) {$\cdots$};
  \end{tikzpicture}
  & $\longleftrightarrow$ &
  \begin{tikzpicture}[x=6mm,y=6mm,baseline=0pt]
    \foreach \x in {2,6,14,18} {
      \draw[black,very thick] (\x,0) circle (2);
      \draw[black,very thick] (\x,-2) arc (-90:90:.47619048 and 2);
    }
    \node[inner sep=0pt] at (10,0) {$\cdots$};
  \end{tikzpicture}
\end{tabular}%
}}
$$

\end{prop}

\newpage
\setlength{\abovedisplayskip}{7pt plus 1pt minus 1pt}
\setlength{\belowdisplayskip}{\abovedisplayskip}
\setlength{\abovedisplayshortskip}{2pt plus 1pt}
\setlength{\belowdisplayshortskip}{\belowdisplayskip}
We now investigate some genus one examples.

\begin{prop}
Let $\Sigma$ be a torus with the horizontal line field,
and $n\ge1$ interior stops.

\noindent
(1) If $n=1$, then
$$
D^{\pi}\Fuk(\Sigma)
\simeq
\Perf\left(\mathbb{P}^1/(0\sim\infty)\right).
$$
$$
\resizebox{.65\linewidth}{!}{\makebox[225mm][c]{%
\begin{tikzpicture}[x=20.53mm,y=20.53mm,line cap=round,line join=round]
  \useasboundingbox (-2.16,-1.32) rectangle (7.705,1.32);

  \draw[very thick] (0,0) ellipse (2.08 and 1.04);
  \draw[very thick]
    (-.61,.02) .. controls (-.52,-.14) and (-.25,-.215) .. (0,-.215)
    .. controls (.25,-.215) and (.52,-.14) .. (.61,.02);
  \draw[very thick]
    (-.54,-.069) .. controls (-.29,.10) and (.29,.10) .. (.54,-.069);
  \fill[red] (1.7,0) circle (2.1pt);

  \node at (2.772,0) {$\longleftrightarrow$};

  \begin{scope}[shift={(5.545,0)}]
    \draw[very thick] (-.215,0) ellipse (1.575 and 1.19);
    \foreach \sign in {-1,1} {
      \begin{scope}[yscale=\sign]
        \draw[very thick]
          (-.93,0)
          .. controls (-.93,.189) and (-.544,.35) .. (-.402,.394)
          .. controls (.022,.523) and (.52,.51) .. (.86,.32)
          .. controls (1.055,.211) and (1.24,.045) .. (1.36,0);
      \end{scope}
    }
    \draw[very thick]
      (-1.79,0) .. controls (-1.5033,-.155) and (-1.2167,-.155) .. (-.93,0);
  \end{scope}
\end{tikzpicture}%
}}
$$

\noindent
(2) If $n\ge2$, let $C_n$ be
the cycle of $n$ projective lines.
Then
$$
D^{\pi}\Fuk(\Sigma)\simeq\Perf(C_n).
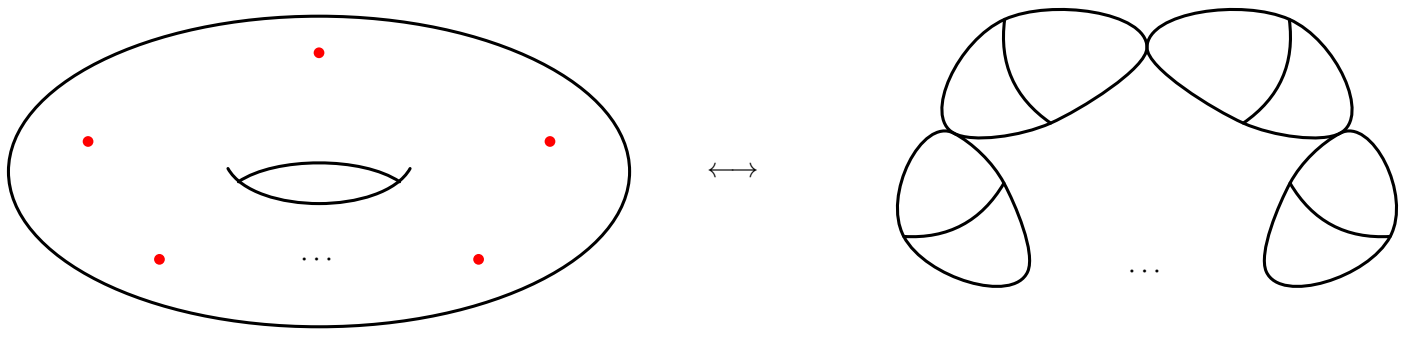
$$
$$
\resizebox{.65\linewidth}{!}{\makebox[225mm][c]{%
\begin{tikzpicture}[x=20.53mm,y=20.53mm,line cap=round,line join=round]
  \useasboundingbox (-2.16,-1.32) rectangle (7.705,1.32);

  \draw[very thick] (0,0) ellipse (2.08 and 1.04);
  \draw[very thick]
    (-.61,.02) .. controls (-.52,-.14) and (-.25,-.215) .. (0,-.215)
    .. controls (.25,-.215) and (.52,-.14) .. (.61,.02);
  \draw[very thick]
    (-.54,-.069) .. controls (-.29,.10) and (.29,.10) .. (.54,-.069);

  \foreach \x/\y in {0/.795,-1.5468/.2010,-1.0687/-.5884,
                     1.0687/-.5884,1.5468/.2010} {
    \fill[red] (\x,\y) circle (2.1pt);
  }
  \node[inner sep=0pt] at (0,-.5884) {$\cdots$};

  \node at (2.772,0) {$\longleftrightarrow$};

  \begin{scope}[shift={(5.545,0)}]
    \foreach \sign in {-1,1} {
      \begin{scope}[xscale=\sign]
        \draw[very thick]
          (0,.83)
          .. controls (0,1.07) and (-.641,1.158) .. (-.953,1.019)
          .. controls (-1.266,.88) and (-1.505,.369) .. (-1.293,.256)
          .. controls (-1.17,.191) and (-.848,.234) .. (-.645,.324)
          .. controls (-.443,.414) and (0,.69) .. cycle;
        \draw[very thick]
          (-.953,1.019)
          .. controls (-.992,.7245) and (-.8894,.4929) .. (-.645,.324);

        \draw[very thick]
          (-1.293,.256)
          .. controls (-1.505,.369) and (-1.777,-.157) .. (-1.629,-.435)
          .. controls (-1.481,-.713) and (-.897,-.891) .. (-.799,-.671)
          .. controls (-.743,-.544) and (-.882,-.22) .. (-.958,-.078)
          .. controls (-1.034,.064) and (-1.17,.191) .. cycle;
        \draw[very thick]
          (-1.629,-.435)
          .. controls (-1.3325,-.4528) and (-1.1089,-.3338) .. (-.958,-.078);
      \end{scope}
    }
    \node[inner sep=0pt] at (0,-.671) {$\cdots$};
  \end{scope}
\end{tikzpicture}%
}}
$$
\end{prop}

\endgroup
\begin{proof}

\begingroup
\setlength{\abovedisplayskip}{7pt plus 1pt minus 1pt}
\setlength{\belowdisplayskip}{\abovedisplayskip}
\setlength{\abovedisplayshortskip}{2pt plus 1pt}
\setlength{\belowdisplayshortskip}{\belowdisplayskip}
\noindent
(1)
Let $\Sigma$ be a torus with the horizontal line field,
and one interior stop.
Denote by $\mathcal{A}:=\Fuk(\Sigma)$
the compact Fukaya category of $\Sigma$.
\definecolor{intersectiongreen}{rgb}{0,.4,0}
\definecolor{intersectionamber}{rgb}{.7,.7,0}
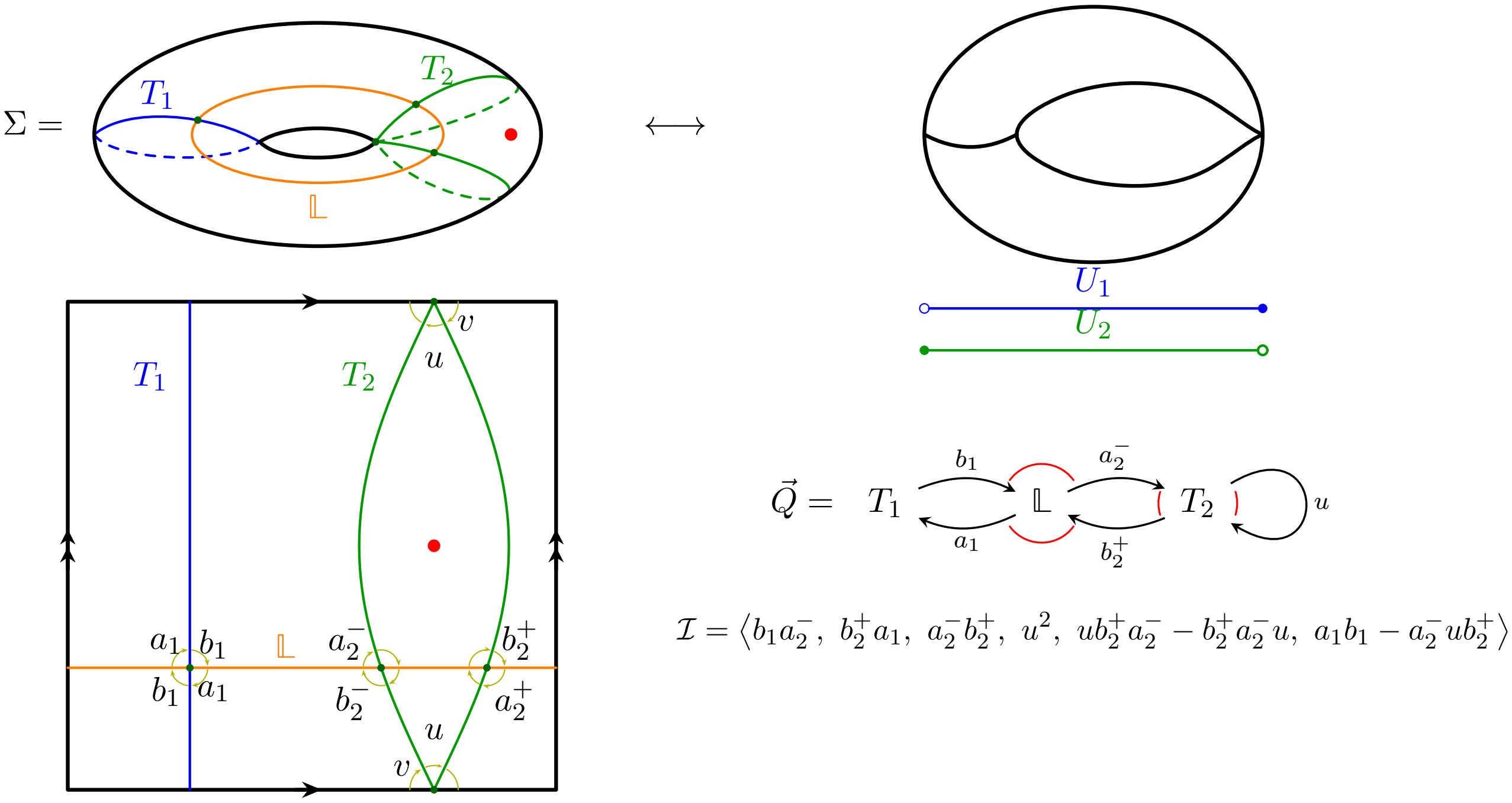
$$
\begin{tabular}{@{}c@{\enspace}c@{\enspace}c@{}}
  \llap{$\Sigma=$\enspace}
  \begin{tikzpicture}[x=12mm,y=12mm,baseline=0pt,
      line cap=round,line join=round]
    \coordinate (upper) at ({2.08*cos(27)},{1.04*sin(27)});
    \coordinate (lower) at ({2.08*cos(-32)},{1.04*sin(-32)});

    \draw[blue,thick,dashed]
      (-2.08,0) .. controls (-1.93,-.24) and (-.87,-.30) .. (-.54,-.069);
    \draw[green!60!black,thick,dashed]
      (upper) .. controls (2.00438,.32389) and (.91,-.017) .. (.54,-.069);
    \draw[green!60!black,thick,dashed]
      (lower) .. controls (1.55452,-.71869) and (.78,-.44) .. (.54,-.069);

    \draw[blue,thick]
      (-.54,-.069) .. controls (-1,.20) and (-1.77,.26) .. (-2.08,0);
    \draw[green!60!black,thick]
      (.54,-.069) .. controls (.86,.38) and (1.63610,.68528) .. (upper);
    \draw[green!60!black,thick]
      (.54,-.069) .. controls (.96,-.082) and (1.94030,-.41000) .. (lower);

    \draw[orange,thick] (0,0) ellipse (1.17 and .45);
    \draw[very thick] (0,0) ellipse (2.08 and 1.04);
    \draw[very thick]
      (-.54,-.069) .. controls (-.29,.10) and (.29,.10) .. (.54,-.069)
      .. controls (.43,-.178) and (.22,-.215) .. (0,-.215)
      .. controls (-.22,-.215) and (-.43,-.178) .. (-.54,-.069);

    \fill[red] (1.8,0) circle (2pt);
    \fill[intersectiongreen]
      (-1.11673,.13424) circle (1.2pt)
      (.91503,.28043) circle (1.2pt)
      (1.08457,-.16880) circle (1.2pt)
      (.54,-.069) circle (1.2pt);

    \node[orange] at (0,-.67) {$\mathbb L$};
    \node[blue] at (-1.49,.37) {$T_1$};
    \node[green!60!black] at (1.12,.6) {$T_2$};
  \end{tikzpicture}
  &
  \hspace{7mm}$\longleftrightarrow$\hspace{-7mm}
  &
  \begin{tikzpicture}[x=12mm,y=12mm,baseline=0pt,
      line cap=round,line join=round]
    \draw[very thick] (-.215,0) ellipse (1.575 and 1.19);

    \foreach \sign in {-1,1} {
      \begin{scope}[yscale=\sign]
        \draw[very thick]
          (-.93,0)
          .. controls (-.93,.189) and (-.544,.35) .. (-.402,.394)
          .. controls (.022,.523) and (.52,.51) .. (.86,.32)
          .. controls (1.055,.211) and (1.24,.045) .. (1.36,0);
      \end{scope}
    }
    \draw[very thick]
      (-1.79,0) .. controls (-1.5033,-.155) and (-1.2167,-.155) .. (-.93,0);

    \draw[blue,thick,shorten <=1.5pt,shorten >=1.5pt]
      (-1.79,-1.62) -- (1.36,-1.62);
    \draw[blue] (-1.79,-1.62) circle (1.5pt);
    \fill[blue] (1.36,-1.62) circle (1.5pt);
    \node[blue,above] at (-.215,-1.62) {$U_1$};

    \draw[green!60!black,thick,shorten <=1.5pt,shorten >=1.5pt]
      (-1.79,-2.01) -- (1.36,-2.01);
    \fill[green!60!black] (-1.79,-2.01) circle (1.5pt);
    \draw[green!60!black,thick] (1.36,-2.01) circle (1.5pt);
    \node[green!60!black,above] at (-.215,-2.01) {$U_2$};
  \end{tikzpicture}
  \\
  \noalign{\vskip -7mm}
  \begin{tikzpicture}[x=22mm,y=22mm,baseline=(current bounding box.center),
      line cap=round,line join=round,>=stealth]
    \draw[very thick] (-1.24,-1.24) rectangle (1.24,1.24);

    \foreach \y in {-1.24,1.24} {
      \draw[very thick,-{Stealth[length=2.2mm,width=1.8mm]}]
        (-.08,\y) -- (.05,\y);
    }
    \foreach \x in {-1.24,1.24} {
      \draw[very thick,-{Stealth[length=1.7mm,width=1.7mm]}]
        (\x,-.12) -- (\x,-.007);
      \draw[very thick,-{Stealth[length=1.7mm,width=1.7mm]}]
        (\x,-.035) -- (\x,.084);
    }

    \draw[blue,thick] (-.62,-1.24) -- (-.62,1.24);
    \foreach \sign in {-1,1} {
      \draw[green!60!black,thick,domain=-90:90,samples=81,smooth]
        plot ({.62+\sign*.38*cos(\x)},{1.24*\x/90});
    }
    \draw[orange,thick] (-1.24,-.62) -- (1.24,-.62);
    \fill[red] (.62,0) circle (2pt);

    \coordinate (p1) at (-.62,-.62);
    \coordinate (p2) at ({.62-.38*cos(45)},-.62);
    \coordinate (p3) at ({.62+.38*cos(45)},-.62);
    \coordinate (selftop) at (.62,1.24);
    \coordinate (selfbottom) at (.62,-1.24);

    \filldraw[intersectiongreen]
      (p1) circle (1pt)
      (p2) circle (1pt)
      (p3) circle (1pt)
      (selftop) circle (1pt)
      (selfbottom) circle (1pt);

    \begin{scope}[intersectionamber,thin,
        >={Stealth[length=2.1pt,width=1.5pt]}]
      \foreach \start/\endangle in {174/96,-6/-84,84/6,264/186} {
        \draw[->] (p1) ++(\start:2mm) arc (\start:\endangle:2mm);
      }
      \foreach \start/\endangle in {174/115,-6/-65,103/6,283/186} {
        \draw[->] (p2) ++(\start:2mm) arc (\start:\endangle:2mm);
      }
      \foreach \start/\endangle in {174/77,-6/-103,65/6,245/186} {
        \draw[->] (p3) ++(\start:2mm) arc (\start:\endangle:2mm);
      }

      \draw[-{Stealth[length=1.6pt,width=1.2pt]}]
        (selfbottom) ++(110:2.7mm) arc (110:70:2.7mm);
      \draw[-{Stealth[length=1.6pt,width=1.2pt]}]
        (selftop) ++(290:2.7mm) arc (290:250:2.7mm);
      \draw (selfbottom) ++(58:2.7mm) arc (58:0:2.7mm);
      \draw[->] (selftop) ++(0:2.7mm) arc (0:-58:2.7mm);
      \draw (selftop) ++(238:2.7mm) arc (238:180:2.7mm);
      \draw[->] (selfbottom) ++(180:2.7mm) arc (180:122:2.7mm);
    \end{scope}

    \begin{scope}[every node/.style={text=black,inner sep=0pt}]
      \node at ([shift={(135:3.75mm)}]p1) {$a_1$};
      \node at ([shift={(-45:3.75mm)}]p1) {$a_1$};
      \node at ([shift={(45:3.75mm)}]p1) {$b_1$};
      \node at ([shift={(225:3.75mm)}]p1) {$b_1$};

      \node at ([shift={(140:4.8mm)}]p2) {$a_2^-$};
      \node at ([shift={(230:4.8mm)}]p2) {$b_2^-$};
      \node at ([shift={(-50:4.8mm)}]p3) {$a_2^+$};
      \node at ([shift={(40:4.8mm)}]p3) {$b_2^+$};

      \node at ([shift={(90:6.5mm)}]selfbottom) {$u$};
      \node at ([shift={(-90:6.5mm)}]selftop) {$u$};
      \node at ([shift={(146:4.3mm)}]selfbottom) {$v$};
      \node at ([shift={(-34:4.3mm)}]selftop) {$v$};
    \end{scope}

    \node[blue] at (-.82,.86) {$T_1$};
    \node[green!60!black] at (.24,.86) {$T_2$};
    \node[orange,above,inner sep=3pt] at ({-.19*cos(45)},-.62) {$\mathbb L$};
  \end{tikzpicture}
  &
  \multicolumn{2}{c}{
    \begin{tabular}{@{}c@{}}
      $\vec{Q}=\;
      \begin{tikzcd}[ampersand replacement=\&,column sep=11mm,
          arrow style=tikz,arrows={line width=.65pt,>=stealth},
          execute before arrows={
            \draw[red,semithick,line cap=round]
              (L.center) ++(36:4.4mm) arc (36:144:4.4mm);
            \draw[red,semithick,line cap=round]
              (L.center) ++(-144:4.4mm) arc (-144:-36:4.4mm);
            \draw[red,semithick,line cap=round]
              (Ttwo.center) ++(163:4.4mm) arc (163:197:4.4mm);
            \draw[red,semithick,line cap=round]
              (Ttwo.center) ++(-17:4.4mm) arc (-17:17:4.4mm);
          }]
        T_1 \arrow[r,bend left=24,"b_1"]
        \&
        |[alias=L]| \mathbb L
          \arrow[l,bend left=24,"a_1"]
          \arrow[r,bend left=24,"a_2^-"]
        \&
        |[alias=Ttwo]| T_2
          \arrow[l,bend left=24,"b_2^+"]
          \arrow[loop right,out=31,in=-31,distance=13mm,"u"]
      \end{tikzcd}$
      \\
      \noalign{\vskip 3mm}
      \scalebox{.90}{$\displaystyle
        \hspace{10mm}
        \mathcal I=\bigl\langle b_1a_2^-,\ b_2^+a_1,\ a_2^-b_2^+,\ u^2,
        \ ub_2^+a_2^--b_2^+a_2^-u,\ a_1b_1-a_2^-ub_2^+\bigr\rangle$}
    \end{tabular}
  }
\end{tabular}
$$

Let $\mathbb{L}$, $T_1$, $T_2$ be the loops (possibly immersed, with the trivial local system) shown in the picture.
Choose their gradings so that
$|a_1|=|a_2^\pm|=0$ and $|b_1|=|b_2^\pm|=1$.
At the self-crossing of $T_2$, we have $|u|=0$ and $|v|=1$.
\par
\newpage
\noindent
We have an isomorphism of graded algebras
$$
H^*\!\left(\operatorname{end}_{\mathcal A}
(\mathbb L\oplus T_1\oplus T_2)\right)
\cong\field\vec Q/\mathcal I,
$$
where $a_2^+=a_2^-u,\ b_2^-=ub_2^+,\ v=b_2^+a_2^-,\
o_{\mathbb L}=a_1b_1=a_2^-b_2^-=a_2^+b_2^+,\
o_{T_1}=b_1a_1,\
o_{T_2}=b_2^-a_2^-=b_2^+a_2^+=uv=vu$.
This $\AI$-algebra is minimal,
and the perturbed polygons\footnote{
This method is explained in the author's lecture notes
and computable using a software in the author's webpage.
}
give
\begin{equation}\label{eqn:DegenerationEllipticCurveHigherOperations}
\operatorm_3^{\mathcal A}(o_{T_1},b_1,a_1)
=-o_{T_1},
\end{equation}
\begin{equation}\label{eqn:DegenerationEllipticCurveHigherOperations2}
\operatorm_6^{\mathcal A}(a_2^+,v,b_2^+,a_2^-,v,b_2^-)
=
\operatorm_6^{\mathcal A}(a_2^-,v,b_2^-,a_2^+,v,b_2^+)
=e_{\mathbb{L}},
\end{equation}
\begin{equation}\label{eqn:DegenerationEllipticCurveHigherOperations3}
\operatorm_4^{\mathcal A}(a_2^+,v,b_2^+,a_1)=a_1,
\quad
\operatorm_5^{\mathcal A}(b_1,a_2^+,v,b_2^+,a_1)
=e_{T_1},
\end{equation}

By Proposition \ref{prop:MonomialCaseBasis},
we have
\begin{align*}
H^*\left(\operatorname{end}_{\mathcal{A}/\left<T_1\right>}(\mathbb{L})\right)
&=
\left<
e_{\mathbb{L}},\
a_1\bullet o_{T_1}\bullet b_1,\
a_1\bullet o_{T_1}\bullet o_{T_1}\bullet b_1,\dots
\right>
\\[2mm]
&\cong
\left<e_{\mathbb{L}},w_1,w_2,\dots\right>
\quad
\text{where }
w_i:=
a_1\bullet
o_{T_1}^{\bullet i}
\bullet b_1
\end{align*}
with
the multiplication structure given by
$w_i w_j=-w_{i+j}+w_{i+j+1}$
for
$i$, $j\ge1$,
which comes from
$\operatorm_2(b_1,a_1)=o_{T_1}$
and
(\ref{eqn:DegenerationEllipticCurveHigherOperations}).
Therefore, we get
$$
H^*\left(\operatorname{end}_{\mathcal{A}/\left<T_1\right>}(\mathbb{L})\right)
\cong
\field[x,y]/(y^2-xy+x^3)
\quad
\text{where }
x:=-w_1,\
y:=-w_2,
$$
which is the coordinate ring of the nodal curve
obtained by identifying $0$ and $1$ in $\mathbb{A}^1$.

By the definitions of $C:=\operatorname{end}_{\mathcal{A}/\left<T_2\right>}(\mathbb{L})$ and $\gamma$,
a basis of
$C/\left<\gamma\right>$
is given by
$$
\delta
:=
\left\{e_{\mathbb{L}},o_{\mathbb{L}}\right\}
\cup
\big\{a_2^{\sigma}\bullet z_1\bullet \cdots\bullet z_k\bullet b_2^{\tau}
\ |\
\sigma,\tau\in\left\{+,-\right\},\
k\ge0,\
z_i\in\left\{u,v,o_{T_2}\right\}
\big\},
$$
with
$$
d_2(e_{\mathbb{L}})
=
d_2(o_{\mathbb{L}})
=
0,
\quad
d_2(a_2^-\bullet b_2^-)
=
d_2(a_2^+\bullet b_2^+)
=
o_{\mathbb{L}},
\quad
d_2(a_2^-\bullet b_2^+)
=
d_2(a_2^+\bullet b_2^-)=0,
$$
\begin{align*}
d_2(a_2^{\sigma}\bullet z_1\bullet \cdots\bullet z_k\bullet b_2^{\tau})
=&
\begin{cases}
a_2^+\bullet z_2\bullet\cdots\bullet z_k\bullet b_2^{\tau},
&\text{if }\sigma=-,\ z_1=u,\\
0,
&\text{otherwise}
\end{cases}
\\[2mm]
&+
\sum_{\substack{
1\le i<k\\
(z_i,z_{i+1})\in\left\{(u,v),(v,u)\right\}
}}
\pm
a_2^{\sigma}\bullet z_1\bullet\cdots\bullet z_{i-1}
\bullet o_{T_2}\bullet z_{i+2}\bullet\cdots\bullet z_k\bullet b_2^{\tau}
\\[2mm]
&+
\begin{cases}
\pm
a_2^{\sigma}\bullet z_1\bullet\cdots\bullet z_{k-1}\bullet b_2^-,
&\text{if }z_k=u,\ \tau=+,\\
0,
&\text{otherwise}.
\end{cases}
\end{align*}

We divide $\delta$ into
$\delta
=
\delta_0\cup\delta_1\cup\delta_2
$,
where
\begin{align*}
\delta_0
:=&
\left\{
e_{\mathbb{L}},\
a_2^-\bullet b_2^+
\right\}
\cup
\big\{
a_2^{\sigma}\bullet
v^{\bullet k}
\bullet b_2^+
\ \big| \
\sigma\in\left\{+,-\right\},\
k\ge1
\big\},
\\
\delta_1
:=&
\big\{
a_2^+\bullet b_2^+
\big\}
\cup
\big\{
a_2^{\sigma}\bullet z_1\bullet \cdots \bullet z_j\bullet u\bullet
v^{\bullet r}
\bullet b_2^+
\ \big| \
\sigma\in\left\{+,-\right\},\
j\ge 0,\
z_i\in\left\{u,v,o_{T_2}\right\},\
r\ge 0
\big\},
\\
\delta_2
:=&
\{o_{\mathbb{L}}\}
\cup
\big\{
a_2^{\sigma}\bullet z_1\bullet \cdots\bullet z_j\bullet o_{T_2}\bullet
v^{\bullet r}
\bullet b_2^+
\ \big| \
\sigma\in\left\{+,-\right\},\
j\ge0,\
z_i\in\left\{u,v,o_{T_2}\right\},\
r\ge0
\big\},
\\
&
\phantom{\{o_{\mathbb{L}}\}}
\cup
\big\{
a_2^{\sigma}\bullet z_1\bullet \cdots\bullet z_j\bullet b_2^-
\ \big| \
\sigma\in\left\{+,-\right\},
j\ge0,
z_i\in\left\{u,v,o_{T_2}\right\}
\big\}.
\end{align*}
\par
\newpage
\setlength{\abovedisplayskip}{10pt plus 1pt minus 1pt}
\setlength{\belowdisplayskip}{\abovedisplayskip}
\setlength{\abovedisplayshortskip}{2pt plus 1pt}
\setlength{\belowdisplayshortskip}{\belowdisplayskip}
\setlength{\jot}{4pt}
\noindent
Then
$d_2(\left<\delta_0\right>)=0$,
and
the restriction of $d_2$ on $\left<\delta_1\right>$
followed by the projection onto $\left<\delta_2\right>$
gives an isomorphism
$
\operatorname{pr}_{\left<\delta_2\right>}
\circ
d_2|_{\left<\delta_1\right>}
:
\left<\delta_1\right>
\xrightarrow{\cong}
\left<\delta_2\right>,
$
and thus
we have
$
C/\left<\gamma\right>
=
\left<\delta_0\right>
\oplus
\left<\delta_1\right>
\oplus
d_2(\left<\delta_1\right>)
$,
implying
$
H^*(C/\left<\gamma\right>,d_2)
\cong
\left<\delta_0\right>.
$
As
$\operatorm_1^C(w)=0$
for every $w\in\delta_0$,
by
Lemma \ref{lem:ReducingToD2},
we know that $[\delta_0]$
is a basis of
$H^*(C,\operatorm_1^C)$.

From the computation
$$
\operatorm_1^C
\bigg(
\sum_{j=0}^k
a_2^-\bullet
v^{\bullet j}
\bullet u \bullet
v^{\bullet (k-j) }
\bullet
b_2^+
\bigg)
=
a_2^+\bullet
v^{\bullet k}
\bullet b_2^+
+
a_2^-\bullet
v^{\bullet k}
\bullet b_2^-
+
a_2^-\bullet
v^{\bullet (k-1)}
\bullet b_2^+
$$
for $k\ge 1$,
we obtain
$$
[
a_2^-\bullet
v^{\bullet k}
\bullet b_2^-
]
=
[
a_2^+\bullet
v^{\bullet k}
\bullet b_2^+
]
+
[
a_2^-\bullet
v^{\bullet (k-1)}
\bullet b_2^+
]
\quad
\text{in }
H^*(C,\operatorm_1^C).
$$
Thus,
for each $k\ge 1$,
we may replace
$
[
a_2^-\bullet
v^{\bullet (k-1)}
\bullet b_2^+
]
$
in the basis $[\delta_0]$ by
$
[
a_2^-\bullet
v^{\bullet k}
\bullet b_2^-
]
$,
while retaining
$
[
a_2^+\bullet
v^{\bullet k}
\bullet b_2^+
]
$.
It follows that
$$
\left\{e_{\mathbb{L}}\right\}
\cup
\big\{
[
a_2^+\bullet
v^{\bullet k}
\bullet b_2^+
],\
[
a_2^-\bullet
v^{\bullet k}
\bullet b_2^-
]
\ \big| \
k\ge1
\big\}
$$
is a basis of $H^*(C,\operatorm_1^C)$.
Therefore,
\begin{align*}
H^*\left(\operatorname{end}_{\mathcal{A}/\left<T_2\right>}(\mathbb{L})\right)
&\cong
\big<
e_{\mathbb{L}},\
a_2^+\bullet v^{\bullet k} \bullet b_2^+,\
a_2^-\bullet v^{\bullet k} \bullet b_2^-
\ \big| \
k\in\mathbb{Z}_{\ge1}
\big>
\\[2mm]
&\cong
\field[s,s^{-1}]
\quad
\text{where }
s:=a_2^+\bullet v\bullet b_2^+,\
s^{-1}:=a_2^-\bullet v\bullet b_2^-,
\end{align*}
where the relation $s s^{-1}=s^{-1} s =1$ comes from
(\ref{eqn:DegenerationEllipticCurveHigherOperations2}).

In a similar manner,
we compute
\begin{align*}
H^*\left(\operatorname{end}_{\mathcal{A}/\left<T_1,T_2\right>}(\mathbb{L})\right)
&
\cong
\big<
e_{\mathbb{L}},\
a_1\bullet b_1 - a_2^+\bullet b_2^+,\
a_1\bullet o_{T_1}^{\bullet k}\bullet b_1,\
a_2^+\bullet v^{\bullet k}\bullet b_2^+,\
a_2^-\bullet v^{\bullet k}\bullet b_2^-
\ \big| \
k\in\mathbb{Z}_{\ge1}
\big>
\\
&\cong
\field[s,s^{-1},q]/(sq-q-s)
\\
&\hspace{20mm}
\text{where }
s:=a_2^+\bullet v\bullet b_2^+,\
s^{-1}:=a_2^-\bullet v\bullet b_2^-,\
q:=a_1\bullet b_1-a_2^+\bullet b_2^+,\
\\
&\hspace{30mm}
w_i:=
a_1\bullet
o_{T_1}^{\bullet i}
\bullet b_1
\\
&\cong
\field[s,s^{-1},(s-1)^{-1}],
\end{align*}
where the relation
$w_i=q^{i}(q-1)$
comes from
(\ref{eqn:DegenerationEllipticCurveHigherOperations}),
and
$sq=qs=q+s$
comes from
(\ref{eqn:DegenerationEllipticCurveHigherOperations3}).

The $\AI$-algebras
$\operatorname{end}_{\mathcal{A}/\left<T_1\right>}(\mathbb{L})$,
$\operatorname{end}_{\mathcal{A}/\left<T_2\right>}(\mathbb{L})$,
$\operatorname{end}_{\mathcal{A}/\left<T_1,T_2\right>}(\mathbb{L})$
are all formal as their cohomologies are concentrated in degree $0$.
It follows that
$$
\begin{gathered}
U_1
=
\Spec\left(
\field[x,y]/(y^2-xy+x^3)
\right)
\cong
\mathbb{P}^1\setminus\left\{1\right\}\big/(0\sim\infty),
\quad
U_2
=
\Spec\left(\field[s,s^{-1}]\right)
=
\Gm,
\\
U_{12}
=
\Spec\left(\field[s,s^{-1},(s-1)^{-1}]\right)
=
\Gm\setminus\left\{1\right\},
\end{gathered}
$$
and therefore
$
X
=
\Big(
\mathbb{P}^1\setminus\left\{1\right\}\big/(0\sim\infty)
\Big)
\underset{\Gm\setminus\left\{1\right\}}{\cup}
\Gm
=
\mathbb{P}^1/(0\sim\infty).
$
By Theorem \ref{thm:MirrorCondition},
we have
$D^{\pi}W\Fuk(\Sigma)\simeq
\Perf\left(
\mathbb{P}^1/(0\sim\infty)
\right)$.

\par
\newpage
\endgroup
\noindent
(2)
Let $\Sigma$ be a torus with the horizontal line field,
and $n$ interior stops.
(The picture is drawn for the case $n=5$.)
Denote by $\mathcal{A}:=\Fuk(\Sigma)$
the compact Fukaya category of $\Sigma$.
\begingroup
\colorlet{TorusBlue}{blue!77!black}
\colorlet{TorusGreen}{green!57!black}
\colorlet{TorusViolet}{violet!62!white}
\colorlet{TorusPurple}{violet!75!black}
\colorlet{TorusCyan}{cyan!53!black}
\definecolor{intersectiongreen}{rgb}{0,.4,0}
\def\TorusHole{(-.54,-.069)
  .. controls (-.29,.10) and (.29,.10) .. (.54,-.069)
  .. controls (.43,-.178) and (.22,-.215) .. (0,-.215)
  .. controls (-.22,-.215) and (-.43,-.178) .. (-.54,-.069) -- cycle}
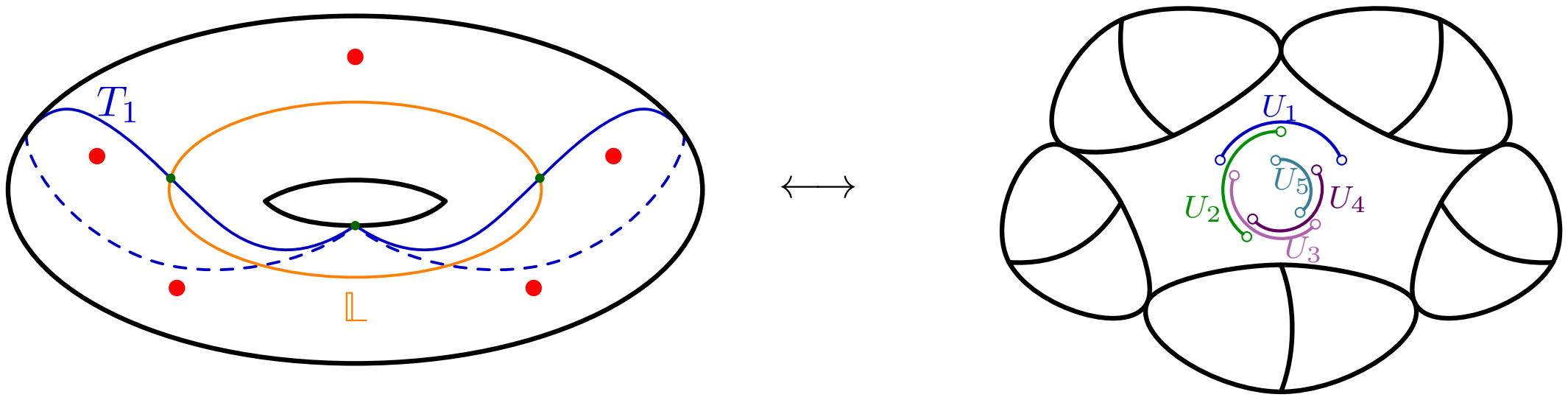
\begin{center}
\begin{tikzpicture}[x=15mm,y=15mm,line cap=round,line join=round]
  \begin{scope}[even odd rule]
    \clip (0,0) ellipse (2.08 and 1.04) \TorusHole;

    \draw[TorusBlue,line width=.72pt,dashed]
      (-1.9667,.3386)
      .. controls (-2,.26) and (-1.82,-.18) .. (-1.29,-.40)
      .. controls (-.87,-.57434) and (-.25,-.44) .. (0,-.215);
    \draw[TorusBlue,line width=.72pt,dashed]
      (1.9667,.3386)
      .. controls (2,.26) and (1.82,-.18) .. (1.29,-.40)
      .. controls (.87,-.57434) and (.25,-.44) .. (0,-.215);

    \draw[orange,line width=.72pt]
      (0,0) ellipse (1.11513 and .52421);

    \draw[TorusBlue,line width=.72pt]
      (0,-.215)
      .. controls (-.23,-.37) and (-.47,-.42) .. (-.72,-.27)
      .. controls (-.97,-.12) and (-1.29,.33) .. (-1.62,.46)
      .. controls (-1.75,.511) and (-1.86,.476) .. (-1.9667,.3386);
    \draw[TorusBlue,line width=.72pt]
      (0,-.215)
      .. controls (.23,-.37) and (.47,-.42) .. (.72,-.27)
      .. controls (.97,-.12) and (1.29,.33) .. (1.62,.46)
      .. controls (1.75,.511) and (1.86,.476) .. (1.9667,.3386);
  \end{scope}

  \draw[very thick] (0,0) ellipse (2.08 and 1.04);
  \draw[very thick] \TorusHole;

  \fill[intersectiongreen] (-1.10545,.06891) circle (1.2pt);
  \fill[intersectiongreen] (1.10545,.06891) circle (1.2pt);
  \fill[intersectiongreen] (0,-.215) circle (1.2pt);

  \fill[red] (0,.795) circle (2.1pt);
  \fill[red] (-1.5468,.2010) circle (2.1pt);
  \fill[red] (-1.0687,-.5884) circle (2.1pt);
  \fill[red] (1.0687,-.5884) circle (2.1pt);
  \fill[red] (1.5468,.2010) circle (2.1pt);

  \node[TorusBlue,inner sep=.4pt] at (-1.42,.51) {$T_1$};
  \node[orange,inner sep=.4pt] at (0,-.70) {$\mathbb L$};
  \node at (2.772,0) {$\longleftrightarrow$};

  \begin{scope}[shift={(5.545,0)}]
    \draw[very thick]
      (0,.83)
      .. controls (0,1.07) and (-.641,1.158) .. (-.953,1.019)
      .. controls (-1.266,.88) and (-1.505,.369) .. (-1.293,.256)
      .. controls (-1.17,.191) and (-.848,.234) .. (-.645,.324)
      .. controls (-.443,.414) and (0,.69) .. (0,.83) -- cycle;
    \draw[very thick]
      (-.953,1.019)
      .. controls (-.992,.7245) and (-.8894,.4929) .. (-.645,.324);

    \draw[very thick]
      (-1.293,.256)
      .. controls (-1.505,.369) and (-1.777,-.157) .. (-1.629,-.435)
      .. controls (-1.481,-.713) and (-.897,-.891) .. (-.799,-.671)
      .. controls (-.743,-.544) and (-.882,-.22) .. (-.958,-.078)
      .. controls (-1.034,.064) and (-1.17,.191) .. (-1.293,.256) -- cycle;
    \draw[very thick]
      (-1.629,-.435)
      .. controls (-1.3325,-.4528) and (-1.1089,-.3338) .. (-.958,-.078);

    \draw[very thick]
      (0,.83)
      .. controls (0,1.07) and (.641,1.158) .. (.953,1.019)
      .. controls (1.266,.88) and (1.505,.369) .. (1.293,.256)
      .. controls (1.17,.191) and (.848,.234) .. (.645,.324)
      .. controls (.443,.414) and (0,.69) .. (0,.83) -- cycle;
    \draw[very thick]
      (.953,1.019)
      .. controls (.992,.7245) and (.8894,.4929) .. (.645,.324);

    \draw[very thick]
      (1.293,.256)
      .. controls (1.505,.369) and (1.777,-.157) .. (1.629,-.435)
      .. controls (1.481,-.713) and (.897,-.891) .. (.799,-.671)
      .. controls (.743,-.544) and (.882,-.22) .. (.958,-.078)
      .. controls (1.034,.064) and (1.17,.191) .. (1.293,.256) -- cycle;
    \draw[very thick]
      (1.629,-.435)
      .. controls (1.3325,-.4528) and (1.1089,-.3338) .. (.958,-.078);

    \draw[very thick]
      (-.799,-.671)
      .. controls (-.897,-.891) and (-.395,-1.21) .. (0,-1.21)
      .. controls (.395,-1.21) and (.897,-.891) .. (.799,-.671)
      .. controls (.743,-.544) and (.282,-.45) .. (0,-.45)
      .. controls (-.282,-.45) and (-.743,-.544) .. (-.799,-.671) -- cycle;
    \draw[very thick]
      (0,-1.21) .. controls (.09,-.98) and (.09,-.68) .. (0,-.45);

    \draw[TorusBlue,thick,shorten <=1.2pt,shorten >=1.2pt]
      (26:.405) arc (26:154:.405);
    \draw[TorusBlue] (26:.405) circle (1.2pt) (154:.405) circle (1.2pt);
    \node[TorusBlue,inner sep=0pt] at (90:.49) {$\scriptstyle U_1$};

    \draw[TorusGreen,thick,shorten <=1.2pt,shorten >=1.2pt]
      (90:.348) arc (90:234:.348);
    \draw[TorusGreen] (90:.348) circle (1.2pt) (234:.348) circle (1.2pt);
    \node[TorusGreen,inner sep=0pt] at (194:.48) {$\scriptstyle U_2$};

    \draw[TorusViolet,thick,shorten <=1.2pt,shorten >=1.2pt]
      (163:.292) arc (163:315:.292);
    \draw[TorusViolet] (163:.292) circle (1.2pt) (315:.292) circle (1.2pt);
    \node[TorusViolet,inner sep=0pt] at (291:.382) {$\scriptstyle U_3$};

    \draw[TorusPurple,thick,shorten <=1.2pt,shorten >=1.2pt]
      (226:.244) arc (226:389:.244);
    \draw[TorusPurple] (226:.244) circle (1.2pt) (389:.244) circle (1.2pt);
    \node[TorusPurple,inner sep=0pt] at (352:.405) {$\scriptstyle U_4$};

    \draw[TorusCyan,thick,shorten <=1.2pt,shorten >=1.2pt]
      (310:.178) arc (310:460:.178);
    \draw[TorusCyan] (310:.178) circle (1.2pt) (460:.178) circle (1.2pt);
    \node[TorusCyan,inner sep=0pt] at (39:.087) {$\scriptstyle U_5$};
  \end{scope}
\end{tikzpicture}
\end{center}
\endgroup

\begingroup
\colorlet{TorusBlue}{blue!77!black}
\colorlet{TorusGreen}{green!57!black}
\colorlet{TorusViolet}{violet!62!white}
\colorlet{TorusPurple}{violet!75!black}
\colorlet{TorusCyan}{cyan!53!black}
\definecolor{intersectiongreen}{rgb}{0,.4,0}
\definecolor{intersectionamber}{rgb}{.7,.7,0}

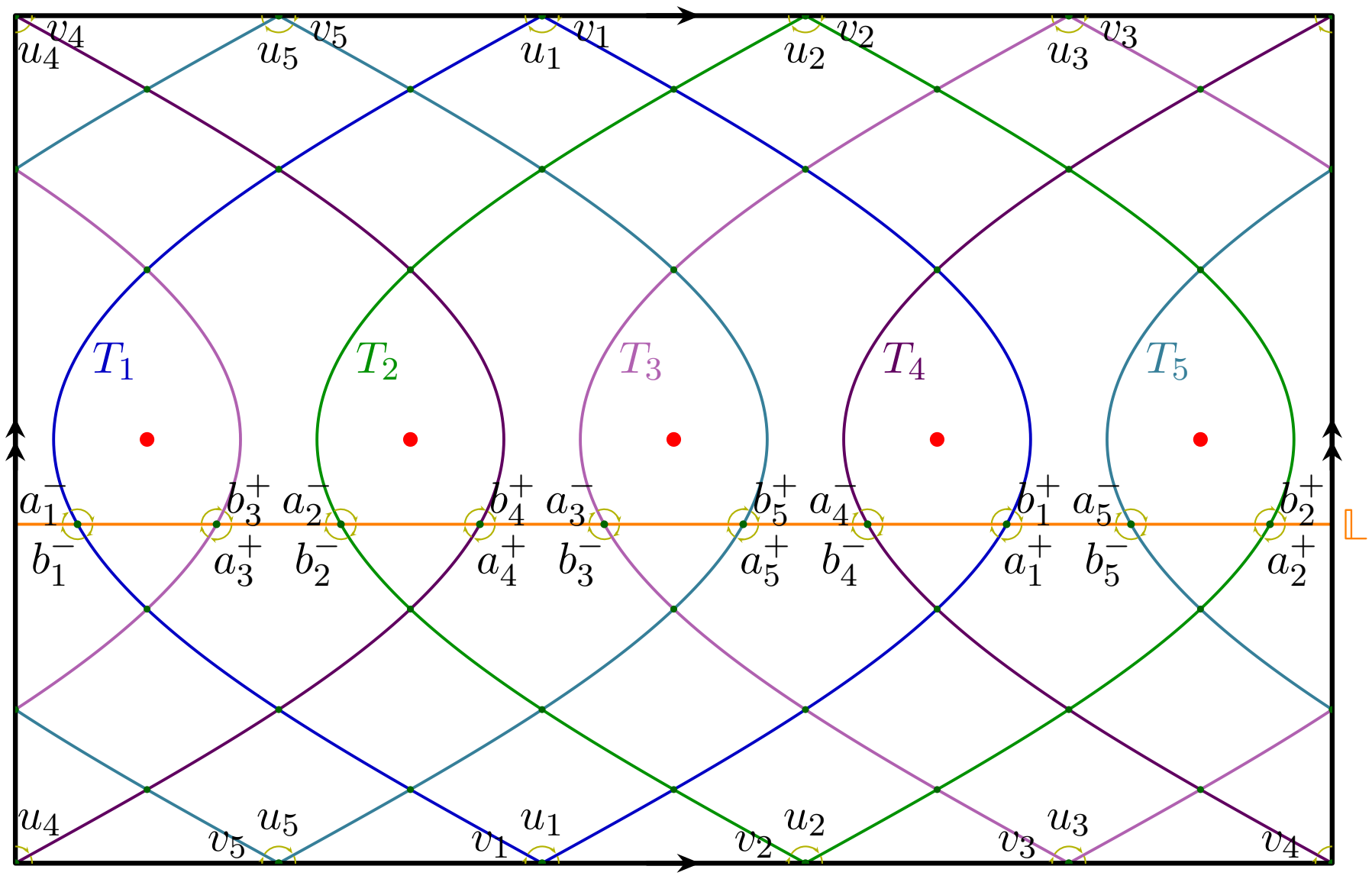
\begin{center}
\begin{tikzpicture}[
    x=46mm,y=29.6mm,line cap=round,line join=round,
    torus curve/.style={line width=.72pt,domain=-90:90,samples=81,smooth},
    angle marks/.style={intersectionamber,thin,>={Stealth[length=1.7pt,width=1.2pt]}},
    morphism label/.style={text=black,inner sep=.25pt}]
  \def\Lheight{-.2482155}
  \pgfmathsetmacro{\Loffset}{.92*cos(90*\Lheight/1.24)}
  \pgfmathsetmacro{\labeloffset}{.92*cos(90*.23/1.24)}

  \newcommand{\torusLMarks}[2]{
    \begin{scope}[angle marks]
      \draw[->] (#1) ++(175:1.3mm) arc (175:125:1.3mm);
      \draw[->] (#1) ++(114:1.3mm) arc (114:5:1.3mm);
      \draw[->] (#1) ++(-5:1.3mm) arc (-5:-55:1.3mm);
      \draw[->] (#1) ++(-66:1.3mm) arc (-66:-175:1.3mm);
      \draw[->] (#2) ++(175:1.3mm) arc (175:66:1.3mm);
      \draw[->] (#2) ++(55:1.3mm) arc (55:5:1.3mm);
      \draw[->] (#2) ++(-5:1.3mm) arc (-5:-114:1.3mm);
      \draw[->] (#2) ++(-125:1.3mm) arc (-125:-175:1.3mm);
    \end{scope}}

  \newcommand{\torusBoundaryMarks}[2]{
    \begin{scope}[angle marks]
      \draw[->] (#2) ++(145:1.45mm) arc (145:35:1.45mm);
      \draw[->] (#1) ++(-35:1.45mm) arc (-35:-145:1.45mm);
      \draw (#2) ++(23:1.45mm) arc (23:0:1.45mm);
      \draw[->] (#1) ++(0:1.45mm) arc (0:-23:1.45mm);
      \draw (#1) ++(203:1.45mm) arc (203:180:1.45mm);
      \draw[->] (#2) ++(180:1.45mm) arc (180:157:1.45mm);
    \end{scope}}

  \begin{scope}
    \clip (-1.24,-1.24) rectangle (1.24,1.24);

    \draw[TorusBlue,torus curve] plot ({-.248-.92*cos(\x)},{1.24*\x/90});
    \draw[TorusBlue,torus curve] plot ({-.248+.92*cos(\x)},{1.24*\x/90});

    \draw[TorusGreen,torus curve] plot ({.248-.92*cos(\x)},{1.24*\x/90});
    \draw[TorusGreen,torus curve] plot ({.248+.92*cos(\x)},{1.24*\x/90});

    \draw[TorusViolet,torus curve] plot ({-1.736+.92*cos(\x)},{1.24*\x/90});
    \draw[TorusViolet,torus curve] plot ({.744-.92*cos(\x)},{1.24*\x/90});
    \draw[TorusViolet,torus curve] plot ({.744+.92*cos(\x)},{1.24*\x/90});

    \draw[TorusPurple,torus curve] plot ({-1.24+.92*cos(\x)},{1.24*\x/90});
    \draw[TorusPurple,torus curve] plot ({1.24-.92*cos(\x)},{1.24*\x/90});

    \draw[TorusCyan,torus curve] plot ({-.744-.92*cos(\x)},{1.24*\x/90});
    \draw[TorusCyan,torus curve] plot ({-.744+.92*cos(\x)},{1.24*\x/90});
    \draw[TorusCyan,torus curve] plot ({1.736-.92*cos(\x)},{1.24*\x/90});

    \draw[orange,line width=.72pt] (-1.24,\Lheight) -- (1.24,\Lheight);
  \end{scope}

  \draw[very thick] (-1.24,-1.24) rectangle (1.24,1.24);
  \draw[very thick,-{Stealth[length=2mm,width=1.6mm]}] (-.05,-1.24) -- (.05,-1.24);
  \draw[very thick,-{Stealth[length=2mm,width=1.6mm]}] (-.05,1.24) -- (.05,1.24);

  \begin{scope}[y=22mm,very thick,>={Stealth[length=1.7mm,width=1.7mm]}]
    \draw[->] (-1.24,-.12) -- (-1.24,-.007);
    \draw[->] (-1.24,-.035) -- (-1.24,.084);
    \draw[->] (1.24,-.12) -- (1.24,-.007);
    \draw[->] (1.24,-.035) -- (1.24,.084);
  \end{scope}

  \begin{scope}
    \clip (-1.24,-1.24) rectangle (1.24,1.24);

    \fill[intersectiongreen] (-.992,1.024538) circle (.85pt) (-.992,-1.024538) circle (.85pt);
    \fill[intersectiongreen] (-.496,1.024538) circle (.85pt) (-.496,-1.024538) circle (.85pt);
    \fill[intersectiongreen] (0,1.024538) circle (.85pt) (0,-1.024538) circle (.85pt);
    \fill[intersectiongreen] (.496,1.024538) circle (.85pt) (.496,-1.024538) circle (.85pt);
    \fill[intersectiongreen] (.992,1.024538) circle (.85pt) (.992,-1.024538) circle (.85pt);

    \fill[intersectiongreen] (-1.24,.790507) circle (.85pt) (-1.24,-.790507) circle (.85pt);
    \fill[intersectiongreen] (-.744,.790507) circle (.85pt) (-.744,-.790507) circle (.85pt);
    \fill[intersectiongreen] (-.248,.790507) circle (.85pt) (-.248,-.790507) circle (.85pt);
    \fill[intersectiongreen] (.248,.790507) circle (.85pt) (.248,-.790507) circle (.85pt);
    \fill[intersectiongreen] (.744,.790507) circle (.85pt) (.744,-.790507) circle (.85pt);
    \fill[intersectiongreen] (1.24,.790507) circle (.85pt) (1.24,-.790507) circle (.85pt);

    \fill[intersectiongreen] (-.992,.496431) circle (.85pt) (-.992,-.496431) circle (.85pt);
    \fill[intersectiongreen] (-.496,.496431) circle (.85pt) (-.496,-.496431) circle (.85pt);
    \fill[intersectiongreen] (0,.496431) circle (.85pt) (0,-.496431) circle (.85pt);
    \fill[intersectiongreen] (.496,.496431) circle (.85pt) (.496,-.496431) circle (.85pt);
    \fill[intersectiongreen] (.992,.496431) circle (.85pt) (.992,-.496431) circle (.85pt);

    \fill[red] (-.992,0) circle (1.8pt);
    \fill[red] (-.496,0) circle (1.8pt);
    \fill[red] (0,0) circle (1.8pt);
    \fill[red] (.496,0) circle (1.8pt);
    \fill[red] (.992,0) circle (1.8pt);

    \coordinate (T1minus) at ({-.248-\Loffset},\Lheight);
    \coordinate (T1plus) at ({-.248+\Loffset},\Lheight);
    \fill[intersectiongreen] (T1minus) circle (.95pt) (T1plus) circle (.95pt);
    \torusLMarks{T1minus}{T1plus}
    \node[morphism label] at ([xshift=-2.85mm,yshift=2.1mm]T1minus) {$a_1^-$};
    \node[morphism label] at ([shift={(238:3.7mm)}]T1minus) {$b_1^-$};
    \node[morphism label] at ([shift={(302:3.7mm)}]T1plus) {$a_1^+$};
    \node[morphism label] at ([xshift=2.85mm,yshift=2.1mm]T1plus) {$b_1^+$};
    \coordinate (T1label) at ({-.248-\labeloffset},.23);
    \node[TorusBlue,anchor=west,inner sep=0pt] at ([xshift=1.5mm]T1label) {$T_1$};

    \coordinate (T2minus) at ({.248-\Loffset},\Lheight);
    \coordinate (T2plus) at ({.248+\Loffset},\Lheight);
    \fill[intersectiongreen] (T2minus) circle (.95pt) (T2plus) circle (.95pt);
    \torusLMarks{T2minus}{T2plus}
    \node[morphism label] at ([xshift=-2.85mm,yshift=2.1mm]T2minus) {$a_2^-$};
    \node[morphism label] at ([shift={(238:3.7mm)}]T2minus) {$b_2^-$};
    \node[morphism label] at ([shift={(302:3.7mm)}]T2plus) {$a_2^+$};
    \node[morphism label] at ([xshift=2.85mm,yshift=2.1mm]T2plus) {$b_2^+$};
    \coordinate (T2label) at ({.248-\labeloffset},.23);
    \node[TorusGreen,anchor=west,inner sep=0pt] at ([xshift=1.5mm]T2label) {$T_2$};

    \coordinate (T3minus) at ({.744-\Loffset},\Lheight);
    \coordinate (T3plus) at ({-1.736+\Loffset},\Lheight);
    \fill[intersectiongreen] (T3minus) circle (.95pt) (T3plus) circle (.95pt);
    \torusLMarks{T3minus}{T3plus}
    \node[morphism label] at ([xshift=-2.85mm,yshift=2.1mm]T3minus) {$a_3^-$};
    \node[morphism label] at ([shift={(238:3.7mm)}]T3minus) {$b_3^-$};
    \node[morphism label] at ([shift={(302:3.7mm)}]T3plus) {$a_3^+$};
    \node[morphism label] at ([xshift=2.85mm,yshift=2.1mm]T3plus) {$b_3^+$};
    \coordinate (T3label) at ({.744-\labeloffset},.23);
    \node[TorusViolet,anchor=west,inner sep=0pt] at ([xshift=1.5mm]T3label) {$T_3$};

    \coordinate (T4minus) at ({1.24-\Loffset},\Lheight);
    \coordinate (T4plus) at ({-1.24+\Loffset},\Lheight);
    \fill[intersectiongreen] (T4minus) circle (.95pt) (T4plus) circle (.95pt);
    \torusLMarks{T4minus}{T4plus}
    \node[morphism label] at ([xshift=-2.85mm,yshift=2.1mm]T4minus) {$a_4^-$};
    \node[morphism label] at ([shift={(238:3.7mm)}]T4minus) {$b_4^-$};
    \node[morphism label] at ([shift={(302:3.7mm)}]T4plus) {$a_4^+$};
    \node[morphism label] at ([xshift=2.85mm,yshift=2.1mm]T4plus) {$b_4^+$};
    \coordinate (T4label) at ({1.24-\labeloffset},.23);
    \node[TorusPurple,anchor=west,inner sep=0pt] at ([xshift=1.5mm]T4label) {$T_4$};

    \coordinate (T5minus) at ({1.736-\Loffset},\Lheight);
    \coordinate (T5plus) at ({-.744+\Loffset},\Lheight);
    \fill[intersectiongreen] (T5minus) circle (.95pt) (T5plus) circle (.95pt);
    \torusLMarks{T5minus}{T5plus}
    \node[morphism label] at ([xshift=-2.85mm,yshift=2.1mm]T5minus) {$a_5^-$};
    \node[morphism label] at ([shift={(238:3.7mm)}]T5minus) {$b_5^-$};
    \node[morphism label] at ([shift={(302:3.7mm)}]T5plus) {$a_5^+$};
    \node[morphism label] at ([xshift=2.85mm,yshift=2.1mm]T5plus) {$b_5^+$};
    \coordinate (T5label) at ({1.736-\labeloffset},.23);
    \node[TorusCyan,anchor=west,inner sep=0pt] at ([xshift=1.5mm]T5label) {$T_5$};

    \coordinate (T1top) at (-.248,1.24);
    \coordinate (T1bottom) at (-.248,-1.24);
    \fill[intersectiongreen] (T1top) circle (.95pt) (T1bottom) circle (.95pt);
    \torusBoundaryMarks{T1top}{T1bottom}
    \node[morphism label] at ([yshift=-3.5mm]T1top) {$u_1$};
    \node[morphism label] at ([yshift=3.5mm]T1bottom) {$u_1$};
    \node[morphism label] at ([shift={(-20:4.7mm)}]T1top) {$v_1$};
    \node[morphism label] at ([shift={(160:4.7mm)}]T1bottom) {$v_1$};

    \coordinate (T2top) at (.248,1.24);
    \coordinate (T2bottom) at (.248,-1.24);
    \fill[intersectiongreen] (T2top) circle (.95pt) (T2bottom) circle (.95pt);
    \torusBoundaryMarks{T2top}{T2bottom}
    \node[morphism label] at ([yshift=-3.5mm]T2top) {$u_2$};
    \node[morphism label] at ([yshift=3.5mm]T2bottom) {$u_2$};
    \node[morphism label] at ([shift={(-20:4.7mm)}]T2top) {$v_2$};
    \node[morphism label] at ([shift={(160:4.7mm)}]T2bottom) {$v_2$};

    \coordinate (T3top) at (.744,1.24);
    \coordinate (T3bottom) at (.744,-1.24);
    \fill[intersectiongreen] (T3top) circle (.95pt) (T3bottom) circle (.95pt);
    \torusBoundaryMarks{T3top}{T3bottom}
    \node[morphism label] at ([yshift=-3.5mm]T3top) {$u_3$};
    \node[morphism label] at ([yshift=3.5mm]T3bottom) {$u_3$};
    \node[morphism label] at ([shift={(-20:4.7mm)}]T3top) {$v_3$};
    \node[morphism label] at ([shift={(160:4.7mm)}]T3bottom) {$v_3$};

    \coordinate (T4topleft) at (-1.24,1.24);
    \coordinate (T4bottomleft) at (-1.24,-1.24);
    \fill[intersectiongreen] (T4topleft) circle (.95pt) (T4bottomleft) circle (.95pt);
    \torusBoundaryMarks{T4topleft}{T4bottomleft}
    \node[morphism label,anchor=west] at ([yshift=-3.5mm]T4topleft) {$u_4$};
    \node[morphism label,anchor=west] at ([yshift=3.5mm]T4bottomleft) {$u_4$};
    \node[morphism label] at ([shift={(-20:4.7mm)}]T4topleft) {$v_4$};

    \coordinate (T4topright) at (1.24,1.24);
    \coordinate (T4bottomright) at (1.24,-1.24);
    \fill[intersectiongreen] (T4topright) circle (.95pt) (T4bottomright) circle (.95pt);
    \torusBoundaryMarks{T4topright}{T4bottomright}
    \node[morphism label] at ([shift={(160:4.7mm)}]T4bottomright) {$v_4$};

    \coordinate (T5top) at (-.744,1.24);
    \coordinate (T5bottom) at (-.744,-1.24);
    \fill[intersectiongreen] (T5top) circle (.95pt) (T5bottom) circle (.95pt);
    \torusBoundaryMarks{T5top}{T5bottom}
    \node[morphism label] at ([yshift=-3.5mm]T5top) {$u_5$};
    \node[morphism label] at ([yshift=3.5mm]T5bottom) {$u_5$};
    \node[morphism label] at ([shift={(-20:4.7mm)}]T5top) {$v_5$};
    \node[morphism label] at ([shift={(160:4.7mm)}]T5bottom) {$v_5$};
  \end{scope}

  \node[orange,right,inner sep=2pt] at (1.24,\Lheight) {$\mathbb L$};
\end{tikzpicture}
\end{center}
\endgroup

Let $\mathbb{L}$, $T_1,\dots,T_n$ be the loops (possibly immersed, with the trivial local system) shown in the picture.
Choose their gradings so that
$|a_i^\pm|=0$ and $|b_i^\pm|=1$.
At the self-crossing of $T_i$, we have $|u_i|=0$ and $|v_i|=1$.
We compute
for $i\in\mathbb{Z}_n$,
as in the previous examples,
$$
\adjustbox{max width=\linewidth}{$\displaystyle
\begin{aligned}
H^*\left(
\operatorname{end}_{\mathcal{A}/\left<T_i\right>}(\mathbb{L})
\right)
&\cong
\big<
e_{\mathbb{L}},\
a_i^+\bullet v_i^{\bullet k}\bullet b_i^+,\
a_i^-\bullet v_i^{\bullet k}\bullet b_i^-
\ \big| \
k\in\mathbb{Z}_{\ge1}
\big>
\\[2mm]
&\cong
\field[x_i^+,x_i^-]/(x_i^+x_i^-)
\quad
\text{where }
x_i^+:=a_i^+\bullet v_i\bullet b_i^+,\
x_i^-:=a_i^-\bullet v_i\bullet b_i^-,
\\[2mm]
H^*\left(
\operatorname{end}_{\mathcal{A}/\left<T_i,T_{i+1}\right>}(\mathbb{L})
\right)
&\cong
\big<
e_{\mathbb{L}},\
a_i^-\bullet v_i^{\bullet k}\bullet b_i^-,\
a_{i+1}^+\bullet v_{i+1}^{\bullet k}\bullet b_{i+1}^+
\ \big| \
k\in\mathbb{Z}_{\ge1}
\big>
\\[2mm]
&\cong
\field[x_i^-,x_{i+1}^+]/(x_i^-x_{i+1}^+-1)
\quad
\text{where }
x_i^-:=a_i^-\bullet v_i\bullet b_i^-,\
x_{i+1}^+:=a_{i+1}^+\bullet v_{i+1}\bullet b_{i+1}^+,
\\[2mm]
H^*\left(
\operatorname{end}_{\mathcal{A}/\left<T_i,T_{i+2}\right>}(\mathbb{L})
\right)
&=0.
\
\end{aligned}
$}
$$

The $\AI$-algebras
$\operatorname{end}_{\mathcal A/\left<T_i\,:\,i\in I\right>}(\mathbb L)$,
$\emptyset\ne I\subseteq\{1,\dots,n\}$,
are all formal as their cohomologies are concentrated in degree $0$.
It follows that
$$
\begin{gathered}
U_i
=\Spec\left(
\field[x_i^+,x_i^-]/(x_i^+x_i^-)
\right)
\cong\mathbb A^1\underset{\operatorname{pt}}{\cup}\mathbb A^1,
\\
U_{i(i+1)}
=
\Spec\left(
\field[x_i^-,x_{i+1}^+]/(x_i^-x_{i+1}^+-1)
\right)
\cong\Gm,
\qquad
U_{i(i+2)}=\emptyset,
\end{gathered}
$$
and therefore
$X
=
U_1\cup\cdots \cup U_n
$
is isomorphic to the cycle of $n$ projective lines.
By Theorem \ref{thm:MirrorCondition},
we have
$D^{\pi}W\Fuk(\Sigma)\simeq
\Perf\left(
X
\right)$.
\end{proof}

\newpage

\section{HMS for elliptic curves}
\label{sec:EllipticCurves}

Homological mirror symmetry for elliptic curves
was first established by Polishchuk and Zaslow
\cite{PZ-E}
at the level of cohomology categories.
For a detailed treatment of the non-transversal case,
see Kreu{\ss}ler \cite{Kre01}.
Abouzaid and Smith
\cite[Section~6]{AS10}
proved the derived equivalence over the Novikov field,
and Lekili and Perutz
\cite[Theorem~A]{LP12}
established an arithmetic version over $\mathbb Z[[q]]$
using the relative Fukaya category.
See also Zaslow
\cite{Zaslow}
for the reconstruction of the mirror elliptic curve
via its homogeneous coordinate ring.
In this section,
we use our framework to give another proof of
homological mirror symmetry for elliptic curves over $\mathbb C$.

Let $T^2$ be a torus with a horizontal line field,
a symplectic form
(=area form)
$\omega$
and a B-field
(=$2$-form)
$\beta$
whose total area and integral over $T^2$ are
$A$ and $B$,
respectively.
We first consider the
compact Fukaya category
$\mathcal{A}:=\Fuk(T^2)$
of $T^2$
over $\mathbb{C}$,
where the $\AI$-operations are defined by
$$
\operatorm_k(p_1,\dots,p_k)
:=
\sum_{q\in L_0 \cap L_k}
\sum_{u\in\mathcal{M}(p_1,\dots,p_k,q)}
\sign(u)
e^{-\omega(u)-i\beta(u)}\cdot q
$$
for transversal intersections
$p_i\in L_{i-1}\cap L_i$
($i\in\{1,\dots,k\}$)
between loops $L_i$'s
(with the trivial local system),
where
$\mathcal{M}(p_1,\dots,p_k,q)$
is the moduli space of convex polygons
bounded by $L_0,\dots,L_k$
and
having corners at $p_1,\dots,p_k$ and $q$,
and the sign of each polygon is determined by Seidel's convention
$$
\sign(u)
:=
\textstyle
(-1)^\wedge
\left(
\sum_{i=1}^k
\left|p_i\right|
\mathbb{1}_{\operatorname{ori}\left(L_i\right)\ne\operatorname{ori}\left(\partial u\right)}
+
\left|q\right|
\mathbb{1}_{\operatorname{ori}\left(L_k\right)\ne\operatorname{ori}\left(\partial u\right)}
\right).
$$

For non-transversal morphisms $e_{L}$ and $o_L$,
we perturb the loop $L$ recursively to $L', L'',\dots$,
so that they intersect $L$ near $e_{L}$ and $o_L$.
See \cite[\S A.2]{CR24} and \cite{Rho25} for details and the convention.

\subsection{Endomorphism $\AI$-algebra of a split-generator}
Let $\mathbb{L}$, $T$ be the loops (with the trivial local system) shown in the figure.
Choose their gradings so that
$|a|=0$ and $|b|=1$.
Note that
$\mathbb{L}\oplus T$
is a split-generator of $\mathcal{A}$
(cf.~\cite[Proposition~6.1]{AS10}
and \cite[\S6.3]{LP12}).
\begingroup
\colorlet{torusL}{orange}
\definecolor{torusT}{HTML}{6A5ACD}
\definecolor{darkgreen}{rgb}{0,.4,0}
\definecolor{intersectionamber}{rgb}{.7,.7,0}
\tikzset{
  torus diagram/.style={line cap=round,line join=round},
  marked/.style={postaction={decorate},decoration={markings,#1}},
  /pgf/decoration/direction/.style={mark=at position #1 with {\arrow{stealth}}},
  /pgf/decoration/edge mark/.style={mark=at position #1 with
    {\arrow{Stealth[length=1.8mm,width=1.3mm]}}}
}
\newcommand{\crossinglabels}{%
  \filldraw[darkgreen] (0,0) circle (1pt);
  \begin{scope}[intersectionamber,thin,
                >={Stealth[length=2.1pt,width=1.5pt]}]
    \foreach \start/\finish in {174/96,-6/-84,84/6,264/186}
      \draw[->] (\start:2mm) arc (\start:\finish:2mm);
  \end{scope}
  \foreach \ang/\lab in {135/a,-45/a,45/b,225/b}
    \node[black,inner sep=0pt] at (\ang:3.75mm) {$\lab$};
}
\[
\begin{array}{@{}c@{\quad}c@{\quad}c@{}}
\vcenter{\hbox{%
\begin{tikzpicture}[torus diagram,x=14mm,y=14mm]
  \coordinate (crossing) at (-.16,-.6275);
  \def\meridian{(0,-1.04) arc[start angle=270,end angle=90,
                              x radius=.16,y radius=.4125]}
  \pgfmathsetmacro{\Lheight}{.6275/sqrt(1-(.16/1.62)^2)}

  \begin{scope}[xscale=-1]
    \draw[torusT,thick,dashed] \meridian;
  \end{scope}
  \draw[torusL,thick,preaction={draw=white,line width=3pt},
        marked={direction=.82}]
    (0,0) ellipse (1.62 and \Lheight);
  \draw[torusT,thick,marked={direction=.8}] \meridian;

  \draw[very thick] (0,0) ellipse (2.08 and 1.04);
  \draw[very thick]
    (-.61,.02) .. controls (-.52,-.14) and (-.25,-.215) .. (0,-.215)
    .. controls (.25,-.215) and (.52,-.14) .. (.61,.02);
  \draw[very thick]
    (-.54,-.069) .. controls (-.29,.10) and (.29,.10) .. (.54,-.069);

  \begin{scope}[shift={(crossing)}]
  \filldraw[darkgreen] (0,0) circle (1pt);
  \end{scope}
  \node[torusL] at (0.5,-.8) {$\mathbb L$};
  \node[torusT] at (-.3,-.4) {$T$};
\end{tikzpicture}
}}
& \quad\cong\quad\quad &
\vcenter{\hbox{%
\begin{tikzpicture}[torus diagram,x=3.5cm,y=3.5cm]
  \foreach \s in {-.5,.5}{
    \draw[gray,line width=.4pt,marked={edge mark=.75}]
      (-.5,\s) -- (.5,\s);
    \draw[gray,line width=.4pt,marked={edge mark=.73,edge mark=.76}]
      (\s,-.5) -- (\s,.5);
  }

  \foreach \ang/\col in {0/torusL,90/torusT}{
    \begin{scope}[rotate=\ang]
      \draw[\col,thick,marked={direction=.125,
                              direction=.875}]
        (-.5,0) -- (.5,0);
      \foreach \x in {-.25,.25}
        \filldraw[darkgreen] (\x,0) circle (1pt);
    \end{scope}
  }

  \begin{scope}[every node/.style={black,scale=.8,inner sep=0pt}]
    \node[below=3pt] at (-.25,0) {$o_{\mathbb L}$};
    \node[below=3pt] at ( .25,0) {$e_{\mathbb L}$};
    \node[right=2pt] at (0,-.25) {$o_T$};
    \node[right=2pt] at (0, .25) {$e_T$};
  \end{scope}
  \node[torusL,above] at (.43,0) {$\mathbb L$};
  \node[torusT,left] at (0,.43) {$T$};

  \crossinglabels
\end{tikzpicture}%
}}
\end{array}
\]
\endgroup

\begin{prop}\label{prop:TorusOperations}
The $\AI$-algebra
$$
A:=\operatorname{end}_{\mathcal A}(\mathbb L\oplus T)
=
\mathbb C\left<
e_{\mathbb L},o_{\mathbb L},e_T,o_T,a,b
\right>
$$
is minimal, with strict units $e_{\mathbb L}$ and $e_T$.
The only nonzero $\operatorm_2$ on pairs of nonunit generators are
$$
\operatorm_2(a,b)=o_{\mathbb L}
\quad\text{and}\quad
\operatorm_2(b,a)=o_T.
$$
The only possibly nonzero higher operations
$\operatorm_{k\ge3}$
on generators are given by
$$
\operatorm_3(o_{\mathbb L},a,b)=o_{\mathbb L}
\quad\text{and}\quad
\operatorm_3(o_T,b,a)=o_T,
$$
and the following formulas
for $p,q,r,s,t\in\mathbb Z_{\ge0}$:

\noindent
\adjustbox{scale=0.75}{$
\operatorm_{3+p+q+r+s}\big(
o_{\mathbb{L}}^{\otimes p},
a,
o_T^{\otimes q},
b,
o_{\mathbb{L}}^{\otimes r},
a,
o_T^{\otimes s}
\big)
\displaystyle
=
-\mathbb{1}_{p=q=r=s=0}\cdot a
+
\sum_{
m,n\ge1
}
\Bigg(
(-1)^{p+q}
\binom{m+p-1}{p}
\binom{n+q-1}{q}
\binom{m}{r}
\binom{n}{s}
$}

\adjustbox{scale=0.75}{$
\displaystyle
\hspace{106mm}
+
(-1)^{r+s+1}
\binom{m}{p}
\binom{n}{q}
\binom{m+r-1}{r}
\binom{n+s-1}{s}
\Bigg)
e^{-mn(A+iB)}\cdot a
$}

\noindent
\adjustbox{scale=0.75}{$
\operatorm_{3+p+q+r+s}\big(
o_T^{\otimes p},
b,
o_{\mathbb{L}}^{\otimes q},
a,
o_T^{\otimes r},
b,
o_{\mathbb{L}}^{\otimes s}
\big)
\displaystyle
=
\sum_{
m,n\ge1
}
\Bigg(
(-1)^{p+s}
\binom{n+p-1}{p}
\binom{m}{q}
\binom{n}{r}
\binom{m+s-1}{s}
$}

\noindent
\adjustbox{scale=0.75}{$
\hspace{80mm}
\displaystyle
+
(-1)^{q+r+1}
\binom{n}{p}
\binom{m+q-1}{q}
\binom{n+r-1}{r}
\binom{m}{s}
\Bigg)
e^{-mn(A+iB)}\cdot b
$}

\noindent
(In particular,
$\operatorm_3(a,b,a)=-a$
and
$\operatorm_3(b,a,b)=0$.)

\noindent
\adjustbox{scale=0.75}{$
\operatorm_{4+p+q+r+s+t}\big(
o_{\mathbb{L}}^{\otimes p},
a,
o_T^{\otimes q},
b,
o_{\mathbb{L}}^{\otimes r},
a,
o_T^{\otimes s},
b,
o_{\mathbb{L}}^{\otimes t}
\big)
\displaystyle
=
\sum_{
m,n\ge1
}
\Bigg(
(-1)^{p+q+t+1}
\Bigg(
\binom{m+p+t-1}{p+t+1}
+
\delta_{p0}
\binom{m+t-1}{t}
\Bigg)
\binom{n+q-1}{q}
\binom{m}{r}
\binom{n}{s}
$}

\adjustbox{scale=0.75}{$
\hspace{71mm}
\displaystyle
+
(-1)^{r+s+1}
\Bigg(
\binom{m+1}{t+p+1}
-
\delta_{p0}
\binom{m}{t}
\Bigg)
\binom{n}{q}
\binom{m+r-1}{r}
\binom{n+s-1}{s}
\Bigg)
e^{-mn(A+iB)}\cdot e_{\mathbb{L}}
$}

\noindent
\adjustbox{scale=0.75}{$
\operatorm_{4+p+q+r+s+t}\big(
o_T^{\otimes p},
b,
o_{\mathbb{L}}^{\otimes q},
a,
o_T^{\otimes r},
b,
o_{\mathbb{L}}^{\otimes s},
a,
o_T^{\otimes t}
\big)
\displaystyle
=
\sum_{
m,n\ge1
}
\Bigg(
(-1)^{p+s+t+1}
\Bigg(
\binom{n+p+t-1}{p+t+1}
+
\delta_{p0}
\binom{n+t-1}{t}
\Bigg)
\binom{m}{q}
\binom{n}{r}
\binom{m+s-1}{s}
$}

\noindent
\adjustbox{scale=0.75}{$
\hspace{76mm}
\displaystyle
+
(-1)^{q+r+1}
\Bigg(
\binom{n+1}{t+p+1}
-
\delta_{p0}
\binom{n}{t}
\Bigg)
\binom{m+q-1}{q}
\binom{n+r-1}{r}
\binom{m}{s}
\Bigg)
e^{-mn(A+iB)}\cdot e_T
$}

\end{prop}

\begin{proof}
We illustrate the computation
by considering the operation
$$
\operatorm_{4+p+q+r+s+t}\big(
o_{\mathbb L}^{\otimes p},a,o_T^{\otimes q},b,
o_{\mathbb L}^{\otimes r},a,o_T^{\otimes s},b,
o_{\mathbb L}^{\otimes t}\big).
$$
It counts perturbed rectangles of width $m$ and height $n$,
with the output $e_{\mathbb L}$ on either the bottom or the top side.
We explain the case in which $e_{\mathbb L}$ lies on the bottom side.
\enlargethispage{3pt}
\begin{figure}[H]
\centering
\definecolor{torusL}{HTML}{CD853F}
\definecolor{torusLa}{HTML}{D99346}
\definecolor{torusLb}{HTML}{D9AD70}
\definecolor{torusLc}{HTML}{D9C59C}
\definecolor{torusT}{HTML}{6A5ACD}
\definecolor{torusTa}{HTML}{378EAE}
\definecolor{torusTb}{HTML}{65AFC3}
\definecolor{torusTc}{HTML}{9ACAD0}

\colorlet{torusLd}{torusLc!60!torusL}
\colorlet{torusTd}{torusTc!62!torusT}
\begin{tikzpicture}[x=26mm,y=26mm,line cap=round,line join=round,
  curve/.style={line width=.36pt},edge/.style={line width=1.02pt}]
  \definecolor{darkgreen}{rgb}{0,.4,0}
  \definecolor{cornergold}{HTML}{EDBC19}

  \foreach \i/\x/\y in {
    0/-.25/-1.5, 1/.62/-1.62, 2/.56/-.7269697,
    3/.527/.2195618, 4/.527/.44, 5/-.7804382/.473,
    6/-.8291604/.4865, 7/-1.4865/.4865,
    8/-1.5/-.8697443, 9/-1.5/-1.5}
    \coordinate (v\i) at (\x,\y);

  \tikzset{
    side A/.style={insert path={
      .. controls (-.22875,-1.44) and (-.2075,-1.38) .. (-.165,-1.38)
      -- (.165,-1.38)
      .. controls (.25,-1.38) and (.25,-1.62) .. (.335,-1.62)
      -- (v1)}},
    side B/.style={insert path={
      -- (.62,-1.335)
      .. controls (.62,-1.25) and (.38,-1.25) .. (.38,-1.165)
      -- (.38,-.835)
      .. controls (.38,-.7777399) and (.4889124,-.759053) .. (v2)}},
    side C/.style={insert path={
      -- (.56,-.263)
      .. controls (.56,-.2) and (.41,-.2) .. (.41,-.137)
      -- (.41,.137)
      .. controls (.41,.1809006) and (.4828368,.1942097) .. (v3)}},
    side D/.style={insert path={-- (v4)}},
    first turn/.style args={#1}{insert path={
      -- ({#1+.263},.44)
      .. controls ({#1+.2439006},.44) and ({#1+.2305915},.4537864)
         .. ({#1+.2195618},.473)}},
    second turn/.style args={#1}{insert path={
      -- ({#1+.20},.473)
      .. controls ({#1+.1877799},.473) and ({#1+.1785464},.4783759)
         .. ({#1+.1708396},.4865)}},
    side E/.style={insert path={
      -- (.263,.44)
      .. controls (.2,.44) and (.2,.59) .. (.137,.59)
      -- (-.137,.59)
      .. controls (-.2,.59) and (-.2,.44) .. (-.263,.44)
      [first turn=-1]}},
    side F/.style={second turn=-1},
    hump/.style args={#1}{insert path={
      -- ({#1+.15},.4865)
      .. controls ({#1+.125},.4865) and ({#1+.125},.5315) .. ({#1+.10},.5315)
      -- ({#1-.10},.5315)
      .. controls ({#1-.125},.5315) and ({#1-.125},.4865) .. ({#1-.15},.4865)}},
    side G/.style={insert path={[hump=-1] -- (v7)}},
    side H/.style={insert path={
      -- (-1.4865,.15)
      .. controls (-1.4865,.125) and (-1.5315,.125) .. (-1.5315,.10)
      -- (-1.5315,-.10)
      .. controls (-1.5315,-.125) and (-1.4865,-.125) .. (-1.4865,-.15)
      -- (-1.4865,-.85)
      .. controls (-1.4865,-.8590814) and (-1.4924380,-.8648640) .. (v8)}},
    side I/.style={insert path={-- (v9)}},
    side J/.style={insert path={-- (v0)}}}

  \fill[white] (-2,-2) rectangle (1,1);
  \fill[yellow,fill opacity=.16] (v0) [side A] [side B] [side C] [side D]
    [side E] [side F] [side G] [side H] [side I] [side J] -- cycle;
  \foreach \g in {-2,-1,0,1}
    \draw[gray!45,line width=.32pt] (\g,-2) -- (\g,1) (-2,\g) -- (1,\g);

  \def\wholecurve#1#2#3#4#5{%
    \draw[curve,#1!62!white] (-2,#2)
      foreach \c in {-1.5,-.5,.5}{
        -- ({\c-#4-#5},#2)
        .. controls ({\c-#4},#2) and ({\c-#4},-#3) .. ({\c-#4+#5},-#3)
        -- ({\c+#4-#5},-#3)
        .. controls ({\c+#4},-#3) and ({\c+#4},#2) .. ({\c+#4+#5},#2)}
      -- (1,#2);}
  \foreach \row in {-1.5,-.5,.5}{
    \foreach \ang/\family/\dx/\dy in {0/L/0/\row,90/T/\row/0}{
      \begin{scope}[shift={(\dx,\dy)},rotate=\ang]
        \wholecurve{torus\family d}{.0315}{.0135}{.375}{.025}
        \wholecurve{torus\family c}{.063}{.027}{.350}{.050}
        \wholecurve{torus\family b}{.090}{.060}{.300}{.063}
        \wholecurve{torus\family a}{.120}{.120}{.250}{.085}
        \draw[curve,torus\family!62!white] (-2,0) -- (1,0);
      \end{scope}}}

  \foreach \i/\side/\col/\x/\y/\where/\lab in {
    0/A/torusLa/0.20971/-1.40849/north west/{\mathbb L'},
    1/B/torusTa/0.38606/-1.18703/west/{T'},
    2/C/torusTb/0.50334/-0.20784/south west/{T''},
    3/D/torusTc/0.527/0.32978/west/{T'''},
    4/E/torusLb/-0.13367/0.59/south/{\mathbb L''},
    5/F/torusLc/-0.80674/0.47358/south/{\mathbb L'''},
    6/G/torusLd/-1.1379/0.49093/south/{\mathbb L''''},
    7/H/torusTd/-1.4865/-0.1733/east/{T''''},
    8/I/torusT/-1.5/-1.18487/east/{T},
    9/J/torusL/-0.875/-1.5/north/{\mathbb L}}{
    \draw[edge,\col] (v\i) [side \side];
    \node[anchor=\where,text=\col,inner sep=2pt,scale=.82]
      at (\x,\y) {$\lab$};}

  \def\cornerarrows#1#2#3{%
    \foreach \turn in {0,180}
      \draw[cornergold,line width=.5pt,-{Stealth[length=.55mm,width=.40mm]}]
        ({#1+\turn-6}:#3)
        arc[start angle={#1+\turn-6},end angle={#2+\turn+6},radius=#3];}
  \foreach \i/\start/\finish/\where/\lab in {
    1/180/90/south east/a,
    2/204.3/90/south east/{o_T},
    3/209.9/90/south east/{o_T},
    4/270/180/north east/b,
    7/0/-90/north west/a,
    8/32.84/-90/north west/{o_T},
    9/90/0/south west/b}{
    \begin{scope}[shift={(v\i)}]
      \cornerarrows{\start}{\finish}{1.55mm}
      \fill[darkgreen] (0,0) circle[radius=1pt];
      \node[anchor=\where,inner sep=0pt,scale=.77]
        at ({(\start+\finish)/2}:2mm) {$\lab$};
    \end{scope}}
  \begin{scope}[shift={(v0)}]
    \cornerarrows{70.5}{0}{1.55mm}
    \fill[darkgreen] (0,0) circle[radius=1pt];
    \node[anchor=south east,inner sep=.8pt,scale=.77]
      at (125:1.2mm) {$e_{\mathbb L}$};
  \end{scope}
  \foreach \i/\ang/\where in {5/299.86/north west,6/313.49/north east}{
    \begin{scope}[shift={(v\i)}]
      \cornerarrows{\ang}{180}{.82mm}
      \fill[darkgreen] (0,0) circle[radius=.85pt];
      \node[anchor=\where,inner sep=.2pt,scale=.77]
        at (-90:1.2mm) {$o_{\mathbb L}$};
    \end{scope}}
\end{tikzpicture}
\par

\makeatletter
\long\def\@makecaption#1#2{%
  \vskip\abovecaptionskip
  \sbox\@tempboxa{#2}%
  \hbox to \linewidth{\hfil
    \ifdim\wd\@tempboxa>\linewidth
      \resizebox{\linewidth}{!}{\usebox\@tempboxa}%
    \else
      \usebox\@tempboxa
    \fi
    \hfil}%
  \vskip\belowcaptionskip}
\makeatother

\newcommand{\mkabove}[3][blue]{\overset{\textcolor{#1}{#2}}{\mathstrut #3}}
\caption[A perturbed polygon contributing to \(m_9\)]{%
  A perturbed polygon contributing to
  \(\displaystyle
    \operatorm_9
    \mkabove[torusLa]{\mathbb L'}{(}
    \mkabove{\to}{a}\mkabove[torusTa]{T'}{,}
    \mkabove{\to}{o_T}\mkabove[torusTb]{T''}{,}
    \mkabove{\to}{o_T}\mkabove[torusTc]{T'''}{,}
    \mkabove{\to}{b}\mkabove[torusLb]{\mathbb L''}{,}
    \mkabove{\to}{o_{\mathbb L}}\mkabove[torusLc]{\mathbb L'''}{,}
    \mkabove{\to}{o_{\mathbb L}}\mkabove[torusLd]{\mathbb L''''}{,}
    \mkabove{\to}{a}\mkabove[torusTd]{T''''}{,}
    \mkabove{\to}{o_T}\mkabove[torusT]{T}{,}
    \mkabove{\to}{b}\mkabove[torusL]{\mathbb L}{)}
  \).}
\label{fig:torus-perturbed-polygon}
\end{figure}

Number the $m$ possible positions of $e_{\mathbb L}$ from left to right.
If $e_{\mathbb L}$ occupies the $k$-th position,
we choose $t$ of the $k-1$ positions to its left
and $p$ of the $m-k+1$ positions to its right
for the $o_{\mathbb L}$-corners.
Thus the bottom side contributes
\[
\sum_{k=1}^{m}\binom{k-1}{t}\binom{m-k+1}{p}
=
\binom{m+1}{t+p+1}-\delta_{p0}\binom{m}{t}.\footnote{
Indeed, extending the sum to $k=m+1$ gives $\binom{m+1}{t+p+1}$,
and the added term is $\binom{m}{t}\binom{0}{p}$.
}
\]

On the right side, we choose $q$ distinct positions for the $o_T$-corners
among the $n$ available positions.
On the top and left sides, the boundary may turn several times
in the same fundamental domain at successive intersections
of the perturbed curves.
We may therefore choose the $r$ positions on the top side
and the $s$ positions on the left side with repetition.
The right, top, and left sides contribute, respectively,
$\binom{n}{q}$,
$\binom{m+r-1}{r}$,
and
$\binom{n+s-1}{s}$.

The curve orientations disagree with the boundary orientation
on the top and left sides.
The inputs with target on these sides are
$b,o_{\mathbb L}^{\otimes r},a,o_T^{\otimes s}$.
Their degrees sum to $1+r+0+s$, giving the sign $(-1)^{r+s+1}$.
The figure shows one such rectangle for $m=n=2$
and $(p,q,r,s,t)=(0,2,2,1,0)$,
with both $o_{\mathbb L}$-corners in the same fundamental domain
on the top side.

Since each such rectangle contributes
with weight $e^{-mn(A+iB)}$,
we obtain the second term in parentheses
in the above formula.
The other rectangle counts are similar.
\end{proof}

It follows from Proposition~\ref{prop:TorusOperations} that
$A$, with multiplication
$\alpha \cdot \beta:=(-1)^{|\alpha|}\operatorm_2(\alpha,\beta)$
for homogeneous elements,
is isomorphic as a graded algebra to
$\mathbb{C}\vec{Q}/\mathcal{I}$,
where
$$
  \begin{aligned}
    \vec Q:=\;
    \begin{tikzcd}[
      ampersand replacement=\&,column sep=11mm,
      arrow style=tikz,arrows={line width=.65pt,>=stealth},
      ]
      \mathbb{L} \arrow[r,bend left=20,"a"]
      \&
      |[alias=L]| T \arrow[l,bend left=20,"b"]
    \end{tikzcd}\quad
  \end{aligned}
  \text{with }
  |a|=0,\ |b|=1
  \quad\text{and}\quad
  \mathcal{I}:=
  \left<aba,bab\right>.
$$

\subsection{The localized endomorphism $\AI$-algebra}

By Proposition \ref{prop:MonomialCaseBasis},
we have
\begin{align*}
H^*\left(
\operatorname{end}_{\mathcal{A}/\left<T\right>}
(\mathbb{L})
\right)
&=
\left<
e_{\mathbb{L}},\
a\bullet o_{T}\bullet b,\
a\bullet o_{T}\bullet o_{T}\bullet b,\dots
\right>
\\[2mm]
&\cong
\left<e_{\mathbb{L}},w_1,w_2,\dots\right>
\quad
\text{where }
w_i:=
a\bullet
o_T^{\bullet i}
\bullet b.
\end{align*}
For $i,j\ge1$, the product is given by
$$
\medmuskip=2.5mu
\thickmuskip=3.5mu
\thinmuskip=2.5mu
\adjustbox{max width=\linewidth}{$
\begin{aligned}
w_iw_j
=&
\operatorm_2^{\mathcal A/\langle T\rangle}
\left(
a\bullet o_T^{\bullet i}\bullet b,\,
a\bullet o_T^{\bullet j}\bullet b
\right)\\[2pt]
=&
-\sum_{k=0}^{i}\sum_{\ell=0}^{j}
a\bullet o_T^{\bullet(i-k)}
\bullet
\operatorm_{2+k+\ell}^{\mathcal A}
\left(o_T^{\otimes k},b,a,o_T^{\otimes\ell}\right)
\bullet o_T^{\bullet(j-\ell)}\bullet b
+
\sum_{k=0}^{j}
\operatorm_{3+i+k}^{\mathcal A}
\left(a,o_T^{\otimes i},b,a,o_T^{\otimes k}\right)
\bullet o_T^{\bullet(j-k)}\bullet b
\\
&-
\sum_{k=0}^{i}
a\bullet o_T^{\bullet(i-k)}
\bullet
\operatorm_{3+k+j}^{\mathcal A}
\left(o_T^{\otimes k},b,a,o_T^{\otimes j},b\right)
+
\operatorm_{4+i+j}^{\mathcal A}
\left(a,o_T^{\otimes i},b,a,o_T^{\otimes j},b\right).
\end{aligned}
$}
$$
Using
$
\operatorm_2^{\mathcal{A}}(b,a)=o_T,
$
$
\operatorm_3^{\mathcal{A}}(o_T,b,a)=o_T,
$
and
$$
\medmuskip=2.5mu
\thickmuskip=3.5mu
\thinmuskip=2.5mu
\adjustbox{max width=\linewidth}{$
\begin{aligned}
\operatorm_{3+i+k}^{\mathcal A}
\left(a,o_T^{\otimes i},b,a,o_T^{\otimes k}\right)
&=
\sum_{m,n\ge1}
\Bigg(
(-1)^i\binom{n+i-1}{i}\binom nk
+
(-1)^{k+1}\binom ni\binom{n+k-1}{k}
\Bigg)
e^{-mn(A+iB)}\cdot a,
\\[4pt]
\operatorm_{3+k+j}^{\mathcal A}
\left(o_T^{\otimes k},b,a,o_T^{\otimes j},b\right)
&=
\sum_{m,n\ge1}
\Bigg(
(-1)^k\binom{n+k-1}{k}\binom nj
+
(-1)^{j+1}\binom nk\binom{n+j-1}{j}
\Bigg)
e^{-mn(A+iB)}\cdot b,
\\[4pt]
\operatorm_{4+i+j}^{\mathcal A}
\left(a,o_T^{\otimes i},b,a,o_T^{\otimes j},b\right)
&=
\sum_{m,n\ge1}m
\Bigg(
(-1)^{i+1}\binom{n+i-1}{i}\binom nj
+
(-1)^{j+1}\binom ni\binom{n+j-1}{j}
\Bigg)
e^{-mn(A+iB)}\cdot e_{\mathbb L},
\end{aligned}
$}
$$
we obtain
\begin{equation}\label{eqn:MultiplicationOfwi}
\medmuskip=2.5mu
\thickmuskip=3.5mu
\thinmuskip=2.5mu
\adjustbox{max width=\dimexpr\linewidth-3.1em\relax}{$
\begin{aligned}
w_i w_j
=
-
w_{i+j}
-
w_{i+j+1}
&+\sum_{k=0}^{j-1}\sum_{m,n\ge1}
\Bigg(
(-1)^i
\binom{n+i-1}{i}\binom{n}{k}
+
(-1)^{k+1}
\binom{n}{i}\binom{n+k-1}{k}
\Bigg)
e^{-mn(A+iB)}\cdot w_{j-k}\\
&-\sum_{k=0}^{i-1}\sum_{m,n\ge1}
\Bigg(
(-1)^k
\binom{n+k-1}{k}\binom{n}{j}
+
(-1)^{j+1}
\binom{n}{k}\binom{n+j-1}{j}
\Bigg)
e^{-mn(A+iB)}\cdot w_{i-k}\\
&+\sum_{m,n\ge1}m
\Bigg(
(-1)^{i+1}
\binom{n+i-1}{i}\binom{n}{j}
+
(-1)^{j+1}
\binom{n}{i}\binom{n+j-1}{j}
\Bigg)
e^{-mn(A+iB)}\cdot e_{\mathbb L}.
\end{aligned}
$}
\end{equation}
In particular, $w_iw_j=w_jw_i$ for all $i,j\ge1$.
Since the formula for $w_1w_j$ expresses $w_{j+2}$
in terms of $w_1,\dots,w_{j+1}$,
it follows that
$
H^*\left(
\operatorname{end}_{\mathcal{A}/\left<T\right>}
(\mathbb{L})
\right)
$
is a commutative $\mathbb{C}$-algebra generated by $w_1$ and $w_2$.

\subsection{The cubic relation}

We next determine the relation between $w_1$ and $w_2$.
The cases $(i,j)=(1,1),(1,3),(2,2)$ in the formula
(\ref{eqn:MultiplicationOfwi})
give
$$
\medmuskip=2.5mu
\thickmuskip=3.5mu
\thinmuskip=2.5mu
\adjustbox{max width=\linewidth}{$
\begin{aligned}
w_1^2
={}&-w_2-w_3
-4\bigg(\sum_{m,n\ge1}n e^{-mn(A+iB)}\bigg)
w_1
+2\bigg(\sum_{m,n\ge1}mn^2 e^{-mn(A+iB)}\bigg)
e_{\mathbb L},
\\
w_1w_3
={}&-w_4-w_5
-2\bigg(\sum_{m,n\ge1}n e^{-mn(A+iB)}\bigg)
w_3
-\bigg(\sum_{m,n\ge1}\frac{4n^3+2n}{3}\,e^{-mn(A+iB)}\bigg)
w_1
+\bigg(\sum_{m,n\ge1}\frac{mn^2(n^2+2)}{3}\,e^{-mn(A+iB)}\bigg)
e_{\mathbb L},
\\[4pt]
w_2^2
={}&-w_4-w_5
+2\bigg(\sum_{m,n\ge1}n e^{-mn(A+iB)}\bigg)
w_2
+2\bigg(\sum_{m,n\ge1}n^3 e^{-mn(A+iB)}\bigg)
w_1
-\bigg(\sum_{m,n\ge1}\frac{mn^2(n^2-1)}{2}\,e^{-mn(A+iB)}\bigg)
e_{\mathbb L}.
\end{aligned}
$}
$$
Subtracting the second identity from the third
gives
$$
\begin{aligned}
w_2^2-w_1w_3
=&
2\bigg(\sum_{m,n\ge1}n e^{-mn(A+iB)}\bigg)
w_3
+2\bigg(\sum_{m,n\ge1}n e^{-mn(A+iB)}\bigg)
w_2
\\
&+\bigg(\sum_{m,n\ge1}\frac{10n^3+2n}{3}\,e^{-mn(A+iB)}\bigg)
w_1
-\bigg(\sum_{m,n\ge1}\frac{mn^2(5n^2+1)}{6}\,e^{-mn(A+iB)}\bigg)
e_{\mathbb L}.
\end{aligned}
$$
Eliminating $w_3$ using the first identity, we obtain the cubic relation
\begin{equation}\label{eqn:CubicRelation}
\medmuskip=2.5mu
\thickmuskip=3.5mu
\thinmuskip=2.5mu
\adjustbox{max width=\dimexpr\linewidth-3.1em\relax}{$
\begin{aligned}
w_2^2+w_1w_2
={}&-w_1^3
-6\bigg(\sum_{m,n\ge1}n e^{-mn(A+iB)}\bigg)
w_1^2
\\
&+\Bigg(
\sum_{m,n\ge1}
\bigg(2mn^2+\frac{10n^3+2n}{3}\bigg)
e^{-mn(A+iB)}
-
8\bigg(\sum_{m,n\ge1}n e^{-mn(A+iB)}\bigg)^2
\Bigg)
w_1
\\
&+
\Bigg(
4\bigg(\sum_{m,n\ge1}n e^{-mn(A+iB)}\bigg)
\bigg(\sum_{m,n\ge1}mn^2 e^{-mn(A+iB)}\bigg)
-\sum_{m,n\ge1}\frac{mn^2(5n^2+1)}{6}\,e^{-mn(A+iB)}
\Bigg)
e_{\mathbb L}.
\end{aligned}
$}
\end{equation}

This cubic generates the ideal of relations between $w_1$ and $w_2$.
Indeed, it is monic of degree two in $w_2$, so every polynomial
reduces to a linear combination of $e_{\mathbb L}$,
$w_1^d$ for $d\ge1$, and $w_1^d w_2$ for $d\ge0$.
By the multiplication formula, the terms of largest index in
$w_1^d$ and $w_1^d w_2$ are
$(-1)^{d-1}w_{2d-1}$ and $(-1)^d w_{2d+2}$, respectively.
These indices are pairwise distinct, so the resulting monomials
are linearly independent.

\pagebreak
\subsection{The mirror elliptic curve}
We now identify the cubic obtained in
\eqref{eqn:CubicRelation}
with the Weierstrass equation of an elliptic curve.
For
the normalized Eisenstein series
$$
E_2
:=
1
-
24
\sum_{m,n\ge1}nq^{mn},
\quad
E_4
:=
1
+
240
\sum_{m,n\ge1}
n^3 q^{mn},
\quad
E_6
:=
1
-
504
\sum_{m,n\ge1}
n^5 q^{mn},
$$
Ramanujan's identities
(see \cite[Proposition 15]{Zagier})
give
$$
12q \frac{dE_2}{dq}
=
E_2^2-E_4
\quad\text{and}\quad
3q \frac{dE_4}{dq}
=
E_2E_4 - E_6.
$$
Since
$
q\frac{d}{dq}q^{mn}
=
mn q^{mn},
$
the two identities become
\begin{align*}
-288
\sum_{m,n\ge1} mn^2 q^{mn}
&=
\bigg(
1
-
24
\sum_{m,n\ge1}
n q^{mn}
\bigg)^2
-
\bigg(
1
+
240
\sum_{m,n\ge1}
n^3 q^{mn}
\bigg)
\\
&=
(1-24 S_1)^2
-
(1+240 S_3)
\\[3mm]
&=
-48 S_1
+
576 S_1^2
-
240
S_3,
\\
720
\sum_{m,n\ge1}
mn^4 q^{mn}
&=
\bigg(
1
-
24
\sum_{m,n\ge1}
n q^{mn}
\bigg)\bigg(
1
+
240
\sum_{m,n\ge1}
n^3 q^{mn}
\bigg)
-
\bigg(
1
-
504
\sum_{m,n\ge1}
n^5 q^{mn}
\bigg)
\\
&=
(1-24S_1)
(1+240S_3)
-
(1-504S_5)
\\[3mm]
&=
-24 S_1
+
240 S_3
+
504 S_5
-
5760 S_1 S_3,
\end{align*}
where
$
S_r
:=
\displaystyle
\sum_{m,n\ge1}
n^r
q^{mn}
$
($r\ge1$).
Setting $q:=e^{-(A+iB)}$ and writing $e_{\mathbb L}=1$,
we substitute the two identities above into the cubic relation
\eqref{eqn:CubicRelation} to obtain
\[
\begin{aligned}
w_2^2+w_1w_2
={}&-w_1^3-6S_1w_1^2
+(S_1+5S_3-12S_1^2)w_1
+S_1^2+10S_1S_3-8S_1^3
-
\frac{5}{12}S_3
-
\frac{7}{12}S_5.
\end{aligned}
\]
Completing the square and the cube gives
\[
\begin{aligned}
(2w_2+w_1)^2
=
&-4\left(w_1+2S_1-\frac1{12}\right)^3
+
\left(\frac1{12}+20S_3\right)
\left(w_1+2S_1-\frac1{12}\right)
+
\frac1{216}-\frac73S_5\\[3pt]
={}&-4\left(w_1+2S_1-\frac1{12}\right)^3
+\frac{E_4}{12}
\left(w_1+2S_1-\frac1{12}\right)
+\frac{E_6}{216}.
\end{aligned}
\]
The change of coordinates
\[
x:=4\pi^2\left(w_1+2S_1-\frac1{12}\right),
\quad
y:=8\pi^3i(2w_2+w_1)
\]
then yields
\[
y^2=4x^3-\frac{4\pi^4}{3}E_4\,x-\frac{8\pi^6}{27}E_6.
\]

Let
$\tau:=(-B+iA)/(2\pi)$
and
$
\Lambda_\tau:=\mathbb Z+\tau\mathbb Z.
$
Then $q=e^{2\pi i\tau}$,
and the Weierstraß invariants satisfy
\[
\begin{aligned}
g_2(\tau)
=60\sum_{\omega\in\Lambda_\tau\setminus\{0\}}\omega^{-4}
=\frac{4\pi^4}{3}E_4(\tau)
\quad\text{and}\quad
g_3(\tau)
=140\sum_{\omega\in\Lambda_\tau\setminus\{0\}}\omega^{-6}
=\frac{8\pi^6}{27}E_6(\tau).
\end{aligned}
\]
Thus we obtain
the Weierstraß equation
$$
y^2
=
4x^3
-
g_2(\tau)x
-
g_3(\tau)
$$
of the elliptic curve
$E_\tau:=\mathbb C/\Lambda_\tau$
with modulus $\tau$.

We summarize the above computation
in the following proposition.

\begin{prop}\label{prop:AffineEllipticCurve}
There is an isomorphism of graded $\mathbb C$-algebras
$$
H^*\left(
\operatorname{end}_{\mathcal A/\left<T\right>}
(\mathbb L)
\right)
\cong
\mathbb C[x,y]
/
\left(y^2-4x^3+g_2(\tau)x+g_3(\tau)\right)
\cong
\mathbb C\left[E_\tau\setminus\{0\}\right].
$$

Moreover,
there is a quasi-equivalence of $\AI$-categories
\begin{equation}\label{eqn:AffineEllipticQequiv}
\mathcal Y^{\mathbb L}:
\Pi\Tw\left(\mathcal A/\left<T\right>\right)
\xrightarrow{\simeq}
\Perf(E_\tau\setminus\{0\})_{\dg}
\end{equation}
sending $\mathbb L$ to $\mathcal O_{E_\tau\setminus\{0\}}$
and inducing the above isomorphism on cohomology.
\end{prop}

\begin{proof}
The first assertion follows from the above computation.
Since the cohomology of
$\operatorname{end}_{\mathcal A/\left<T\right>}(\mathbb L)$
is concentrated in degree zero,
the endomorphism algebra is formal.
Choose an $\AI$-quasi-isomorphism
$
\mathbb C[E_\tau\setminus\{0\}]
\xrightarrow{\cong}
\operatorname{end}_{\mathcal A/\langle T\rangle}(\mathbb L).
$
We use the dg category of perfect $\AI$-modules over
$\mathbb C[E_\tau\setminus\{0\}]$
as the dg-enhancement
$\Perf(E_\tau\setminus\{0\})_{\dg}$,
as in
\cite[III]{Rho25}.
Since $\mathbb L$ split-generates $\mathcal A/\langle T\rangle$,
the $\AI$-Yoneda functor
$
M\mapsto
\hom_{\mathcal A/\langle T\rangle}(\mathbb L,M)
$,
followed by restriction along the chosen quasi-isomorphism,
induces the quasi-equivalence
(\ref{eqn:AffineEllipticQequiv}).
It sends $\mathbb L$ to the rank-one free module
$\mathbb C[E_\tau\setminus\{0\}]$,
representing the structure sheaf
$\mathcal O_{E_\tau\setminus\{0\}}$.
\end{proof}

\subsection{Gluing the affine charts}
We now apply Proposition~\ref{prop:AffineEllipticCurve}
to two disjoint parallel loops,
each intersecting $\mathbb L$ transversely at a single point.
By gluing the resulting affine charts,
we recover $E_\tau$
and prove homological mirror symmetry
for elliptic curves over $\mathbb C$.

\begin{thm}
A torus $T^2$ with symplectic area $A>0$
and a $B$-field of total integral $B\in\mathbb{R}$
is mirror to the elliptic curve
$E_\tau:=\mathbb C/(\mathbb Z+\tau\mathbb Z)$,
where
$\tau:=(-B+iA)/(2\pi)$.
More precisely, there is an equivalence of triangulated categories
$$
D^\pi\operatorname{Fuk}(T^2)
\simeq
\Perf(E_\tau).
$$
\end{thm}

\begin{proof}
Choose disjoint parallel loops
(with trivial local systems)
$T_1$, $T_2$,
each intersecting $\mathbb L$ transversely at a single point
as shown in the figure.
Choose their gradings so that
$|a_i|=0$ and $|b_i|=1$
($i\in\{1,2\}$).
\begingroup
\tikzset{
  marked/.style={
    postaction={decorate},
    decoration={markings,#1}
  },
  /pgf/decoration/edge mark/.style={
    mark=at position #1 with {
      \arrow{Stealth[length=1.8mm,width=1.3mm]}
    }
  }
}

\noindent\makebox[\linewidth][c]{%
\resizebox{135mm}{!}
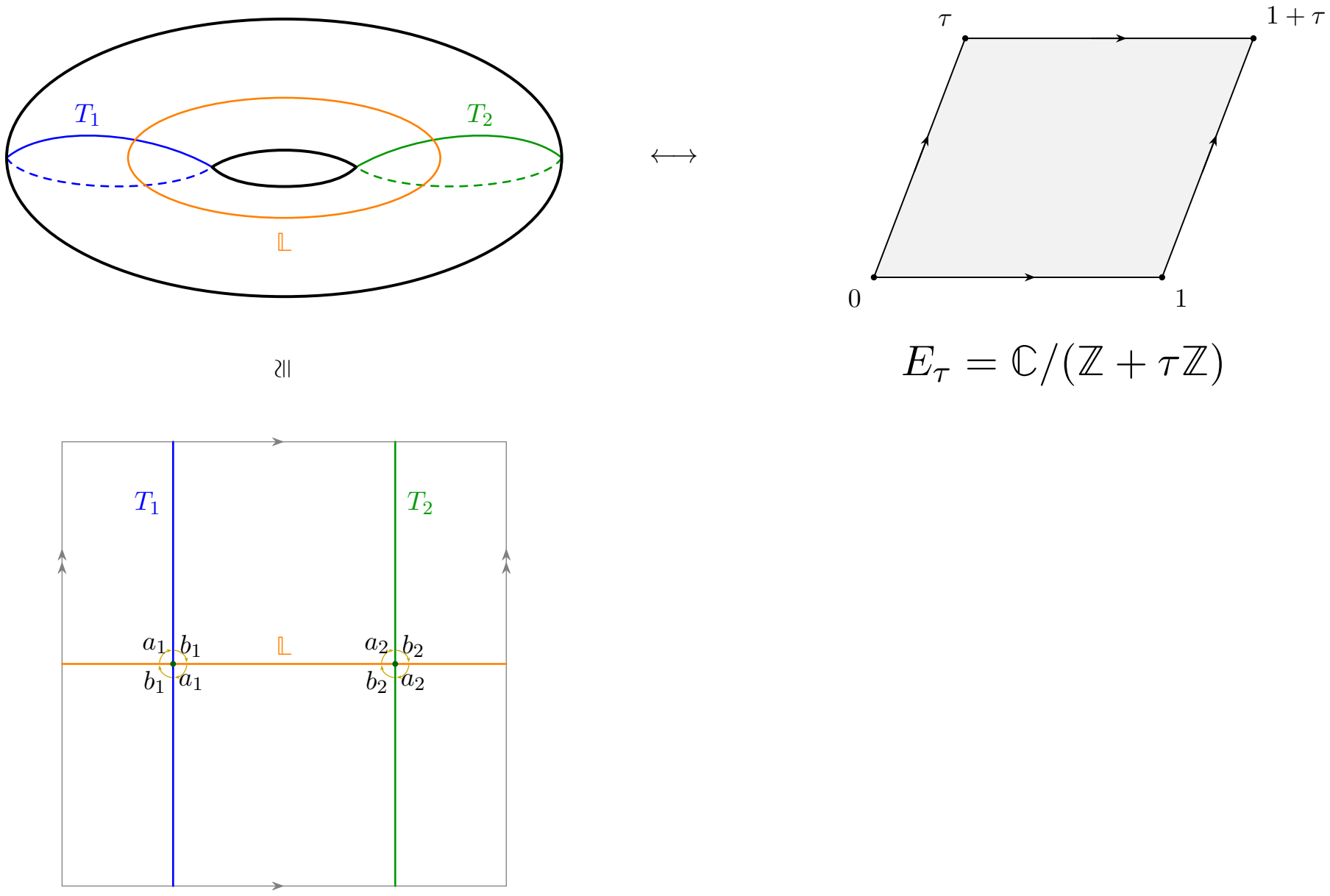
{%
\begin{tikzpicture}[
  x=20.53mm,
  y=20.53mm,
  line cap=round,
  line join=round
]
  \useasboundingbox
    (-2.72,-5.45) rectangle (7.96,1.24);

  \definecolor{intersectiongreen}{rgb}{0,.4,0}
  \definecolor{intersectionyellow}{rgb}{.80,.65,0}

  \pgfmathsetmacro{\TorusScale}{12*10.68/135}
  \pgfmathsetmacro{\ETauTextScale}{20.53*10.68/135}

  \begin{scope}[scale=\TorusScale]
    \foreach \sign/\curvecolor in {
      1/blue,
      -1/green!60!black%
    } {
      \begin{scope}[xscale=\sign]
        \draw[\curvecolor,thick,dashed]
          (-2.08,0)
          .. controls (-1.93,-.24) and (-.87,-.30)
          .. (-.54,-.069);
        \draw[\curvecolor,thick]
          (-.54,-.069)
          .. controls (-1,.20) and (-1.77,.26)
          .. (-2.08,0);
      \end{scope}
    }

    \draw[orange,thick]
      (0,0) ellipse (1.17 and .45);
    \draw[very thick]
      (0,0) ellipse (2.08 and 1.04);
    \draw[very thick]
      (-.54,-.069)
      .. controls (-.29,.10) and (.29,.10)
      .. (.54,-.069)
      .. controls (.43,-.178) and (.22,-.215)
      .. (0,-.215)
      .. controls (-.22,-.215) and (-.43,-.178)
      .. cycle;

    \node[blue] at (-1.47,.32) {$T_1$};
    \node[green!60!black] at (1.47,.32) {$T_2$};
    \node[orange] at (0,-.63) {$\mathbb L$};
  \end{scope}

  \node at (2.772,0) {$\longleftrightarrow$};

  \node[rotate=90] at (0,-1.50) {$\cong$};

  \begin{scope}[shift={(5.545,0)}]
    \filldraw[fill=gray!10,draw=black,semithick]
      (-1.35,-.85)
      -- (.70,-.85)
      -- (1.35,.85)
      -- (-.70,.85)
      -- cycle;

    \begin{scope}[
      semithick,
      -{Stealth[length=1.6mm,width=1.2mm]}
    ]
      \draw (-.45,-.85) -- (-.20,-.85);
      \draw (.20,.85) -- (.45,.85);
      \draw (-1.0625,-.10) -- (-.9625,.1625);
      \draw (.9875,-.10) -- (1.0875,.1625);
    \end{scope}

    \foreach \point in {
      {(-1.35,-.85)},
      {(.70,-.85)},
      {(1.35,.85)},
      {(-.70,.85)}
    } {
      \fill \point circle (.022);
    }

    \node[below left=2pt]
      at (-1.35,-.85) {$0$};
    \node[below right=2pt]
      at (.70,-.85) {$1$};
    \node[above left=2pt]
      at (-.70,.85) {$\tau$};
    \node[above right=2pt]
      at (1.35,.85) {$1+\tau$};

    \node[overlay] at (0,-1.47) {%
      \scalebox{\ETauTextScale}{%
        \normalsize
        $E_\tau=\mathbb C/(\mathbb Z+\tau\mathbb Z)$%
      }%
    };
  \end{scope}

  \begin{scope}[shift={(0,-3.60)}]
    \foreach \s in {-1.58,1.58} {
      \draw[
        gray,
        line width=.4pt,
        marked={edge mark=.5}
      ]
        (-1.58,\s) -- (1.58,\s);
      \draw[
        gray,
        line width=.4pt,
        marked={edge mark=.73,edge mark=.76}
      ]
        (\s,-1.58) -- (\s,1.58);
    }

    \draw[orange,thick]
      (-1.58,0) -- (1.58,0);
    \draw[blue,thick]
      (-.79,-1.58) -- (-.79,1.58);
    \draw[green!60!black,thick]
      (.79,-1.58) -- (.79,1.58);

    \node[orange,above]
      at (0,0) {$\mathbb L$};
    \node[blue,above]
      at (-.97,1) {$T_1$};
    \node[green!60!black,above]
      at (.97,1) {$T_2$};

    \foreach \x/\i in {-.79/1,.79/2} {
      \begin{scope}[shift={(\x,0)}]
        \filldraw[intersectiongreen]
          (0,0) circle (1pt);

        \begin{scope}[
          intersectionyellow,
          thin,
          >={Stealth[length=2.1pt,width=1.5pt]}
        ]
          \foreach \start/\finish in {
            174/96,
            -6/-84,
            84/6,
            264/186
          } {
            \draw[->]
              (\start:2mm)
              arc (\start:\finish:2mm);
          }
        \end{scope}

        \node[inner sep=0pt]
          at (135:3.75mm) {$a_{\i}$};
        \node[inner sep=0pt]
          at (-45:3.75mm) {$a_{\i}$};
        \node[inner sep=0pt]
          at (45:3.75mm) {$b_{\i}$};
        \node[inner sep=0pt]
          at (225:3.75mm) {$b_{\i}$};
      \end{scope}
    }
  \end{scope}
\end{tikzpicture}%
}}
\endgroup

Set
$
R_i
:=
H^0\left(
\operatorname{end}_{\mathcal A/\langle T_i\rangle}
(\mathbb L)
\right)
$
and
$U_i:=\operatorname{Spec}(R_i)$.
By the preceding discussion,
we know
$
U_i\cong E_{\tau}\setminus\{0\}
$
and there is a quasi-equivalence
$
\mathcal{Y}_i^{\mathbb{L}}:
\Pi\left(\mathcal A/\langle T_i\rangle\right)
\xrightarrow{\simeq}
\Perf(U_i)_{\dg}
$
as in
(\ref{eqn:AffineEllipticQequiv}).
For $i\ne j$, the disjointness of $T_i,T_j$ gives
$\operatorname{hom}_{\mathcal A}(T_i,T_j)=0$.
Consequently,
$
\hom_{\mathcal A/\left<T_i\right>}
(\mathbb L,T_j)
=
\left<a_j\right>.
$
Since $U_i$ is affine and $|a_j|=0$,
$\mathcal{Y}_i^{\mathbb{L}}(T_j)$ is a sheaf corresponding to
a one-dimensional $R_i$-module.
Thus $\mathcal{Y}_i^{\mathbb{L}}(T_j)\cong\mathcal O_{p_{j}}$
is a skyscraper (in degree $0$)
at some $p_{j}\in U_i$.
Since $U_i$ is a smooth curve,
$\mathcal O_{p_j}$ split-generates
$\Perf_{\{p_j\}}(U_i)$.
Applying
Proposition~\ref{prop:PerfLocalization},
we obtain quasi-equivalences
$$
\begin{aligned}
\Pi\left(\mathcal A/\langle T_1,T_2\rangle\right)
&\simeq
\Pi\left(
\Perf(U_i)_{\dg}/\Perf_{\{p_j\}}(U_i)_{\dg}
\right)\\
&\simeq
\Perf\left(U_i\setminus\{p_j\}\right)_{\dg},
\end{aligned}
$$
under which the image of $\mathbb L$ corresponds to
$\mathcal O_{U_i}|_{U_i\setminus\{p_j\}}
=\mathcal O_{U_i\setminus\{p_j\}}$.
Taking degree-zero endomorphisms gives
$$
\begin{aligned}
R_{12}
:=
H^0\left(
\operatorname{end}_{\mathcal A/\langle T_1,T_2\rangle}
(\mathbb L)
\right)
\cong
\operatorname{End}_{\Perf(U_i\setminus\{p_j\})}
\big(\mathcal O_{U_i\setminus\{p_j\}}\big)
\cong
\mathbb{C}\left[
U_i\setminus\{p_j\}
\right].
\end{aligned}
$$

Consider the ring homomorphism
$\rho_i:R_i\hookrightarrow R_{12}$
induced by the quotient functor
$
\mathcal A/\langle T_i\rangle
\to\mathcal A/\langle T_1,T_2\rangle.
$
Under the above identifications,
this is the restriction homomorphism
$\mathbb C[U_i]\to\mathbb C[U_i\setminus\{p_j\}]$,
which
is injective
because $U_i$ is integral
and $U_i\setminus\{p_j\}$ is dense.
Set $U_{12}:=\Spec(R_{12})$.
Since $U_i\setminus\{p_j\}$ is affine,
the induced morphism
$f_i:=\Spec(\rho_i):U_{12}\to U_i$
identifies $U_{12}$ with the open subscheme
$U_i\setminus\{p_j\}$.
Thus $f_i$ factors through an isomorphism
$\underline{f_i}:U_{12}\xrightarrow{\cong}
U_i\setminus\{p_j\}$.
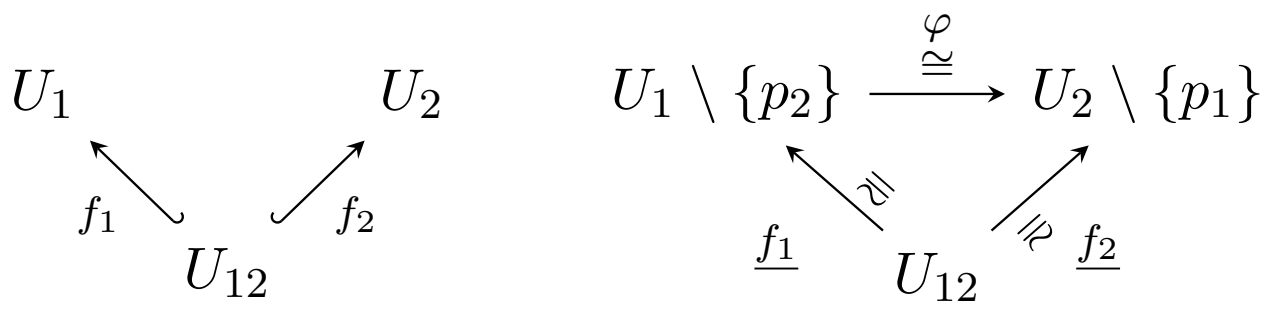
$$
\begin{tikzcd}[arrow style=tikz,>=stealth,row sep=1.5em,column sep=1em]
U_1
&
&
U_2
\\
&
U_{12}
  \arrow[hook',lu,"f_1"]
  \arrow[hook,ru,swap,"f_2"]
&
\end{tikzcd}
\qquad
\begin{tikzcd}[
  arrow style=tikz,
  >=stealth,
  row sep=1.5em,
  column sep=0em
]
U_1\setminus\{p_2\}
  \arrow[rr,"\cong","\varphi"{inner sep=3.4mm}]
&
&
U_2\setminus\{p_1\}
\\
&
U_{12}
  \arrow[lu,
    "\cong"'{pos=.25,sloped,rotate=180},
    "\underline{f_1}"{pos=.5,inner sep=0.6em}
  ]
  \arrow[ru,
    "\cong"{pos=.25,sloped,rotate=180},
    "\underline{f_2}"'{pos=.5,inner sep=0.6em}
  ]
&
\end{tikzcd}$$
Therefore,
the composition
$
\varphi
:=
\underline{f_1}
^{-1}
\comp
\underline{f_2}
$
gives an isomorphism
$$
\varphi:
U_1\setminus\{p_2\}
\xrightarrow{\cong}
U_2\setminus\{p_1\}.
$$

Using $U_i\cong E_\tau\setminus\{0\}$,
we regard
$\varphi$
as an isomorphism
$
\varphi
:
E_{\tau}\setminus\{0,p_2\}
\xrightarrow{\cong}
E_{\tau}\setminus\{0,p_1\}
$
between
dense open subsets of $E_\tau$.
By \cite[Proposition I.6.8]{Hartshorne},
it extends uniquely
to an automorphism of the smooth projective completions
$\overline\varphi:E_\tau\xrightarrow{\cong}E_\tau$
satisfying
$\overline\varphi(\{0,p_2\})=\{0,p_1\}$.

Suppose that $\overline\varphi(0)=0$.
Then $\overline\varphi$ restricts to an isomorphism
$\widetilde{\varphi}:U_1\xrightarrow{\cong}U_2$
satisfying
$f_2=f_1\comp \widetilde{\varphi}$
by construction.
It induces an isomorphism
$
\widetilde{\varphi}^*
:
R_2
\xrightarrow{\cong}
R_1
$
satisfying
$
\rho_2
=
\widetilde{\varphi}^*
\comp
\rho_1.
$
Consequently,
$$
\rho_2(R_2)
=
\rho_1\bigl(
\widetilde{\varphi}^*
(R_2)
\bigr)
=
\rho_1(R_1)
\subseteq
R_{12},
$$
and hence
$$
\rho_1(R_1)\cap \rho_2(R_2)
=
\rho_1(R_1)
\cong
R_1.
$$

On the other hand, the image $\rho_i(R_i)$ is spanned by
$e_{\mathbb L}$ and the classes of the words
$a_i\bullet o_{T_i}^{\bullet n}\bullet b_i$
for $n\ge1$.
These two families of words are disjoint,
and hence we know
$$
\rho_1(R_1)\cap\rho_2(R_2)
=
\left<e_{\mathbb{L}}\right>.\footnote{
More generally,
if
$
\hom_{\mathcal{A}}(T_1,T_2)
=
0
=
\hom_{\mathcal{A}}(T_2,T_1),
$
we have
$
\rho_1(R_1)\cap\rho_2(R_2)
=
\rho_{0}(R_0),
$
where
$
R_0
:=
H^0\left(
\operatorname{end}_{\mathcal{A}}(\mathbb{L})
\right)
$
and
$\rho_{0}:R_0\rightarrow R_{12}$
is induced by the quotient functor
$
\mathcal{A}\rightarrow\mathcal{A}/\left<T_1,T_2\right>.
$
}
$$
This gives $R_1\cong\left<e_{\mathbb L}\right>$,
contradicting the infinite-dimensionality of $R_1$
over $\mathbb C$.
Therefore $\overline\varphi(0)\ne0$.

We conclude that
$\overline\varphi(0)=p_1$
and $\overline\varphi(p_2)=0$,
and consequently, gluing $U_1$ and $U_2$ along $\varphi$
gives $E_\tau$.
By Theorem \ref{thm:MirrorCondition},
we have
$
D^\pi\operatorname{Fuk}(T^2)
\simeq
\Perf(E_\tau).
$
\end{proof}

\appendix

\newpage

\section{\texorpdfstring{$\AI$}{A-infinity}-categories}
\label{sec:AICategories}

Let us first recall the definition (and convention) of $\mathbb{Z}$-graded \emph{$\AI$-categories}
over a field $\field$ and related concepts.

\begin{defn}\label{defn:AinftyCategory}
A $\mathbb{Z}$-graded \textnormal{\textbf{$\AI$-category}} $\mathcal{A}$ over $\field$ consists of
a class of objects $\operatorname{Ob}\left(\mathcal{A}\right)$,
a $\mathbb{Z}$-graded $\field$-vector space
$
\hom_{\mathcal{A}}(\objectL_0,\objectL_1)
=
\bigoplus_{\bullet\in\mathbb{Z}}
\hom_{\mathcal{A}}^\bullet\left(\objectL_0,\objectL_1\right)
$
for each $\objectL_0$, $\objectL_1 \in \operatorname{Ob}\left(\mathcal{A}\right)$,
and \emph{$\AI$-operations} $\left( \operatorm_{k} \right)_{k \geq 1}$
given by $\field$-linear maps
of degree $2-k$
$$
\operatorm_{k}
:
\hom_{\mathcal{A}}\left(\objectL_0,\objectL_1\right)
\otimes \cdots \otimes
\hom_{\mathcal{A}}\left(\objectL_{k-1},\objectL_k\right)
\rightarrow
\hom_{\mathcal{A}}\left(\objectL_0,\objectL_k\right)
$$
for $L_0,\dots,L_k\in\operatorname{Ob}(\mathcal{A})$,
satisfying \emph{$\AI$-relations}
\begin{equation}\label{eqn:AI-relation}
\sum_{0\le i<j\le n} (-1)^{|f_{1}| + \cdots + |f_{i}| - i} \operatorm_{n-j+i+1} \left (f_{1},\ldots,f_{i}, \operatorm_{j-i} \left( f_{i+1}, \ldots, f_{j} \right),f_{j+1}, \ldots, f_{n} \right)=0
\end{equation}
for any fixed $n\in\mathbb{Z}_{\ge1}$
and homogeneous morphisms
$
f_i\in\hom^\bullet\left(\objectL_{i-1},\objectL_{i}\right)
$
($i\in\left\{1,\dots,n\right\}$, $\bullet\in\mathbb{Z}$).

It is called \textnormal{\textbf{strictly unital}} if each object $\objectL$ has a \emph{strict unit}
$
e_{\objectL}
\in
\hom_{\mathcal{A}}^0\left(\objectL,\objectL\right)
$
satisfying
\begin{equation}\label{eqn:Unit}
\operatorm_2\left(e_{\objectL},f\right)
=
f,
\quad
\operatorm_2\left(g,e_{\objectL}\right)
=
(-1)^{|g|}
g
\quad\text{and}\quad
\operatorm_k\left(\dots,e_{\objectL},\dots\right) = 0
\quad
\text{if }k\ne2
\end{equation}
for any $\objectL'\in\operatorname{Ob}\left(\mathcal{A}\right)$, $f\in\hom_{\mathcal{A}}\left(\objectL,\objectL'\right)$ and $g\in\hom^\bullet\left(\objectL',\objectL\right)$ ($\bullet\in\mathbb{Z}$).

\end{defn}

\begin{defn}
For an $\AI$-category $\mathcal{A}$,
its \textnormal{\textbf{cohomology category}}
$H^*(\mathcal{A})$
(resp.,
\textnormal{\textbf{homotopy category}}
$H^0(\mathcal{A})$)
is a graded
(resp., ordinary)
category
(possibly without units)
whose objects are the same as $\mathcal{A}$
and the morphism space between two objects $L_0$, $L_1$ is given by
$$
\adjustbox{max width=\linewidth}{$\displaystyle
\Hom_{H^*(\mathcal{A})}(L_0,L_1)
:=
H^*\left(\hom_{\mathcal{A}}(L_0,L_1),\operatorm_1^{\mathcal{A}}\right)
\quad
\Big(\text{resp., }
\Hom_{H^0(\mathcal{A})}(L_0,L_1)
:=
H^0\left(\hom_{\mathcal{A}}(L_0,L_1),\operatorm_1^{\mathcal{A}}\right)
\Big)
$}
$$
and the composition of morphisms is given by
$$
[f]\comp[g]
:=
(-1)^{|f|}
[\operatorm_2^{\mathcal A}(f,g)]
$$
for homogeneous closed morphisms
$f\in\hom_{\mathcal A}(L_0,L_1)$
and
$g\in\hom_{\mathcal A}(L_1,L_2)$.
In particular,
the composition in $H^0(\mathcal A)$
is induced by $\operatorm_2^{\mathcal A}$.
If $\mathcal{A}$ is strictly unital,
then $H^*(\mathcal{A})$
(resp.,
$H^0(\mathcal{A})$)
is \emph{unital},
that is,
each object $L$ has a unit
given by
$
[e_L]
\in
\Hom_{H^*(\mathcal{A})}(L,L)
$
(resp.,
$
[e_L]
\in
\Hom_{H^0(\mathcal{A})}(L,L)
$).

We say that $\mathcal{A}$ is
\textnormal{\textbf{cohomologically unital}}
if $H^*(\mathcal{A})$ is unital.
That is,
each object $L$ has a \emph{cohomological unit}
$e_L\in\hom_{\mathcal{A}}^0(L,L)$
such that
$e_L$ is closed and
$[e_L]\in\Hom_{H^*(\mathcal{A})}(L,L)$
is a unit in $H^*(\mathcal{A})$.
\end{defn}

\begin{defn}
Let $\mathcal A$ be a cohomologically unital $\AI$-category.
A morphism $\alpha\in\hom_{\mathcal A}^0(L,L')$
is called a \textnormal{\textbf{quasi-isomorphism}}
if $\operatorm_1(\alpha)=0$ and $[\alpha]$ is an isomorphism
in $H^0(\mathcal A)$.
Two objects $L,L'$ are called
\textnormal{\textbf{quasi-isomorphic}}
if there exists a quasi-isomorphism between them.

Equivalently,
there are morphisms
$\alpha\in\hom_{\mathcal A}^0(L,L')$ and
$\beta\in\hom_{\mathcal A}^0(L',L)$ satisfying
$$
\operatorm_1(\alpha)=0,
\quad
\operatorm_1(\beta)=0,
\quad
\operatorm_2(\alpha,\beta)
=
e_L
+
\operatorm_1(\gamma),
\quad
\operatorm_2(\beta,\alpha)
=
e_{L'}
+
\operatorm_1(\delta)
$$
for some morphisms
$\gamma\in\hom_{\mathcal{A}}^{-1}(L,L)$
and
$\delta\in\hom_{\mathcal{A}}^{-1}(L',L')$.
\end{defn}

\begin{defn}\label{defn:AinftyFunctor}

An \textnormal{\textbf{$\AI$-functor}} $\mathcal{F}:=\left\{\mathcal{F}_k\right\}_{k\ge0}$ between two $\AI$-categories $\mathcal{A}$ and $\mathcal{B}$ consists of
a mapping
$$\mathcal{F}_{0} : \operatorname{Ob}(\mathcal{A}) \to \operatorname{Ob}(\mathcal{B})$$
and $\field$-linear maps
of degree $1-k$
$$
\mathcal{F}_{k}
:
\hom_{\mathcal{A}}\left(\objectL_0,\objectL_1\right)
\otimes \cdots \otimes
\hom_{\mathcal{A}}\left(\objectL_{k-1},\objectL_k\right)
\rightarrow
\hom_{\mathcal{B}}\left(\mathcal{F}_{0}\left(\objectL_0\right),\mathcal{F}_{0}\left(\objectL_k\right)\right)
$$
for $L_0,\dots,L_k\in\operatorname{Ob}(\mathcal{A})$
($k\ge 1$),
satisfying \emph{$\AI$-relations}
\begin{align}\label{eqn:AI-relationsFunctor}
\begin{split}
&
\sum_{1\le k \le n}\
\sum_{1\le i_1<\cdots<i_k= n}
\operatorm_{k}^{\mathcal{B}}
\left(
\mathcal{F}_{i_{1}} \left( f_{1}, \dots, f_{i_{1}} \right),
\dots,
\mathcal{F}_{n-i_{k-1}} \left( f_{i_{k-1} + 1}, \dots, f_{n} \right)
\right)
\\
&
\hspace{10mm}
=
\sum_{0\le i<j\le n}
(-1)^{|f_{1}| + \cdots + |f_{i}| - i}
\mathcal{F}_{n-j+i+1}
\left(
f_{1}, \dots, f_{i},
\operatorm_{j-i}^{\mathcal{A}} \left( f_{i+1}, \ldots, f_{j} \right),
f_{j+1}, \dots, f_{n}
\right)
\end{split}
\end{align}
for any fixed $n\in\mathbb{Z}_{\ge1}$
and homogeneous morphisms
$
f_i\in\hom_{\mathcal{A}}^{\bullet}\left(\objectL_{i-1},\objectL_{i}\right)
$
($i\in\left\{1,\dots,n\right\}$, $\bullet\in\mathbb{Z}$).

The \textnormal{\textbf{composition}}
$
\mathcal{F}\comp\mathcal{G}
:=
\left\{
\left(
\mathcal{F}\comp\mathcal{G}
\right)_k
\right\}_{k\ge0}
$
of two $\AI$-functors
$
\mathcal{F}:\mathcal{A}\rightarrow\mathcal{B}
$
and
$
\mathcal{G}:\mathcal{B}\rightarrow\mathcal{C}
$
is given by
$
(\mathcal{F}\comp\mathcal{G})_0
:=
\mathcal{F}_0\comp\mathcal{G}_0
$
and
$$
\left(\mathcal{F}\comp\mathcal{G}\right)_n
\left(f_1,\dots,f_n\right)
:=
\sum_{1\le k \le n}\
\sum_{1\le i_1<\cdots<i_k= n}
\mathcal{G}_k \left(\mathcal{F}_{i_{1}} \left( f_{1}, \dots, f_{i_{1}} \right), \dots, \mathcal{F}_{n-i_{k-1}} \left( f_{i_{k-1} + 1}, \dots, f_{n} \right) \right)
$$
for $n\ge1$.

An $\AI$-functor $\mathcal{F}:\mathcal{A}\rightarrow\mathcal{B}$ is called \textnormal{\textbf{strictly unital}} if $\mathcal{A}$, $\mathcal{B}$ are strictly unital and
$$
\mathcal{F}_1\left(e_{\objectL}\right)
=
e_{\mathcal{F}_0\left(\objectL\right)}
\quad\text{and}\quad
\mathcal{F}_k\left(\dots,e_{\objectL},\dots\right) = 0
\quad\text{if }k\ge2
$$
for each $\objectL\in\operatorname{Ob}\left(\mathcal{A}\right)$.

\end{defn}

\begin{ex}
For any $\AI$-category $\mathcal{A}$,
the \textnormal{\textbf{identity functor}}
$\id_{\mathcal{A}}:\mathcal{A}\rightarrow\mathcal{A}$
is defined by the identity mapping
$\left(\id_{\mathcal{A}}\right)_0:=\id_{\operatorname{Ob}\left(\mathcal{A}\right)}$
and identity maps
$\left(\id_{\mathcal{A}}\right)_1:\hom_{\mathcal{A}}\left(\objectL_0,\objectL_1\right)\rightarrow\hom_{\mathcal{A}}\left(\objectL_0,\objectL_1\right)$
for any $\objectL_0$, $\objectL_1\in\operatorname{Ob}\left(\mathcal{A}\right)$.
Higher components $\left(\id_{\mathcal{A}}\right)_{k\ge2}$ are defined to be zero.
It is a strictly unital $\AI$-functor if $\mathcal{A}$ is strictly unital.
\end{ex}

\begin{defn}

An $\AI$-functor $\mathcal F:\mathcal A\to\mathcal B$
induces a graded functor
$
H^*(\mathcal F):H^*(\mathcal A)\to H^*(\mathcal B),
$
called its \textnormal{\textbf{cohomology functor}}.
It sends an object $L$ to $\mathcal F_0(L)$ and acts on morphisms by
$$
\Hom_{H^*(\mathcal A)}(L_0,L_1)
\rightarrow
\Hom_{H^*(\mathcal B)}
\big(\mathcal F_0(L_0),\mathcal F_0(L_1)\big),
\qquad
[f]\longmapsto[\mathcal F_1(f)].
$$

We call $\mathcal F$ a \textnormal{\textbf{quasi-isomorphism}}
if $H^*(\mathcal F)$ is an isomorphism of graded categories, and a
\textnormal{\textbf{quasi-embedding}}
(or \textnormal{\textbf{cohomologically fully faithful}})
if $H^*(\mathcal F)$ is fully faithful.

The functor $\mathcal F$ is \textnormal{\textbf{cohomologically unital}}
if $\mathcal A$ and $\mathcal B$ are cohomologically unital and
$H^*(\mathcal F)$ preserves identity morphisms.
It is a \textnormal{\textbf{quasi-equivalence}}
if it is cohomologically unital and $H^*(\mathcal F)$
is an equivalence of graded categories.

\end{defn}

\begin{defn}
Let
$\mathcal{F}, \mathcal{G}:\mathcal{A}\rightarrow\mathcal{B}$
be two $\AI$-functors
between $\AI$-categories $\mathcal{A}$ and $\mathcal{B}$.
A \textnormal{\textbf{pre-natural transformation}}
$
\mathcal{N}:=\left(\mathcal{N}_k\right)_{k\ge0}
$
from $\mathcal{F}$ to $\mathcal{G}$
of degree $|\mathcal{N}|\in\mathbb{Z}$
consists of a collection
$
\mathcal{N}_0(L)
\in\hom_{\mathcal{B}}^{|\mathcal{N}|}\left(\mathcal{F}_0(L),\mathcal{G}_0(L)\right)
$
for each $L\in\operatorname{Ob}(\mathcal{A})$
and a collection of $\field$-linear maps of degree
$
|\mathcal{N}|-k
$
$$
\mathcal{N}_k:
\hom_\mathcal{A}(L_0,L_1)\otimes\cdots\otimes\hom_{\mathcal{A}}(L_{k-1},L_k)
\rightarrow
\hom_\mathcal{B}\left(\mathcal{F}_0(L_0),\mathcal{G}_0(L_k)\right)
$$
for $L_0,\dots,L_k\in\operatorname{Ob}(\mathcal{A})$
($k\ge1$).

\end{defn}

\begin{defn}
Given two cohomologically unital $\AI$-categories
$\mathcal{A}$, $\mathcal{B}$,
we define the
\textbf{\emph{$\AI$-functor category}}
$\AIFun(\mathcal{A},\mathcal{B})$
\footnote{
We also use the notation
$\AIFun(\mathcal{A},\mathcal{B})_{\AI}$
to emphasize that it is an $\AI$-category.
}
from $\mathcal{A}$ to $\mathcal{B}$
as an $\AI$-category in the following way:
\begin{itemize}
\item
Its objects are the cohomologically unital
$\AI$-functors from $\mathcal{A}$ to $\mathcal{B}$.

\item
Morphisms between two $\AI$-functors
$\mathcal{F}$, $\mathcal{G}:\mathcal{A}\rightarrow\mathcal{B}$
are given by pre-natural transformations
from $\mathcal{F}$ to $\mathcal{G}$:
$$
\hom_{\AIFun(\mathcal{A},\mathcal{B})}
(\mathcal{F},\mathcal{G})
:=
\left\{
\textnormal{
pre-natural transformations from $\mathcal{F}$ to $\mathcal{G}$
}
\right\}
$$

\item
The $\AI$-operations
\\

\adjustbox{scale=0.8,max width=\dimexpr\linewidth-\parindent\relax}{
$
\operatorm_r^{\AIFun(\mathcal{A},\mathcal{B})}
:
\hom_{\AIFun(\mathcal{A},\mathcal{B})}\big(\mathcal{F}^{(0)},\mathcal{F}^{(1)}\big)
\otimes\cdots\otimes
\hom_{\AIFun(\mathcal{A},\mathcal{B})}\big(\mathcal{F}^{(r-1)},\mathcal{F}^{(r)}\big)
\rightarrow
\hom_{\AIFun(\mathcal{A},\mathcal{B})}\big(\mathcal{F}^{(0)},\mathcal{F}^{(r)}\big)
$
}
\\

\noindent
are defined as
\\

\adjustbox{scale=0.8}{
\hspace{-10mm}
$
\left(
\operatorm_1^{\AIFun(\mathcal{A},\mathcal{B})}
(\mathcal{N})
\right)_n
(f_1,\dots,f_n)
:=
$
}
\\

\adjustbox{scale=0.8}{
\hspace{-10mm}
$
\displaystyle
\sum_{1\le l\le k\le n+1}
\ \sum_{\substack{
0=i_0\le i_1\le\cdots\le i_k=n
\\[1mm]
i_{a-1}<i_a\ \text{for }a\ne l
}}
(-1)^{
(|\mathcal{N}|-1)
(|f_1|+\cdots+|f_{i_{l-1}}|-i_{l-1})
}
$
}
\\

\adjustbox{scale=0.8,max width=\dimexpr\linewidth-\parindent\relax}{
\hspace{-4mm}
$
\operatorm_k^{\mathcal{B}}\Big(
\mathcal{F}^{(0)}(f_1,\dots,f_{i_1}),
\dots,
\mathcal{F}^{(0)}(f_{i_{l-2}+1},\dots,f_{i_{l-1}}),
\mathcal{N}(f_{i_{l-1}+1},\dots,f_{i_{l}}),
\mathcal{F}^{(1)}(f_{i_{l}+1},\dots,f_{i_{l+1}}),
\dots,
\mathcal{F}^{(1)}(f_{i_{k-1}+1},\dots,f_n)
\Big)
$
}
\\

\adjustbox{scale=0.8}{
\hspace{-10mm}
$
\displaystyle
+
\sum_{
0\le i < j \le n
}
(-1)^{
(|\mathcal{N}|+|f_1|+\cdots+|f_i|-i)
}
\mathcal{N}_{n-j+i+1}
\big(
f_1,\dots,f_i,
\operatorm_{j-i}^{\mathcal{A}}
(f_{i+1},\dots,f_j),
f_{j+1},\dots,f_n
\big)
$
}
\\

\noindent
for $r=1$
and $n\ge0$\footnote{
In particular,
we have
$
\left(
\operatorm_1^{\AIFun(\mathcal{A},\mathcal{B})}
(\mathcal{N})
\right)_0
(L)
:=
\operatorm_1^{\mathcal{B}}(\mathcal{N}_0(L)).
$
},
and
\\

\adjustbox{scale=0.8}{
\hspace{-10mm}
$
\left(
\operatorm_r^{\AIFun(\mathcal{A},\mathcal{B})}
(\mathcal{N}^{(1)},\dots,\mathcal{N}^{(r)})
\right)_n
(f_1,\dots,f_n)
:=
$
}
\\

\adjustbox{scale=0.8}{
\hspace{-10mm}
$
\displaystyle
\sum_{1\le l_1<\cdots<l_r\le k\le n+r}
\
\sum_{\substack{
0=i_0\le i_1\le\cdots\le i_k=n\\
i_{a-1}<i_a\
\text{for }a\notin\{l_1,\ldots,l_r\}
}}
(-1)^{
\sum_{1\le a \le r}
(|\mathcal{N}^{(a)}|-1)
(|f_1|+\cdots+|f_{i_{l_a-1}}|-i_{l_a-1})
}
$
}
\\

\adjustbox{scale=0.8}{
\hspace{-4mm}
$
\operatorm_k^{\mathcal{B}}\Big(
\mathcal{F}^{(0)}(f_1,\dots,f_{i_1}),
\dots,
\mathcal{F}^{(0)}(f_{i_{l_1-2}+1},\dots,f_{i_{l_1-1}}),
\mathcal{N}^{(1)}(f_{i_{l_1-1}+1},\dots,f_{i_{l_1}}),
\mathcal{F}^{(1)}(f_{i_{l_1}+1},\dots,f_{i_{l_1+1}}),
$
}

\adjustbox{scale=0.8}{
\hspace{32mm}
$
\dots,
\mathcal{F}^{(1)}(f_{i_{l_2-2}+1},\dots,f_{i_{l_2-1}}),
\mathcal{N}^{(2)}(f_{i_{l_2-1}+1},\dots,f_{i_{l_2}}),
\mathcal{F}^{(2)}(f_{i_{l_2}+1},\dots,f_{i_{l_2+1}}),
$
}

\adjustbox{scale=0.8}{
\hspace{32mm}
$
\dots,
$
}

\adjustbox{scale=0.8,max width=\dimexpr\linewidth-\parindent\relax}{
\hspace{32mm}
$
\dots,
\mathcal{F}^{(r-1)}(f_{i_{l_r-2}+1},\dots,f_{i_{l_r-1}}),
\mathcal{N}^{(r)}(f_{i_{l_r-1}+1},\dots,f_{i_{l_r}}),
\mathcal{F}^{(r)}(f_{i_{l_r}+1},\dots,f_{i_{l_r+1}}),
\dots,
\mathcal{F}^{(r)}(f_{i_{k-1}+1},\dots,f_n)
\Big)
$
}
for $r\ge 2$ and $n\ge0$\footnote{
In particular,
we have
$
\left(
\operatorm_r^{\AIFun(\mathcal A,\mathcal B)}
(\mathcal N^{(1)},\ldots,\mathcal N^{(r)})
\right)_0(L)
:=
\operatorm_r^{\mathcal B}
\big(\mathcal N^{(1)}_0(L),\ldots,
      \mathcal N^{(r)}_0(L)\big).
$
}.
\end{itemize}

\end{defn}

\begin{defn}\label{defn:CompositionWithPreNaturalTransformations}
\cite[Proposition 4.1, Examples 4.2]{Lyubashenko03}
Let
$\mathcal F,\mathcal G:\mathcal A\rightarrow\mathcal B$
be cohomologically unital $\AI$-functors,
and let
$
\mathcal N
\in
\hom^{|\mathcal N|}_{\AIFun(\mathcal A,\mathcal B)}
(\mathcal F,\mathcal G)
$
be a pre-natural transformation.

For a cohomologically unital $\AI$-functor
$
\mathcal P:\widetilde{\mathcal A}\rightarrow\mathcal A,
$
we define the \textnormal{\textbf{composition}}
$
\mathcal P\comp\mathcal N
$
to be the pre-natural transformation
of degree $|\mathcal N|$
from $\mathcal P\comp\mathcal F$
to $\mathcal P\comp\mathcal G$
given by
$$
(\mathcal P\comp\mathcal N)_0(L)
:=
\mathcal N_0(\mathcal P_0(L))
$$
and
$$
\begin{aligned}
&(\mathcal P\comp\mathcal N)_n(f_1,\dots,f_n)
:=
\sum_{1\le k\le n}
\ \sum_{0=i_0<i_1<\cdots<i_k=n}
\mathcal N_k
\Big(
\mathcal P_{i_1}(f_1,\dots,f_{i_1}),
\dots,
\mathcal P_{n-i_{k-1}}
(f_{i_{k-1}+1},\dots,f_n)
\Big)
\end{aligned}
$$
for $n\ge1$
and homogeneous morphisms
$
f_i\in
\hom_{\widetilde{\mathcal A}}(L_{i-1},L_i)
$
($i\in\{1,\dots,n\}$).

For a cohomologically unital $\AI$-functor
$
\mathcal Q:\mathcal B\rightarrow\tilde{\mathcal{B}},
$
we define the \textnormal{\textbf{composition}}
$
\mathcal N\comp\mathcal Q
$
to be the pre-natural transformation
of degree $|\mathcal N|$
from $\mathcal F\comp\mathcal Q$
to $\mathcal G\comp\mathcal Q$
given by
$$
(\mathcal N\comp\mathcal Q)_0(L)
:=
\mathcal Q_1(\mathcal N_0(L))
$$
and
$$
\begin{aligned}
&(\mathcal N\comp\mathcal Q)_n(f_1,\dots,f_n)
\\
&\quad:=
\sum_{1\le l\le k\le n+1}
\ \sum_{\substack{
0=i_0\le i_1\le\cdots\le i_k=n
\\
i_{a-1}<i_a\ \text{for }a\ne l
}}
(-1)^{
(|\mathcal N|-1)
(|f_1|+\cdots+|f_{i_{l-1}}|-i_{l-1})
}
\\
&\qquad\quad
\mathcal Q_k
\Big(
\mathcal F_{i_1}(f_1,\dots,f_{i_1}),
\dots,
\mathcal F_{i_{l-1}-i_{l-2}}
(f_{i_{l-2}+1},\dots,f_{i_{l-1}}),
\mathcal N_{i_l-i_{l-1}}
(f_{i_{l-1}+1},\dots,f_{i_l}),
\\
&\hspace{38mm}
\mathcal G_{i_{l+1}-i_l}
(f_{i_l+1},\dots,f_{i_{l+1}}),
\dots,
\mathcal G_{n-i_{k-1}}
(f_{i_{k-1}+1},\dots,f_n)
\Big)
\end{aligned}
$$
for $n\ge1$
and homogeneous morphisms
$
f_i\in\hom_{\mathcal A}(L_{i-1},L_i)
$
($i\in\{1,\dots,n\}$).

By \cite[Proposition 7.1]{Lyubashenko03},
these compositions satisfy
$$
\adjustbox{max width=\linewidth}{$\displaystyle
\operatorm_1^{\AIFun(\widetilde{\mathcal A},\mathcal B)}
(\mathcal P\comp\mathcal N)
=
\mathcal P\comp
\big(
\operatorm_1^{\AIFun(\mathcal A,\mathcal B)}
(\mathcal N)
\big)
\quad\text{and}\quad
\operatorm_1^{\AIFun(\mathcal A,\tilde{\mathcal B})}
(\mathcal N\comp\mathcal Q)
=
\big(
\operatorm_1^{\AIFun(\mathcal A,\mathcal B)}
(\mathcal N)
\big)
\comp\mathcal Q.
$}
$$
In particular,
if $\mathcal N$ is an $\AI$-natural transformation,
then
$\mathcal P\comp\mathcal N$
and
$\mathcal N\comp\mathcal Q$
are also $\AI$-natural transformations.
\end{defn}

\begin{defn}
A pre-natural transformation
$
\mathcal{N}\in\hom^0_{\AIFun(\mathcal{A},\mathcal{B})}
(\mathcal{F},\mathcal{G})
$
is called an
\textnormal{\textbf{$\AI$-natural transformation}}
if it is a degree $0$ closed morphism in
$\AIFun(\mathcal{A},\mathcal{B})$,
that is,
$
\operatorm_1^{\AIFun(\mathcal{A},\mathcal{B})}(\mathcal{N})=0.
$

Note that $\AIFun(\mathcal A,\mathcal B)$
is cohomologically unital.
We call $\mathcal N$
an \textnormal{\textbf{$\AI$-natural isomorphism}}
if it is a quasi-isomorphism
in $\AIFun(\mathcal A,\mathcal B)$.

\end{defn}

Note that an $\AI$-natural transformation
$\mathcal{N}:\mathcal{F}\Rightarrow\mathcal{G}$
yields a natural transformation
$[\mathcal{N}_0]:H^*(\mathcal{F})\Rightarrow H^*(\mathcal{G})$.
Indeed we have
$\operatorm_1^{\mathcal B}(\mathcal N_0(L))=0$
and
$$
\operatorm_2^{\mathcal B}
  (\mathcal N_0(L_0),\mathcal G_1(f))
-(-1)^{|f|}
 \operatorm_2^{\mathcal B}
  (\mathcal F_1(f),\mathcal N_0(L_1))
+\operatorm_1^{\mathcal B}(\mathcal N_1(f))
+\mathcal N_1(\operatorm_1^{\mathcal A}(f))
=
0
$$
from the equation
$\operatorm_1^{\AIFun(\mathcal{A},\mathcal{B})}(\mathcal{N})=0$.
For homogeneous closed $f$,
this yields
$$
[\mathcal{N}_0(L_0)]\comp[\mathcal{G}_1(f)]
=
[\mathcal{F}_1(f)]\comp[\mathcal{N}_0(L_1)].
$$
If $\mathcal N$ is an $\AI$-natural isomorphism, this is a
natural isomorphism; in particular,
$H^0(\mathcal F)\cong H^0(\mathcal G)$.

\begin{prop}\cite[Proposition 7.15]{Lyubashenko03}
\label{prop:NaturalIsomorphismObjectwiseIsomorphism}
Let
$\mathcal F,\mathcal G:\mathcal A\rightarrow\mathcal B$
be cohomologically unital $\AI$-functors\footnote{
Note that, since $\field$ is a field,
any cohomologically unital $\AI$-category is \emph{unital}
in the sense of \cite[Definition 7.3]{Lyubashenko03}.
}.
An $\AI$-natural transformation
$
\mathcal N
\in
\hom^0_{\AIFun(\mathcal A,\mathcal B)}
(\mathcal F,\mathcal G)
$
is an $\AI$-natural isomorphism
if and only if
$
\mathcal N_0(L)
\in
\hom_{\mathcal B}^0
\left(\mathcal F_0(L),\mathcal G_0(L)\right)
$
is a quasi-isomorphism in $\mathcal B$
for each $L\in\operatorname{Ob}(\mathcal A)$.
\end{prop}

\begin{thm}\cite[Theorem I.2.9]{S08}
Let $\mathcal F:\mathcal A\to\mathcal B$ be a quasi-equivalence
of $\AI$-categories. Then $\mathcal F$ admits a quasi-inverse:
there is a quasi-equivalence
$\mathcal G:\mathcal B\to\mathcal A$
and $\AI$-natural isomorphisms
$
\mathcal F\comp\mathcal G\cong\id_{\mathcal A}
$
and
$
\mathcal G\comp\mathcal F\cong\id_{\mathcal B}.
$
\end{thm}

\begin{defn}
Let $\mathcal F$, $\mathcal G:\mathcal A\to\mathcal B$
be cohomologically unital $\AI$-functors with $\mathcal F_0=\mathcal G_0$.
An \textnormal{\textbf{$\AI$-homotopy}}
from $\mathcal F$ to $\mathcal G$
is a degree $0$ pre-natural transformation
$
\mathcal H
\in
\hom^{0}_{\AIFun(\mathcal A,\mathcal B)}
(\mathcal F,\mathcal G)
$
such that
$\mathcal H_0(L)=0$
for every
$L\in\operatorname{Ob}(\mathcal A)$
and
$$
\left(
\operatorm_1^{A_\infty\operatorname{-Fun}(\mathcal A,\mathcal B)}
(\mathcal H)
\right)_n
=
\mathcal F_n-\mathcal G_n
\quad\text{for }n\ge1.
$$
We say that $\mathcal F$ and $\mathcal G$ are
\textnormal{\textbf{$\AI$-homotopic}},
and write $\mathcal{F}\simeq \mathcal{G}$,
if there exists an $\AI$-homotopy from
$\mathcal F$ to $\mathcal G$.
\end{defn}

Note that $\AI$-homotopic functors induce the same cohomology functor:
$H^*(\mathcal F)=H^*(\mathcal G)$.
Indeed, for $n=1$, the homotopy equation reads
$$
\mathcal F_1(f)-\mathcal G_1(f)
=
\operatorm_1^{\mathcal B}(\mathcal H_1(f))
+
\mathcal H_1(\operatorm_1^{\mathcal A}(f)),
$$
which yields
$$
[\mathcal{F}_1(f)]=[\mathcal{G}_1(f)].
$$

\begin{defn}
Let
$\mathcal N$, $\mathcal N':\mathcal F\Rightarrow\mathcal G$
be $\AI$-natural transformations.
An \textnormal{\textbf{$\AI$-homotopy}}
from $\mathcal N$ to $\mathcal N'$
is a degree $-1$ pre-natural transformation
$
\mathcal K
\in
\hom^{-1}_{\AIFun(\mathcal A,\mathcal B)}
(\mathcal F,\mathcal G)
$
such that
$$
\operatorm_1^{\AIFun(\mathcal A,\mathcal B)}
(\mathcal K)
=
\mathcal N-\mathcal N'.
$$
We say that $\mathcal N$ and $\mathcal N'$ are
\textnormal{\textbf{$\AI$-homotopic}},
and write $\mathcal N\simeq\mathcal N'$,
if there exists an $\AI$-homotopy
from $\mathcal N$ to $\mathcal N'$.
\end{defn}

\begin{prop}\label{prop:HomotopicNaturallyIsomorphic}
Let $\mathcal F,\mathcal G:\mathcal A\to\mathcal B$ be
cohomologically unital
$\AI$-functors with $\mathcal F_0=\mathcal G_0$, and suppose
that $\mathcal B$ is strictly unital.
If $\mathcal H$ is an $\AI$-homotopy from $\mathcal F$ to
$\mathcal G$,
then
$$
\mathcal N_0(L):=e_{\mathcal F_0(L)},\qquad
\mathcal N_n:=\mathcal H_n\quad(n\ge1)
$$
defines an $\AI$-natural isomorphism
$\mathcal N:\mathcal F\to\mathcal G$.

\end{prop}

\begin{proof}
Let $\mathcal H$ be an $\AI$-homotopy from $\mathcal F$ to $\mathcal G$,
so that it satisfies
$\mathcal H_0(L)=0$
for every
$L\in\operatorname{Ob}(\mathcal A)$
and
\begin{equation}\label{eqn:m1(H)n}
\left(
\operatorm_1^{A_\infty\operatorname{-Fun}(\mathcal A,\mathcal B)}
(\mathcal H)
\right)_n
=
\mathcal F_n-\mathcal G_n
\quad\text{for }n\ge1.
\end{equation}
Note also that
\begin{equation}\label{eqn:m1(H)0}
\big(\operatorm_1^{\AIFun(\mathcal{A},\mathcal{B})}(\mathcal H)\big)_0(L)
=
\operatorm_1^{\mathcal{B}}(\mathcal{H}_0(L))
=
0.
\end{equation}

Let $\mathcal E$ be the degree $0$ pre-natural transformation
given by
$$
\mathcal E_0(L)=e_{\mathcal F_0(L)},\qquad
\mathcal E_n=0\quad(n\ge1).
$$
Using the strict unitality
of $\mathcal{B}$,
we have
\begin{equation}\label{eqn:m1(E)0}
\big(\operatorm_1^{\AIFun(\mathcal{A},\mathcal{B})}(\mathcal E)\big)_0(L)
=
\operatorm_1^{\mathcal{B}}(\mathcal{E}_0(L))
=
\operatorm_1^{\mathcal{B}}(e_{\mathcal{F}_0(L)})
=
0
\end{equation}
and
$$
\adjustbox{max width=\linewidth}{$\displaystyle
\begin{aligned}
\bigl(\operatorm_1^{\AIFun(\mathcal{A},\mathcal{B})}(\mathcal E)\bigr)_n(f_1,\ldots,f_n)
&=
\operatorm_2^{\mathcal B}
\bigl(e_{\mathcal F_0(L_0)},\mathcal G_n(f_1,\ldots,f_n)\bigr)
+
(-1)^{|f_1|+\cdots+|f_n|-n}
\operatorm_2^{\mathcal B}
\bigl(\mathcal F_n(f_1,\ldots,f_n),
e_{\mathcal F_0(L_n)}\bigr)
\\[2mm]
&
=\mathcal G_n(f_1,\ldots,f_n)
-\mathcal F_n(f_1,\ldots,f_n)
\quad\text{for }n\ge1,
\end{aligned}
$}
$$
implying that
\begin{equation}\label{eqn:m1(E)n}
\left(\operatorm_1^{\AIFun(\mathcal{A},\mathcal{B})}(\mathcal{E})\right)_n
=
\mathcal{G}_n - \mathcal{F}_n
\quad\text{for }n\ge1.
\end{equation}
Therefore,
$\mathcal{N}:=\mathcal{E}+\mathcal{H}$
satisfies
$\operatorm_1^{\AIFun(\mathcal{A},\mathcal{B})}(\mathcal{N})=0$
from (\ref{eqn:m1(H)n}), (\ref{eqn:m1(H)0}), (\ref{eqn:m1(E)0}), (\ref{eqn:m1(E)n}),
and
$\mathcal N_0(L)=e_{\mathcal F_0(L)}$,
implying that $\mathcal N$ is an $\AI$-natural isomorphism
by Proposition \ref{prop:NaturalIsomorphismObjectwiseIsomorphism}.
\end{proof}

\subsection{$\AI$-algebras}

\begin{defn}
An \textnormal{\textbf{$\AI$-algebra}} $A$ is an
$\AI$-category $\underline A$ with one object $*$,
whose endomorphism space is $A$.
Equivalently, $A$ is a $\mathbb Z$-graded
$\field$-vector space equipped with operations
$
\operatorm_n^A:A^{\otimes n}\rightarrow A
$
($n\ge1$)
of degree $2-n$, satisfying \eqref{eqn:AI-relation}.
We use the notions of strict and cohomological unitality
of $\underline A$ also for $A$.
\end{defn}

\begin{defn}\label{defn:AIHomomorphisms}
An \textnormal{\textbf{$\AI$-homomorphism}}
$\mathcal F:A\to B$ is an $\AI$-functor
$\underline A\to\underline B$.
Equivalently, since its map on objects is uniquely
determined, $\mathcal F$ consists of maps
$
\mathcal F_n:A^{\otimes n}\rightarrow B
$
($n\ge1$)
of degree $1-n$, satisfying
\eqref{eqn:AI-relationsFunctor}.

We call $\mathcal F$ strictly unital, cohomologically
unital, a quasi-isomorphism, a quasi-embedding, or a
quasi-equivalence if the corresponding $\AI$-functor has
that property. In particular, $\mathcal F$ is a
quasi-isomorphism if and only if
$
H^*(\mathcal F_1):H^*(A)\longrightarrow H^*(B)
$
is an isomorphism
of graded $\field$-algebras.

For $\AI$-homomorphisms $\mathcal F$, $\mathcal G:A\to B$,
we likewise use the notion of
\textnormal{\textbf{pre-natural transformation}}
of the corresponding functors
$\underline A\to\underline B$.
If $\mathcal F$ and $\mathcal G$ are cohomologically unital,
we also use the notions of
\textnormal{\textbf{$\AI$-natural transformation}},
\textnormal{\textbf{$\AI$-natural isomorphism}},
and
\textnormal{\textbf{$\AI$-homotopy}}
of the corresponding functors.
Equivalently, an $\AI$-homotopy from $\mathcal F$ to
$\mathcal G$ is a degree $0$ pre-natural transformation
$\mathcal H$ satisfying
$$
\mathcal H_0=0
\quad\text{and}\quad
\bigl(
\operatorm_1^{\AIFun(\underline A,\underline B)}
(\mathcal H)
\bigr)_n
=\mathcal F_n-\mathcal G_n
\quad(n\ge1).
$$
\end{defn}

Let $\mathcal{A}$ be an $\AI$-category.
For an object $L\in\Ob(\mathcal{A})$,
put
$
A_L
:=
\operatorname{end}_{\mathcal{A}}(L)=
\hom_{\mathcal A}(L,L).
$
The $\AI$-operations of $\mathcal A$ make $A_L$ an $\AI$-algebra.
The associated one-object category $\underline{A_L}$ is a
full subcategory of $\mathcal A$ on $L$.

For an $\AI$-functor
$\mathcal{F}:\mathcal{A}\rightarrow\mathcal{B}$,
consider an $\AI$-algebra
$
B_{\mathcal{F}_0(L)}:=
\hom_{\mathcal{B}}(\mathcal{F}_0(L),\mathcal{F}_0(L)).
$
Then $\mathcal{F}$
restricts to an $\AI$-homomorphism
$
\mathcal F|_L:A_L\rightarrow B_{\mathcal{F}_0(L)}
$
in an obvious way.

Note that if $\mathcal{F}$ is
strictly unital or cohomologically unital,
then
$\mathcal{F}|_L$ has the same property.
If $\mathcal{F}$ is a quasi-embedding
(in particular, if it is a quasi-isomorphism or a quasi-equivalence),
then $\mathcal{F}|_L$ is a quasi-isomorphism.

For two cohomologically unital $\AI$-functors
$\mathcal{F}$, $\mathcal{G}:\mathcal{A}\rightarrow\mathcal{B}$
such that
$\mathcal{F}_0(L)=\mathcal{G}_0(L)$,
an $\AI$-natural transformation
$\mathcal N:\mathcal F\Rightarrow\mathcal G$
restricts to
an $\AI$-natural transformation
$\mathcal{N}|_L:\mathcal{F}|_L\Rightarrow\mathcal{G}|_L$
in an obvious way.
An $\AI$-homotopy
$\mathcal{H}:\mathcal{F}\Rightarrow\mathcal{G}$
also restricts to
an $\AI$-homotopy
$\mathcal{H}|_L:\mathcal{F}|_L\Rightarrow\mathcal{G}|_L$.

\begin{prop}\label{prop:NaturallyIsomorphicHomotopic}
Let $A$ be an $\AI$-algebra and let $R$ be a unital
commutative $\field$-algebra, regarded as the
$\AI$-algebra concentrated in degree $0$.
Then
two cohomologically unital $\AI$-homomorphisms
$\mathcal F$, $\mathcal G:A\rightarrow R$
are $\AI$-naturally isomorphic
if and only if they are $\AI$-homotopic.
\end{prop}

\begin{proof}
($\Leftarrow$)
It follows directly from
Proposition \ref{prop:HomotopicNaturallyIsomorphic}.

\noindent
($\Rightarrow$)
Let $\mathcal{N}:\mathcal{F}\Rightarrow\mathcal{G}$
be an $\AI$-natural isomorphism
with
$\mathcal{N}_0=u\in R^{\times}$.
Thus
$\operatorm_1^{\AIFun(\underline{A},\underline{R})}(\mathcal{N})=0$.
Set $\widetilde{\mathcal N}_n:=u^{-1}\mathcal N_n$
for every $n\ge0$. Since $R$ is commutative and
has only the multiplication $\operatorm_2$,
the differential
$\operatorm_1^{\AIFun(\underline{A},\underline{R})}$
is $R$-linear.
Hence
$\widetilde{\mathcal N}$ is an $\AI$-natural
transformation and $\widetilde{\mathcal N}_0=1_R$.

Let $\mathcal E$ be the degree $0$ pre-natural
transformation with
$\mathcal E_0=1_R$ and $\mathcal E_n=0$ for $n\ge1$.
The calculation in
(\ref{eqn:m1(E)0}), (\ref{eqn:m1(E)n})
gives
$$
\bigl(\operatorm_1^{\AIFun(\underline{A},\underline{R})}(\mathcal E)\bigr)_0=0
\quad\text{and}\quad
\bigl(\operatorm_1^{\AIFun(\underline{A},\underline{R})}(\mathcal E)\bigr)_n
=\mathcal G_n-\mathcal F_n
\quad\text{for }n\ge1.
$$
Therefore $\mathcal H:=\widetilde{\mathcal N}-\mathcal E$
satisfies
$$
\mathcal H_0=0
\quad\text{and}\quad
\bigl(\operatorm_1(\mathcal H)\bigr)_n
=\mathcal F_n-\mathcal G_n
\quad\text{for }n\ge1,
$$
so it is an $\AI$-homotopy.
\end{proof}

\newpage

\section{Split-closure of \texorpdfstring{$\AI$}{A-infinity}-categories}
\label{sec:SplitClosureOfAICategories}

\subsection{Idempotent completion of ordinary categories}

\begin{defn}
Given an (ordinary) category $\bm{\mathcal{C}}$,
its \textnormal{\textbf{idempotent completion}}
$\bm{\Pi} \bm{\mathcal{C}}$
is a category defined as follows:
\begin{itemize}
\item
Its objects are
\textnormal{\textbf{idempotents}}
in $\bm{\mathcal{C}}$,
namely,
they are pairs
$(L,\bm{\varepsilon})$
of an object $L$ of $\bm{\mathcal{C}}$
and an endomorphism $\bm\varepsilon\in\End_{\bm{\mathcal{C}}}(L)$
satisfying
$\bm\varepsilon\comp \bm\varepsilon = \bm\varepsilon$.

\item
The morphism space between
$(L,\bm\varepsilon)$
and
$(L',\bm\varepsilon')$
is
$$
\Hom_{\bm{\Pi}\bm{\mathcal{C}}}\left((L,\bm\varepsilon),(L',\bm\varepsilon')\right)
:=
\bm\varepsilon\comp\Hom_{\bm{\mathcal{C}}}(L,L')\comp\bm\varepsilon'
\subseteq
\Hom_{\bm{\mathcal{C}}}(L,L').
$$

\item
The composition of two morphisms
$\bm\varepsilon\comp \bm f\comp \bm\varepsilon'
\in\Hom_{\bm{\Pi}\bm{\mathcal{C}}}\left((L,\bm\varepsilon),(L',\bm\varepsilon')\right)$
and
$\bm\varepsilon'\comp \bm g\comp \bm\varepsilon''
\in\Hom_{\bm{\Pi}\bm{\mathcal{C}}}\left((L',\bm\varepsilon'),(L'',\bm\varepsilon'')\right)$
is given by
$$
(\bm\varepsilon\comp \bm f\comp \bm\varepsilon')
\comp
(\bm\varepsilon'\comp \bm g\comp \bm\varepsilon'')
:=
\bm\varepsilon \comp\bm f \comp\bm\varepsilon'\comp\bm g \comp \bm\varepsilon''
\in
\Hom_{\bm{\Pi}\bm{\mathcal{C}}}\left((L,\bm\varepsilon),(L'',\bm\varepsilon'')\right).
$$

\item
For each object $(L,\bm\varepsilon)$,
the identity morphism is
$
\bm\varepsilon=\bm\varepsilon \comp\bm e_{L} \comp \bm\varepsilon
\in
\End_{\bm{\Pi}\bm{\mathcal{C}}}\left((L,\bm\varepsilon)\right),
$
where
$e_L\in\End_{\bm{\mathcal{C}}}(L)$
is the identity morphism for $L$ in $\bm{\mathcal{C}}$.

\end{itemize}
\end{defn}

Note that there is a fully faithful functor
$\bm\imath:\bm{\mathcal{C}}\hookrightarrow\bm{\Pi}\bm{\mathcal{C}}$
sending each object $L$ of $\bm{\mathcal{C}}$
to the idempotent
$(L,\bm{e}_L)$,
and each morphism
$\bm f\in\hom_{\bm{\mathcal{C}}}(L,L')$
in $\bm{\mathcal{C}}$
to the morphism
$
\bm f = \bm e_L\comp \bm f\comp\bm e_{L'}
\in
\Hom_{\bm{\Pi}\bm{\mathcal{C}}}\left((L,\bm e_L),(L',\bm e_{L'})\right)
$
in $\bm{\Pi}\bm{\mathcal{C}}$.

\begin{defn}
A category $\bm{\mathcal{C}}$ is said to be \textnormal{\textbf{idempotent-complete}}
if the embedding
$\bm{\imath}:\bm{\mathcal{C}}\hookrightarrow\bm{\Pi}\bm{\mathcal{C}}$
is an equivalence of categories.
\end{defn}

\begin{lemma}\label{lem:IdempotentsIsomorphicCondition}
Two objects $(L,\bm\varepsilon)$ and $(L',\bm\varepsilon')$
in $\bm{\Pi}\bm{\mathcal{C}}$ are isomorphic to each other
if and only if
there are morphisms
$\bm\alpha\in \Hom_{\bm{\mathcal{C}}}(L,L')$
and
$\bm\beta\in \Hom_{\bm{\mathcal{C}}}(L',L)$
satisfying
$\bm\alpha\comp\bm\beta=\bm\varepsilon$
and
$\bm\beta\comp\bm\alpha=\bm\varepsilon'$.
\end{lemma}

\begin{defn}\label{defn:IdempotentCompletionFunctor}
A functor
$\bm{\mathcal{F}}:\bm{\mathcal{C}}\rightarrow\bm{\mathcal{D}}$
between two ordinary categories
induces a functor
$
\bm{\Pi}\bm{\mathcal{F}}:\bm{\Pi}\bm{\mathcal{C}}\rightarrow\bm{\Pi}\bm{\mathcal{D}}
$
between their idempotent completions
as follows:
\begin{itemize}
\item
An object $(L,\bm\varepsilon)$ in $\bm{\Pi}\bm{\mathcal{C}}$
is mapped
to an object $(\bm{\mathcal{F}}(L),\bm{\mathcal{F}}(\bm\varepsilon))$ in $\bm{\Pi}\bm{\mathcal{D}}$.

\item
A morphism
$\bm\varepsilon\comp\bm f\comp \bm\varepsilon'
\in\Hom_{\bm{\Pi}\bm{\mathcal{C}}}\left((L,\bm\varepsilon),(L',\bm\varepsilon')\right)$
in $\bm{\Pi}\bm{\mathcal{C}}$
is mapped
to a morphism
$
\bm{\mathcal{F}}(\bm\varepsilon)\comp\bm{\mathcal{F}}(\bm f)\comp\bm{\mathcal{F}}(\bm\varepsilon')
\in
\Hom_{\bm{\Pi}\bm{\mathcal{D}}}\left((\bm{\mathcal{F}}(L),\bm{\mathcal{F}}(\bm\varepsilon)),(\bm{\mathcal{F}}(L'),\bm{\mathcal{F}}(\bm\varepsilon'))\right)
$
in $\bm{\Pi}\bm{\mathcal{D}}$.
\end{itemize}

\end{defn}

\begin{remark}\label{rmk:IdempotentCompleted}
(1)
It is obvious that
if $\bm{\mathcal{F}}$ is faithful (resp. full),
then $\bm{\Pi}\bm{\mathcal{F}}$ is also faithful (resp. full).
It is also easy to check that
if $\bm{\mathcal{F}}$ is an equivalence of categories,
then so is $\bm{\Pi}\bm{\mathcal{F}}$.
Note that,
however,
$\bm{\mathcal{F}}$ being only essentially surjective
doesn't implies that $\bm{\Pi}\bm{\mathcal{F}}$ is also essentially surjective.

\noindent
(2)
If $\bm{\mathcal{C}}\simeq\bm{\mathcal{D}}$ are equivalent categories
and $\bm{\mathcal{C}}$ is idempotent-complete,
then so is $\bm{\mathcal{D}}$.

\noindent
(3)
The functor
$\bm{\Pi}\imath:\bm{\Pi}\bm{\mathcal{C}}\hookrightarrow\bm{\Pi}\bm{\Pi}\bm{\mathcal{C}}$
is essentially surjective,
and therefore is an equivalence of categories.
\end{remark}

\begin{defn}
A natural transform
$\bm{\mathcal{N}}:\bm{\mathcal{F}}\Rightarrow\bm{\mathcal{G}}$
between two functors
$\bm{\mathcal{F}},\bm{\mathcal{G}}:\bm{\mathcal{C}}\rightarrow\bm{\mathcal{D}}$
induces a natural transform
$\bm{\Pi}\bm{\mathcal{N}}:\bm{\Pi}\bm{\mathcal{F}}\Rightarrow\bm{\Pi}\bm{\mathcal{G}}$
between their induced functors
$\bm{\Pi}\bm{\mathcal{F}},\bm{\Pi}\bm{\mathcal{G}}:\bm{\Pi}\bm{\mathcal{C}}\rightarrow\bm{\Pi}\bm{\mathcal{D}}$
as follows:
\begin{itemize}
\item
It associates each object $(L,\bm\varepsilon)$ in $\bm{\Pi}\bm{\mathcal{C}}$
a morphism in $\bm{\Pi}\bm{\mathcal{D}}$
given by
$$
(\bm{\Pi}\bm{\mathcal{N}}){(L,\bm\varepsilon)}
:=
\bm{\mathcal{F}}(\bm\varepsilon)\comp\bm{\mathcal{N}}(L)\comp\bm{\mathcal{G}}(\bm\varepsilon)
\in
\Hom_{\bm{\Pi}\bm{\mathcal{D}}}\left((\bm{\mathcal{F}}(L),\bm{\mathcal{F}}(\bm\varepsilon)),(\bm{\mathcal{G}}(L),\bm{\mathcal{G}}(\bm\varepsilon))\right),
$$
from $(\bm{\Pi}\bm{\mathcal{F}})(L,\bm\varepsilon)$
to $(\bm{\Pi}\bm{\mathcal{G}})(L,\bm\varepsilon)$,
where
$
\bm{\mathcal{N}}(L)\in\Hom_{\bm{\mathcal{D}}}(\bm{\mathcal{F}}(L),\bm{\mathcal{G}}(L))
$
is a morphism in $\bm{\mathcal{D}}$ associated to $L$ by $\bm{\mathcal{N}}$.

\end{itemize}

Note that if $\bm{\mathcal{N}}$ is a natural isomorphism,
then so is $\bm{\Pi}\bm{\mathcal{N}}$.
\end{defn}

\subsection{Split-closure of $\AI$-categories}

We follow \cite[\S I.4]{S08} in the following subsections.

\begin{defn}\label{defn:IdempotentUpToHomotopy}
Let $\mathcal{A}$ be an $\AI$-category.
An \textnormal{\textbf{idempotent up to homotopy}}
in $\mathcal{A}$
is a pair
$\left(L,\varepsilon\right)$
of an object $L$ of $\mathcal{A}$
and a sequence
$\varepsilon:=(\varepsilon^{-i})_{i\ge 0}$
of endomorphisms
$\varepsilon^{-i}\in \operatorname{end}_{\mathcal{A}}^{-i}(L)$
satisfying
\begin{equation}\label{eqn:IdempotentHomotopyEquation}
\sum_{1\le k\le n}
\sum_{1\le i_1 <\cdots<i_k=n}
\operatorm_k(\varepsilon^{1-i_1},\varepsilon^{1-i_2+i_1},\dots,\varepsilon^{1-n+i_{k-1}})
=
\begin{cases}
\varepsilon^{2-n}
&
\textnormal{if $n$ is even},
\\
0
&
\textnormal{if $n$ is odd}
\end{cases}
\end{equation}
for each $n\in\mathbb{Z}_{\ge1}$.
We also say that $\varepsilon$ is an
\emph{idempotent up to homotopy}
of $L$ in $\mathcal{A}$.

If $\mathcal{A}$ is strictly unital,
we write
it
in a matrix form
$$
\tilde{\varepsilon}
:=
\left(\tilde{\varepsilon}_{ij}\in\operatorname{end}_{\mathcal{A}}^{1+i-j}(L)\right)_{1\le i<j<\infty}
=
\begin{psmallmatrix}
0 & \varepsilon^0 - e_L & \varepsilon^{-1} & \varepsilon^{-2} & \varepsilon^{-3} & \cdots
\\[2mm]
0 & 0 & \varepsilon^0 & \varepsilon^{-1} & \varepsilon^{-2} & \cdots
\\[2mm]
0 & 0 & 0 & \varepsilon^0 - e_L & \varepsilon^{-1} & \cdots
\\[2mm]
0 & 0 & 0 & 0 & \varepsilon^0 & \cdots
\\[2mm]
0 & 0 & 0 & 0 & 0 & \cdots
\\[0mm]
\scalebox{0.7}{$\vdots$} & \scalebox{0.7}{$\vdots$} & \scalebox{0.7}{$\vdots$} & \scalebox{0.7}{$\vdots$} & \scalebox{0.7}{$\vdots$} & \scalebox{0.7}{$\ddots$}
\end{psmallmatrix}
\in
\prod_{i=1}^{\infty}
\prod_{j=1}^{\infty}
\operatorname{end}_{\mathcal{A}}^{1+i-j}(L),
$$
where
$e_L$ is the strict unit for $L$ in $\mathcal{A}$,
and
$$
\tilde{\varepsilon}_{ij}
=
\begin{cases}
\varepsilon^0 & \textnormal{if $j=i+1$ is odd},
\\
\varepsilon^0 - e_L & \textnormal{if $j=i+1$ is even},
\\
\varepsilon^{1-j+i} & \textnormal{if $j>i+1$},
\\
0 & \textnormal{otherwise}.
\end{cases}
$$
Then the equation (\ref{eqn:IdempotentHomotopyEquation})
is equivalent to the \textnormal{Maurer-Cartan equation}
$$
\operatorm_0^{\tilde{\varepsilon}}(L)
:=
\sum_{n=1}^{\infty}
\operatorm_n(\tilde{\varepsilon},\dots,\tilde{\varepsilon})
=
0,
$$
where $\operatorm_n(\tilde{\varepsilon},\dots,\tilde{\varepsilon})$
is a $\mathbb{Z}_{\ge1}\times \mathbb{Z}_{\ge1}$-matrix
whose $(i,j)$-entry is given by
\begin{equation}\label{eqn:MaurerCartanComponents}
(\operatorm_n(\tilde{\varepsilon},\dots,\tilde{\varepsilon}))_{ij}
:=
\sum_{i<i_1<\dots<i_{n-1}<j}
\operatorm_n(\tilde{\varepsilon}_{ii_1},\tilde{\varepsilon}_{i_1i_2},\dots,\tilde{\varepsilon}_{i_{n-1}j})
\in
\operatorname{end}_{\mathcal{A}}^{2+i-j}(L).
\end{equation}
\end{defn}

Note that an idempotent up to homotopy
$(L,\varepsilon=(\varepsilon^{-i})_{i\ge0})$
in $\mathcal{A}$
induces an idempotent
$(L,[\varepsilon^0])$
in $H^0(\mathcal{A})$.
Conversely,
any idempotent in $H^0(\mathcal{A})$ arises in this way:

\begin{lemma}[\cite{S08} Lemma I.4.2]\label{lem:HomotopyUpToHomotopyExistence}
For any idempotent $(L,\bm\varepsilon)$ in $H^0(\mathcal{A})$,
there is an idempotent up to homotopy $(L,\varepsilon=(\varepsilon^{-i})_{i\ge 0})$ in $\mathcal{A}$
such that $[\varepsilon^0]=\bm\varepsilon$.
\end{lemma}

\begin{defn}\label{defn:SplitClosure}
Given a strictly unital $\AI$-category $\mathcal{A}$,
we define its
\textnormal{\textbf{split-closure}}
$\Pi\mathcal{A}$
as an $\AI$-category in the following way:
\begin{itemize}
\item
Its objects are the idempotents up to homotopy $(L,\varepsilon)$ in $\mathcal{A}$.

\item
A morphism between
$(L,\varepsilon)$
and
$(L',\varepsilon')$
of degree $\bullet\in\mathbb{Z}$
is given by a collection of morphisms
$
g:=\left(g_{ij}\in\hom_{\mathcal{A}}^{\bullet+i-j}(L,L')\right)_{1\le i,j<\infty}
$
that is \textnormal{essentially upper triangular},
in the sense that there exists some $N\in\mathbb{Z}_{\ge1}$
(depending on $g$)
such that $g_{ij}=0$ if $j<i-N$\footnote{
In short,
we write
$g_{ij}=0$ if $j\ll i$.
}.
That is,
$$
\adjustbox{max width=\linewidth}{$\displaystyle
\hom_{\Pi\mathcal{A}}^{\bullet}
\left(
(L,\varepsilon),(L',\varepsilon')
\right)
:=
\left\{
\left.
g=\left(g_{ij}\in\hom_{\mathcal{A}}^{\bullet+i-j}(L,L')\right)_{1\le i,j<\infty}
\right|
{}^\exists \ N\in\mathbb{Z}_{\ge1}
\textnormal{ such that }
g_{ij}=0
\textnormal{ if }
j<i-N
\right\}
$}
$$
$$
\subseteq
\prod_{i=1}^{\infty}
\prod_{j=1}^{\infty}
\hom_{\mathcal{A}}^{\bullet+i-j}(L,L').
$$

\item
The $\AI$-operations
$\left(\operatorm_k^{\Pi\mathcal{A}}\right)_{k\ge1}$
are defined as
$$
\hspace{-10mm}
\operatorm_k^{\Pi\mathcal{A}}
:
\hom_{\Pi\mathcal{A}}\left(\left(L_0,\varepsilon_0\right),\left(L_1,\varepsilon_1\right)\right)
\otimes
\cdots
\otimes
\hom_{\Pi\mathcal{A}}\left(\left(L_{k-1},\varepsilon_{k-1}\right),\left(L_k,\varepsilon_{k}\right)\right)
\rightarrow
\hom_{\Pi\mathcal{A}}\left(\left(L_0,\varepsilon_{0}\right),\left(L_k,\varepsilon_{k}\right)\right),
$$
$$
\adjustbox{max width=\linewidth}{$\displaystyle
\hspace{-10mm}
\displaystyle
g_1\otimes\cdots\otimes g_k
\mapsto
\operatorm_k^{\widetilde{\varepsilon_{0}},\dots,\widetilde{\varepsilon_{k}}}\left(g_1,\dots,g_k\right)
:=
\sum_{
m_0,\dots,m_k\ge0
}
\operatorm_{k+m_0+\cdots+m_k}^{\mathcal{A}[\mathbb{Z}]}
\big(
\underbrace{
\widetilde{\varepsilon_{0}},\dots,\widetilde{\varepsilon_{0}}
}_{m_0
},
g_1,
\underbrace{
\widetilde{\varepsilon_{1}},\dots,\widetilde{\varepsilon_{1}}
}_{m_1
},
g_2,
\dots,
g_k,
\underbrace{
\widetilde{\varepsilon_{k}},\dots,\widetilde{\varepsilon_{k}}
}_{m_k
}
\big)
$}
$$
for
$
g_i
\in
\hom_{\Pi\mathcal{A}}
\left(
\left(L_{i-1},\varepsilon_{i-1}\right),
\left(L_i,\varepsilon_{i}\right)
\right)
$
($i\in\left\{1,\dots,k\right\}$),
where
$$
\left(\operatorm_n^{\mathcal{A}[\mathbb{Z}]}(h_1,\dots,h_n)\right)_{ij}
:=
(-1)^{i-1}
\sum_{i_1,\dots,i_{n-1}\ge1}
\operatorm_n^{\mathcal{A}}
((h_1)_{ii_1}, (h_2)_{i_1i_2}, \dots, (h_n)_{i_{n-1}j}).
$$

\end{itemize}
\end{defn}

Note that there is a strict $\AI$-functor
$\imath:\mathcal{A}\hookrightarrow\Pi\mathcal{A}$
of $\AI$-categories mapping each object $L$ of $\mathcal{A}$
to the idempotent up to homotopy
$(L,\imath(e_L):=(e_L,0,\dots))$,
and each morphism
$f\in\hom_{\mathcal{A}}(L,L')$
in $\mathcal{A}$
to the morphism
$$
\adjustbox{max width=\linewidth}{$\displaystyle
\triangle(f)
:=
\left(f_{ij}\in\hom_{\mathcal{A}}(L,L')\right)_{1\le i,j<\infty}
=
\begin{psmallmatrix}
f & 0 & 0 & 0 & 0 & \cdots
\\[2mm]
0 & (-1)^{|f|-1}f & 0 & 0 & 0 & \cdots
\\[2mm]
0 & 0 & f & 0 & 0 & \cdots
\\[2mm]
0 & 0 & 0 & (-1)^{|f|-1}f & 0 & \cdots
\\[2mm]
0 & 0 & 0 & 0 & f & \cdots
\\[0mm]
\scalebox{0.7}{$\vdots$} & \scalebox{0.7}{$\vdots$} & \scalebox{0.7}{$\vdots$} & \scalebox{0.7}{$\vdots$} & \scalebox{0.7}{$\vdots$} & \scalebox{0.7}{$\ddots$}
\end{psmallmatrix}
\in
\hom_{\Pi\mathcal{A}}\left((L,\imath(e_L)),(L',\imath(e_{L'}))\right)
$}
$$
in $\Pi\mathcal{A}$,
where
$$
f_{ij}
=
\begin{cases}
f & \textnormal{if $i=j$ is odd},
\\
(-1)^{|f|-1}f & \textnormal{if $i=j$ is even},
\\
0 & \textnormal{if $i\ne j$}.
\end{cases}
$$

\begin{lemma}\label{lem:Diagonalization}
For any
$g\in\hom_{\Pi\mathcal{A}}((L,\imath(e_L)),(L',\imath(e_{L'})))$
satisfying
$\operatorm_1^{\Pi\mathcal{A}}(g)=0$,
there is
$
h
\in
\hom_{\Pi\mathcal{A}}((L,\imath(e_L)),(L',\imath(e_{L'})))
$
such that
$$
g
=
\triangle(g_{11})
+
\operatorm_1^{\Pi\mathcal{A}}(h).
$$
\end{lemma}
\begin{proof}
For any
$g\in\hom_{\Pi\mathcal{A}}^{|g|}((L,\imath(e_L)),(L',\imath(e_{L'})))$,
straightforward computations yields the following,
proving the lemma:
$$
\adjustbox{max width=\linewidth}{$\displaystyle
\operatorm_1^{\Pi\mathcal{A}}(g)
=
\begin{psmallmatrix}
\operatorm_1^{\mathcal{A}}(g_{11}) & \operatorm_1^{\mathcal{A}}(g_{12}) & \operatorm_1^{\mathcal{A}}(g_{13}) + (-1)^{|g|-1}g_{12} & \operatorm_1^{\mathcal{A}}(g_{14}) & \operatorm_1^{\mathcal{A}}(g_{15}) + (-1)^{|g|-3}g_{14} & \cdots
\\[2mm]
-\operatorm_1^{\mathcal{A}}(g_{21}) - g_{31} & -\operatorm_1^{\mathcal{A}}(g_{22}) - g_{32} & -\operatorm_1^{\mathcal{A}}(g_{23}) - g_{33} - (-1)^{|g|}g_{22} & -\operatorm_1^{\mathcal{A}}(g_{24}) - g_{34} & -\operatorm_1^{\mathcal{A}}(g_{25}) - g_{35} - (-1)^{|g|-2}g_{24} & \cdots
\\[2mm]
\operatorm_1^{\mathcal{A}}(g_{31}) & \operatorm_1^{\mathcal{A}}(g_{32}) & \operatorm_1^{\mathcal{A}}(g_{33}) + (-1)^{|g|+1}g_{32} & \operatorm_1^{\mathcal{A}}(g_{34}) & \operatorm_1^{\mathcal{A}}(g_{35}) + (-1)^{|g|-1}g_{34} & \cdots
\\[2mm]
-\operatorm_1^{\mathcal{A}}(g_{41}) - g_{51} & -\operatorm_1^{\mathcal{A}}(g_{42}) - g_{52} & -\operatorm_1^{\mathcal{A}}(g_{43}) - g_{53} - (-1)^{|g|+2}g_{42} & -\operatorm_1^{\mathcal{A}}(g_{44}) - g_{54} & -\operatorm_1^{\mathcal{A}}(g_{45}) - g_{55} - (-1)^{|g|}g_{44} & \cdots
\\[2mm]
\operatorm_1^{\mathcal{A}}(g_{51}) & \operatorm_1^{\mathcal{A}}(g_{52}) & \operatorm_1^{\mathcal{A}}(g_{53}) + (-1)^{|g|+3}g_{52} & \operatorm_1^{\mathcal{A}}(g_{54}) & \operatorm_1^{\mathcal{A}}(g_{55}) + (-1)^{|g|+1}g_{54} & \cdots
\\[0mm]
\scalebox{0.7}{$\vdots$} & \scalebox{0.7}{$\vdots$} & \scalebox{0.7}{$\vdots$} & \scalebox{0.7}{$\vdots$} & \scalebox{0.7}{$\vdots$} & \scalebox{0.7}{$\ddots$}
\end{psmallmatrix}
$}
$$
$$
\adjustbox{max width=\linewidth}{$\displaystyle
h
:=
\begin{psmallmatrix}
0 & (-1)^{|g|}g_{13} & 0 & (-1)^{|g|}g_{15} & 0 & \cdots
\\[2mm]
0 & (-1)^{|g|}g_{23} & 0 & (-1)^{|g|}g_{25} & 0 & \cdots
\\[2mm]
-g_{21} & (-1)^{|g|}(g_{33}-g_{11}) & 0 & (-1)^{|g|}g_{35} & 0 & \cdots
\\[2mm]
0 & (-1)^{|g|}g_{43} & 0 & (-1)^{|g|}g_{45} & 0 & \cdots
\\[2mm]
-g_{41} & (-1)^{|g|}g_{53} & 0 & (-1)^{|g|}(g_{55}-g_{11}) & 0 & \cdots
\\[0mm]
\scalebox{0.7}{$\vdots$} & \scalebox{0.7}{$\vdots$} & \scalebox{0.7}{$\vdots$} & \scalebox{0.7}{$\vdots$} & \scalebox{0.7}{$\vdots$} & \scalebox{0.7}{$\ddots$}
\end{psmallmatrix}
\ \Rightarrow\
\operatorm_1^{\Pi\mathcal{A}}(h)
=
\begin{psmallmatrix}
0 & g_{12} & g_{13} & g_{14} & g_{15} & \cdots
\\[2mm]
g_{21} & g_{22} + (-1)^{|g|}g_{11} & g_{23} & g_{24} & g_{25} & \cdots
\\[2mm]
g_{31} & g_{32} & g_{33} - g_{11} & g_{34} & g_{35} & \cdots
\\[2mm]
g_{41} & g_{42} & g_{43} & g_{44} + (-1)^{|g|}g_{11} & g_{45} & \cdots
\\[2mm]
g_{51} & g_{52} & g_{53} & g_{54} & g_{55} - g_{11} & \cdots
\\[0mm]
\scalebox{0.7}{$\vdots$} & \scalebox{0.7}{$\vdots$} & \scalebox{0.7}{$\vdots$} & \scalebox{0.7}{$\vdots$} & \scalebox{0.7}{$\vdots$} & \scalebox{0.7}{$\ddots$}
\end{psmallmatrix}
$}
$$
\end{proof}

\begin{cor}\label{cor:SplitClosureEmbedding}
The strict $\AI$-functor $\imath:\mathcal{A}\hookrightarrow\Pi\mathcal{A}$
is cohomologically fully faithful.
\end{cor}
\begin{proof}
The fact that $\imath$ is cohomologically full follows immediately from
Lemma \ref{lem:Diagonalization}.

\thinmuskip=2mu \medmuskip=3mu plus 2mu minus 3mu \thickmuskip=4mu plus 3mu minus 3mu
To see that $\imath$ is cohomologically faithful,
assume that $f\in\hom_{\mathcal{A}}(L,L')$
satisfies
$
[\triangle(f)]=0\in \Hom_{H^0(\Pi\mathcal{A})}
((L,\imath(e_L)),(L',\imath(e_{L'}))).
$
Then
$\triangle(f)=\operatorm_1^{\Pi(\mathcal{A})}(g)$
for some
$g\in\hom_{\Pi\mathcal{A}}((L,\imath(e_L)),(L',\imath(e_{L'})))$.
Comparing the $(1,1)$-entries,
we have
$f=\operatorm_1^{\mathcal{A}}(g_{11})$,
resulting in
$[f]=0\in\Hom_{H^0(\mathcal{A})}(L,L')$.
\end{proof}

Note that
each object $(L,\varepsilon)$ in $\Pi\mathcal{A}$
has a strict unit given by
$\triangle(e_L)$.
This makes
$\Pi\mathcal{A}$
into a strictly unital $\AI$-category,
and
$\imath:\mathcal{A}\hookrightarrow\Pi\mathcal{A}$
a strictly unital $\AI$-functor.

\subsection{Equivalence of $H^0(\Pi\mathcal{A})$ and $\bm{\Pi} H^0(\mathcal{A})$}

From the quasi-embedding of $\AI$-categories
$$
\imath_{\mathcal{A}}:\mathcal{A}\hookrightarrow\Pi\mathcal{A},
\quad
L\mapsto (L,\imath(e_L)),
\quad
f\mapsto \triangle(f),
$$
we have an embedding of ordinary categories
$$
H^0(\imath_{\mathcal{A}}):H^0(\mathcal{A})\hookrightarrow H^0(\Pi\mathcal{A}),
\quad
L\mapsto (L,\imath(e_L)),
\quad
[f]\mapsto[\triangle(f)]
$$
By Definition \ref{defn:IdempotentCompletionFunctor},
this induces an embedding
$$
\adjustbox{max width=\linewidth}{$\displaystyle
\bm{\Pi} H^0(\imath_{\mathcal{A}}):\bm{\Pi} H^0(\mathcal{A})\hookrightarrow \bm{\Pi} H^0(\Pi\mathcal{A}),
\quad
(L,[\varepsilon^0])\mapsto
\left((L,\imath(e_L)),[\triangle(\varepsilon^0)]\right),
\quad
[\varepsilon^0]\comp[f]\comp[\varepsilon'^0]
\mapsto
[\triangle(\varepsilon^0)]\comp[\triangle(f)]\comp[\triangle(\varepsilon'^0)].
$}
$$

On the other hand,
there is another embedding
$$
\bm{\imath}_{H^0(\Pi\mathcal{A})}:
H^0(\Pi\mathcal{A})
\hookrightarrow
\bm{\Pi} H^0(\Pi\mathcal{A}),
\quad
(L,\varepsilon)
\mapsto
\left((L,\varepsilon),[\triangle(e_L)]\right),
\quad
[g]
\mapsto
[\triangle(e_L)]\comp[g]\comp[\triangle(e_{L'})].
$$

\begin{lemma}\label{lem:EssentialImagesCoincide}
The essential images of two embeddings
$$
\bm{\Pi} H^0(\imath_{\mathcal{A}}):\bm{\Pi} H^0(\mathcal{A})\hookrightarrow \bm{\Pi} H^0(\Pi\mathcal{A})
\quad\text{and}\quad
\bm{\imath}_{H^0(\Pi\mathcal{A})}:
H^0(\Pi\mathcal{A})
\hookrightarrow
\bm{\Pi} H^0(\Pi\mathcal{A})
$$
in
$\bm{\Pi} H^0(\Pi\mathcal{A})$
coincide.
\end{lemma}
\begin{proof}
For any object $(L,[\varepsilon^0])$ in $\bm{\Pi} H^0(\mathcal{A})$,
by Lemma \ref{lem:HomotopyUpToHomotopyExistence},
there is an object $(L,\varepsilon=(\varepsilon^{-i})_{i\ge0})$ in $H^0(\Pi\mathcal{A})$,
and vice versa.
Thus,
it suffices to show that there is an isomorphism in $\bm{\Pi} H^0(\Pi\mathcal{A})$
$$
((L,\imath(e_L)),[\triangle(\varepsilon^0)])
\cong
((L,\varepsilon),[\triangle(e_L)]),
$$
or equivalently
(by Lemma \ref{lem:IdempotentsIsomorphicCondition}),
there are morphisms
$[\alpha]\in \Hom_{H^0(\Pi\mathcal{A})}\left((L,\imath(e_L)),(L,\varepsilon)\right)$
and
$[\beta]\in \Hom_{H^0(\Pi\mathcal{A})}\left((L,\varepsilon),(L,\imath(e_L))\right)$
satisfying
\begin{equation}\label{eqn:IsomorphismsInHomotopyCategoryOfIdempotents}
[\alpha]\comp[\beta]=[\triangle(\varepsilon^0)]
\quad\textnormal{and}\quad
[\beta]\comp[\alpha]=[\triangle(e_L)].
\end{equation}

We define morphisms $\alpha,\beta,\gamma,\delta$ in $\Pi\mathcal{A}$
as follows:
$$
\begin{tikzcd}[arrow style=tikz,>=stealth,row sep=2.5em,column sep=3.5em]
(L,\imath(e_L))
  \arrow[r, shift left, "\alpha"]
  \arrow[loop left, <-, "\gamma"]
&
(L,\varepsilon)
  \arrow[l, shift left, "\beta"]
  \arrow[loop right, <-, "\delta"]
\end{tikzcd}
$$
\begin{equation}\label{eqn:AlphaBetaGammaDelta}
\adjustbox{max width=\dimexpr\linewidth-3.4em\relax}{$\displaystyle
\alpha
:=
\begin{psmallmatrix}
\varepsilon^0 & \varepsilon^{-1} & \varepsilon^{-2} & \varepsilon^{-3} & \varepsilon^{-4} & \cdots
\\[2mm]
0 & 0 & 0 & 0 & 0 & \cdots
\\[2mm]
0 & 0 & 0 & 0 & 0 & \cdots
\\[2mm]
0 & 0 & 0 & 0 & 0 & \cdots
\\[2mm]
0 & 0 & 0 & 0 & 0 & \cdots
\\[0mm]
\scalebox{0.7}{$\vdots$} & \scalebox{0.7}{$\vdots$} & \scalebox{0.7}{$\vdots$} & \scalebox{0.7}{$\vdots$} & \scalebox{0.7}{$\vdots$} & \scalebox{0.7}{$\ddots$}
\end{psmallmatrix},
~
\beta
:=
\begin{psmallmatrix}
e_L & 0 & 0 & 0 & 0 & \cdots
\\[1.5mm]
0 & 0 & 0 & 0 & 0 & \cdots
\\[2mm]
0 & 0 & 0 & 0 & 0 & \cdots
\\[2mm]
0 & 0 & 0 & 0 & 0 & \cdots
\\[2mm]
0 & 0 & 0 & 0 & 0 & \cdots
\\[0mm]
\scalebox{0.7}{$\vdots$} & \scalebox{0.7}{$\vdots$} & \scalebox{0.7}{$\vdots$} & \scalebox{0.7}{$\vdots$} & \scalebox{0.7}{$\vdots$} & \scalebox{0.7}{$\ddots$}
\end{psmallmatrix},
~\gamma
:=
\begin{psmallmatrix}
0 & 0 & 0 & 0 & 0 & \cdots
\\[2mm]
\varepsilon^0 & 0 & 0 & 0 & 0 & \cdots
\\[2mm]
0 & -\varepsilon^0 & 0 & 0 & 0 & \cdots
\\[2mm]
0 & 0 & \varepsilon^0 & 0 & 0 & \cdots
\\[2mm]
0 & 0 & 0 & -\varepsilon^0 & 0 & \cdots
\\[0mm]
\scalebox{0.7}{$\vdots$} & \scalebox{0.7}{$\vdots$} & \scalebox{0.7}{$\vdots$} & \scalebox{0.7}{$\vdots$} & \scalebox{0.7}{$\vdots$} & \scalebox{0.7}{$\ddots$}
\end{psmallmatrix},
~\delta
:=
\begin{psmallmatrix}
0 & 0 & 0 & 0 & 0 & \cdots
\\[2mm]
e_L & 0 & 0 & 0 & 0 & \cdots
\\[2mm]
0 & -e_L & 0 & 0 & 0 & \cdots
\\[2mm]
0 & 0 & e_L & 0 & 0 & \cdots
\\[2mm]
0 & 0 & 0 & -e_L & 0 & \cdots
\\[0mm]
\scalebox{0.7}{$\vdots$} & \scalebox{0.7}{$\vdots$} & \scalebox{0.7}{$\vdots$} & \scalebox{0.7}{$\vdots$} & \scalebox{0.7}{$\vdots$} & \scalebox{0.7}{$\ddots$}
\end{psmallmatrix}.
$}
\end{equation}

\noindent
It is straightforward to check the following identities:
$$
\operatorm_1^{\Pi\mathcal{A}}(\alpha)=0,
\quad
\operatorm_1^{\Pi\mathcal{A}}(\beta)=0,
\quad
\operatorm_2^{\Pi\mathcal{A}}(\alpha,\beta)
=
\triangle(\varepsilon^0)
+
\operatorm_1^{\Pi\mathcal{A}}(\gamma),
\quad
\operatorm_2^{\Pi\mathcal{A}}(\beta,\alpha)
=
\triangle(e_L)
+
\operatorm_1^{\Pi\mathcal{A}}(\delta),
$$
which implies (\ref{eqn:IsomorphismsInHomotopyCategoryOfIdempotents})
in the homotopy category $H^0(\Pi\mathcal{A})$.
\end{proof}

Lemma \ref{lem:EssentialImagesCoincide}
implies an equivalence of
two categories
$\bm{\Pi} H^0(\mathcal{A})$
and
$H^0(\Pi\mathcal{A}).$
This implies,
in particular,
that
$H^0(\Pi\mathcal{A})$
is idempotent-complete
(Remark \ref{rmk:IdempotentCompleted}.(2)).
Therefore,
the embedding
$
\bm{\imath}_{H^0(\Pi\mathcal{A})}:
H^0(\Pi\mathcal{A})
\hookrightarrow
\bm{\Pi} H^0(\Pi\mathcal{A})
$
is indeed an equivalence of categories.
It follows that
the other embedding
$
\bm{\Pi} H^0(\imath_{\mathcal{A}}):\bm{\Pi} H^0(\mathcal{A})\hookrightarrow \bm{\Pi} H^0(\Pi\mathcal{A})
$
is also an equivalence of categories.

The above discussion inspires us to construct explicit functors between
$H^0(\Pi\mathcal{A})$
and
$\bm{\Pi} H^0(\mathcal{A})$
that realize the equivalence.

\begin{defn}\label{defn:ExplicitFunctors}
(1)
A functor
$
\bm{\Phi}:
H^0(\Pi\mathcal{A})
\xrightarrow{}
\bm{\Pi} H^0(\mathcal{A})
$
is defined in the following way.
\begin{itemize}
\item
An object
$(L,\varepsilon)$ in $H^0(\Pi\mathcal{A})$
is mapped to the object $(L,[\varepsilon^0])$
in $\bm{\Pi} H^0(\mathcal{A})$.

\item
A morphism
$
[g]\in
\Hom_{H^0(\Pi\mathcal{A})}
((L,\varepsilon),(L',\varepsilon'))
$
(where
$
g
:=
\left(g_{ij}\in\hom_{\mathcal{A}}^{i-j}(L,L')\right)_{1\le i,j<\infty}
\in
\hom_{\Pi\mathcal{A}}^0((L,\varepsilon),(L',\varepsilon'))
$
is closed)
is mapped to
\adjustbox{scale=0.88}{$
[\varepsilon^0]\comp[\varepsilon\ast g]\comp[\varepsilon'^0]
\in
\Hom_{\bm{\Pi} H^0(\mathcal{A})}
((L,[\varepsilon^0]),(L',[\varepsilon'^0])),
$}
where
$\varepsilon\ast g$
denotes the $(1,1)$-entry of
$\operatorm_2^{\Pi\mathcal{A}}(\alpha,g)$.
Explicitly, we have
$$
\varepsilon\ast g
=
\sum_{k\ge1}
\sum_{i_1,\dots,i_k\ge1}
\operatorm_{k+1}^{\mathcal{A}}
\left(
\varepsilon^{1-i_1},
\dots,
\varepsilon^{1-i_k},
g_{i_1+\cdots+i_k,1}
\right)
\in
\hom_{\mathcal{A}}^0(L,L').\mbox{\footnotemark}
$$
\footnotetext{
In particular, if $\mathcal{A}$ is a dg-category
($\operatorm_k^{\mathcal{A}}=0$ for all $k\ge3$),
we have
$$
\varepsilon\ast g
=
\sum_{i\ge1}
\operatorm_2^{\mathcal{A}}(\varepsilon^{1-i},g_{i1})
=
\operatorm_2^{\mathcal{A}}(\varepsilon^{0},g_{11})
+
\operatorm_2^{\mathcal{A}}(\varepsilon^{-1},g_{21})
+
\operatorm_2^{\mathcal{A}}(\varepsilon^{-2},g_{31})
+
\cdots.
$$
}
This is a finite sum because $g$ is essentially upper triangular.
\end{itemize}

\noindent
(2)
A functor
$
\bm{\Psi}:
\bm{\Pi} H^0(\mathcal{A})
\xrightarrow{}
H^0(\Pi\mathcal{A})
$
is defined in the following way.
\begin{itemize}
\item
An object
$(L,[\varepsilon^0])$ in $\bm{\Pi} H^0(\mathcal{A})$
is mapped to an object
$(L,\varepsilon=(\varepsilon^{-i})_{i\ge0})$
in $H^0(\Pi\mathcal{A})$
(which exists by Lemma \ref{lem:HomotopyUpToHomotopyExistence}
and is fixed once and for all for each object).

\item
A morphism
$
[\varepsilon^0]\comp[f]\comp[\varepsilon'^0]
\in
\Hom_{\bm{\Pi} H^0(\mathcal{A})}
((L,[\varepsilon^0]),(L',[\varepsilon'^0]))
$
(where $f\in\hom_{\mathcal{A}}^0(L,L')$ is closed)
is mapped to
$
[f\ast\varepsilon']
\in
\Hom_{H^0(\Pi\mathcal{A})}
((L,\varepsilon),(L',\varepsilon')),
$
where $f\ast\varepsilon'$ denotes the composition of
$\operatorm_2^{\Pi\mathcal{A}}(\beta,\triangle(f))$
with $\alpha'$
under $\operatorm_2^{\Pi\mathcal{A}}$.
Explicitly, all the entries of $f\ast\varepsilon'$
except those in the first row are zero,
and the $(1,n)$-entry is given by
$$
(f\ast\varepsilon')_{1n}
=
\sum_{1\le k\le n}
\sum_{\substack{
i_1+\cdots+i_k=n\\
i_1,\dots,i_k\ge1
}}
\operatorm_{k+1}^{\mathcal{A}}
\left(
f,
\varepsilon'^{1-i_1},
\dots,
\varepsilon'^{1-i_k}
\right)
\in
\hom_{\mathcal{A}}^{1-n}(L,L')
$$
for each $n\ge1$.\footnote{
In particular, if $\mathcal{A}$ is a dg-category
($\operatorm_k^{\mathcal{A}}=0$ for all $k\ge3$),
we have
$$
f\ast\varepsilon'
=
\begin{psmallmatrix}
\operatorm_2^{\mathcal{A}}(f,\varepsilon'^0)
& \operatorm_2^{\mathcal{A}}(f,\varepsilon'^{-1})
& \operatorm_2^{\mathcal{A}}(f,\varepsilon'^{-2})
& \operatorm_2^{\mathcal{A}}(f,\varepsilon'^{-3})
& \cdots
\\[2mm]
0 & 0 & 0 & 0 & \cdots
\\[2mm]
0 & 0 & 0 & 0 & \cdots
\\[2mm]
0 & 0 & 0 & 0 & \cdots
\\[0mm]
\vdots & \vdots & \vdots & \vdots & \ddots
\end{psmallmatrix}.
$$
}
\end{itemize}
\end{defn}

\begin{prop}\label{prop:SplitClosureOnCohomology}
The functors
$
\bm{\Phi}:
H^0(\Pi\mathcal{A})
\xrightarrow{}
\bm{\Pi} H^0(\mathcal{A})
$
and
$
\bm{\Psi}:
\bm{\Pi} H^0(\mathcal{A})
\xrightarrow{}
H^0(\Pi\mathcal{A})
$
are well-defined,
and are quasi-inverse to each other,
realizing the equivalence of categories.
\end{prop}
\begin{proof}
\emergencystretch=8em
Recall from
(\ref{eqn:AlphaBetaGammaDelta})
the definition of closed morphisms
$
\alpha
\in
\hom_{\Pi\mathcal{A}}^0
((L,\imath(e_L)),(L,\varepsilon)),
$
$
\beta
\in
\hom_{\Pi\mathcal{A}}^0
((L,\varepsilon),(L,\imath(e_L)))
$
in $\Pi\mathcal{A}$,
and define
$
\alpha'
\in
\hom_{\Pi\mathcal{A}}^0
((L',\imath(e_{L'})),(L',\varepsilon')),
$
$
\beta'
\in
\hom_{\Pi\mathcal{A}}^0
((L',\varepsilon'),(L',\imath(e_{L'})))
$
in a similar way.

\emergencystretch=2em
We first check that the morphism map of $\bm{\Phi}$ is well-defined.
A straightforward computation yields
\begin{equation}\label{eqn:EquationForPhi}
[\alpha]\comp[g]\comp[\beta']
=
\left[
\begin{psmallmatrix}
\varepsilon\ast g & 0 & 0 & \cdots
\\[1.5mm]
0 & 0 & 0 & \cdots
\\[2mm]
0 & 0 & 0 & \cdots
\\[0mm]
\scalebox{0.7}{$\vdots$} & \scalebox{0.7}{$\vdots$} & \scalebox{0.7}{$\vdots$} & \scalebox{0.7}{$\ddots$}
\end{psmallmatrix}
\right]
=
\left[\triangle(\varepsilon\ast g)\right]
\in
\Hom_{H^0(\Pi\mathcal{A})}
((L,\imath(e_L)),(L',\imath(e_{L'}))),
\end{equation}
where the second identity follows from Lemma \ref{lem:Diagonalization}.
From this,
one can check
$\operatorm_1^{\mathcal{A}}(\varepsilon\ast g)=0$.
If $[g]=0$,
then $[\triangle(\varepsilon\ast g)]=0$,
and it follows that $[\varepsilon\ast g]=0$,
since
$\imath_A:\mathcal{A}\hookrightarrow\Pi\mathcal{A}$
is a quasi-embedding.

To see that $\bm{\Phi}$ preserves the composition of morphisms,
note that the following identity holds
$$
[\alpha]\comp[g]\comp[g']\comp[\beta'']
=
[\alpha]\comp[g]\comp[\beta']
\comp
[\triangle(\varepsilon'^0)]
\comp
[\alpha']\comp[g']\comp[\beta'']
\quad\text{in }H^0(\Pi\mathcal{A})
$$
as
$[\alpha']\comp[\beta']=[\triangle(\varepsilon'^0)]$,
and
$[\beta']\comp[\alpha']=[\triangle(e_{L'})]$ is a unit of
$(L',\varepsilon')$
in $H^0(\Pi\mathcal{A})$ from (\ref{eqn:IsomorphismsInHomotopyCategoryOfIdempotents}).
Thus,
$$
[\triangle(\varepsilon\ast\operatorm_2^{\Pi\mathcal{A}}(g,g'))]
=
[\triangle(\varepsilon\ast g)]\comp[\triangle(\varepsilon'^0)]\comp[\triangle(\varepsilon'\ast g')]
\quad\text{in }H^0(\Pi\mathcal{A}).
$$
Since
$\imath_A:\mathcal{A}\hookrightarrow\Pi\mathcal{A}$
is a quasi-embedding, we have
$$
[\varepsilon\ast\operatorm_2^{\Pi\mathcal{A}}(g,g')]
=
[\varepsilon\ast g]\comp[\varepsilon'^0]\comp[\varepsilon'\ast g']
\quad\text{in }H^0(\mathcal{A}),
$$
and therefore,
$$
[\varepsilon^0]\comp
\left[\varepsilon\ast\operatorm_2^{\Pi\mathcal{A}}(g,g')\right]
\comp[\varepsilon''^0]
=
[\varepsilon^0]\comp[\varepsilon\ast g]\comp[\varepsilon'^0]
\comp
[\varepsilon'^0]\comp[\varepsilon'\ast g']\comp[\varepsilon''^0]
\quad\text{in }\bm{\Pi} H^0(\mathcal{A}).
$$
Thus,
the functor $\bm{\Phi}$ is well-defined.

We now show that $\bm{\Phi}$ is faithful.
If
$[\varepsilon^0]\comp[\varepsilon\ast g]\comp[\varepsilon'^0]=0$
in
$\bm{\Pi} H^0(\mathcal{A})$,
then
$[\triangle(\varepsilon^0)]\comp[\triangle(\varepsilon\ast g)]\comp[\triangle(\varepsilon'^0)]=0$
in
$H^0(\Pi\mathcal{A})$.
Therefore,
$[\triangle(\varepsilon^0)]\comp[\alpha]\comp[g]\comp[\beta']\comp[\triangle(\varepsilon'^0)]=0$
and we deduce
$[g]=0$
using
(\ref{eqn:IsomorphismsInHomotopyCategoryOfIdempotents}).
To see that $\bm{\Phi}$ is full,
let
$[h]\in\Hom_{H^0(\mathcal{A})}(L,L')$.
Using
(\ref{eqn:IsomorphismsInHomotopyCategoryOfIdempotents})
and
(\ref{eqn:EquationForPhi}),
we have
$$
\adjustbox{max width=\linewidth}{$\displaystyle
[\triangle(\varepsilon^0)]\comp[\triangle(h)]\comp[\triangle(\varepsilon'^0)]
=
[\alpha]\comp[\beta]\comp[\triangle(h)]\comp[\alpha']\comp[\beta']
=
[\alpha]\comp[\operatorm_2^{\Pi\mathcal{A}}(\operatorm_2^{\Pi\mathcal{A}}(\beta,\triangle(h)),\alpha')]\comp[\beta']
=
[\triangle(\varepsilon\ast\operatorm_2^{\Pi\mathcal{A}}(\operatorm_2^{\Pi\mathcal{A}}(\beta,\triangle(h)),\alpha'))].
$}
$$
Since
$\imath_A:\mathcal{A}\hookrightarrow\Pi\mathcal{A}$
is a quasi-embedding, we have
$$
[\varepsilon^0]\comp[h]\comp[\varepsilon'^0]
=
[\varepsilon\ast\operatorm_2^{\Pi\mathcal{A}}(\operatorm_2^{\Pi\mathcal{A}}(\beta,\triangle(h)),\alpha')].
$$
Therefore,
the morphism
$
[\varepsilon^0]\comp[h]\comp[\varepsilon'^0]
\in
\Hom_{\bm{\Pi} H^0(\mathcal{A})}
((L,[\varepsilon^0]),(L',[\varepsilon'^0]))
$
is mapped from\linebreak
$
[\operatorm_2^{\Pi\mathcal{A}}(\operatorm_2^{\Pi\mathcal{A}}(\beta,\triangle(h)),\alpha')]
\in
\Hom_{H^0(\Pi\mathcal{A})}
((L,\varepsilon),(L',\varepsilon')).
$

Next,
we check that the morphism map of $\bm{\Psi}$ is well-defined.
Since $\beta$, $\triangle(f)$ and $\alpha'$ are closed,
so is $f\ast\varepsilon'$.
By definition, we have
\begin{equation}\label{eqn:EquationForPsi}
[\beta]\comp[\triangle(f)]\comp[\alpha']
=
[f\ast\varepsilon']
\in
\Hom_{H^0(\Pi\mathcal{A})}
((L,\varepsilon),(L',\varepsilon')).
\end{equation}
If
$[\varepsilon^0]\comp[f]\comp[\varepsilon'^0]=0$ in $\bm{\Pi} H^0(\mathcal{A})$,
then
$[\triangle(\varepsilon^0)]\comp[\triangle(f)]\comp[\triangle(\varepsilon'^0)]=0$
in
$H^0(\Pi\mathcal{A})$,
and
using
(\ref{eqn:IsomorphismsInHomotopyCategoryOfIdempotents})
and
(\ref{eqn:EquationForPsi}),
it follows that
$$
\adjustbox{max width=\linewidth}{$\displaystyle
[f\ast\varepsilon']
=
[\beta]\comp[\alpha]\comp[f\ast\varepsilon']\comp[\beta']\comp[\alpha']
=
[\beta]\comp[\alpha]\comp[\beta]\comp[\triangle(f)]\comp[\alpha']\comp[\beta']\comp[\alpha']
=
[\beta]\comp[\triangle(\varepsilon^0)]\comp[\triangle(f)]\comp[\triangle(\varepsilon'^0)]\comp[\alpha']
=
0.
$}
$$

To see that $\bm{\Psi}$ preserves the composition of morphisms,
note that the identity
$$
[\beta]\comp[\triangle(f)]\comp[\triangle(\varepsilon'^0)]\comp[\triangle(f')]\comp[\alpha'']
=
[\beta]\comp[\triangle(f)]\comp[\alpha']\comp[\beta']\comp[\triangle(f')]\comp[\alpha'']
\quad\text{in }H^0(\Pi\mathcal{A})
$$
holds.
Using
$[\triangle(f)]\comp[\triangle(\varepsilon'^0)]\comp[\triangle(f')]
=
[\triangle(\operatorm_2^{\mathcal{A}}(\operatorm_2^{\mathcal{A}}(f,\varepsilon'^0),f')],
$
it follows that
$$
[\operatorm_2^{\mathcal{A}}(\operatorm_2^{\mathcal{A}}(f,\varepsilon'^0),f')\ast\varepsilon'']
=
[f\ast\varepsilon']\comp[f'\ast\varepsilon'']
\quad\text{in }H^0(\Pi\mathcal{A}).
$$
Thus,
the functor $\bm{\Psi}$ is well-defined.

It is easy to see that
$\bm{\Psi}\comp\bm{\Phi}=\id_{\bm{\Pi} H^0(\mathcal{A})}$.
Since $\bm{\Phi}$ is fully faithful,
this implies that
$\bm{\Phi}$ and $\bm{\Psi}$ are
equivalence of categories,
and are
quasi-inverse of each other.
\end{proof}

\subsection{Functoriality of split-closures}

\begin{defn}\label{defn:SplitClosureFunctor}
A strictly unital $\AI$-functor
$\mathcal{F}:\mathcal{A}\rightarrow\mathcal{B}$
between two strictly unital $\AI$-categories
induces a strictly unital $\AI$-functor
$
\Pi\mathcal{F}:\Pi\mathcal{A}\rightarrow\Pi\mathcal{B}
$
between their split-closures,
where
$(\Pi\mathcal{F})_0$
is a mapping between objects defined by
$$
(L,\tilde{\varepsilon})\in\Ob(\Pi\mathcal{A})
\mapsto
\left(\mathcal{F}_0(L),
\sum_{m\ge1}\mathcal{F}_m(
\tilde{\varepsilon},\dots,\tilde{\varepsilon}
)
\right)
\in\Ob(\Pi\mathcal{B}),
$$
and the higher components $(\Pi\mathcal{F})_n$ ($n\ge1$) are
defined as follows:
$$
\adjustbox{scale=0.85}{$
(\Pi\mathcal{F})_n
:
\hom_{\Pi\mathcal{A}}((L_0,\widetilde{\varepsilon_0}),(L_1,\widetilde{\varepsilon_1}))
\otimes\cdots\otimes
\hom_{\Pi\mathcal{A}}((L_{n-1},\widetilde{\varepsilon_{n-1}}),(L_n,\widetilde{\varepsilon_n}))
\rightarrow
\hom_{\Pi\mathcal{B}}((\Pi\mathcal{F})_0(L_0,\widetilde{\varepsilon_0}),(\Pi\mathcal{F})_0(L_n,\widetilde{\varepsilon_n}))
$}
$$
$$
g_1\otimes\cdots\otimes g_n
\mapsto
\sum_{
m_0,\dots,m_n\ge0
}
\mathcal{F}_{n+m_0+\cdots+m_n}
\big(
\underbrace{
\widetilde{\varepsilon_{0}},\dots,\widetilde{\varepsilon_{0}}
}_{m_0
},
g_1,
\underbrace{
\widetilde{\varepsilon_{1}},\dots,\widetilde{\varepsilon_{1}}
}_{m_1
},
g_2,
\dots,
g_n,
\underbrace{
\widetilde{\varepsilon_{n}},\dots,\widetilde{\varepsilon_{n}}
}_{m_n
}
\big)
$$
for
$
g_i
\in
\hom_{\Pi\mathcal{A}}
\left(
\left(L_{i-1},\widetilde{\varepsilon_{i-1}}\right),
\left(L_i,\widetilde{\varepsilon_{i}}\right)
\right)
$
($i\in\left\{1,\dots,n\right\}$),
where
$$
\left(\mathcal{F}_n(h_1,\dots,h_n)\right)_{ij}
:=
\sum_{i_1,\dots,i_{n-1}\ge1}
\mathcal{F}_n
((h_1)_{ii_1}, (h_2)_{i_1i_2}, \dots, (h_n)_{i_{n-1}j}).
$$

\end{defn}

\begin{remark}\label{rmk:SplitClosurePreservesCompositionOfAIFunctors}
For two strictly unital $\AI$-functors
$\mathcal{F}:\mathcal{A}\rightarrow\mathcal{B}$
and
$\mathcal{G}:\mathcal{B}\rightarrow\mathcal{C}$,
we have
$
\Pi(\mathcal{F}\comp\mathcal{G})
=
\Pi\mathcal{F}\comp\Pi\mathcal{G}.
$
\end{remark}

\begin{defn}\label{defn:SplitClosurePreNaturalTransform}
A pre-natural transform
$\mathcal{N}:\mathcal{F}\Rightarrow\mathcal{G}$
between two strictly unital $\AI$-functors
$\mathcal{F}$, $\mathcal{G}:\mathcal{A}\rightarrow\mathcal{B}$
induces a pre-natural transform
$\Pi\mathcal{N}:\Pi\mathcal{F}\Rightarrow\Pi\mathcal{G}$
between their induced functors
$\Pi\mathcal{F}$, $\Pi\mathcal{G}:\Pi\mathcal{A}\rightarrow\Pi\mathcal{B}$,
where $(\Pi\mathcal{N})_0$ is a mapping of an object $(L,\tilde{\varepsilon})$
to a morphism
$$
(\Pi\mathcal{N})_0(L,\tilde{\varepsilon})
:=
\triangle(\mathcal{N}_0(L))
+
\sum_{n\ge1}
(\mathcal{N}[\mathbb{Z}])_n(\tilde{\varepsilon},\dots,\tilde{\varepsilon})
\in
\hom_{\Pi\mathcal{B}}
\left(
(\Pi\mathcal{F})_0(L,\tilde{\varepsilon}),(\Pi\mathcal{G})_0(L,\tilde{\varepsilon})
\right),
$$
and the higher components
$(\Pi\mathcal{N})_n$ ($n\ge1$)
are defined
as follows:
$$
\adjustbox{scale=0.85}{$
(\Pi\mathcal{N})_n
:
\hom_{\Pi\mathcal{A}}((L_0,\widetilde{\varepsilon_0}),(L_1,\widetilde{\varepsilon_1}))
\otimes\cdots\otimes
\hom_{\Pi\mathcal{A}}((L_{n-1},\widetilde{\varepsilon_{n-1}}),(L_n,\widetilde{\varepsilon_n}))
\rightarrow
\hom_{\Pi\mathcal{B}}((\Pi\mathcal{F})_0(L_0,\widetilde{\varepsilon_0}),(\Pi\mathcal{G})_0(L_n,\widetilde{\varepsilon_n}))
$}
$$
$$
g_1\otimes\cdots\otimes g_n
\mapsto
\sum_{
m_0,\dots,m_n\ge0
}
(\mathcal{N}[\mathbb{Z}])_{n+m_0+\cdots+m_n}
\big(
\underbrace{
\widetilde{\varepsilon_{0}},\dots,\widetilde{\varepsilon_{0}}
}_{m_0
},
g_1,
\underbrace{
\widetilde{\varepsilon_{1}},\dots,\widetilde{\varepsilon_{1}}
}_{m_1
},
g_2,
\dots,
g_n,
\underbrace{
\widetilde{\varepsilon_{n}},\dots,\widetilde{\varepsilon_{n}}
}_{m_n
}
\big)
$$
for
$
g_i
\in
\hom_{\Pi\mathcal{A}}
\left(
\left(L_{i-1},\widetilde{\varepsilon_{i-1}}\right),
\left(L_i,\widetilde{\varepsilon_{i}}\right)
\right)
$
($i\in\left\{1,\dots,n\right\}$),
where
$$
\left((\mathcal{N}[\mathbb{Z}])_n(h_1,\dots,h_n)\right)_{ij}
:=
(-1)^{(i-1)(|\mathcal{N}|-1)}
\sum_{i_1,\dots,i_{n-1}\ge1}
\mathcal{N}_n
((h_1)_{ii_1}, (h_2)_{i_1i_2}, \dots, (h_n)_{i_{n-1}j}).
$$

For strictly unital $\AI$-categories
$\mathcal{A}$ and $\mathcal{B}$,
let $\AIFun_{\mathrm{su}}(\mathcal{A},\mathcal{B})_{\AI}$
denote the full $\AI$-subcategory of
$\AIFun(\mathcal{A},\mathcal{B})_{\AI}$
consisting of strictly unital $\AI$-functors.
The above constructions define a strict $\AI$-functor
\begin{equation}\label{eqn:FunctorPi}
\Pi:
\AIFun_{\mathrm{su}}(\mathcal{A},\mathcal{B})_{\AI}
\rightarrow
\AIFun_{\mathrm{su}}(\Pi\mathcal{A},\Pi\mathcal{B})_{\AI}
\end{equation}
mapping objects
$\mathcal{F}\mapsto\Pi\mathcal{F}$
(Definition \ref{defn:SplitClosureFunctor})
and morphisms
$\mathcal{N}\mapsto\Pi\mathcal{N}$
(Definition \ref{defn:SplitClosurePreNaturalTransform}).
It follows that
if $\mathcal{N}$ is a $\AI$-natural transform
($\operatorm_1^{\AIFun(\mathcal{A},\mathcal{B})_{\AI}}(\mathcal{N})=0$),
then so is $\Pi\mathcal{N}$.
Note also that
if $\mathcal{N}$ is a $\AI$-natural isomorphism
($\mathcal{N}$ is a quasi-isomorphism
in $\AIFun(\mathcal{A},\mathcal{B})_{\AI}$,
or equivalently,
$\mathcal{N}_0(L)\in
\hom_{\mathcal{B}}(\mathcal{F}_0(L),\mathcal{G}_0(L))$
is a quasi-isomorphism
in $\mathcal{B}$
for all $L\in\Ob(\mathcal{A})$
\cite[Proposition 8.2.2.3]{Hasegawa}),
then so is $\Pi\mathcal{N}$.
\end{defn}

\begin{remark}\label{rmk:FunctorialityOfTwistedCompletions}
Similarly, given two cohomologically unital $\AI$-categories
$\mathcal{A}$ and $\mathcal{B}$,
taking twisted completions defines a strict $\AI$-functor
\begin{equation}\label{eqn:FunctorTw}
\Tw:
\AIFun(\mathcal{A},\mathcal{B})_{\AI}
\rightarrow
\AIFun(\Tw\mathcal{A},\Tw\mathcal{B})_{\AI}
\end{equation}
mapping objects
$\mathcal{F}\mapsto\Tw\mathcal{F}$
and morphisms
$\mathcal{N}\mapsto\Tw\mathcal{N}$
\cite[(3.24)--(3.26) and Lemma 3.24]{S08}.
\end{remark}

The equivalences
$
\begin{tikzcd}[arrow style=tikz,>=stealth,column sep=1.5em]
H^0(\Pi\mathcal{A})
  \arrow[r, shift left=1.5, "\bm{\Phi}_{\mathcal{A}}", "\simeq"']
&
\bm{\Pi} H^0(\mathcal{A})
  \arrow[l, shift left=1.5, "\bm{\Psi}_{\mathcal{A}}"]
\end{tikzcd}
$
and
$
\begin{tikzcd}[arrow style=tikz,>=stealth,column sep=1.5em]
H^0(\Pi\mathcal{B})
  \arrow[r, shift left=1.5, "\bm{\Phi}_{\mathcal{B}}", "\simeq"']
&
\bm{\Pi} H^0(\mathcal{B})
  \arrow[l, shift left=1.5, "\bm{\Psi}_{\mathcal{B}}"]
\end{tikzcd}
$
yields an equivalence of functor categories.
Namely,
the functor
$$
\bm{T}:
\Fun(H^0(\Pi\mathcal{A}),H^0(\Pi\mathcal{B}))
\rightarrow
\Fun(\bm{\Pi}H^0(\mathcal{A}),\bm{\Pi}H^0(\mathcal{B}))
$$
maps an object
$
\bm{\mathcal{F}}
:
H^0(\Pi\mathcal{A})
\rightarrow
H^0(\Pi\mathcal{B})
$
to
$
\bm{T}
(\bm{\mathcal{F}})
:=
\bm{\Psi}_{\mathcal{A}}\comp\bm{\mathcal{F}}\comp\bm{\Phi}_{\mathcal{B}}
:
\bm{\Pi}H^0(\mathcal{A})
\rightarrow
\bm{\Pi}H^0(\mathcal{B}),
$
and
a morphism
$
\bm{\mathcal{N}}
:
\bm{\mathcal{F}}
\Rightarrow
\bm{\mathcal{F}}'
$
to
$
\bm{T}(\bm{\mathcal{N}})
:
\bm{T}(\bm{\mathcal{F}})
\Rightarrow
\bm{T}(\bm{\mathcal{F}}'),
$
where
$
\bm{T}(\bm{\mathcal{N}})
$
is a natural transform
assigning each object
$(L,[\varepsilon^0])$
in
$\bm{\Pi}H^0(\mathcal{A})$
a morphism
$
\bm{\Phi}_{\mathcal{B}}
(
\bm{\mathcal{N}}
(
\bm{\Psi}_{\mathcal{A}}(L,[\varepsilon^0])
))
\in
\Hom_{\bm{\Pi}H^0(\mathcal{B})}
(\bm{T}(\bm{\mathcal{F}}),\bm{T}(\bm{\mathcal{F}}')).
$

Similarly,
the functor
$$
\bm{S}:
\Fun(\bm{\Pi}H^0(\mathcal{A}),\bm{\Pi}H^0(\mathcal{B}))
\rightarrow
\Fun(H^0(\Pi\mathcal{A}),H^0(\Pi\mathcal{B}))
$$
maps an object
$
\bm{\mathcal{G}}
:
\bm{\Pi}H^0(\mathcal{A})
\rightarrow
\bm{\Pi}H^0(\mathcal{B}),
$
to
$
\bm{S}
(\bm{\mathcal{G}})
:=
\bm{\Phi}_{\mathcal{A}}\comp\bm{\mathcal{G}}\comp\bm{\Psi}_{\mathcal{B}}
:
H^0(\Pi\mathcal{A})
\rightarrow
H^0(\Pi\mathcal{B})
$
and
a morphism
$
\bm{\mathcal{P}}
:
\bm{\mathcal{G}}
\Rightarrow
\bm{\mathcal{G}}'
$
to
$
\bm{S}(\bm{\mathcal{P}})
:
\bm{S}(\bm{\mathcal{G}})
\Rightarrow
\bm{S}(\bm{\mathcal{G}}'),
$
where
$
\bm{S}(\bm{\mathcal{P}})
$
is a natural transform
assigning each object
$(L,\varepsilon)$
in
$H^0(\Pi\mathcal{A})$
a morphism
$
\bm{\Psi}_{\mathcal{B}}
(
\bm{\mathcal{P}}
(
\bm{\Phi}_{\mathcal{A}}(L,\varepsilon)
))
\in
\Hom_{H^0(\Pi\mathcal{B})}
(\bm{S}(\bm{\mathcal{G}}),\bm{S}(\bm{\mathcal{G}}')).
$

It is elementary to check that $\bm{T}$ and $\bm{S}$ are quasi-inverse of each other,
inducing an equivalence of categories:
\begin{equation}\label{eqn:FunctorCategoriesEquivalence}
\begin{tikzcd}[arrow style=tikz,>=stealth,column sep=2.5em]
\Fun(H^0(\Pi\mathcal{A}),H^0(\Pi\mathcal{B}))
  \arrow[r, shift left=1.5, "\bm{T}", "\simeq"']
&
\Fun(\bm{\Pi}H^0(\mathcal{A}),\bm{\Pi}H^0(\mathcal{B})).
  \arrow[l, shift left=1.5, "\bm{S}"]
\end{tikzcd}
\end{equation}

\begin{prop}\label{prop:FunctorialityOfSplitClosureOnCohomology}
(1)
For a strictly unital $\AI$-functor $\mathcal{F}:\mathcal{A}\rightarrow\mathcal{B}$,
the induced functors
$$
H^0(\Pi\mathcal{F})
:
H^0(\Pi\mathcal{A})
\rightarrow
H^0(\Pi\mathcal{B})
\quad\text{and}\quad
\bm{\Pi}H^0(\mathcal{F})
:
\bm{\Pi}H^0(\mathcal{A})
\rightarrow
\bm{\Pi}H^0(\mathcal{B})
$$
correspond to each other
under the equivalence
(\ref{eqn:FunctorCategoriesEquivalence}).
More precisely,
we have
$
\bm{\Pi}H^0(\mathcal{F})
=
\bm{T}(H^0(\Pi\mathcal{F}))
$
and
$
H^0(\Pi\mathcal{F})
\cong
\bm{S}(\bm{\Pi}H^0(\mathcal{F})).
$

\noindent
(2)
For an $\AI$-natural transform
$
\mathcal{N}:\mathcal{F}\Rightarrow\mathcal{F}',
$
where $\mathcal{F}$ and $\mathcal{F}'$ are strictly unital,
the induced natural transforms
$$
H^0(\Pi\mathcal{N})
:
H^0(\Pi\mathcal{F})
\Rightarrow
H^0(\Pi\mathcal{F}')
\quad\text{and}\quad
\bm{\Pi}H^0(\mathcal{N})
:
\bm{\Pi}H^0(\mathcal{F})
\Rightarrow
\bm{\Pi}H^0(\mathcal{F}')
$$
correspond to each other
under the equivalence
(\ref{eqn:FunctorCategoriesEquivalence}).
More precisely,
we have
$
\bm{\Pi}H^0(\mathcal{N})
=
\bm{T}(H^0(\Pi\mathcal{N})).
$

\end{prop}

\begin{proof}
(1)
We claim that the following diagram of categories and functors commutes up to natural isomorphisms:
$$
\begin{tikzcd}[arrow style=tikz,>=stealth,row sep=2.5em,column sep=3.5em]
H^0(\Pi\mathcal{A})
  \arrow[r, "H^0(\Pi\mathcal{F})"]
  \arrow[d, shift right=1.5, "\bm{\Phi}_{\mathcal{A}}"', "\rotatebox{90}{$\simeq$}"]
& H^0(\Pi\mathcal{B})
  \arrow[d, shift right=1.5, "\bm{\Phi}_{\mathcal{B}}"', "\rotatebox{90}{$\simeq$}"]
\\
\bm{\Pi} H^0(\mathcal{A})
  \arrow[r, "\bm{\Pi} H^0(\mathcal{F})"]
  \arrow[u, shift right=1.5, "\bm{\Psi}_{\mathcal{A}}"']
& \bm{\Pi} H^0(\mathcal{B})
  \arrow[u, shift right=1.5, "\bm{\Psi}_{\mathcal{B}}"']
\end{tikzcd}
$$
The object mapping (in red)
and the morphism mapping (in orange)
are described below:
$$
\color{red}
\begin{tikzcd}[arrow style=tikz,>=stealth,row sep=1.7em,column sep=0.5em]
(L,\tilde{\varepsilon})
  \arrow[r, mapsto]
  \arrow[d, mapsto, shift right=1.5]
&
\text{\Small
$\displaystyle\Bigg(\mathcal{F}_0(L),\sum_{m\ge1}\mathcal{F}_m(\tilde{\varepsilon},\cdots,\tilde{\varepsilon})\Bigg)$
}
  \arrow[d, mapsto, shift right=1.5]
\\
(L,[\varepsilon^0])
  \arrow[r, mapsto]
  \arrow[u, mapsto, shift right=1.5]
&
\left(\mathcal{F}_0(L),[\mathcal{F}_1(\varepsilon^0)]\right)
\end{tikzcd}
\quad
\color{orange}
\begin{tikzcd}[arrow style=tikz,>=stealth,row sep=2.7em,column sep=0.5em]
[g]
  \arrow[r, mapsto]
  \arrow[d, mapsto, shift right=1.5, "f:=\varepsilon\ast g"']
&
\text{\Small
$\displaystyle\Bigg[\sum_{m,m'\ge0}\mathcal{F}_{m+1+m'}(\underbrace{\tilde{\varepsilon},\cdots,\tilde{\varepsilon}}_{m},g,\underbrace{\tilde{\varepsilon}',\cdots,\tilde{\varepsilon}'}_{m'})\Bigg]$
}
  \arrow[d, mapsto, shift right=1.5, "g=f\ast\varepsilon'"]
\\
\ [\varepsilon^0]\comp[f]\comp[\varepsilon'^0]
  \arrow[r, mapsto]
  \arrow[u, mapsto, shift right=1.5, "g:=f\ast\varepsilon'"']
&
\ [\mathcal{F}_1(\varepsilon^0)]\comp[\mathcal{F}_1(f)]\comp[\mathcal{F}_1(\varepsilon'^0)]
\end{tikzcd}
$$
One can check that the functors
$
\bm{\Pi}H^0(\mathcal{F})
$
and
$
\bm{T}(H^0(\Pi\mathcal{F}))
=
\bm{\Psi}_{\mathcal{A}}\comp H^0(\Pi\mathcal{F})\comp\bm{\Phi}_{\mathcal{B}}
$
identical
(in both objects and morphisms).
Since
$\bm{\Phi}_{\mathcal{A}}$,
$\bm{\Psi}_{\mathcal{A}}$
and
$\bm{\Phi}_{\mathcal{B}}$,
$\bm{\Psi}_{\mathcal{B}}$
are equivalence of categories,
it follows that the functors
$
H^0(\Pi\mathcal{F})
$
and
$
\bm{S}(\bm{\Pi}H^0(\mathcal{F}))
=
\bm{\Phi}_{\mathcal{A}}\comp\bm{\Pi}H^0(\mathcal{F})\comp\bm{\Psi}_{\mathcal{B}}
$
are naturally isomorphic to each other,
proving the claim.

\noindent
(2)
We need to show
$
\bm{T}(H^0(\Pi\mathcal{N}))
=
\bm{\Pi}H^0(\mathcal{N})
$
are the same natural transform
from
$\bm{T}(H^0(\Pi\mathcal{F}))=\bm{\Pi} H^0(\mathcal{F})$
to
$\bm{T}(H^0(\Pi\mathcal{F}'))=\bm{\Pi} H^0(\mathcal{F}')$.
$$
\begin{tikzcd}[arrow style=tikz,>=stealth,row sep=2.5em,column sep=3.5em]
H^0(\Pi\mathcal{F})
  \arrow[r,double, "H^0(\Pi\mathcal{N})"]
  \arrow[d,mapsto, "\bm{T}"']
& H^0(\Pi\mathcal{F}')
  \arrow[d,mapsto, "\bm{T}"] \\
\bm{\Pi} H^0(\mathcal{F})
  \arrow[r,double, "\bm{\Pi} H^0(\mathcal{N})"]
& \bm{\Pi} H^0(\mathcal{F}')
\end{tikzcd}
$$
For any object $(L,[\varepsilon^0])$
in $\bm{\Pi}H^0(\mathcal{A})$,
we compute
\begin{align*}
(\bm{T}(H^0(\Pi\mathcal{N})))(L,[\varepsilon^0])
&=
\bm{\Phi}_{\mathcal{B}}
\left(
(H^0(\Pi\mathcal{N}))
(
\bm{\Psi}_{\mathcal{A}}(L,[\varepsilon^0])
)\right)
=
\bm{\Phi}_{\mathcal{B}}
\left(
(H^0(\Pi\mathcal{N}))
(
L,\tilde{\varepsilon}
)\right)
\\
&=
\bm{\Phi}_{\mathcal{B}}
\left(\left[(\Pi\mathcal{N})_0(L,\tilde{\varepsilon})\right]\right)
=
\bm{\Phi}_{\mathcal{B}}
\Bigg(\Bigg[
\sum_{m\ge0}(\mathcal{N}[\mathbb{Z}])_m(\tilde{\varepsilon},\dots,\tilde{\varepsilon})
\Bigg]\Bigg).
\end{align*}
As
$
\sum_{m\ge0}(\mathcal{N}[\mathbb{Z}])_m(\tilde{\varepsilon},\dots,\tilde{\varepsilon})
$
is upper-triangular with the $(1,1)$-entry $\mathcal{N}_0(L)$,
we have
\begin{align*}
\bm{\Phi}_{\mathcal{B}}
\Bigg(\Bigg[
\sum_{m\ge0}(\mathcal{N}[\mathbb{Z}])_m(\tilde{\varepsilon},\dots,\tilde{\varepsilon})
\Bigg]\Bigg)
&=
[\mathcal{F}_1(\varepsilon^0)]
\comp
[\mathcal{N}_0(L)]
\comp
[\mathcal{F}'_1(\varepsilon^0)]
\\
&=
(H^0(\mathcal{F}))([\varepsilon^0])
\comp
(H^0(\mathcal{N}))(L)
\comp
(H^0(\mathcal{F}'))([\varepsilon^0])
\\
&=
(\bm{\Pi} H^0(\mathcal{N}))(L,[\varepsilon^0]).
\end{align*}
\end{proof}

\begin{lemma}\label{lem:RestrictionToSplitGeneratingSubcategory}
Let $\mathcal{A}$ be a cohomologically unital,
pre-triangulated $\AI$-category
and $\mathfrak{t}$ a split-generating full $\AI$-subcategory
of $\mathcal{A}$.
Then, for any cohomologically unital $\AI$-category
$\mathcal{B}$,
the restriction functor
$$
\operatorname{res}:
\AIFun(\mathcal{A},\mathcal{B})_{\AI}
\rightarrow
\AIFun(\mathfrak{t},\mathcal{B})_{\AI}
$$
is a quasi-embedding.
If, in addition, $\mathcal{B}$ is pre-triangulated
and split-closed,
then $\operatorname{res}$ is a quasi-equivalence.
\end{lemma}

\begin{proof}
We may assume that $\mathcal{A}$, $\mathfrak{t}$, $\mathcal{B}$
are strictly unital
and minimal
\cite[Proposition I.1.12, Remark I.1.13 and Lemma I.2.1]{S08}.
Let $\mathcal{F},\mathcal{G}:\mathcal{A}\rightarrow\mathcal{B}$
be two cohomologically unital $\AI$-functors.
We will show that the restriction map
$$
\hom_{\AIFun(\mathcal{A},\mathcal{B})}
(\mathcal{F},\mathcal{G})
\rightarrow
\hom_{\AIFun(\mathfrak{t},\mathcal{B})}
(\mathcal{F}|_{\mathfrak{t}},\mathcal{G}|_{\mathfrak{t}})
$$
is a quasi-isomorphism.
Applying \cite[Theorem 3.2.2.1]{Hasegawa},
we see that $\mathcal{F}$ and $\mathcal{G}$
are $\AI$-homotopic to strictly unital $\AI$-functors.
Hence, by Proposition \ref{prop:HomotopicNaturallyIsomorphic},
we may assume that $\mathcal{F}$ and $\mathcal{G}$
are strictly unital.

Since $\mathfrak{t}$ split-generates $\mathcal{A}$,
the inclusion
$$
q:\Pi\Tw\mathfrak{t}\hookrightarrow\Pi\Tw\mathcal{A},
$$
is a quasi-equivalence.
As $\Tw$ and $\Pi$ preserves strict unitality,
we have the following commutative diagram of $\AI$-categories
by Remark \ref{rmk:FunctorialityOfTwistedCompletions}
and \eqref{eqn:FunctorPi}.
$$
\begin{tikzcd}[arrow style=tikz,>=stealth,row sep=3em,column sep=2.5em]
\AIFun_{\mathrm{su}}(\mathcal{A},\mathcal{B})
  \arrow[r,"\operatorname{res}"]
  \arrow[d,"\Pi\Tw"']
&
\AIFun_{\mathrm{su}}(\mathfrak{t},\mathcal{B})
  \arrow[d,"\Pi\Tw"]
\\
\AIFun(\Pi\Tw\mathcal{A},\Pi\Tw\mathcal{B})
  \arrow[r,"q^*","\simeq"']
&
\AIFun(\Pi\Tw\mathfrak{t},\Pi\Tw\mathcal{B}).
\end{tikzcd}
$$
Here, each vertical arrow is the composition of
$\Tw$, $\Pi$ and the full inclusion,
and $q^*$ is a quasi-equivalence by \cite[Lemma I.2.10]{S08}.

For $\mathcal{X}=\mathcal{A},\mathfrak{t},\mathcal{B}$,
let $j_{\mathcal{X}}:\mathcal{X}\hookrightarrow\Pi\Tw\mathcal{X}$
be the composition of the inclusion
$\mathcal{X}\hookrightarrow\Tw\mathcal{X}$
and
$\imath_{\Tw\mathcal{X}}:\Tw\mathcal{X}\hookrightarrow\Pi\Tw\mathcal{X}$.
By Corollary \ref{cor:SplitClosureEmbedding},
$j_{\mathcal{B}}$ is a quasi-embedding.
Thus, for $\mathcal{X}=\mathcal{A},\mathfrak{t}$,
the cochain map
\begin{equation}\label{eqn:PostCompositionWithEmbedding}
\begin{aligned}
\hom_{\AIFun(\mathcal{X},\mathcal{B})}
(\mathcal{F}|_{\mathcal{X}},\mathcal{G}|_{\mathcal{X}})
&\rightarrow
\hom_{\AIFun(\mathcal{X},\Pi\Tw\mathcal{B})}
(\mathcal{F}|_{\mathcal{X}}\comp j_{\mathcal{B}},
\mathcal{G}|_{\mathcal{X}}\comp j_{\mathcal{B}}),
\\
\mathcal{N}
&\mapsto
\mathcal{N}\comp j_{\mathcal{B}}
\end{aligned}
\end{equation}
given by Definition \ref{defn:CompositionWithPreNaturalTransformations}
is a quasi-isomorphism by \cite[Lemma I.1.7]{S08}.

Let $\mathcal{N}$ be a closed pre-natural transformation
from $\mathcal{F}|_{\mathcal{X}}$ to $\mathcal{G}|_{\mathcal{X}}$.
Note that
$j_{\mathcal{X}}\comp\Pi\Tw(\mathcal{F}|_{\mathcal{X}})
=\mathcal{F}|_{\mathcal{X}}\comp j_{\mathcal{B}}$
by strictly unitality of $\mathcal{F}$,
and similarly for $\mathcal{G}$.
We claim that
\begin{equation}\label{eqn:RestrictionOfSplitClosure}
[j_{\mathcal{X}}\comp\Pi\Tw\mathcal{N}]
=
[\mathcal{N}\comp j_{\mathcal{B}}].
\end{equation}
By \cite[Lemma 8.2.1.3]{Hasegawa},
we may assume that $\mathcal{N}_n(f_1,\dots,f_n)=0$
if $f_i$ is a strict unit for some $i$.
For each object $L$ of $\mathcal{X}$,
the entries of $\imath(e_L)$ are either $0$ or $e_L$.
Thus, all the terms involving insertions of $\imath(e_L)$
in Definition \ref{defn:SplitClosurePreNaturalTransform} vanish,
and we have
\begin{align*}
(j_{\mathcal{X}}\comp\Pi\Tw\mathcal{N})_0(L)
&=
\triangle(\mathcal{N}_0(L))
=
(\mathcal{N}\comp j_{\mathcal{B}})_0(L),
\\
(j_{\mathcal{X}}\comp\Pi\Tw\mathcal{N})_n(f_1,\dots,f_n)
&=
\triangle(\mathcal{N}_n(f_1,\dots,f_n))
=
(\mathcal{N}\comp j_{\mathcal{B}})_n(f_1,\dots,f_n)
\end{align*}
for $n\ge1$, proving \eqref{eqn:RestrictionOfSplitClosure}.

We first show that the restriction map
induces an injection on cohomology.
Let $\mathcal{X}=\mathcal{A}$ and suppose that
$[\operatorname{res}\mathcal{N}]=0$.
By the commutativity of the above diagram,
we have
$[q\comp\Pi\Tw\mathcal{N}]
=[\Pi\Tw(\operatorname{res}\mathcal{N})]=0$.
Since $q^*$ is a quasi-equivalence,
it follows that $[\Pi\Tw\mathcal{N}]=0$.
Thus, by \eqref{eqn:RestrictionOfSplitClosure},
we have
$[\mathcal{N}\comp j_{\mathcal{B}}]
=[j_{\mathcal{A}}\comp\Pi\Tw\mathcal{N}]=0$,
and hence $[\mathcal{N}]=0$
by \eqref{eqn:PostCompositionWithEmbedding}
for $\mathcal{X}=\mathcal{A}$.

To see that the induced map is surjective,
let $\mathcal{X}=\mathfrak{t}$.
Since $q^*$ is a quasi-equivalence,
there is a closed pre-natural transformation
$\mathcal{M}:\Pi\Tw\mathcal{F}\Rightarrow\Pi\Tw\mathcal{G}$
such that
$[q\comp\mathcal{M}]=[\Pi\Tw\mathcal{N}]$.
By \eqref{eqn:PostCompositionWithEmbedding}
for $\mathcal{X}=\mathcal{A}$,
there is a closed pre-natural transformation
$\mathcal{P}:\mathcal{F}\Rightarrow\mathcal{G}$
such that
$[\mathcal{P}\comp j_{\mathcal{B}}]
=[j_{\mathcal{A}}\comp\mathcal{M}]$.
Then, using \eqref{eqn:RestrictionOfSplitClosure},
we have
\begin{align*}
[(\operatorname{res}\mathcal{P})\comp j_{\mathcal{B}}]
=
[j_{\mathfrak{t}}\comp q\comp\mathcal{M}]
=
[j_{\mathfrak{t}}\comp\Pi\Tw\mathcal{N}]
=
[\mathcal{N}\comp j_{\mathcal{B}}],
\end{align*}
which implies $[\operatorname{res}\mathcal{P}]=[\mathcal{N}]$
by \eqref{eqn:PostCompositionWithEmbedding}
for $\mathcal{X}=\mathfrak{t}$.

Suppose now that $\mathcal{B}$ is pre-triangulated and split-closed.
Then $j_{\mathcal{B}}$ is a quasi-equivalence.
Take quasi-inverses $q^{-1}$ and $j^{-1}_{\mathcal{B}}$ of $q$ and $j_{\mathcal{B}}$, respectively.
Let $\mathcal{H}:\mathfrak{t}\rightarrow\mathcal{B}$ be a cohomologically unital $\AI$-functor.
As above, we may assume that $\mathcal{H}$ is strictly unital.
Then
\begin{align*}
\operatorname{res}(j_{\mathcal{A}}\comp q^{-1}\comp\Pi\Tw\mathcal{H}\comp j^{-1}_{\mathcal{B}})
\cong j_{\mathfrak{t}}\comp\Pi\Tw\mathcal{H}\comp j^{-1}_{\mathcal{B}}
=\mathcal{H}\comp j_{\mathcal{B}}\comp j^{-1}_{\mathcal{B}}
\cong\mathcal{H},
\end{align*}
proving the essential surjectivity of $H^0(\operatorname{res})$.
\end{proof}

\begin{cor}[Universal property of split-closures]
\label{cor:SplitClosureUniversalProperty}
Let $\mathcal{A}$ be a strictly unital $\AI$-category
and $\imath:\mathcal{A}\hookrightarrow\Pi\mathcal{A}$
the inclusion into its split-closure.
For any cohomologically unital, pre-triangulated and split-closed $\AI$-category
$\mathcal{B}$
with a cohomologically unital $\AI$-functor
$\mathcal{F}:\mathcal{A}\rightarrow\mathcal{B}$,
there is a cohomologically unital $\AI$-functor
$
\overline{\mathcal{F}}:\Pi\mathcal{A}\rightarrow\mathcal{B}
$
such that $\mathcal{F}$ and $\imath\comp\overline{\mathcal{F}}$
are $\AI$-naturally isomorphic.
Moreover, such an $\AI$-functor is unique
up to $\AI$-natural isomorphism.
$$
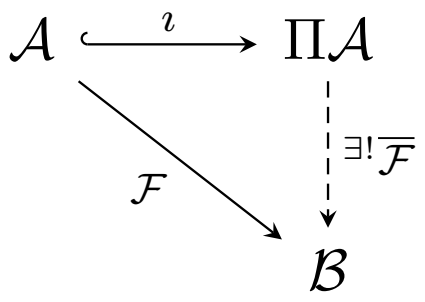
\begin{tikzcd}[arrow style=tikz,>=stealth,row sep=2.5em,column sep=3em]
\mathcal{A}
    \arrow[r,hook,"\imath"]
    \arrow[rd,swap,"\mathcal{F}"]
&
\Pi\mathcal{A}
    \arrow[d,dashed,"^{\exists!}\overline{\mathcal{F}}"{solid}]
\\
&
\mathcal{B}
\end{tikzcd}
$$
\end{cor}
\begin{proof}
Regard $\mathcal{A}$ as a full $\AI$-subcategory of $\Pi\mathcal{A}$,
and
consider the restriction functors
$$
\AIFun(\Tw(\Pi\mathcal{A}),\mathcal{B})_{\AI}
\xrightarrow{\operatorname{res}}
\AIFun(\Pi\mathcal{A},\mathcal{B})_{\AI}
\xrightarrow{\operatorname{res}}
\AIFun(\mathcal{A},\mathcal{B})_{\AI}.
$$
By Lemma \ref{lem:RestrictionToSplitGeneratingSubcategory},
the first functor and the composition of the two functors
are quasi-equivalences.
Hence so is the second functor.
\end{proof}

\begin{lemma}\label{lem:EvaluationAtL}
Let $\mathcal{A}$ be a cohomologically unital,
pre-triangulated $\AI$-category
split-generated by an object $\mathbb{L}$
such that
$
H^*\big(\operatorname{end}_{\mathcal{A}}(\mathbb{L})\big)
$
is concentrated in degree $0$.
Let $\mathcal{B}$ be a cohomologically unital $\AI$-category
and $\mathcal{F},\mathcal{G}:\mathcal{A}\rightarrow\mathcal{B}$
be cohomologically unital $\AI$-functors
such that
$
H^r\big(
\operatorname{end}_{\mathcal{B}}(\mathcal{F}_0(\mathbb{L}))
\big)
=0
$
for $r<0$.
Suppose that there is an isomorphism
$u:\mathcal{F}_0(\mathbb{L})\xrightarrow{\cong}\mathcal{G}_0(\mathbb{L})$
in $H^0(\mathcal{B})$
such that
$
H^0(\mathcal{F})(a)\comp u
=
u\comp H^0(\mathcal{G})(a)
$
for any $a\in H^0\big(\operatorname{end}_{\mathcal{A}}(\mathbb{L})\big)$
in the following diagram:
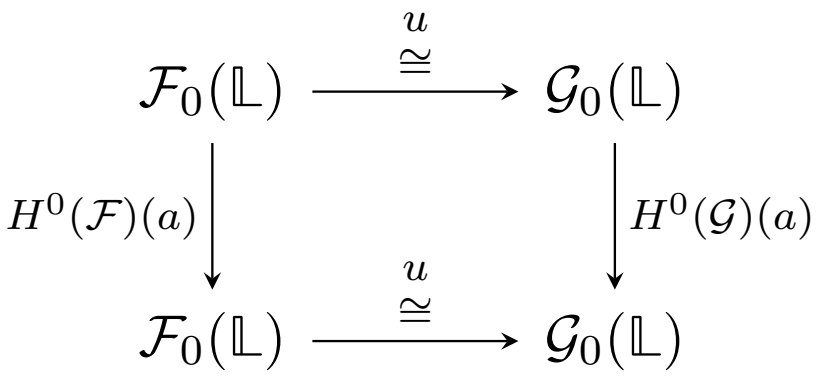
\vspace{-3mm}
$$
\begin{tikzcd}[arrow style=tikz,>=stealth,row sep=2.5em,column sep=3.5em]
\mathcal{F}_0(\mathbb{L})
  \arrow[r,"u"{inner sep=1em},"\cong"] \arrow[d,"H^0(\mathcal{F})(a)"']
& \mathcal{G}_0(\mathbb{L})
  \arrow[d,"H^0(\mathcal{G})(a)"] \\
\mathcal{F}_0(\mathbb{L})
  \arrow[r,"u"{inner sep=1em},"\cong"]
& \mathcal{G}_0(\mathbb{L})
\end{tikzcd}
$$

Then there is an $\AI$-natural isomorphism
$\mathcal{N}:\mathcal{F}\xrightarrow{\cong}\mathcal{G}$
such that $[\mathcal{N}_0(\mathbb{L})]=u$.
\end{lemma}

\begin{proof}
Let $\mathfrak{t}$ be the full $\AI$-subcategory of $\mathcal{A}$
consisting of $\mathbb{L}$.
Since $\mathbb{L}$ split-generates $\mathcal{A}$,
the restriction functor
$
\operatorname{res}:
\AIFun(\mathcal{A},\mathcal{B})
\rightarrow
\AIFun(\mathfrak{t},\mathcal{B})
$
is a quasi-embedding
by Lemma \ref{lem:RestrictionToSplitGeneratingSubcategory}.
Thus, it suffices to find an $\AI$-natural isomorphism
$\mathcal{N}:\mathcal{F}|_{\mathfrak{t}}
\xrightarrow{\cong}\mathcal{G}|_{\mathfrak{t}}$
such that $[\mathcal{N}_0(\mathbb{L})]=u$.

We may assume that $\mathfrak{t}$ and $\mathcal{B}$ are minimal
\cite[Lemma I.1.7, Proposition I.1.12 and Remark I.1.13]{S08},
as the quasi-isomorphisms to and from their minimal models
can be chosen to be the identity on objects
and to induce the identity on cohomology,
preserving the evaluation at $\mathbb{L}$ on cohomology
by Definition \ref{defn:CompositionWithPreNaturalTransformations}.

Let $\mathcal{N}$ be the degree $0$ pre-natural transformation
from $\mathcal{F}|_{\mathfrak{t}}$ to $\mathcal{G}|_{\mathfrak{t}}$
given by
$$
\mathcal{N}_0(\mathbb{L}):=u,
\quad
\mathcal{N}_n:=0\quad(n\ge1).
$$
We claim that $\operatorm_1(\mathcal{N})=0$.
By minimality, $\big(\operatorm_1(\mathcal{N})\big)_0=0$.
For any $a\in H^0\big(\operatorname{end}_{\mathcal{A}}(\mathbb{L})\big)$,
we have
\begin{align*}
\big(\operatorm_1(\mathcal{N})\big)_1(a)
&=
\operatorm_2^{\mathcal{B}}(u,\mathcal{G}_1(a))
-
\operatorm_2^{\mathcal{B}}(\mathcal{F}_1(a),u)
=
u\comp H^0(\mathcal{G})(a)
-
H^0(\mathcal{F})(a)\comp u
=0
\end{align*}
by assumption.
For $n\ge2$, since all the inputs have degree $0$,
we have
\begin{align*}
\big(\operatorm_1(\mathcal{N})\big)_n(a_1,\dots,a_n)
&\in
\hom_{\mathcal{B}}^{1-n}
(\mathcal{F}_0(\mathbb{L}),\mathcal{G}_0(\mathbb{L}))
\cong
\operatorname{end}_{\mathcal{B}}^{1-n}
(\mathcal{F}_0(\mathbb{L}))
=0,
\end{align*}
where the isomorphism is given by post-composition with $u^{-1}$.
This proves the claim.

Since $\mathcal{N}_0(\mathbb{L})=u$ is an isomorphism,
$\mathcal{N}$ is an $\AI$-natural isomorphism
by Proposition \ref{prop:NaturalIsomorphismObjectwiseIsomorphism}.
\end{proof}

\pagebreak

\section{Localization of \texorpdfstring{$\AI$}{A-infinity}-categories}
\label{sec:LocalizationOfAICategories}

We collect some basic facts about the localization of $\AI$-categories
used throughout this paper.

\begin{defn}\cite{LO06}\label{defn:Localization}
Given an $\AI$-category $\mathcal{A}$ over a field $\field$
and a small full $\AI$-subcategory $\mathfrak{t}$ of $\mathcal{A}$,
we define the \textnormal{\textbf{localization}}
$\mathcal{A}/\mathfrak{t}$
of $\mathcal{A}$ by $\mathfrak{t}$ as follows.

\begin{itemize}
\item
The objects of $\mathcal{A}/\mathfrak{t}$
are the same as those of $\mathcal{A}$.

\item
For any two objects $L_0,L_1$ of $\mathcal{A}$,
the morphism space is given by
$$
\adjustbox{max width=\linewidth}{$\displaystyle
\begin{aligned}
&\hom_{\mathcal{A}\left/\mathfrak{t}\right.}(L_0,L_1)
:=
\hom_{\mathcal{A}}(L_0,L_1)
\\
&\hspace{32mm}
\oplus
\bigoplus_{\substack{
l\ge2\\
T_1,\dots,T_{l-1}\in\mathfrak{t}
}}
\hom_{\mathcal{A}}(L_0,T_1)
\otimes
\hom_{\mathcal{A}}(T_1,T_2)
\otimes\cdots\otimes
\hom_{\mathcal{A}}(T_{l-2},T_{l-1})
\otimes
\hom_{\mathcal{A}}(T_{l-1},L_1).
\end{aligned}
$}
$$
We denote
$a_1\otimes\cdots\otimes a_l$
by
$a_1\bullet a_2\bullet\cdots\bullet a_{l-1}\bullet a_l$,
and define its degree by
$$
|a_1\bullet\cdots\bullet a_l|
:=
|a_1|+\cdots+|a_l|-l+1.
$$

\item
The $\AI$-operations are given by
$$
\begin{aligned}
&\operatorm_k^{\mathcal{A}\left/\mathfrak{t}\right.}
\left(
a_1\bullet\cdots\bullet a_{l_1},
\dots,
a_{l_{k-1}+1}\bullet\cdots\bullet a_n
\right)
\\
&\qquad:=
\sum_{\substack{
0\le p<l_1\\
l_{k-1}+1\le q\le n\\
p<q
}}
(-1)^{|a_1|+\cdots+|a_p|-p}
a_1\bullet\cdots\bullet a_p\bullet
\operatorm_{q-p}^{\mathcal{A}}
(a_{p+1},\dots,a_q)
\bullet a_{q+1}\bullet\cdots\bullet a_n
\end{aligned}
$$
for any
$0=l_0<l_1<\cdots<l_k=n$.
In particular, the differential is given by
$$
\begin{aligned}
&\operatorm_1^{\mathcal{A}\left/\mathfrak{t}\right.}
\left(a_1\bullet\cdots\bullet a_l\right)
:=
\sum_{0\le p<q\le l}
(-1)^{|a_1|+\cdots+|a_p|-p}
a_1\bullet\cdots\bullet a_p\bullet
\operatorm_{q-p}^{\mathcal{A}}
(a_{p+1},\dots,a_q)
\bullet a_{q+1}\bullet\cdots\bullet a_l.
\end{aligned}
$$

\end{itemize}
\end{defn}

Note that there is a strict $\AI$-functor
$\rho:\mathcal{A}\rightarrow\mathcal{A}/\mathfrak{t}$,
called the \emph{localization functor},
which is the identity on objects
and the inclusion into the first direct summand on morphism spaces.
Indeed, by definition, we have
$
\operatorm_n^{\mathcal{A}/\mathfrak{t}}(a_1,\dots,a_n)
=\operatorm_n^{\mathcal{A}}(a_1,\dots,a_n)
$
for any composable morphisms $a_1,\dots,a_n$ in $\mathcal{A}$.

If $\mathcal{A}$ is cohomologically unital
(resp., strictly unital),
then so are $\mathcal{A}/\mathfrak{t}$ and $\rho$
by \cite[Section 2.5, Proposition 5.1 and Remark 5.4]{LO06}
(see also \cite[Lemma 3.11]{GPS20}).
In this case, every object $T$ of $\mathfrak{t}$
is a zero object in $H^0(\mathcal{A}/\mathfrak{t})$.
(Indeed,
as
$
\operatorm_1^{\mathcal{A}/\mathfrak{t}}(e_T\bullet e_T)
=\operatorm_2^{\mathcal{A}}(e_T,e_T)=e_T,
$
we have
$[e_T]=0$
in $H^0(\mathcal{A}/\mathfrak{t})$.)

In what follows, we assume that $\mathcal{A}$ is cohomologically unital.
We denote by $\left<\mathfrak{t}\right>$
the thick subcategory of $H^0(\Tw\mathcal{A})$
generated by the objects of $\mathfrak{t}$.
We use the same notation for the corresponding full $\AI$-subcategory
of $\Tw\mathcal{A}$.
By $\mathcal{A}/\left<\mathfrak{t}\right>$ we mean
the full $\AI$-subcategory of
$(\Tw\mathcal{A})/\left<\mathfrak{t}\right>$
consisting of the objects of $\mathcal{A}$.
If $\mathcal{A}$ is pre-triangulated,
we may take the thick closure in $H^0(\mathcal{A})$.

\begin{prop}\label{prop:LocalizationByThickClosure}
The inclusion $\mathfrak{t}\subseteq\left<\mathfrak{t}\right>$
induces a quasi-equivalence
$
\mathcal{A}\left/\mathfrak{t}\right.
\simeq
\mathcal{A}\left/\left<\mathfrak{t}\right>\right..
$
\end{prop}

\begin{proof}
As $\mathfrak{t}$ split-generates $\left<\mathfrak{t}\right>$,
the canonical functor
$
(\Tw\mathcal{A})/\mathfrak{t}
\rightarrow
(\Tw\mathcal{A})/\left<\mathfrak{t}\right>
$
induces a quasi-isomorphism on each morphism space
by \cite[Corollary 3.14]{GPS20}.
Restricting to the objects of $\mathcal{A}$ on both sides,
we obtain the desired quasi-equivalence.
\end{proof}

\pagebreak
For the following universal property, see
\cite[Section 1.2, Theorem 1.3 and Proposition 7.4]{LM04}.

\begin{prop}[Universal property of localizations]
\label{prop:LocalizationUniversalProperty}
Let $\rho:\mathcal{A}\rightarrow\mathcal{A}/\mathfrak{t}$
be the localization functor.
For any cohomologically unital $\AI$-category $\mathcal{B}$
and any cohomologically unital $\AI$-functor
$\mathcal{F}:\mathcal{A}\rightarrow\mathcal{B}$
such that
$\mathcal{F}(\mathfrak{t})\simeq\left\{0\right\}$,
there is a cohomologically unital $\AI$-functor
$\overline{\mathcal{F}}:
\mathcal{A}/\mathfrak{t}\rightarrow\mathcal{B}$
such that $\mathcal{F}$ and $\rho\comp\overline{\mathcal{F}}$
are $\AI$-naturally isomorphic.
Moreover, such an $\AI$-functor is unique
up to $\AI$-natural isomorphism.
$$
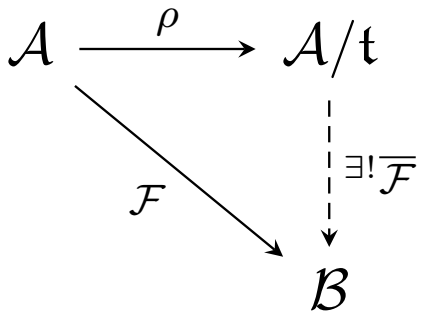
\begin{tikzcd}[
    arrow style=tikz,
    >=stealth,
    row sep=2.5em,
    column sep=3em
]
\mathcal{A}
    \arrow[r, "\rho"]
    \arrow[rd, swap, "\mathcal{F}"]
&
\mathcal{A}/\mathfrak{t}
    \arrow[d, dashed, "^{\exists!}\overline{\mathcal{F}}"{solid}]
\\
&
\mathcal{B}
\end{tikzcd}
$$
\end{prop}

\begin{prop}\label{prop:LocalizationVerdierQuotient}
Suppose that $\mathcal{A}$ is pre-triangulated
and $H^0(\mathfrak{t})$ is a thick subcategory of $H^0(\mathcal{A})$.
Then $\mathcal{A}/\mathfrak{t}$ is pre-triangulated
and $H^0(\rho)$ induces an equivalence of triangulated categories
$$
H^0(\mathcal{A})/H^0(\mathfrak{t})
\xrightarrow{\simeq}
H^0(\mathcal{A}/\mathfrak{t}),
$$
where the left hand side denotes the Verdier quotient.
\end{prop}

\begin{proof}
For the first assertion of the following proposition,
see \cite[Proposition 3.4]{BCJKL22}.
For the second, choose a quasi-equivalence from $\mathcal{A}$
to a dg category \cite[Remark 1.11 and Lemma 1.16]{COS24}
and consider the full dg subcategory consisting of the images
of the objects of $\mathfrak{t}$.
By Proposition \ref{prop:LocalizationUniversalProperty},
the quasi-equivalence and its quasi-inverse
induce quasi-inverse functors on the corresponding localizations,
commuting with the localization functors up to $\AI$-natural isomorphism.
As the localization in Definition \ref{defn:Localization}
coincides with the Drinfeld quotient for dg categories
\cite[Section 2.6]{LO06},
the second assertion follows from \cite[Theorem 3.4]{Dri04}.
\end{proof}

\section{Homotopy fiber products of \texorpdfstring{$\AI$}{A-infinity}-categories}
\label{sec:HomotopyFiberProductsOfAICategories}

The existence of homotopy fiber products follows from
the existence of small limits in the $\infty$-category
of $\AI$-categories
(see \cite[Remark 3.25]{Tan24}).
In this section,
we construct the homotopy fiber product directly as an $\AI$-category
by giving explicit formulas for all its $\AI$-operations,
inspired by the dg version described in \cite{CHL-glue}.

\enlargethispage{8pt}
\begin{defn}\label{defn:FiberProductOfAICategories}
Let $\mathcal{B}$, $\mathcal{C}$ and $\mathcal{D}$
be cohomologically unital $\AI$-categories over a field $\field$.
Consider the following diagram of cohomologically unital $\AI$-functors.
$$
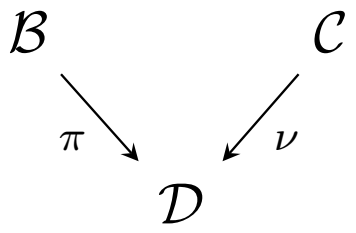
\begin{tikzcd}[arrow style=tikz,>=stealth,row sep=1.5em,column sep=1em]
\mathcal{B}
  \arrow[rd, swap, "\pi"]
&
&
\mathcal{C}
  \arrow[ld, "\nu"]
\\
&
\mathcal{D}
&
\end{tikzcd}
$$
We define the \textnormal{\textbf{homotopy fiber product}}
$
\mathcal{A}
:=
\mathcal{B}\overset{\textnormal{h}}{\underset{\mathcal{D}}{\times}}\mathcal{C}
$
as follows.

\begin{itemize}
\item
The class of objects is given by
$$
\operatorname{Ob}
\left(
\mathcal{A}
\right)
:=
\left\{
\left.
\left(b\in\mathcal{B},c\in\mathcal{C},
\varphi\in\hom_{\mathcal{D}}^0\left(\pi(b),\nu(c)\right)
\right)
\right|
\varphi
\textnormal{
is a quasi-isomorphism in $\mathcal{D}$}
\right\}.
$$

\item
For any two objects $(b_0,c_0,\varphi_0)$, $(b_1,c_1,\varphi_1)$ of $\mathcal{A}$,
the morphism space is given by
$$
\adjustbox{max width=\linewidth}{$
\displaystyle
\hom_{\mathcal{A}}^\bullet
\left(
(b_0,c_0,\varphi_0),
(b_1,c_1,\varphi_1)
\right)
:=
\left\{
\left(
f\in\hom_{\mathcal{B}}^\bullet(b_0,b_1),
g\in\hom_{\mathcal{C}}^\bullet(c_0,c_1),
h\in\hom_{\mathcal{D}}^{\bullet-1}(\pi(b_0),\nu(c_1))
\right)
\right\}.
$}
$$

\item
The $\AI$-operations are given by
\begin{equation}\label{eqn:FiberProductAIOperations}
\adjustbox{max width=\dimexpr\linewidth-3.1em\relax}{$
\displaystyle
\operatorm_n^{\mathcal{A}}
\left(
(f_1,g_1,h_1),
\dots,
(f_n,g_n,h_n)
\right)
:=
\Big(
\operatorm_n^{\mathcal{B}}(f_1,\dots,f_n),\
\operatorm_n^{\mathcal{C}}(g_1,\dots,g_n),\
\mathfrak{n}_n^{\mathcal{D}}
\left(
(f_1,g_1,h_1),
\dots,
(f_n,g_n,h_n)
\right)
\Big)
$}
\end{equation}
for homogeneous morphisms
$(f_i,g_i,h_i)$ from $(b_{i-1},c_{i-1},\varphi_{i-1})$
to $(b_i,c_i,\varphi_i)$
($i\in\{1,\dots,n\}$),

\begin{samepage}
\noindent
where
$
\mathfrak{n}_n^{\mathcal{D}}
\left(
(f_1,g_1,h_1),
\dots,
(f_n,g_n,h_n)
\right)
$
is given by
$$
\adjustbox{max width=\textwidth,center}{$
\displaystyle
\thinmuskip=1.5mu
\medmuskip=2mu
\thickmuskip=2.5mu
\sum_{0\le l \le k \le n}\
\sum_{0=i_0<i_1<\cdots<i_k=n}
(-1)^{|f_1|+\cdots+|f_{i_l}|-i_l}
\operatorm_{k+1}^{\mathcal{D}}
\Big(
\pi\left(f_1,\dots,f_{i_1}\right),\dots,\pi\left(f_{i_{l-1}+1},\dots,f_{i_{l}}\right),
\varphi_{i_l},
\nu\left(g_{i_l+1},\dots,g_{i_{l+1}}\right),\dots,\nu\left(g_{i_{k-1}+1},\dots,g_n\right)
\Big)
$}
$$
$$
\adjustbox{max width=\textwidth,center}{$
\displaystyle
\thinmuskip=1.5mu
\medmuskip=2mu
\thickmuskip=2.5mu
-
\sum_{1\le l \le k \le n}\
\sum_{
\begin{matrix}
0=i_0<i_1<\cdots<i_k=n\\
i_{l}=i_{l-1}+1
\end{matrix}
}
(-1)^{|f_1|+\cdots+|f_{i_{l-1}}|-i_{l-1}}
\operatorm_k^{\mathcal{D}}
\big(
\pi\left(f_1,\dots,f_{i_1}\right),\dots,\pi\left(f_{i_{l-2}+1},\dots,f_{i_{l-1}}\right),
h_{i_l},
\nu\left(g_{i_l+1},\dots,g_{i_{l+1}}\right),\dots,\nu\left(g_{i_{k-1}+1},\dots,g_n\right)
\big).
$}
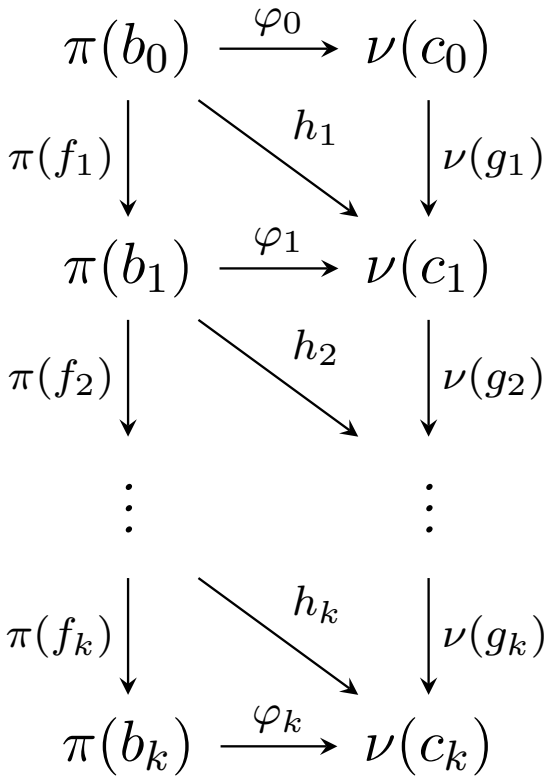
$$
\end{samepage}
\vspace{-5mm}
$$
\begin{tikzcd}[arrow style=tikz,>=stealth,row sep=2em,column sep=2em]
\pi(b_0)
  \arrow[r, "\varphi_0"]
  \arrow[d, swap, "\pi(f_1)"]
  \arrow[rd, "h_1"]
&
\nu(c_0)
  \arrow[d, "\nu(g_1)"]
\\
\pi(b_1)
  \arrow[r, "\varphi_1"]
  \arrow[d, swap, "\pi(f_2)"]
  \arrow[rd, "h_2"]
&
\nu(c_1)
  \arrow[d, "\nu(g_2)"]
\\
\phantom{\pi(b_2)}
&
\phantom{\nu(c_2)}
\\[-15mm]
\vdots
&
\vdots
\\[-13mm]
\phantom{\pi(b_k)}
  \arrow[d, swap, "\pi(f_k)"]
  \arrow[rd, "h_k"]
&
\phantom{\nu(c_k)}
  \arrow[d, "\nu(g_k)"]
\\
\pi(b_k)
  \arrow[r, "\varphi_k"]
&
\nu(c_k)
\end{tikzcd}
$$
In particular, the differential is given by
\begin{align*}
\operatorm_1^{\mathcal{A}}
((f,g,h))
&=
(
\operatorm_1^{\mathcal{B}}(f),
\operatorm_1^{\mathcal{C}}(g),
\operatorn_1^{\mathcal{D}}(f,g,h)
)
\\
&=
\left(
\operatorm_1^{\mathcal{B}}(f),
\operatorm_1^{\mathcal{C}}(g),
\operatorm_2^{\mathcal{D}}(\varphi_0,\nu(g))
+
(-1)^{|f|-1}
\operatorm_2^{\mathcal{D}}(\pi(f),\varphi_1)
-
\operatorm_1^{\mathcal{D}}(h)
\right).
\end{align*}
\end{itemize}
\end{defn}

The first and second projections give strict $\AI$-functors
$\beta:\mathcal{A}\rightarrow\mathcal{B}$
and
$\gamma:\mathcal{A}\rightarrow\mathcal{C}$,
respectively.
Consider the $\AI$-natural transformation
$
\mathcal{N}:\beta\comp\pi\rightarrow\gamma\comp\nu
$
given by
$$
\mathcal{N}_0\left((b,c,\varphi)\right)
:=
-\varphi
\in
\hom_{\mathcal{D}}\left(\pi(b),\nu(c)\right),\quad
\mathcal{N}_1\left((f,g,h)\right)
:=
h
\in
\hom_{\mathcal{D}}\left(\pi(b_0),\nu(c_1)\right),
$$
and
$\mathcal{N}_k:=0$ for $k\ge2$.

Note that $\mathcal{A}$ is a cohomologically unital $\AI$-category
and $\beta$, $\gamma$ are cohomologically unital
as we will see in the proof of Proposition \ref{prop:QuasiIsomorphismOfObjects}.
Since $\mathcal{N}_0\left((b,c,\varphi)\right)=-\varphi$
is a quasi-isomorphism for each $(b,c,\varphi)$,
$\mathcal{N}$ is an $\AI$-natural isomorphism by Proposition A.11.

\begin{prop}\label{prop:QuasiIsomorphismOfObjects}
A closed morphism $(f,g,h)$ of degree $0$ in $\mathcal A$
is a quasi-isomorphism if and only if $f$, $g$ are quasi-isomorphisms.
In particular, two objects $(b,c,\varphi)$ and $(b',c',\varphi')$
of $\mathcal A$ are quasi-isomorphic to each other
if and only if there are quasi-isomorphisms
$f\in\hom_{\mathcal B}^0(b,b')$, $g\in\hom_{\mathcal C}^0(c,c')$ such that
\begin{equation}\label{eqn:CommutingSquare}
[\varphi]\comp[\nu_1(g)]
=
[\pi_1(f)]\comp[\varphi']
\quad\text{in }H^0(\mathcal{D}).
\end{equation}
\end{prop}

\begin{proof}
First note that
any morphism in $H^*(\mathcal A)$
whose images under $H^*(\beta)$ and $H^*(\gamma)$
are both zero
can be represented by $(0,0,\varepsilon)$
by subtracting a coboundary.
By \eqref{eqn:FiberProductAIOperations},
the composition of any two such morphisms is zero.

We first check the cohomological unitality
of $\mathcal A$, $\beta$ and $\gamma$.
For $x=(b,c,\varphi)$,
take cohomological units $e_b$, $e_c$.
Since $\pi$ and $\nu$ are cohomologically unital,
there is
$h\in\hom_{\mathcal D}^{-1}(\pi(b),\nu(c))$
such that $(e_b,e_c,h)$ is closed.
Put $u=[(e_b,e_c,h)]$.
By \eqref{eqn:FiberProductAIOperations},
$u$ acts as a unit on either side
of any morphism of the form $[(0,0,\varepsilon)]$
whenever the compositions are defined.

For any morphism $p$ in $H^*(\mathcal A)$
ending at $x$,
the images of $p\comp u-p$
under $H^*(\beta)$ and $H^*(\gamma)$
are both zero.
Hence
$(p\comp u-p)\comp u=p\comp u-p$,
or equivalently,
$p\comp(2u-u^2)=p$.
Similarly,
$(2u-u^2)\comp q=q$
for any morphism $q$ starting at $x$.
Thus $2u-u^2$ is a unit at $x$,
whose images under $H^0(\beta)$ and $H^0(\gamma)$
are $[e_b]$ and $[e_c]$, respectively.

Now let
$(f,g,h)$ be a closed morphism of degree $0$
from $(b,c,\varphi)$ to $(b',c',\varphi')$.
If $(f,g,h)$ is a quasi-isomorphism,
then so are $f$ and $g$
by applying $\beta$ and $\gamma$.

Conversely,
suppose that $f$ and $g$ are quasi-isomorphisms
and take their quasi-inverses $f'$ and $g'$.
Since $(f,g,h)$ is closed,
\eqref{eqn:CommutingSquare} holds,
which implies
$
[\pi_1(f')]\comp[\varphi]
=
[\varphi']\comp[\nu_1(g')].
$
Hence there is
$h'\in\hom_{\mathcal D}^{-1}(\pi(b'),\nu(c))$
such that $(f',g',h')$ is closed.

Since $[f']$ and $[g']$ are the inverses
of $[f]$ and $[g]$, respectively,
we have
\begin{align*}
[(f,g,h)]\comp[(f',g',h')]
&=
[e_{(b,c,\varphi)}]+[(0,0,\varepsilon)],
\\[1mm]
[(f',g',h')]\comp[(f,g,h)]
&=
[e_{(b',c',\varphi')}]+[(0,0,\varepsilon')]
\end{align*}
for some $\varepsilon$ and $\varepsilon'$.
By the above observation,
$[(0,0,\varepsilon)]^2=0$
and $[(0,0,\varepsilon')]^2=0$.
It follows that both compositions are invertible
in $H^0(\mathcal A)$.
This implies that $[(f,g,h)]$ is invertible
in $H^0(\mathcal A)$,
and thus $(f,g,h)$ is a quasi-isomorphism.

The second assertion follows from the first
since, for quasi-isomorphisms $f$, $g$
as in the statement,
\eqref{eqn:CommutingSquare} holds
if and only if $(f,g,h)$ is closed for some $h$.
\end{proof}

\begin{prop}[Universal property of homotopy fiber products]
\label{prop:FiberProductUniversalProperty}
Let $\tilde{\mathcal A}$ be a cohomologically unital $\AI$-category
with cohomologically unital $\AI$-functors
$\tilde{\beta}:\tilde{\mathcal A}\rightarrow\mathcal B$,
$\tilde{\gamma}:\tilde{\mathcal A}\rightarrow\mathcal C$
and an $\AI$-natural isomorphism
$\tilde{\mathcal N}:\tilde{\beta}\comp\pi\xrightarrow{\cong}\tilde{\gamma}\comp\nu$.
Then we have a cohomologically unital $\AI$-functor
$
\varPhi:\tilde{\mathcal{A}}\rightarrow\mathcal{B}
\overset{\textnormal{h}}{\underset{\mathcal{D}}{\times}}
\mathcal{C}
$
given by
$
\varPhi_0(a)
:=
\left(
\tilde{\beta}_0(a),
\tilde{\gamma}_0(a),
-\tilde{\mathcal{N}}_0(a)
\right)
$
and
$$
\varPhi_k(p_1,\dots,p_k)
:=
\left(
\tilde{\beta}_k(p_1,\dots,p_k),
\tilde{\gamma}_k(p_1,\dots,p_k),
\tilde{\mathcal{N}}_k(p_1,\dots,p_k)
\right)
$$
for $k\ge1$ and homogeneous morphisms
$
p_i\in\hom_{\tilde{\mathcal{A}}}(a_{i-1},a_i)
$
($i\in\left\{1,\dots,k\right\}$).
We have
$$
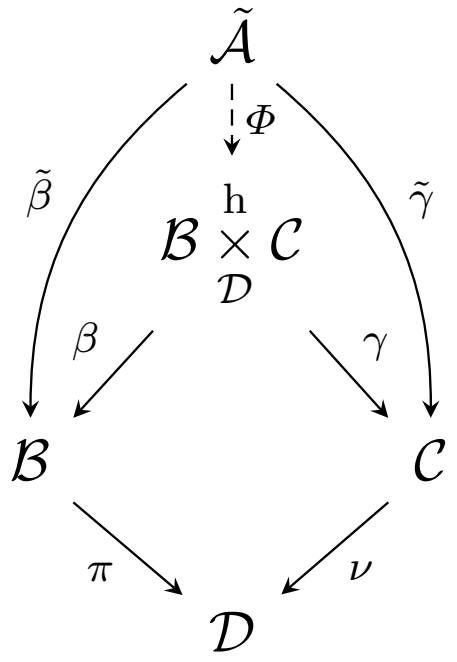
\varPhi\comp\beta=\tilde{\beta},\qquad
\varPhi\comp\gamma=\tilde{\gamma},\qquad
\varPhi\comp\mathcal N=\tilde{\mathcal N}.
$$
$$
\begin{tikzcd}[arrow style=tikz,>=stealth,row sep=1.5em,column sep=1em]
&
\tilde{\mathcal{A}}
  \arrow[ldd, bend right=25, swap, "\tilde{\beta}"]
  \arrow[rdd, bend left=25, "\tilde{\gamma}"]
  \arrow[d, dashed, "\varPhi"]
&
\\[-1mm]
&
\mathcal{B}\overset{\textnormal{h}}{\underset{\mathcal{D}}{\times}}\mathcal{C}
  \arrow[ld, swap, "\beta"]
  \arrow[rd, "\gamma"]
&
\\
\mathcal{B}
  \arrow[rd, swap, "\pi"]
&
&
\mathcal{C}
  \arrow[ld, "\nu"]
\\
&
\mathcal{D}
&
\end{tikzcd}
$$
Moreover, a cohomologically unital $\AI$-functor
$\varPhi':\tilde{\mathcal A}\rightarrow\mathcal A$
is $\AI$-naturally isomorphic to $\varPhi$
if and only if there are $\AI$-natural isomorphisms
$$
\mathcal P:\varPhi'\comp\beta\xrightarrow{\cong}\tilde{\beta},
\qquad
\mathcal Q:\varPhi'\comp\gamma\xrightarrow{\cong}\tilde{\gamma}
$$
such that the following diagram commutes in
$H^0(\AIFun(\tilde{\mathcal A},\mathcal D))$.
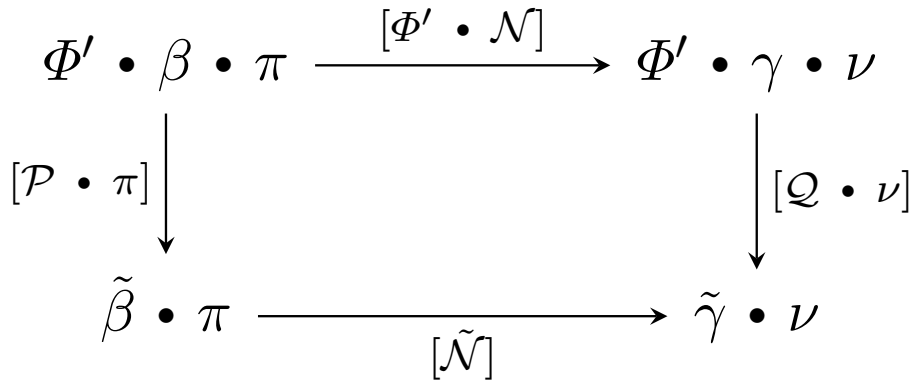
$$
\begin{tikzcd}[arrow style=tikz,>=stealth,row sep=2.4em,column sep=5em]
\varPhi'\comp\beta\comp\pi
  \arrow[r,"{[\varPhi'\comp\mathcal N]}"]
  \arrow[d,swap,"{[\mathcal P\comp\pi]}"]
&
\varPhi'\comp\gamma\comp\nu
  \arrow[d,"{[\mathcal Q\comp\nu]}"]
\\
\tilde{\beta}\comp\pi
  \arrow[r,swap,"{[\tilde{\mathcal N}]}"]
&
\tilde{\gamma}\comp\nu
\end{tikzcd}
$$
\end{prop}

\begin{proof}
By Proposition A.11,
$\tilde{\mathcal N}_0(a)$ is a quasi-isomorphism for each $a\in\tilde{\mathcal A}$.
Thus $\varPhi_0(a)$ is an object of $\mathcal A$.
Note that
$
|\varPhi_k|=1-k
$
since
$
|\tilde{\beta}_k|=|\tilde{\gamma}_k|=1-k
$
and
$
|\tilde{\mathcal{N}}_k|=-k.
$
The first and second entries of the $\AI$-relations for $\varPhi$
follow from those for $\tilde{\beta}$ and $\tilde{\gamma}$.
For the third, the two sums in \eqref{eqn:FiberProductAIOperations}
give the terms containing $\tilde{\mathcal N}_0$
and $\tilde{\mathcal N}_k$ ($k\ge1$), respectively,
in the first sum of the differential in Definition A.8,
with the opposite sign.
Indeed, the first sum inserts $-\tilde{\mathcal N}_0$,
whereas the second sum takes the third entry of $\varPhi$
on a nonempty block.
Since $|\varPhi_k|=1-k$, the shifted degree of the output of
$\varPhi_k$ on $(p_1,\dots,p_k)$ is $|p_1|+\cdots+|p_k|-k$.
Thus we have
\begin{align*}
\begin{split}
&
\sum_{1\le k\le n}\
\sum_{1\le i_1<\cdots<i_k=n}
\operatorn_k^{\mathcal{D}}
\Big(
\varPhi_{i_1}(p_1,\dots,p_{i_1}),
\dots,
\varPhi_{n-i_{k-1}}(p_{i_{k-1}+1},\dots,p_n)
\Big)
\\
&
\hspace{10mm}
=
-\left(
\operatorm_1^{\AIFun(\tilde{\mathcal{A}},\mathcal{D})}
(\tilde{\mathcal{N}})
\right)_n(p_1,\dots,p_n)
\\
&
\hspace{15mm}
+
\sum_{0\le i<j\le n}
(-1)^{|p_1|+\cdots+|p_i|-i}
\tilde{\mathcal{N}}_{n-j+i+1}
\Big(
p_1,\dots,p_i,
\operatorm_{j-i}^{\tilde{\mathcal{A}}}(p_{i+1},\dots,p_j),
p_{j+1},\dots,p_n
\Big)
\\
&
\hspace{10mm}
=
\sum_{0\le i<j\le n}
(-1)^{|p_1|+\cdots+|p_i|-i}
\tilde{\mathcal{N}}_{n-j+i+1}
\Big(
p_1,\dots,p_i,
\operatorm_{j-i}^{\tilde{\mathcal{A}}}(p_{i+1},\dots,p_j),
p_{j+1},\dots,p_n
\Big).
\end{split}
\end{align*}
Therefore,
$\varPhi$ is an $\AI$-functor.
Since $\beta$, $\gamma$ are strict projections, we have
$\varPhi\comp\beta=\tilde{\beta}$ and
$\varPhi\comp\gamma=\tilde{\gamma}$.
For a cohomological unit $e_a$,
$[\varPhi_1(e_a)]$ is an idempotent whose projections are units.
It is invertible by Proposition \ref{prop:QuasiIsomorphismOfObjects}
and hence is a unit.
Therefore, $\varPhi$ is cohomologically unital.
Since $\mathcal N_0((b,c,\varphi))=-\varphi$,
$\mathcal N_1((f,g,h))=h$ and $\mathcal N_k=0$ for $k\ge2$,
we also have $\varPhi\comp\mathcal N=\tilde{\mathcal N}$.

We now prove the uniqueness assertion.
Write a degree $0$ pre-natural transformation
$\mathcal L:\varPhi'\rightarrow\varPhi$ as
$\mathcal L_k=(\mathcal P_k,\mathcal Q_k,\mathcal H_k)$
for $k\ge0$, where $\mathcal P$, $\mathcal Q$ are of degree $0$ and
$\mathcal H:\varPhi'\comp\beta\comp\pi\rightarrow\tilde{\gamma}\comp\nu$
is of degree $-1$.
Put
$$
\mathcal R:=
\operatorm_2(\mathcal P\comp\pi,\tilde{\mathcal N})
-\operatorm_2(\varPhi'\comp\mathcal N,\mathcal Q\comp\nu).
$$
By Definition A.8, Definition A.9 and \eqref{eqn:FiberProductAIOperations},
we have, for $n\ge0$,
\begin{equation}\label{eqn:LiftDifferential}
\left(\operatorm_1(\mathcal L)\right)_n
=\Big(
\left(\operatorm_1(\mathcal P)\right)_n,\
\left(\operatorm_1(\mathcal Q)\right)_n,\
\left(\mathcal R-\operatorm_1(\mathcal H)\right)_n
\Big).
\end{equation}

If $\mathcal L$ is an $\AI$-natural isomorphism, so are its projections
$\mathcal P$ and $\mathcal Q$ by Proposition A.11.
By \eqref{eqn:LiftDifferential}, $\mathcal R=\operatorm_1(\mathcal H)$,
so the diagram commutes.
Conversely, given $\mathcal P$, $\mathcal Q$ as in the statement,
commutativity gives a degree $-1$ pre-natural transformation
$\mathcal H$ such that $\operatorm_1(\mathcal H)=\mathcal R$.
Thus $\mathcal L$ defined above is closed.
For each $a\in\tilde{\mathcal A}$, $\mathcal P_0(a)$ and $\mathcal Q_0(a)$
are quasi-isomorphisms by Proposition A.11.
Hence $\mathcal L_0(a)$ is a quasi-isomorphism
by Proposition \ref{prop:QuasiIsomorphismOfObjects}.
Applying Proposition A.11 again, we obtain $\varPhi'\cong\varPhi$.
\end{proof}

In particular, for each $\tilde{\mathcal A}$, the assignment
$$
\varPhi\longmapsto
(\varPhi\comp\beta,\varPhi\comp\gamma,\varPhi\comp\mathcal N)
$$
gives a bijection between the $\AI$-natural isomorphism classes of
cohomologically unital $\AI$-functors from $\tilde{\mathcal A}$ to $\mathcal A$ and
the isomorphism classes of triples
$(\tilde{\beta},\tilde{\gamma},\tilde{\mathcal N})$.
Here two triples are isomorphic if there are $\AI$-natural isomorphisms
between the first two entries making the square in
Proposition \ref{prop:FiberProductUniversalProperty} commute.
Indeed, the formula in the proposition recovers $\varPhi$ from its triple,
since $\mathcal N_0$ records the negative of the third entry on objects
and $\mathcal N_1$ records the third entry on morphisms.

\begin{cor}\label{cor:FiberProductPreserving}
Consider the following diagram of cohomologically unital $\AI$-categories
and cohomologically unital $\AI$-functors.
$$
\begin{tikzcd}[arrow style=tikz,>=stealth,row sep=2em,column sep=3.3em]
\mathcal B \arrow[r,"\pi"] \arrow[d,"\mathcal F","\rotatebox{90}{$\simeq$}"']
& \mathcal D \arrow[d,"\mathcal H","\rotatebox{90}{$\simeq$}"']
& \mathcal C \arrow[l,swap,"\nu"]\arrow[d,"\mathcal G","\rotatebox{90}{$\simeq$}"']\\
\mathcal B'\arrow[r,swap,"\pi'"] & \mathcal D' & \mathcal C'\arrow[l,"\nu'"]
\end{tikzcd}
$$
Suppose that $\mathcal F$, $\mathcal G$ and $\mathcal H$ are quasi-equivalences
and fix $\AI$-natural isomorphisms
$$
\mathcal P:\mathcal F\comp\pi'\xrightarrow{\cong}\pi\comp\mathcal H,
\qquad
\mathcal Q:\nu\comp\mathcal H\xrightarrow{\cong}\mathcal G\comp\nu'.
$$
Then the induced $\AI$-functor
$$
\mathcal E:
\mathcal B\overset{\textnormal{h}}{\underset{\mathcal D}{\times}}\mathcal C
\longrightarrow
\mathcal B'\overset{\textnormal{h}}{\underset{\mathcal D'}{\times}}\mathcal C'
$$
is a quasi-equivalence.
Denote the projections of the target by $\beta',\gamma'$.
Then $\mathcal E\comp\beta'=\beta\comp\mathcal F$,
$\mathcal E\comp\gamma'=\gamma\comp\mathcal G$
and for each object $(b,c,\varphi)$ we have
\begin{align*}
\mathcal E_0(b,c,\varphi)&=(\mathcal F_0(b),\mathcal G_0(c),\varphi'),\\
[\varphi']&=[\mathcal P_0(b)]\comp[\mathcal H_1(\varphi)]\comp[\mathcal Q_0(c)]
\quad\text{in }H^0(\mathcal D').
\end{align*}
\end{cor}
\begin{proof}
By Definition A.9, we have $\AI$-natural transformations
$$
\beta\comp\mathcal F\comp\pi'
\xrightarrow{\beta\comp\mathcal P}
\beta\comp\pi\comp\mathcal H
\xrightarrow{\mathcal N\comp\mathcal H}
\gamma\comp\nu\comp\mathcal H
\xrightarrow{\gamma\comp\mathcal Q}
\gamma\comp\mathcal G\comp\nu'.
$$
They are $\AI$-natural isomorphisms by Proposition A.11.
Applying Proposition \ref{prop:FiberProductUniversalProperty}
to $\tilde{\beta}:=\beta\comp\mathcal F$,
$\tilde{\gamma}:=\gamma\comp\mathcal G$ and
$$
\tilde{\mathcal N}:=
\operatorm_2\Big(
\operatorm_2(\beta\comp\mathcal P,\mathcal N\comp\mathcal H),
\gamma\comp\mathcal Q
\Big),
$$
we obtain $\mathcal E$ with the desired projections.
Since $\mathcal N_0((b,c,\varphi))=-\varphi$, we have
$$
\varphi'=-\tilde{\mathcal N}_0((b,c,\varphi))
=\operatorm_2^{\mathcal D'}
\Big(
\operatorm_2^{\mathcal D'}(\mathcal P_0(b),\mathcal H_1(\varphi)),
\mathcal Q_0(c)
\Big).
$$

For $x_i=(b_i,c_i,\varphi_i)$,
$\mathcal E_1$ preserves the filtration in the proof of
Proposition \ref{prop:QuasiIsomorphismOfObjects}
and induces $\mathcal F_1\oplus\mathcal G_1$ on the quotient.
For $(0,0,h)\in\hom_{\mathcal A}(x_0,x_1)$, we have
$(\mathcal N\comp\mathcal H)_1(0,0,h)=\mathcal H_1(h)$,
as both projections of $(0,0,h)$ vanish.
In the formula for $\tilde{\mathcal N}_1(0,0,h)$,
only the term in which $\mathcal N\comp\mathcal H$ takes the input survives.
Since $(0,0,h)$ has degree $|h|+1$,
the sign contributed by $\gamma\comp\mathcal Q$ is $(-1)^{|h|}$
by Definition A.8.
Thus we have
$$
\tilde{\mathcal N}_1(0,0,h)
=(-1)^{|h|}\operatorm_2^{\mathcal D'}
\Big(
\operatorm_2^{\mathcal D'}(\mathcal P_0(b_0),\mathcal H_1(h)),
\mathcal Q_0(c_1)
\Big).
$$
It follows that the map induced on the cohomology of the subcomplex is
$$
[h]\longmapsto
[\mathcal P_0(b_0)]\comp[\mathcal H_1(h)]\comp[\mathcal Q_0(c_1)].
$$
This is an isomorphism since $\mathcal H$ is a quasi-equivalence
and $\mathcal P_0(b_0)$, $\mathcal Q_0(c_1)$ are quasi-isomorphisms.
The map $\mathcal F_1\oplus\mathcal G_1$ on the quotient is also a quasi-isomorphism.
Therefore, $\mathcal E$ is a quasi-embedding.

Take an object $(b',c',\psi)$ of the target.
Choose quasi-isomorphisms $f:\mathcal F_0(b)\rightarrow b'$
and $g:\mathcal G_0(c)\rightarrow c'$
by the essential surjectivity of $\mathcal F$ and $\mathcal G$.
Since $H^0(\mathcal H)$ is fully faithful,
there is a quasi-isomorphism $\varphi:\pi(b)\rightarrow\nu(c)$ such that
$$
[\mathcal H_1(\varphi)]
=[\mathcal P_0(b)]^{-1}\comp[\pi'_1(f)]\comp[\psi]
\comp[\nu'_1(g)]^{-1}\comp[\mathcal Q_0(c)]^{-1}.
$$
Then $[\varphi']\comp[\nu'_1(g)]=[\pi'_1(f)]\comp[\psi]$.
By Proposition \ref{prop:QuasiIsomorphismOfObjects},
$\mathcal E_0(b,c,\varphi)$ and $(b',c',\psi)$ are quasi-isomorphic to each other.
Therefore, $\mathcal E$ is essentially surjective.
\end{proof}

\section{Mayer--Vietoris gluing of \texorpdfstring{$\AI$}{A-infinity}-categories}
\label{sec:MayerVietorisGluingOfAICategories}

Balmer and Favi
\cite{BalmerFavi}
call a pair of mutually orthogonal thick subcategories of a triangulated category a
\emph{formal Mayer--Vietoris cover}.
They show that objects in the two idempotent-completed Verdier quotients can be glued along an isomorphism in the common quotient.
For Zariski descent in the setting of rigid 2-rings,
see also \cite[Theorem~D]{ABCSS25}.
We study this gluing problem for $\AI$-categories
to obtain Theorem \ref{thm:MayerVietoris}.

\subsection{Compatibility of fiber products and localizations of $\AI$-categories}
Let $\mathcal{A}$ be an $\AI$-category
and
$\mathfrak{t}_1$, $\mathfrak{t}_2\subset\mathcal{A}$
its full $\AI$-subcategories
such that $\left<\mathfrak{t}_1,\mathfrak{t}_2\right>$
is small.
Consider the following diagram of $\AI$-categories and $\AI$-functors:
$$
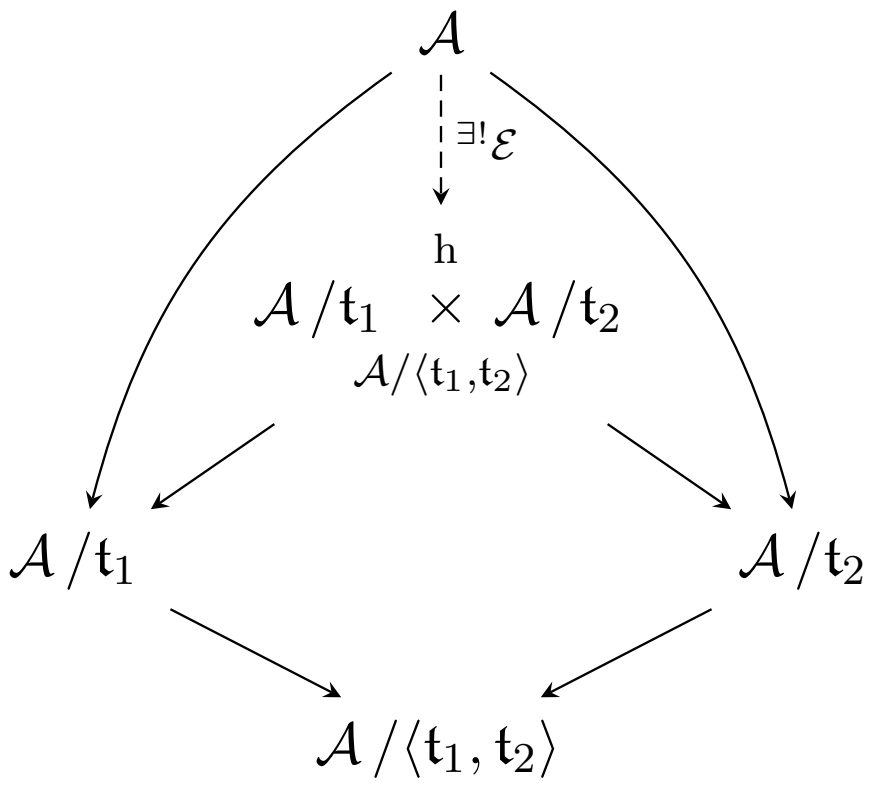
\begin{tikzcd}[arrow style=tikz,>=stealth,row sep=1.5em,column sep=1em]
&
\mathcal{A}
  \arrow[ldd, bend right=20, swap, ""]
  \arrow[rdd, bend left=20, ""]
  \arrow[d, dashed, "{^{\exists!}\mathcal{E}}"]
&
\\[3mm]
&
\mathcal{A}\left/\mathfrak{t}_1\right.\hspace{-3mm}\overset{\textnormal{h}}{\underset{\mathcal{A}\left/\left<\mathfrak{t}_1,\mathfrak{t}_2\right>\right.}{\begin{matrix}\times\end{matrix}}}\hspace{-3mm}\mathcal{A}\left/\mathfrak{t}_2\right.
  \arrow[ld, swap, ""]
  \arrow[rd, ""]
&
\\
\mathcal{A}\left/\mathfrak{t}_1\right.
  \arrow[rd, swap, ""]
&
&
\mathcal{A}\left/\mathfrak{t}_2\right.
  \arrow[ld, ""]
\\
&
\mathcal{A}\left/\left<\mathfrak{t}_1,\mathfrak{t}_2\right>\right.
&
\end{tikzcd}
$$
By the universal property of fiber products
(Proposition \ref{prop:FiberProductUniversalProperty})
and the fact that the $\AI$-functors
$
\mathcal{A}
\rightarrow\mathcal{A}/\mathfrak{t}_i
$
are strict
($i\in\left\{1,2\right\}$),
there is a strict $\AI$-functor
\begin{align}\label{eqn:LocalizationToFiberProductFunctor}
\begin{split}
\mathcal{E}
:
\mathcal{A}
&\ \xrightarrow{} \
\mathcal{A}\left/\mathfrak{t}_1\right.\hspace{-3mm}\overset{\textnormal{h}}{\underset{\mathcal{A}\left/\left<\mathfrak{t}_1,\mathfrak{t}_2\right>\right.}{\begin{matrix}\times\end{matrix}}}\hspace{-3mm}\mathcal{A}\left/\mathfrak{t}_2\right.,
\\[1mm]
L
&\ \mapsto \
\left(
L,L,-\id_{L}\in\hom_{\mathcal{A}/\left<\mathfrak{t}_1,\mathfrak{t}_2\right>}^0(L,L)
\right),
\\[1mm]
p
&\ \mapsto \
(p,p,0).
\end{split}
\end{align}
In this subsection,
we will show that $\mathcal{E}$ is a quasi-equivalence
provided that
$\mathfrak{t}_1$ and $\mathfrak{t}_2$
are \emph{cohomologically orthogonal} in $\mathcal{A}$,
i.e.,
$$
\Hom_{H^\ast(\mathcal{A})}(\mathfrak{t}_1,\mathfrak{t}_2)
=0
\quad\text{and}\quad
\Hom_{H^\ast(\mathcal{A})}(\mathfrak{t}_2,\mathfrak{t}_1)
=0.
$$

\begin{prop}\label{prop:MayerVietorisEmbedding}
Let $\mathcal{A}$ be an $\AI$-category
and
$\mathfrak{t}_1$, $\mathfrak{t}_2\subset\mathcal{A}$
its full $\AI$-subcategories
such that $\left<\mathfrak{t}_1,\mathfrak{t}_2\right>$
is small,
and
$\hom_{\mathcal{A}}(\mathfrak{t}_1,\mathfrak{t}_2)=0$,
$\hom_{\mathcal{A}}(\mathfrak{t}_2,\mathfrak{t}_1)=0$.
Then the induced strict $\AI$-functor
$$
\mathcal{E}:
\mathcal{A}
\ \xhookrightarrow{} \
\mathcal{A}\left/\mathfrak{t}_1\right.\hspace{-3mm}\overset{\textnormal{h}}{\underset{\mathcal{A}\left/\left<\mathfrak{t}_1,\mathfrak{t}_2\right>\right.}{\begin{matrix}\times\end{matrix}}}\hspace{-3mm}\mathcal{A}\left/\mathfrak{t}_2\right.
$$
is cohomologically fully faithful.
\end{prop}

\begin{proof}
Note that $\mathcal{E}$ maps a morphism
$p\in\hom_{\mathcal{A}}(L_0,L_1)$
to a morphism
\begin{align*}
\mathcal{E}(p)
=
(p,p,0)
&\in
\hom_{
\mathcal{A}\left/\mathfrak{t}_1\right.\hspace{-3mm}\overset{\textnormal{h}}{\underset{\mathcal{A}\left/\left<\mathfrak{t}_1,\mathfrak{t}_2\right>\right.}{\begin{matrix}\times\end{matrix}}}\hspace{-3mm}\mathcal{A}\left/\mathfrak{t}_2\right.
}
\left(
(L_0,L_0,-\id_{L_0}),
(L_1,L_1,-\id_{L_1})
\right)
\\
&=
\hom_{\mathcal{A}/\mathfrak{t}_1}(L_0,L_1)
\oplus
\hom_{\mathcal{A}/\mathfrak{t}_2}(L_0,L_1)
\oplus
\hom_{\mathcal{A}/\left<\mathfrak{t}_1,\mathfrak{t}_2\right>}(L_0,L_1).
\end{align*}

To show that $\mathcal{E}$ is cohomologically faithful,
suppose that
$\mathcal{E}(p)$
is a coboundary
in
$
\mathcal{A}\left/\mathfrak{t}_1\right.\hspace{-3mm}\overset{\textnormal{h}}{\underset{\mathcal{A}\left/\left<\mathfrak{t}_1,\mathfrak{t}_2\right>\right.}{\begin{matrix}\times\end{matrix}}}\hspace{-3mm}\mathcal{A}\left/\mathfrak{t}_2\right.,
$
that is,
$$
\mathcal{E}(p)
=
\operatorm_1^{
\mathcal{A}\left/\mathfrak{t}_1\right.\hspace{-3mm}\overset{\textnormal{h}}{\underset{\mathcal{A}\left/\left<\mathfrak{t}_1,\mathfrak{t}_2\right>\right.}{\begin{matrix}\times\end{matrix}}}\hspace{-3mm}\mathcal{A}\left/\mathfrak{t}_2\right.
}
(f,g,h)
$$
for some
$
(f,g,h)
\in
\hom_{\mathcal{A}/\mathfrak{t}_1}(L_0,L_1)
\oplus
\hom_{\mathcal{A}/\mathfrak{t}_2}(L_0,L_1)
\oplus
\hom_{\mathcal{A}/\left<\mathfrak{t}_1,\mathfrak{t}_2\right>}(L_0,L_1).
$
Equivalently,
we have
\begin{equation}\label{eqn:CoboundaryEquation}
(p,p,0)
=
\left(
\operatorm_1^{\mathcal{A}\left/\mathfrak{t}_1\right.}
(f),\
\operatorm_1^{\mathcal{A}\left/\mathfrak{t}_2\right.}
(g),\
-
g
+
f
-
\operatorm_1^{\mathcal{A}\left/\left<\mathfrak{t}_1,\mathfrak{t}_2\right>\right.}(h)
\right).
\end{equation}
We need to show that $p$ is also a coboundary in $\mathcal{A}$,
i.e.,
$p=\operatorm_1^{\mathcal{A}}(p')$
for some
$p'\in\hom_{\mathcal{A}}(L_0,L_1)$.

We denote by
$$
\adjustbox{max width=\linewidth}{$\displaystyle
\hom_{\mathcal{A}/\mathfrak{t}_i}(L_0,L_1)_{\ge2}
:=
\bigoplus_{
\begin{matrix}
l\ge2
\\
T_1,\dots,T_{l-1}\in \mathfrak{t}_i
\end{matrix}
}
\hom_{\mathcal{A}}(L_0,T_1)
\otimes
\hom_{\mathcal{A}}(T_1,T_2)
\otimes
\cdots
\otimes
\hom_{\mathcal{A}}(T_{l-2},T_{l-1})
\otimes
\hom_{\mathcal{A}}(T_{l-1},L_1).
$}
$$
for $i\in\left\{1,2\right\}$.
Then we have filtrations
\begin{align*}
\hom_{\mathcal{A}/\mathfrak{t}_i}(L_0,L_1)
&=
\hom_{\mathcal{A}}(L_0,L_1)
\oplus
\hom_{\mathcal{A}/\mathfrak{t}_i}(L_0,L_1)_{\ge2}
\qquad(i\in\left\{1,2\right\}),
\\[2mm]
\hom_{\mathcal{A}/\left<\mathfrak{t}_1,\mathfrak{t}_2\right>}(L_0,L_1)
&=
\hom_{\mathcal{A}}(L_0,L_1)
\oplus
\hom_{\mathcal{A}/\mathfrak{t}_1}(L_0,L_1)_{\ge2}
\oplus
\hom_{\mathcal{A}/\mathfrak{t}_2}(L_0,L_1)_{\ge2}
\end{align*}
since
$\hom_{\mathcal{A}}(\mathfrak{t}_1,\mathfrak{t}_2)=0$,
$\hom_{\mathcal{A}}(\mathfrak{t}_2,\mathfrak{t}_1)=0$,
and hence
$\mathfrak{t}_1\cap\mathfrak{t}_2\simeq\left\{0\right\}$.
Correspondingly,
morphisms are decomposed as
\begin{align}\label{eqn:MorphismsDecomposition}
\begin{split}
f
=&
f_0 + f_1
\in
\hom_{\mathcal{A}}(L_0,L_1)
\oplus
\hom_{\mathcal{A}/\mathfrak{t}_1}(L_0,L_1)_{\ge2},
\\[2mm]
g
=&
g_0 + g_2
\in
\hom_{\mathcal{A}}(L_0,L_1)
\oplus
\hom_{\mathcal{A}/\mathfrak{t}_2}(L_0,L_1)_{\ge2},
\\[2mm]
h
=&
h_0 + h_1 + h_2
\in
\hom_{\mathcal{A}}(L_0,L_1)
\oplus
\hom_{\mathcal{A}/\mathfrak{t}_1}(L_0,L_1)_{\ge2}
\oplus
\hom_{\mathcal{A}/\mathfrak{t}_2}(L_0,L_1)_{\ge2},
\\[2mm]
\operatorm_1^{\mathcal{A}\left/\left<\mathfrak{t}_1,\mathfrak{t}_2\right>\right.}(h)
=&
\left(
\operatorm_1^{\mathcal{A}\left/\left<\mathfrak{t}_1,\mathfrak{t}_2\right>\right.}(h)
\right)_0
+
\left(
\operatorm_1^{\mathcal{A}\left/\left<\mathfrak{t}_1,\mathfrak{t}_2\right>\right.}(h)
\right)_1
+
\left(
\operatorm_1^{\mathcal{A}\left/\left<\mathfrak{t}_1,\mathfrak{t}_2\right>\right.}(h)
\right)_2
\\[2mm]
&\in
\hom_{\mathcal{A}}(L_0,L_1)
\oplus
\hom_{\mathcal{A}/\mathfrak{t}_1}(L_0,L_1)_{\ge2}
\oplus
\hom_{\mathcal{A}/\mathfrak{t}_2}(L_0,L_1)_{\ge2}.
\end{split}
\end{align}

Comparing each component in the equation
$$
\operatorm_1^{\mathcal{A}\left/\left<\mathfrak{t}_1,\mathfrak{t}_2\right>\right.}(h)
=
f-g
=
f_0-g_0+f_1-g_2
$$
from (\ref{eqn:CoboundaryEquation}),
we have
\begin{equation}\label{eqn:CobouncaryEquationComponentwise}
\left(
\operatorm_1^{\mathcal{A}\left/\left<\mathfrak{t}_1,\mathfrak{t}_2\right>\right.}(h)
\right)_0
=f_0-g_0,
\quad
\left(
\operatorm_1^{\mathcal{A}\left/\left<\mathfrak{t}_1,\mathfrak{t}_2\right>\right.}(h)
\right)_1
=f_1,
\quad
\left(
\operatorm_1^{\mathcal{A}\left/\left<\mathfrak{t}_1,\mathfrak{t}_2\right>\right.}(h)
\right)_2
=
-g_2.
\end{equation}

In the case $h=h_0\in\hom_{\mathcal{A}}(L_0,L_1)$,
we have
$
\operatorm_1^{\mathcal{A}/\left<\mathfrak{t}_1,\mathfrak{t}_2\right>}(h)
=
\operatorm_1^{\mathcal{A}}(h_0)
\in
\hom_{\mathcal{A}}(L_0,L_1).
$
It follows from
(\ref{eqn:CobouncaryEquationComponentwise})
that
$$
f_0 - g_0
=
\operatorm_1^{\mathcal{A}/\left<\mathfrak{t}_1,\mathfrak{t}_2\right>}(h),
\quad
f_1 = 0,
\quad
g_2 = 0.
$$
Therefore,
$
p
=
\operatorm_1^{\mathcal{A}/\mathfrak{t}_1}(f)
=\operatorm_1^{\mathcal{A}}(f_0)
$
is a coboundary in $\mathcal{A}$.

In the case
$
h
=
h_1
\in
\hom_{\mathcal{A}/\mathfrak{t}_1}(L_0,L_1)_{\ge2}
$
where
$$
h_1
:=
k_1\bullet\cdots\bullet k_l
\in
\hom_{\mathcal{A}}(L_0,T_1)
\otimes
\hom_{\mathcal{A}}(T_1,T_2)
\otimes\cdots\otimes
\hom_{\mathcal{A}}(T_{l-2},T_{l-1})
\otimes
\hom_{\mathcal{A}}(T_{l-1},L_1)
$$
for some
$l\ge2$
and
$T_1,\dots,T_{l-1}\in \mathfrak{t}_1$,
we have
$$
\adjustbox{max width=\linewidth}{$\displaystyle
\operatorm_1^{\mathcal{A}\left/\left<\mathfrak{t}_1,\mathfrak{t}_2\right>\right.}(h)
=
\operatorm_l^\mathcal{A}(k_1,\dots,k_l)
+
\sum_{
\begin{matrix}
0\le p< q \le l
\\
(p,q)\ne(0,l)
\end{matrix}
}
(-1)^{
|k_1|+\cdots+|k_p|-p
}
\
k_1\bullet \cdots \bullet k_p \bullet
\operatorm_{q-p}^{\mathcal{A}}
(k_{p+1},\dots,k_q)
\bullet k_{q+1} \bullet \cdots \bullet k_l.
$}
$$
It follows from
(\ref{eqn:CobouncaryEquationComponentwise})
that
$
f_0-g_0
=
\operatorm_l^{\mathcal{A}}(k_1,\dots,k_l),
$
$g_2=0$,
and
$$
f_1
=
\sum_{
\begin{matrix}
0\le p< q \le l
\\
(p,q)\ne(0,l)
\end{matrix}
}
(-1)^{
|k_1|+\cdots+|k_p|-p
}
k_1\bullet \cdots \bullet k_p \bullet
\operatorm_{q-p}^{\mathcal{A}}
(k_{p+1},\dots,k_q)
\bullet k_{q+1} \bullet \cdots \bullet k_l.
$$
Therefore,
\begin{align*}
p
=
\operatorm_1^{\mathcal{A}\left/\mathfrak{t}_1\right.}(f_1)
&=
\sum_{
\begin{matrix}
0\le p< q \le l
\\
(p,q)\ne(0,l)
\end{matrix}
}
(-1)^{
|k_1|+\cdots+|k_p|-p
}
\operatorm^\mathcal{A}
\left(
k_1,\cdots,k_p,
\operatorm_{q-p}^{\mathcal{A}}
(k_{p+1},\dots,k_q),
k_{q+1},\cdots,k_l
\right)
\\[2mm]
&=
-
\operatorm_1^\mathcal{A}
\left(
\operatorm_l^\mathcal{A}(k_1,\dots,k_l)
\right)
\quad
(\because\text{ $\AI$-equations for $\mathcal{A}$})
\end{align*}
is a coboundary in $\mathcal{A}$.

The case $h=h_2\in\hom_{\mathcal{A}/\mathfrak{t}_2}(L_0,L_1)_{\ge2}$
is treated in a similar way,
and
the general case follows from the linearity.

To show that $\mathcal{E}$ is cohomologically full,
suppose that
$$
(f,g,h)
\in
\hom_{\mathcal{A}/\mathfrak{t}_1}(L_0,L_1)
\oplus
\hom_{\mathcal{A}/\mathfrak{t}_2}(L_0,L_1)
\oplus
\hom_{\mathcal{A}/\left<\mathfrak{t}_1,\mathfrak{t}_2\right>}(L_0,L_1)
$$
is a cocycle
in
$
\mathcal{A}\left/\mathfrak{t}_1\right.\hspace{-3mm}\overset{\textnormal{h}}{\underset{\mathcal{A}\left/\left<\mathfrak{t}_1,\mathfrak{t}_2\right>\right.}{\begin{matrix}\times\end{matrix}}}\hspace{-3mm}\mathcal{A}\left/\mathfrak{t}_2\right.,
$
that is,
\begin{equation}\label{eqn:CocycleEquation}
0
=
\operatorm_1^{
\mathcal{A}\left/\mathfrak{t}_1\right.\hspace{-3mm}\overset{\textnormal{h}}{\underset{\mathcal{A}\left/\left<\mathfrak{t}_1,\mathfrak{t}_2\right>\right.}{\times}}\hspace{-3mm}\mathcal{A}\left/\mathfrak{t}_2\right.
}
(f,g,h)
=
\left(
\operatorm_1^{\mathcal{A}\left/\mathfrak{t}_1\right.}
(f),\
\operatorm_1^{\mathcal{A}\left/\mathfrak{t}_2\right.}
(g),\
f
-
g
-
\operatorm_1^{\mathcal{A}\left/\left<\mathfrak{t}_1,\mathfrak{t}_2\right>\right.}(h)
\right).
\end{equation}
We need to show that
$[(f,g,h)] = [\mathcal{E}(p)]$
for some cocycle
$p\in\hom_{\mathcal{A}}(L_0,L_1)$, that is,
$\operatorm_1^{\mathcal{A}}(p)=0$
and
there is
$(f',g',h')$
such that
$$
\mathcal{E}(p)
=
(f,g,h)
+
\operatorm_1^{
\mathcal{A}\left/\mathfrak{t}_1\right.\hspace{-3mm}\overset{\textnormal{h}}{\underset{\mathcal{A}\left/\left<\mathfrak{t}_1,\mathfrak{t}_2\right>\right.}{\times}}\hspace{-3mm}\mathcal{A}\left/\mathfrak{t}_2\right.
}
(f',g',h'),
$$
or equivalently,
\begin{equation}\label{eqn:CohomologicalImage}
(p,p,0)
=
(f,g,h)
+
\left(
\operatorm_1^{\mathcal{A}\left/\mathfrak{t}_1\right.}
(f'),\
\operatorm_1^{\mathcal{A}\left/\mathfrak{t}_2\right.}
(g'),\
f'
-
g'
-
\operatorm_1^{\mathcal{A}\left/\left<\mathfrak{t}_1,\mathfrak{t}_2\right>\right.}(h')
\right).
\end{equation}

As in (\ref{eqn:MorphismsDecomposition}),
we have a decomposition of $h$ given by
$$
h
=
h_0 + h_1 + h_2
\in
\hom_{\mathcal{A}}(L_0,L_1)
\oplus
\hom_{\mathcal{A}/\mathfrak{t}_1}(L_0,L_1)_{\ge2}
\oplus
\hom_{\mathcal{A}/\mathfrak{t}_2}(L_0,L_1)_{\ge2}.
$$
Define
$$
f':=-h_0-h_1,
\quad
g':=h_2,
\quad
h':=0.
$$
From
(\ref{eqn:CocycleEquation}),
we have
$$
f-g
=
\operatorm_1^{\mathcal{A}\left/\left<\mathfrak{t}_1,\mathfrak{t}_2\right>\right.}(h)
=
\operatorm_1^{\mathcal{A}\left/\left<\mathfrak{t}_1,\mathfrak{t}_2\right>\right.}(-f'+g'),
$$
which yields
$$
p
:=
f
+
\operatorm_1^{\mathcal{A}\left/\mathfrak{t}_1\right.}(f')
=
g
+
\operatorm_1^{\mathcal{A}\left/\mathfrak{t}_2\right.}(g')
\quad\textnormal{in}\quad
\mathcal{A}\left/\left<\mathfrak{t}_1,\mathfrak{t}_2\right>\right..
$$

Note that
\begin{align*}
p
&=
f
+
\operatorm_1^{\mathcal{A}\left/\mathfrak{t}_1\right.}(f')
\in
\hom_{\mathcal{A}}(L_0,L_1)
\oplus
\hom_{\mathcal{A}/\mathfrak{t}_1}(L_0,L_1)_{\ge2},
\\[1mm]
p
&=
g
+
\operatorm_1^{\mathcal{A}\left/\mathfrak{t}_2\right.}(g')
\in
\hom_{\mathcal{A}}(L_0,L_1)
\oplus
\hom_{\mathcal{A}/\mathfrak{t}_2}(L_0,L_1)_{\ge2},
\end{align*}
and therefore,
we have
$p\in\hom_{\mathcal{A}}(L_0,L_1)$.
It is a cocycle
in $\mathcal{A}/\mathfrak{t}_1$
since
$\operatorm_1^{\mathcal{A}/\mathfrak{t}_1}(f)=0$
from
(\ref{eqn:CocycleEquation}),
and hence a cocycle in $\mathcal{A}$.
It satisfies
(\ref{eqn:CohomologicalImage})
by definition.
\end{proof}

\begin{thm}\label{thm:MayerVietorisEssentiallySurjective}
Let $\mathcal{A}$ be a pre-triangulated $\AI$-category
and
$\mathfrak{t}_1$, $\mathfrak{t}_2\subset\mathcal{A}$
its full $\AI$-subcategories
such that $\left<\mathfrak{t}_1,\mathfrak{t}_2\right>$
is small,
and
$\hom_{\mathcal{A}}(\mathfrak{t}_1,\mathfrak{t}_2)=0$,
$\hom_{\mathcal{A}}(\mathfrak{t}_2,\mathfrak{t}_1)=0$.
Then the induced strict $\AI$-functor
$$
\mathcal{E}:
\mathcal{A}
\ \xhookrightarrow{} \
\mathcal{A}\left/\mathfrak{t}_1\right.\hspace{-3mm}\overset{\textnormal{h}}{\underset{\mathcal{A}\left/\left<\mathfrak{t}_1,\mathfrak{t}_2\right>\right.}{\begin{matrix}\times\end{matrix}}}\hspace{-3mm}\mathcal{A}\left/\mathfrak{t}_2\right.
$$
is essentially surjective.
In particular,
it is a quasi-equivalence of $\AI$-categories.
\end{thm}
\begin{proof}
Let
$\left(L_1,L_2,\varphi\in\hom_{\mathcal{A}/\left<\mathfrak{t}_1,\mathfrak{t}_2\right>}^0(L_1,L_2)\right)$
be an object of
$
\mathcal{A}\left/\mathfrak{t}_1\right.\hspace{-3mm}\overset{\textnormal{h}}{\underset{\mathcal{A}\left/\left<\mathfrak{t}_1,\mathfrak{t}_2\right>\right.}{\begin{matrix}\times\end{matrix}}}\hspace{-3mm}\mathcal{A}\left/\mathfrak{t}_2\right.,
$
where
$L_i\in\Ob(\mathcal{A})=\Ob(\mathcal{A}/\mathfrak{t}_i)$
($i\in\left\{1,2\right\}$),
and
$\varphi$ is a quasi-isomorphism between their images in
$\mathcal{A}/\left<\mathfrak{t}_1,\mathfrak{t}_2\right>$.
This implies that
$L_1$ and $L_2$ are
isomorphic in the triangulated category
$
H^0\left(\mathcal{A}/\left<\mathfrak{t}_1,\mathfrak{t}_2\right>\right)
\simeq
H^0(\mathcal{A})/H^0(\left<\mathfrak{t}_1,\mathfrak{t}_2\right>)
$,
where the latter denotes the Verdier quotient.
Following the definition of the Verdier quotient,
we know that there is an
object
$N\in \Ob(\mathcal{A})$
and closed morphisms
$\bm{f}_i\in \Hom_{H^0(\mathcal{A})}(N,L_i)$
such that
$\Cone(\bm{f}_i)\in\left<\mathfrak{t}_1,\mathfrak{t}_2\right>$
($i\in\left\{1,2\right\}$)
and
$
[\varphi]
=
\bm{f}_1^{-1}\comp\bm{f}_2
$
in
$
H^0\left(\mathcal{A}/\left<\mathfrak{t}_1,\mathfrak{t}_2\right>\right)
$:
$$
L_1\xleftarrow{\bm{f}_1} N \xrightarrow{\bm{f}_2} L_2
$$

Since
$\hom_{\mathcal{A}}(\mathfrak{t}_1,\mathfrak{t}_2)=0$,
$\hom_{\mathcal{A}}(\mathfrak{t}_2,\mathfrak{t}_1)=0$,
and hence
$\mathfrak{t}_1\cap\mathfrak{t}_2\simeq\left\{0\right\}$,
we have
$
\left<\mathfrak{t}_1,\mathfrak{t}_2\right>
\simeq
\mathfrak{t}_1\oplus \mathfrak{t}_2,
$
and hence the objects are decomposed as
\begin{equation}\label{eqn:ConeDecomposition}
\Cone(\bm{f}_1)
\cong
M_1\oplus K_2
\quad
\text{and}
\quad
\Cone(\bm{f}_2)
\cong
K_1\oplus M_2
\end{equation}
for some
$K_i$, $M_i\in\mathfrak{t}_i$
($i\in\left\{1,2\right\}$).
These yield distinguished triangles
\begin{equation}\label{eqn:DistinguishedTriangle1}
K_2
\rightarrow
\Cone(\bm{f}_1)
\rightarrow
M_1
\rightarrow
K_2[1]
\quad
\text{and}
\quad
K_1
\rightarrow
\Cone(\bm{f}_2)
\rightarrow
M_2
\rightarrow
K_1[1].
\end{equation}
In addition,
the distinguished triangles
$
N
\xrightarrow{\bm{f}_i}
L_i
\rightarrow
\Cone(\bm{f}_i)
\xrightarrow{\bm{u}_i}
N[1]
$
($i\in\left\{1,2\right\}$)
gives another ones
\begin{equation}\label{eqn:DistinguishedTriangle2}
\adjustbox{max width=\dimexpr\linewidth-3.4em\relax}{$\displaystyle
\Cone(\bm{f}_1)
\xrightarrow{\bm{u}_1}
N[1]
\xrightarrow{\bm{f}_1[1]}
L_1[1]
\rightarrow
\Cone(\bm{f}_1)[1]
\quad\text{and}\quad
\Cone(\bm{f}_2)
\xrightarrow{\bm{u}_2}
N[1]
\xrightarrow{\bm{f}_2[1]}
L_2[1]
\rightarrow
\Cone(\bm{f}_2)[1].
$}
\end{equation}
Under the identification
(\ref{eqn:ConeDecomposition}),
the morphisms $u_1$ and $u_2$ are decomposed as
$$
\bm{u}_1
=:
\setlength{\arraycolsep}{2.5pt}
\begin{pmatrix}
\bm{u}_1'
\\[1mm]
\bm{u}_1''
\end{pmatrix}
:
M_1\oplus K_2
\rightarrow
N[1]
\quad\text{and}\quad
\bm{u}_2
=:
\setlength{\arraycolsep}{2.5pt}
\begin{pmatrix}
\bm{u}_2'
\\[1mm]
\bm{u}_2''
\end{pmatrix}
:
K_1\oplus M_2
\rightarrow
N[1],
$$
which yield distinguished triangles
\begin{equation}\label{eqn:DistinguishedTriangle3}
K_2
\xrightarrow{\bm{u}_1''}
N[1]
\xrightarrow{\bm{\imath}_1}
\Cone(\bm{u}_1'')
\rightarrow
K_2[1]
\quad
\text{and}
\quad
K_1
\xrightarrow{\bm{u}_2'}
N[1]
\xrightarrow{\bm{\imath}_2}
\Cone(\bm{u}_2')
\rightarrow
K_1[1].
\end{equation}

Distinguished triangles
(\ref{eqn:DistinguishedTriangle1}),
(\ref{eqn:DistinguishedTriangle2}),
and
(\ref{eqn:DistinguishedTriangle3})
yields
the following octahedrons:
$$
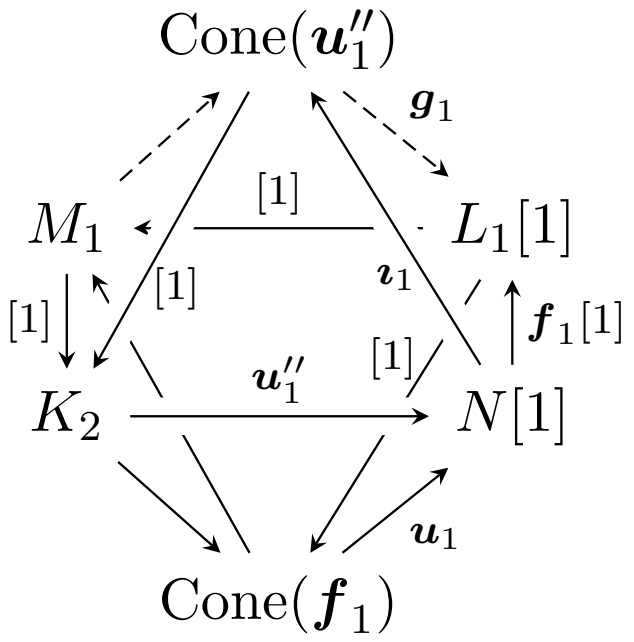
\begin{tikzcd}[arrow style=tikz,>=stealth,row sep=1.5em,column sep=0em]
&
\Cone(\bm{u}_1'')
  \arrow[rd, dashed, "\bm{g}_1"]
&
\\[0mm]
M_1
  \arrow[ru, dashed]
  \arrow[d, "\text{$[1]$}"']
  \arrow[rdd, <-]
&
&
L_1[1]
  \arrow[ll, "\text{$[1]$}"']
  \arrow[ldd, "\text{$[1]$}"'{pos=0.37, inner sep=0pt}]
\\
K_2
  \arrow[rd, swap, ""]
  \arrow[rr, crossing over, "\bm{u}_1''"]
  \arrow[ruu, <-, crossing over, "\text{$[1]$}"'{pos=0.37, inner sep=0pt}]
&
&
N[1]
  \arrow[u, "\bm{f}_1\text{$[1]$}"']
  \arrow[luu, ->, crossing over, "\bm{\imath}_1"{pos=0.37, inner sep=0pt}]
\\
&
\Cone(\bm{f}_1)
  \arrow[ru, "\bm{u}_1"']
&
\end{tikzcd}
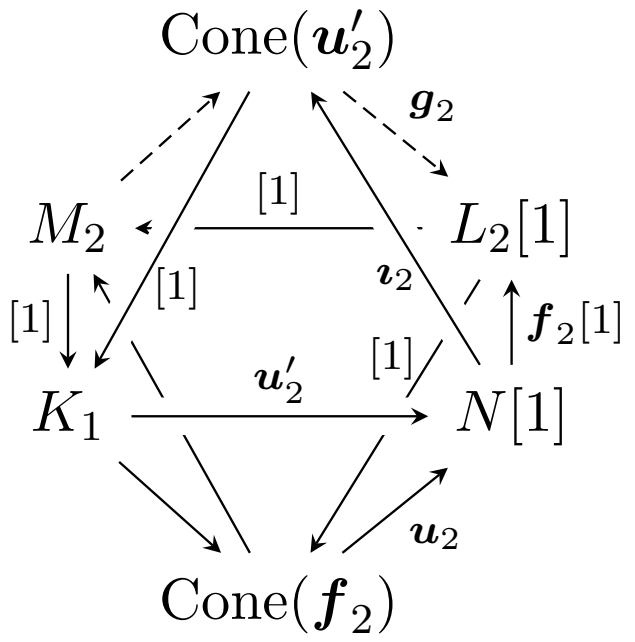
\hspace{20mm}
\begin{tikzcd}[arrow style=tikz,>=stealth,row sep=1.5em,column sep=0em]
&
\Cone(\bm{u}_2')
  \arrow[rd, dashed, "\bm{g}_2"]
&
\\[0mm]
M_2
  \arrow[ru, dashed]
  \arrow[d, "\text{$[1]$}"']
  \arrow[rdd, <-]
&
&
L_2[1]
  \arrow[ll, "\text{$[1]$}"']
  \arrow[ldd, "\text{$[1]$}"'{pos=0.37, inner sep=0pt}]
\\
K_1
  \arrow[rd, swap, ""]
  \arrow[rr, crossing over, "\bm{u}_2'"]
  \arrow[ruu, <-, crossing over, "\text{$[1]$}"'{pos=0.37, inner sep=0pt}]
&
&
N[1]
  \arrow[u, "\bm{f}_2\text{$[1]$}"']
  \arrow[luu, ->, crossing over, "\bm{\imath}_2"{pos=0.37, inner sep=0pt}]
\\
&
\Cone(\bm{f}_2)
  \arrow[ru, "\bm{u}_2"']
&
\end{tikzcd}
$$
The octahedral axiom gives distinguished triangles
\begin{equation*}
M_1
\rightarrow
\Cone(\bm{u}_1'')
\xrightarrow{\bm{g}_1}
L_1[1]
\rightarrow
M_1[1]
\quad
\text{and}
\quad
M_2
\rightarrow
\Cone(\bm{u}_2')
\xrightarrow{\bm{g}_2}
L_2[1]
\rightarrow
M_2[1],
\end{equation*}
or equivalently,
\begin{equation*}\label{eqn:DistinguishedTriangle4}
L_1
\xrightarrow{}
M_1
\rightarrow
\Cone(\bm{u}_1'')
\xrightarrow{\bm{g}_1}
L_1[1]
\quad
\text{and}
\quad
L_2
\xrightarrow{}
M_2
\rightarrow
\Cone(\bm{u}_2')
\xrightarrow{\bm{g}_2}
L_2[1].
\end{equation*}
Therefore,
we obtain isomorphisms
\begin{equation}\label{eqn:ConeIsomorphisms}
\Cone(\bm{u}_1'')
\cong
\Cone(L_1\xrightarrow{} M_1)
\quad
\text{and}
\quad
\Cone(\bm{u}_2')
\cong
\Cone(L_2\xrightarrow{} M_2)
\quad
\text{in }
H^0(\Tw\mathcal{A}).
\end{equation}
We also know that
$
\bm{f}_i[1]
=
\bm{\imath}_i\comp\bm{g}_i
$
($i\in\left\{1,2\right\}$)
from the commutativity,
and that
$\bm{g}_i$ becomes an isomorphism in
$H^0(\mathcal{A}/\mathfrak{t}_i)$
as $M_i\in\mathfrak{t}_i$ becomes a zero object there.

On the other hand,
denoting by
$$
L:=
\Cone\Bigg(
K_1\oplus K_2
\xrightarrow{
\setlength{\arraycolsep}{2.5pt}
\begin{psmallmatrix}
\bm{u}_2'
\\[1mm]
\bm{u}_1''
\end{psmallmatrix}
}
N[1]
\Bigg)[-1],
$$
the distinguished triangles
$$
K_2
\rightarrow
K_1\oplus K_2
\rightarrow K_1
\rightarrow
K_2[1]
\quad\text{and}\quad
K_1
\rightarrow
K_1\oplus K_2
\rightarrow
K_2
\rightarrow
K_1[1],
$$
$$
K_1\oplus K_2
\xrightarrow{
\setlength{\arraycolsep}{2.5pt}
\begin{psmallmatrix}
\bm{u}_2'
\\[1mm]
\bm{u}_1''
\end{psmallmatrix}
}
N[1]
\xrightarrow{\bm{p}[1]}
L[1]
\rightarrow
K_1[1]\oplus K_2[1],
$$
$$
K_2
\xrightarrow{\bm{u}_1''}
N[1]
\xrightarrow{\bm{\imath}_1}
\Cone(\bm{u}_1'')
\rightarrow
K_2[1]
\quad\text{and}\quad
K_1
\xrightarrow{\bm{u}_2'}
N[1]
\xrightarrow{\bm{\imath}_2}
\Cone(\bm{u}_2')
\rightarrow
K_1[1]
$$
yields the following octahedron:
$$
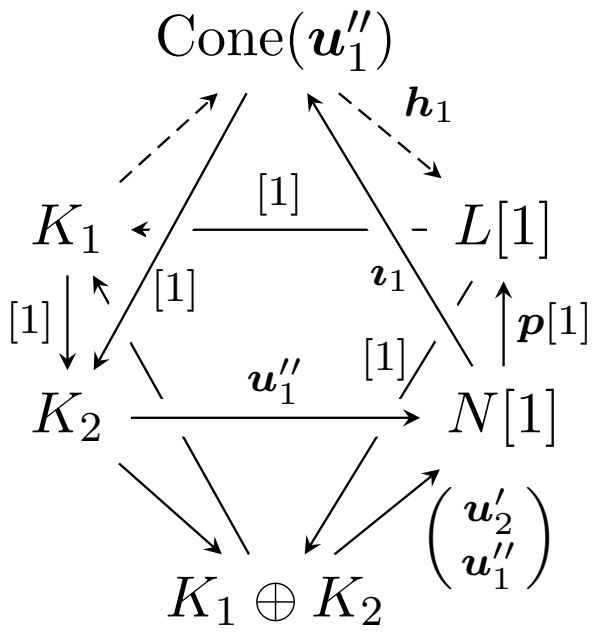
\begin{tikzcd}[arrow style=tikz,>=stealth,row sep=1.5em,column sep=0em]
&
\Cone(\bm{u}_1'')
  \arrow[rd, dashed, "\bm{h}_1"]
&
\\[0mm]
K_1
  \arrow[ru, dashed]
  \arrow[d, "\text{$[1]$}"']
  \arrow[rdd, <-]
&
&
L[1]
  \arrow[ll, "\text{$[1]$}"']
  \arrow[ldd, "\text{$[1]$}"'{pos=0.37, inner sep=0pt}]
\\
K_2
  \arrow[rd, swap, ""]
  \arrow[rr, crossing over, "\bm{u}_1''"]
  \arrow[ruu, <-, crossing over, "\text{$[1]$}"'{pos=0.37, inner sep=0pt}]
&
&
N[1]
  \arrow[u, "\bm{p}\text{$[1]$}"']
  \arrow[luu, ->, crossing over, "\bm{\imath}_1"{pos=0.37, inner sep=0pt}]
\\
&
K_1\oplus K_2
  \arrow[ru, "
\begin{psmallmatrix}
\bm{u}_2'
\\
\bm{u}_1''
\end{psmallmatrix}
"'{pos=0.8, inner sep=0pt}]
&
\end{tikzcd}
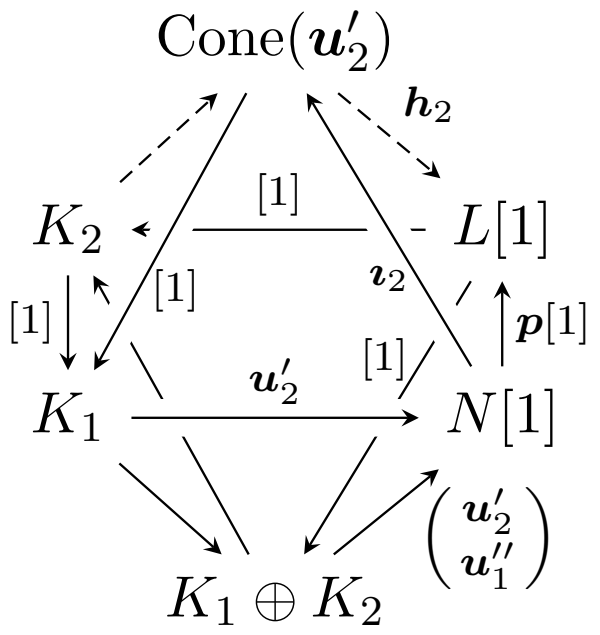
\hspace{20mm}
\begin{tikzcd}[arrow style=tikz,>=stealth,row sep=1.5em,column sep=0em]
&
\Cone(\bm{u}_2')
  \arrow[rd, dashed, "\bm{h}_2"]
&
\\[0mm]
K_2
  \arrow[ru, dashed]
  \arrow[d, "\text{$[1]$}"']
  \arrow[rdd, <-]
&
&
L[1]
  \arrow[ll, "\text{$[1]$}"']
  \arrow[ldd, "\text{$[1]$}"'{pos=0.37, inner sep=0pt}]
\\
K_1
  \arrow[rd, swap, ""]
  \arrow[rr, crossing over, "\bm{u}_2'"]
  \arrow[ruu, <-, crossing over, "\text{$[1]$}"'{pos=0.37, inner sep=0pt}]
&
&
N[1]
  \arrow[u, "\bm{p}\text{$[1]$}"']
  \arrow[luu, ->, crossing over, "\bm{\imath}_2"{pos=0.37, inner sep=0pt}]
\\
&
K_1\oplus K_2
  \arrow[ru, "
\begin{psmallmatrix}
\bm{u}_2'
\\
\bm{u}_1''
\end{psmallmatrix}
"'{pos=0.8, inner sep=0pt}]
&
\end{tikzcd}
$$
The octahedral axiom gives
distinguished triangles
$$
K_1
\xrightarrow{}
\Cone(\bm{u}_1'')
\xrightarrow{\bm{h}_1}
L[1]
\rightarrow
K_1[1]
\quad\text{and}\quad
K_2
\xrightarrow{}
\Cone(\bm{u}_2')
\xrightarrow{\bm{h}_2}
L[1]
\rightarrow
K_2[1],
$$
and hence we have isomorphisms
$$
L[1]
\cong
\Cone(K_1\xrightarrow{} \Cone(\bm{u}_1''))
\cong
\Cone(K_2\xrightarrow{} \Cone(\bm{u}_2'))
\quad\text{in }
H^0(\mathcal{A}).
$$
Using isomorphisms
(\ref{eqn:ConeIsomorphisms}),
we obtain isomorphisms
$$
L[1]
\cong
\Cone(K_1\xrightarrow{} \Cone(L_1 \xrightarrow{} M_1))
\cong
\Cone(K_2\xrightarrow{} \Cone(L_2 \xrightarrow{} M_2))
\quad\text{in }
H^0(\mathcal{A}).
$$
We also know that
$
\bm{p}[1]
=
\bm{\imath}_i\comp\bm{h}_i
$
($i\in\left\{1,2\right\}$)
from the commutativity,
$\bm{h}_i$ becomes an isomorphism in
$H^0(\mathcal{A}/\mathfrak{t}_i)$
as $K_i\in\mathfrak{t}_i$ becomes a zero object there,
and that
$\bm{p}$ becomes an isomorphism in
$H^0(\mathcal{A}/\left<\mathfrak{t}_1,\mathfrak{t}_2\right>)$
as
$K_1$, $K_2\in\left<\mathfrak{t}_1,\mathfrak{t}_2\right>$
becomes a zero object there.

We have an isomorphism
between $L$ and $L_1$
$$
\adjustbox{max width=\linewidth}{$\displaystyle
\bm{k}_1
:=
(\bm{h}_1[-1])^{-1}
\comp
\bm{g}_1[-1]
\in
\Hom_{H^0(\mathcal{A}/\mathfrak{t}_1)}(L,L_1)
:
L
\xrightarrow{(\bm{h}_1[-1])^{-1}}
\Cone(\bm{u}_1'')[-1]
\xrightarrow{\bm{g}_1[-1]}
L_1
\quad\text{in }
H^0(\mathcal{A}/\mathfrak{t}_1),
$}
$$
and
an isomorphism
between $L$ and $L_2$
$$
\adjustbox{max width=\linewidth}{$\displaystyle
\bm{k}_2
:=
(\bm{h}_2[-1])^{-1}
\comp
\bm{g}_2[-1]
\in
\Hom_{H^0(\mathcal{A}/\mathfrak{t}_2)}(L,L_2)
:
L
\xrightarrow{(\bm{h}_2[-1])^{-1}}
\Cone(\bm{u}_2')[-1]
\xrightarrow{\bm{g}_2[-1]}
L_2
\quad
\text{in }
H^0(\mathcal{A}/\mathfrak{t}_2)_.
$}
$$
From
$
\bm{p}[1]
=
\bm{\imath}_i\comp\bm{h}_i
$
and
$
\bm{f}_i[1]
=
\bm{\imath}_i\comp\bm{g}_i
$
($i\in\left\{1,2\right\}$),
we have
$$
\bm{p}\comp\bm{k}_i
=
(\bm{\imath}_i[-1]\comp\bm{h}_i[-1])
\comp
((\bm{h}_i[-1])^{-1}\comp\bm{g}_i[-1])
=
\bm{\imath}_i[-1]\comp\bm{g}_i[-1]
=
\bm{f}_i,
$$
and from
$
[\varphi]
=
\bm{f}_1^{-1}\comp\bm{f}_2,
$
we obtain
$$
[\varphi]
=
\bm{f}_1^{-1}\comp\bm{f}_2
=
(\bm{p}\comp\bm{k}_1)^{-1}
\comp
(\bm{p}\comp\bm{k}_2)
=
\bm{k}_1^{-1}\comp\bm{p}^{-1}\comp\bm{p}\comp\bm{k}_2
=
\bm{k}_1^{-1}\comp\bm{k}_2.
$$

Using
Proposition \ref{prop:QuasiIsomorphismOfObjects}
and the fact that
the isomorphisms
$
-\bm{k}_1
\in
\Hom_{H^0(\mathcal{A}/\mathfrak{t}_1)}(L,L_1)
$
and
$
\bm{k}_2
\in
\Hom_{H^0(\mathcal{A}/\mathfrak{t}_2)}(L,L_2)
$
satisfy
$$
[-\id_L]\comp\bm{k}_2
=
(-\bm{k}_1)\comp[\varphi]
\quad\text{in }H^0(\mathcal{A}/\left<\mathfrak{t}_1,\mathfrak{t}_2\right>),
$$
we conclude
that
two objects
$\mathcal{E}(L)
=
(L,L,-\id_L)
$
and
$(L_1,L_2,\varphi)$
of
$
\mathcal{A}\left/\mathfrak{t}_1\right.\hspace{-3mm}\overset{\textnormal{h}}{\underset{\mathcal{A}\left/\left<\mathfrak{t}_1,\mathfrak{t}_2\right>\right.}{\begin{matrix}\times\end{matrix}}}\hspace{-3mm}\mathcal{A}\left/\mathfrak{t}_2\right.
$
are quasi-isomorphic to each other.
Therefore,
$\mathcal{E}$
is essentially surjective.
\end{proof}

\begin{cor}\label{cor:MayerVietoris}
Let $\mathcal{A}$ be a pre-triangulated $\AI$-category
and
$\mathfrak{t}_1$, $\mathfrak{t}_2\subset\mathcal{A}$
its full $\AI$-subcategories
such that $\left<\mathfrak{t}_1,\mathfrak{t}_2\right>$
is small,
and
$\Hom_{H^\ast(\mathcal{A})}(\mathfrak{t}_1,\mathfrak{t}_2)=0$,
$\Hom_{H^\ast(\mathcal{A})}(\mathfrak{t}_2,\mathfrak{t}_1)=0$.
Then the induced strict $\AI$-functor in
(\ref{eqn:LocalizationToFiberProductFunctor})
$$
\mathcal{E}:
\mathcal{A}
\ \xhookrightarrow{} \
\mathcal{A}\left/\mathfrak{t}_1\right.\hspace{-3mm}\overset{\textnormal{h}}{\underset{\mathcal{A}\left/\left<\mathfrak{t}_1,\mathfrak{t}_2\right>\right.}{\begin{matrix}\times\end{matrix}}}\hspace{-3mm}\mathcal{A}\left/\mathfrak{t}_2\right.
$$
is a quasi-equivalence of $\AI$-categories.
\end{cor}
\begin{proof}
Let $\mathcal{A}'$
be a \emph{minimal model} of $\mathcal{A}$,
i.e.,
$\mathcal{A}'$
is an $\AI$-category with $\operatorm_1^{\mathcal{A}'
}=0$
that is quasi-equivalent to $\mathcal{A}$.
Under the quasi-equivalence,
$\mathfrak{t}_1$ and $\mathfrak{t}_2$
correspond to some full $\AI$-subcategories
$\mathfrak{t}_1'$ and $\mathfrak{t}_2'$
of $\mathcal{A}'$,
respectively.
Then
$\mathcal{A}'$, $\mathfrak{t}_1'$ and $\mathfrak{t}_2'$
satisfy the conditions in
Theorem \ref{thm:MayerVietorisEssentiallySurjective}.
Therefore, the conclusion follows from Corollary \ref{cor:FiberProductPreserving}.
\end{proof}

\subsection{Compatibility with split-closure}

Let $\mathcal{B}_1$, $\mathcal{B}_2$, $\mathcal{C}$
be additive, strictly unital $\AI$-categories,
and
$\pi_i:\mathcal{B}_i\rightarrow\mathcal{C}$
($i\in\left\{1,2\right\}$)
be additive, strictly unital $\AI$-functors.
In this subsection,
we will show that there is a quasi-embedding of $\AI$-categories
$$
\mathcal{F}
:
\Pi\left(
\mathcal{B}_1
\underset{\mathcal{C}}{\times}
\mathcal{B}_2
\right)
\ \hookrightarrow \
\Pi\mathcal{B}_1
\underset{\Pi\mathcal{C}}{\times}
\Pi\mathcal{B}_2,
$$
and that $\mathcal{F}$ is essentially surjective if $\pi_1$, $\pi_2$ are essentially surjective.

Consider the following diagrams of
strictly unital $\AI$-categories and strictly unital $\AI$-functors\footnote{
Here, $\beta_1$ and $\beta_2$ are strict by construction,
but $\pi_1$ and $\pi_2$ are not necessarily strict.
}:
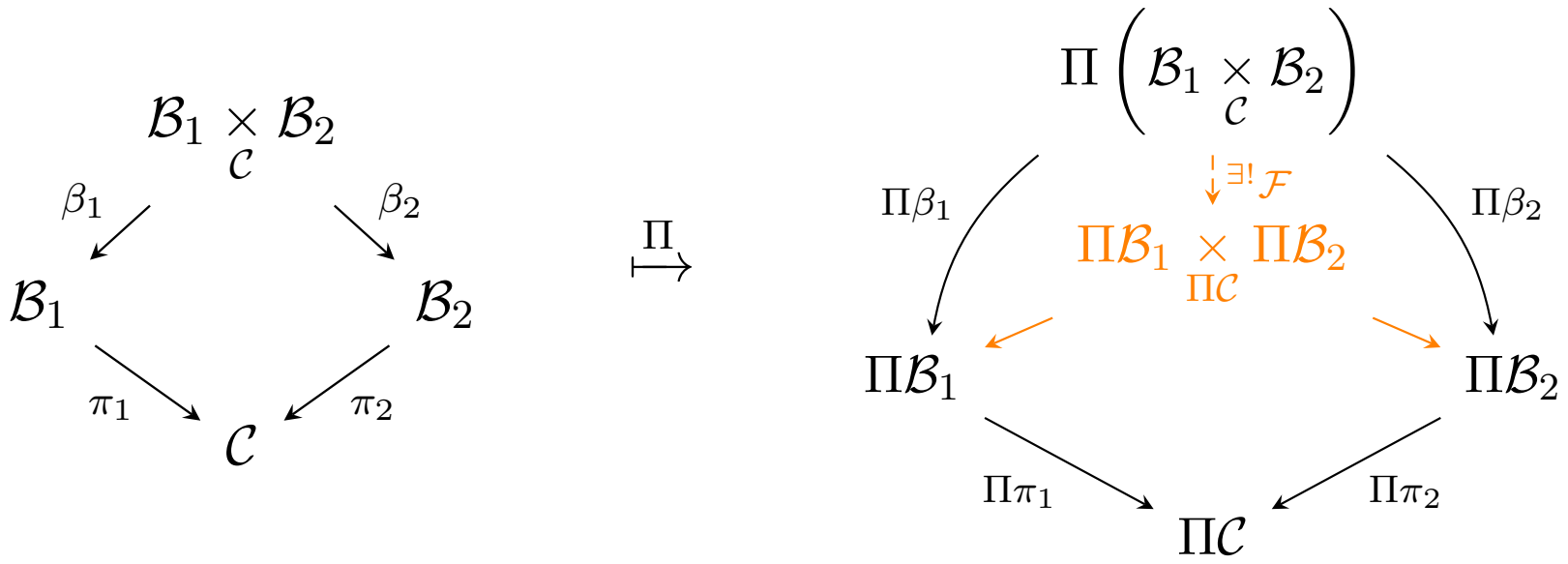
$$
\begin{tikzcd}[arrow style=tikz,>=stealth,row sep=1em,column sep=0.5em]
&
\mathcal{B}_1
\underset{\mathcal{C}}{\times}
\mathcal{B}_2
  \arrow[ld, swap, "\beta_1"]
  \arrow[rd, "\beta_2"]
&
\\
\mathcal{B}_1
  \arrow[rd, swap, "\pi_1"]
&
&
\mathcal{B}_2
  \arrow[ld, "\pi_2"]
\\
&
\mathcal{C}
&
\end{tikzcd}
\qquad\xmapsto{\Pi}\qquad
\adjustbox{height=20mm}{
\begin{tikzcd}[arrow style=tikz,>=stealth,row sep=1.5em,column sep=1em]
&
\Pi\left(
\mathcal{B}_1
\underset{\mathcal{C}}{\times}
\mathcal{B}_2
\right)
  \arrow[ldd, bend right=20, swap, "\Pi\beta_1"]
  \arrow[rdd, bend left=20, "\Pi\beta_2"]
  \arrow[d, color=orange, dashed, "^{\exists!} \mathcal{F}"]
&
\\[-2mm]
&
\color{orange}
\Pi\mathcal{B}_1
\underset{\Pi\mathcal{C}}{\times}
\Pi\mathcal{B}_2
  \arrow[ld, color=orange, swap, ""]
  \arrow[rd, color=orange, ""]
&
\\[-5mm]
\Pi\mathcal{B}_1
  \arrow[rd, swap, "\Pi\pi_1"]
&
&
\Pi\mathcal{B}_2
  \arrow[ld, "\Pi\pi_2"]
\\[0mm]
&
\Pi\mathcal{C}
&
\end{tikzcd}
}
$$
The left diagram commutes up to an $\AI$-natural isomorphism
$\mathcal{N}:\beta_1\comp\pi_1\Rightarrow\beta_2\comp\pi_2$
(Definition \ref{defn:FiberProductOfAICategories}).
It induces the outer part of the right diagram
under $\Pi$
(Definition \ref{defn:SplitClosureFunctor}),
which commutes up to the induced $\AI$-natural isomorphism
$
\Pi\mathcal{N}
:
\Pi\beta_1\comp\Pi\pi_1
\Rightarrow
\Pi\beta_2\comp\Pi\pi_2
$
(Definition \ref{defn:SplitClosurePreNaturalTransform},
Remark \ref{rmk:SplitClosurePreservesCompositionOfAIFunctors}).

Therefore,
by the universal property of fiber products
(Proposition \ref{prop:FiberProductUniversalProperty}),
there is an $\AI$-functor
\begin{align}\label{eqn:SplitCommutingFunctor}
\begin{split}
\mathcal{F}
:
\Pi\left(
\mathcal{B}_1
\underset{\mathcal{C}}{\times}
\mathcal{B}_2
\right)
&\ \xrightarrow{} \
\Pi\mathcal{B}_1
\underset{\Pi\mathcal{C}}{\times}
\Pi\mathcal{B}_2,
\\[1mm]
\bm{M}
&\ \mapsto \
\left(
(\Pi\beta_1)(\bm{M}),(\Pi\beta_2)(\bm{M}),-(\Pi\mathcal{N})_0(\bm{M})\right),
\\[1mm]
\bm{g}
&\ \mapsto \
\left((\Pi\beta_1)(\bm{g}),(\Pi\beta_2)(\bm{g}),(\Pi\mathcal{N})_1(\bm{g})\right)
\end{split}
\end{align}
that commutes the diagram up to $\AI$-natural isomorphisms.
Note that $\beta_1$, $\beta_2$,
and hence
$\Pi\beta_1$, $\Pi\beta_2$,
are strict $\AI$-functors,
and $\mathcal{N}$
as well as $\Pi\mathcal{N}$
has no higher component
($\mathcal{N}_{k\ge2}=0$,
$(\Pi\mathcal{N})_{k\ge2}=0$).
Therefore,
we can take
$\mathcal{F}$
to be a strict $\AI$-functor
by its construction in
Proposition \ref{prop:FiberProductUniversalProperty}.

To keep track the mapping of objects and morphisms
under this strict $\AI$-functor,
we consider the following notation:

\begin{notation}
(1)
Set
$$
\bm{L}:=(L_1,L_2,\varphi)
\in
\Ob\left(
\mathcal{B}_1
\underset{\mathcal{C}}{\times}
\mathcal{B}_2
\right),
$$
where $L_i\in\Ob(\mathcal{B}_i)$,
and
$\varphi\in\hom_{\mathcal{C}}^0(\pi_1(L_1),\pi_2(L_2))$
is a quasi-isomorphism,
and let
$$
\bm{\varepsilon}
:=
\left(
\bm{\varepsilon}^{-k}
:=
(\varepsilon_1^{-k},\varepsilon_2^{-k},\eta^{-k-1})
\in
\operatorname{end}^{-k}_{\mathcal{B}_1\underset{\mathcal{C}}{\times}\mathcal{B}_2}
(\bm{L})
\right)_{k\ge0}
$$
be an idempotent up to homotopy of $\bm{L}$ in
$
\mathcal{B}_1\underset{\mathcal{C}}{\times}\mathcal{B}_2,
$
so that
$$
(\bm{L},\bm{\varepsilon})
\in
\Ob
\left(
\Pi\left(
\mathcal{B}_1
\underset{\mathcal{C}}{\times}
\mathcal{B}_2
\right)
\right)
$$
defines an object of
the domain of $\mathcal{F}$.

\noindent
(2)
A morphism
between two objects
$(\bm{L},\bm{\varepsilon})$
and
$(\bm{L}',\bm{\varepsilon}')$
in
$
\Pi\left(
\mathcal{B}_1
\underset{\mathcal{C}}{\times}
\mathcal{B}_2
\right)
$
is given by
$$
\bm{g}
:=
\left(\bm{g}_{ij}
:=
((g_{ij})_1,(g_{ij})_2,k_{ij})
\in\hom_{
\mathcal{B}_1
\underset{\mathcal{C}}{\times}
\mathcal{B}_2
}
^{\bullet+i-j}
(\bm{L},\bm{L}')
\right)_{1\le i,j<\infty}
\in
\hom_{
\Pi\left(
\mathcal{B}_1
\underset{\mathcal{C}}{\times}
\mathcal{B}_2
\right)
}
^{\bullet}
((\bm{L},\bm{\varepsilon}),(\bm{L}',\bm{\varepsilon}')),
$$
where
$(g_{ij})_1\in\hom_{\mathcal{B}_1}^{\bullet+i-j}(L_1,L_1')$,
$(g_{ij})_2\in\hom_{\mathcal{B}_2}^{\bullet+i-j}(L_2,L_2')$,
$k_{ij}\in\hom_{\mathcal{C}}^{\bullet-1+i-j}(\pi_1(L_1),\pi_2(L_2'))$,
and
$\bm{g}_{ij}=0$ if $j\ll i$.
\end{notation}

\begin{prop}
(1)
The $\AI$-functor $\mathcal{F}$
maps
an object
$(\bm{L},\bm{\varepsilon})
\in
\Ob
\left(
\Pi\left(
\mathcal{B}_1
\underset{\mathcal{C}}{\times}
\mathcal{B}_2
\right)
\right)
$
to
\begin{equation}\label{eqn:MappingObjects}
\mathcal{F}\left((\bm{L},\bm{\varepsilon})\right)=
\left((L_1,\varepsilon_1),(L_2,\varepsilon_2),\triangle(\varphi)-\bar{\eta}\right)
\in
\Ob\left(
\Pi\mathcal{B}_1
\underset{\Pi\mathcal{C}}{\times}
\Pi\mathcal{B}_2
\right),
\end{equation}
where
$
\varepsilon_i
:=
\left(\varepsilon_i^{-k}
\in\operatorname{end}_{\mathcal{B}_i}^{-k}(L_i)\right)_{k\ge0}
$
($i\in\left\{1,2\right\}$),
$$
\triangle(\varphi)
=
\begin{psmallmatrix}
\varphi & 0 & 0 & 0 & 0 & \cdots
\\[2mm]
0 & -\varphi & 0 & 0 & 0 & \cdots
\\[2mm]
0 & 0 & \varphi & 0 & 0 & \cdots
\\[2mm]
0 & 0 & 0 & -\varphi & 0 & \cdots
\\[2mm]
0 & 0 & 0 & 0 & \varphi & \cdots
\\[0mm]
\scalebox{0.7}{$\vdots$} & \scalebox{0.7}{$\vdots$} & \scalebox{0.7}{$\vdots$} & \scalebox{0.7}{$\vdots$} & \scalebox{0.7}{$\vdots$} & \scalebox{0.7}{$\ddots$}
\end{psmallmatrix}
\quad\text{and}\quad
\bar{\eta}
:=
\begin{psmallmatrix}
0 & \eta^{-1} & \eta^{-2} & \eta^{-3} & \eta^{-4} & \cdots
\\[2mm]
0 & 0 & -\eta^{-1} & -\eta^{-2} & -\eta^{-3} & \cdots
\\[2mm]
0 & 0 & 0 & \eta^{-1} & \eta^{-2} & \cdots
\\[2mm]
0 & 0 & 0 & 0 & -\eta^{-1} & \cdots
\\[2mm]
0 & 0 & 0 & 0 & 0 & \cdots
\\[0mm]
\scalebox{0.7}{$\vdots$} & \scalebox{0.7}{$\vdots$} & \scalebox{0.7}{$\vdots$} & \scalebox{0.7}{$\vdots$} & \scalebox{0.7}{$\vdots$} & \scalebox{0.7}{$\ddots$}
\end{psmallmatrix}.
$$

\noindent
(2)
The strict $\AI$-functor $\mathcal{F}$ maps a morphism
$\bm{g}:=\left(\bm{g}_{ij}\right)_{1\le i, j<\infty}
\in
\hom_{
\Pi\left(
\mathcal{B}_1
\underset{\mathcal{C}}{\times}
\mathcal{B}_2
\right)
}
^{\bullet}
((\bm{L},\bm{\varepsilon}),(\bm{L}',\bm{\varepsilon}'))
$
to a morphism
\begin{align*}
\mathcal{F}(\bm{g})
&=
\left(g_1,g_2,\bar{k}\right)
\in
\hom_{
\Pi\mathcal{B}_1
\underset{\Pi\mathcal{C}}{\times}
\Pi\mathcal{B}_2
}^{\bullet}
\left(
\big((L_1,\varepsilon_1),(L_2,\varepsilon_2),\triangle(\varphi)-\bar{\eta}\big),
\big((L_1',\varepsilon_1'),(L_2',\varepsilon_2'),\triangle(\varphi')-\bar{\eta'}\big)
\right),
\end{align*}
where
$$
g_1
\in
\hom_{\Pi\mathcal{B}_1}^{\bullet}
\left((L_1,\varepsilon_1),(L_1',\varepsilon_1')\right),
\ \
g_2
\in
\hom_{\Pi\mathcal{B}_2}^{\bullet}
\left((L_2,\varepsilon_2),(L_2',\varepsilon_2')\right),
\ \
\bar{k}
\in
\hom_{\Pi\mathcal{C}}^{\bullet-1}
\left((\mathbb{L}_1,\delta_1),(\mathbb{L}_2',\delta_2')\right)
$$
are $\mathbb{Z}_{\ge1}\times \mathbb{Z}_{\ge1}$-matrices
whose $(i,j)$-entries are given by
$$
\adjustbox{max width=\linewidth}{$\displaystyle
(g_1)_{ij}:=(g_{ij})_1
\in
\hom_{\mathcal{B}_1}^{\bullet+i-j}(L_1,L_1'),
\ \
(g_2)_{ij}:=(g_{ij})_2
\in
\hom_{\mathcal{B}_2}^{\bullet+i-j}(L_2,L_2'),
\ \
\bar{k}_{ij}
:=
(-1)^{i-1}
k_{ij}
\in\hom_{\mathcal{C}}^{\bullet-1+i-j}(\mathbb{L}_1,\mathbb{L}_2').
$}
$$

\end{prop}

\begin{proof}

The object
$\bm{M}:=(\bm{L},\bm{\varepsilon})
\in
\Pi\left(
\mathcal{B}_1
\underset{\mathcal{C}}{\times}
\mathcal{B}_2
\right)
$
is mapped under $\Pi\beta_i$
to
$(L_i,\varepsilon_i)\in\Pi\mathcal{B}_i$,
where
$
\varepsilon_i
:=
\left(\varepsilon_i^{-k}
\in\operatorname{end}_{\mathcal{B}_i}^{-k}(L_i)\right)_{k\ge0}
$
is an idempotent up to homotopy of $L_i$ in $\mathcal{B}_i$,
as
$$
\adjustbox{max width=\linewidth}{$\displaystyle
\begin{aligned}
(\Pi\beta_i)(\bm{L},\bm{\varepsilon})
&=
\left(\beta_i(\bm{L}),
(\beta_i)_1({\bm{\varepsilon}})
\right)
\quad
(\because \text{$\beta_i$ is strict})
\\[2mm]
&=
\left(L_i,
\begin{psmallmatrix}
0 & (\beta_i)_1\left(\bm{\varepsilon}^0-e_{\bm{L}}\right) & (\beta_i)_1(\bm{\varepsilon}^{-1}) & (\beta_i)_1(\bm{\varepsilon}^{-2}) & (\beta_i)_1(\bm{\varepsilon}^{-3}) & \cdots
\\[2mm]
0 & 0 & (\beta_i)_1(\bm{\varepsilon}^0) & (\beta_i)_1(\bm{\varepsilon}^{-1}) & (\beta_i)_1(\bm{\varepsilon}^{-2}) & \cdots
\\[2mm]
0 & 0 & 0 & (\beta_i)_1\left(\bm{\varepsilon}^0-e_{\bm{L}}\right) & (\beta_i)_1(\bm{\varepsilon}^{-1}) & \cdots
\\[2mm]
0 & 0 & 0 & 0 & (\beta_i)_1(\bm{\varepsilon}^0) & \cdots
\\[2mm]
0 & 0 & 0 & 0 & 0 & \cdots
\\[0mm]
\scalebox{0.7}{$\vdots$} & \scalebox{0.7}{$\vdots$} & \scalebox{0.7}{$\vdots$} & \scalebox{0.7}{$\vdots$} & \scalebox{0.7}{$\vdots$} & \scalebox{0.7}{$\ddots$}
\end{psmallmatrix}
\right)
=
\left(L_i,
\begin{psmallmatrix}
0 & \varepsilon_i^0-e_{L_i} & \varepsilon_i^{-1} & \varepsilon_i^{-2} & \varepsilon_i^{-3} & \cdots
\\[2mm]
0 & 0 & \varepsilon_i^0 & \varepsilon_i^{-1} & \varepsilon_i^{-2} & \cdots
\\[2mm]
0 & 0 & 0 & \varepsilon_i^0-e_{L_i} & \varepsilon_i^{-1} & \cdots
\\[2mm]
0 & 0 & 0 & 0 & \varepsilon_i^0 & \cdots
\\[2mm]
0 & 0 & 0 & 0 & 0 & \cdots
\\[0mm]
\scalebox{0.7}{$\vdots$} & \scalebox{0.7}{$\vdots$} & \scalebox{0.7}{$\vdots$} & \scalebox{0.7}{$\vdots$} & \scalebox{0.7}{$\vdots$} & \scalebox{0.7}{$\ddots$}
\end{psmallmatrix}
\right)
\\[2mm]
&=
(L_i,\varepsilon_i)
\in\Pi\mathcal{B}_i.
\end{aligned}
$}
$$
$$
\color{red}
\adjustbox{height=20mm}{
\begin{tikzcd}[arrow style=tikz,>=stealth,row sep=3em,column sep=-0.0em]
&
\bm{L}
  \arrow[ld, mapsto, swap, "\beta_1"]
  \arrow[rd, mapsto, "\beta_2"]
&
\\L_1
  \arrow[rd, mapsto, swap, "\pi_1"]
&
&
L_2
  \arrow[ld, mapsto, "\pi_2"]
\\
&
\pi_1(L_1)\overset{\varphi}{\cong}\pi_2(L_2)
&
\end{tikzcd}
}
\qquad
\adjustbox{height=20mm}{
\begin{tikzcd}[arrow style=tikz,>=stealth,row sep=2.5em,column sep=-3em]
&
(\bm{L},\bm{\varepsilon})
  \arrow[ldd, mapsto, bend right=20, swap, "\Pi\beta_1"]
  \arrow[rdd, mapsto, bend left=20, "\Pi\beta_2"]
  \arrow[d, mapsto, color=orange, dashed, "\mathcal{F}"]
&
\\[-2mm]
&
\color{orange}
\text{\Small
$\left((L_1,\varepsilon_1),(L_2,\varepsilon_2),-\triangle(\varphi)+\bar{\eta}\right)$
}
  \arrow[ld, mapsto, color=orange, swap, ""]
  \arrow[rd, mapsto, color=orange, ""]
&
\\[-5mm]
(L_1,\varepsilon_1)
  \arrow[rd, mapsto, swap, "\Pi\pi_1"]
&
&
(L_2,\varepsilon_2)
  \arrow[ld, mapsto, "\Pi\pi_2"]
\\[0mm]
&
(\pi_1(L_1),\delta_1)
\overset{\triangle(\varphi)-\bar{\eta}}{\cong}
(\pi_2(L_2),\delta_2)
&
\end{tikzcd}
}
$$
It is then mapped under $\Pi\pi_i$ to
$
(\pi_i(L_i),\delta_i)
\in
\Pi\mathcal{C},
$
where
$\delta_i:=\sum_{m\ge1}(\pi_i)_m(\varepsilon_i,\dots,\varepsilon_i)$
(written in matrix form)
is an idempotent up to homotopy
of $\pi_i(L_i)$ in $\mathcal{C}$,
as
$$
(\Pi\pi_i)(L_i,\varepsilon_i)
=
\Bigg(
\pi_i(L_i),\
\sum_{m\ge1}(\pi_i)_m(\varepsilon_i,\dots,\varepsilon_i)
\Bigg)
=
(\pi_i(L_i),\delta_i)
\in
\Pi\mathcal{C}.
$$

Note that the $\AI$-natural isomorphism
$\mathcal{N}:\beta_1\comp\pi_1\Rightarrow\beta_2\comp\pi_2$
is given by
\begin{align*}
&\mathcal{N}_0(\bm{L})
:=
-\varphi
\in\hom_\mathcal{C}^0(\pi_1(L_1),\pi_2(L_2)),
\quad
^\forall \bm{L}:=(L_1,L_2,\varphi)\in
\Ob\left(
\mathcal{B}_1
\underset{\mathcal{C}}{\times}
\mathcal{B}_2
\right),
\\
&\mathcal{N}_1(\bm{f})
:=
h
\in
\hom_{\mathcal{C}}(\pi_1(L_1),\pi_2(L_2')),
\quad
^\forall
\bm{f}:=(f_1,f_2,h)\in\hom_{
\mathcal{B}_1
\underset{\mathcal{C}}{\times}
\mathcal{B}_2
}
\left(\bm{L},\bm{L}'\right)
\end{align*}
and
$
\mathcal{N}_{k\ge2}:=0
$
(Definition \ref{defn:FiberProductOfAICategories}).
It follows that
the
$\AI$-natural isomorphism
$
\Pi\mathcal{N}
:
\Pi(\beta_1\comp\pi_1)
\Rightarrow
\Pi(\beta_2\comp\pi_2)
$
is given by
$$
\adjustbox{max width=\linewidth}{$\displaystyle
\begin{aligned}
(\Pi\mathcal{N})_0
&
\left(
\bm{L},\bm{\varepsilon}
\right)
=
\triangle(\mathcal{N}_0(\bm{L}))
+
\sum_{n\ge1}
(\mathcal{N}[\mathbb{Z}])_n(\bm{\varepsilon},\dots,\bm{\varepsilon})
\\
&=
-\triangle(\varphi)
+
(\mathcal{N}[\mathbb{Z}])_1(\bm{\varepsilon})
\\
&=
\begin{psmallmatrix}
-\varphi & 0 & 0 & 0 & 0 & \cdots
\\[2mm]
0 & \varphi & 0 & 0 & 0 & \cdots
\\[2mm]
0 & 0 & -\varphi & 0 & 0 & \cdots
\\[2mm]
0 & 0 & 0 & \varphi & 0 & \cdots
\\[2mm]
0 & 0 & 0 & 0 & -\varphi & \cdots
\\[0mm]
\scalebox{0.7}{$\vdots$} & \scalebox{0.7}{$\vdots$} & \scalebox{0.7}{$\vdots$} & \scalebox{0.7}{$\vdots$} & \scalebox{0.7}{$\vdots$} & \scalebox{0.7}{$\ddots$}
\end{psmallmatrix}
+
\begin{psmallmatrix}
0 & \mathcal{N}_1\left(\bm{\varepsilon}^0-e_{\bm{L}}\right) & \mathcal{N}_1(\bm{\varepsilon}^{-1}) & \mathcal{N}_1(\bm{\varepsilon}^{-2}) & \mathcal{N}_1(\bm{\varepsilon}^{-3}) & \cdots
\\[2mm]
0 & 0 & -\mathcal{N}_1(\bm{\varepsilon}^0) & -\mathcal{N}_1(\bm{\varepsilon}^{-1}) & -\mathcal{N}_1(\bm{\varepsilon}^{-2}) & \cdots
\\[2mm]
0 & 0 & 0 & \mathcal{N}_1\left(\bm{\varepsilon}^0-e_{\bm{L}}\right) & \mathcal{N}_1(\bm{\varepsilon}^{-1}) & \cdots
\\[2mm]
0 & 0 & 0 & 0 & -\mathcal{N}_1(\bm{\varepsilon}^0) & \cdots
\\[2mm]
0 & 0 & 0 & 0 & 0 & \cdots
\\[0mm]
\scalebox{0.7}{$\vdots$} & \scalebox{0.7}{$\vdots$} & \scalebox{0.7}{$\vdots$} & \scalebox{0.7}{$\vdots$} & \scalebox{0.7}{$\vdots$} & \scalebox{0.7}{$\ddots$}
\end{psmallmatrix}
=
\begin{psmallmatrix}
-\varphi & \eta^{-1} & \eta^{-2} & \eta^{-3} & \eta^{-4} & \cdots
\\[2mm]
0 & \varphi & -\eta^{-1} & -\eta^{-2} & -\eta^{-3} & \cdots
\\[2mm]
0 & 0 & -\varphi & \eta^{-1} & \eta^{-2} & \cdots
\\[2mm]
0 & 0 & 0 & \varphi & -\eta^{-1} & \cdots
\\[2mm]
0 & 0 & 0 & 0 & -\varphi & \cdots
\\[0mm]
\scalebox{0.7}{$\vdots$} & \scalebox{0.7}{$\vdots$} & \scalebox{0.7}{$\vdots$} & \scalebox{0.7}{$\vdots$} & \scalebox{0.7}{$\vdots$} & \scalebox{0.7}{$\ddots$}
\end{psmallmatrix}
\\[2mm]
&=-\triangle(\varphi)
+
\bar{\eta}
\in
\hom_{\Pi\mathcal{C}}^0
\left(
(\Pi(\beta_1)\comp\Pi(\pi_1))_0(\bm{L},\bm{\varepsilon}),
(\Pi(\beta_2)\comp\Pi(\pi_2))_0(\bm{L},\bm{\varepsilon})
\right),
\\[2mm]
(\Pi\mathcal{N})_1&(\bm{g})
=
(\mathcal{N}[\mathbb{Z}])_1(\bm{g})
=
\begin{psmallmatrix}
\mathcal{N}_1(\bm{g}_{11}) & \mathcal{N}_1\left(\bm{g}_{12}\right) & \mathcal{N}_1(\bm{g}_{13}) & \mathcal{N}_1(\bm{g}_{14}) & \mathcal{N}_1(\bm{g}_{15}) & \cdots
\\[2mm]
-\mathcal{N}_1(\bm{g}_{21}) & -\mathcal{N}_1\left(\bm{g}_{22}\right) & -\mathcal{N}_1(\bm{g}_{23}) & -\mathcal{N}_1(\bm{g}_{24}) & -\mathcal{N}_1(\bm{g}_{25}) & \cdots
\\[2mm]
\mathcal{N}_1(\bm{g}_{31}) & \mathcal{N}_1\left(\bm{g}_{32}\right) & \mathcal{N}_1(\bm{g}_{33}) & \mathcal{N}_1(\bm{g}_{34}) & \mathcal{N}_1(\bm{g}_{35}) & \cdots
\\[2mm]
-\mathcal{N}_1(\bm{g}_{41}) & -\mathcal{N}_1\left(\bm{g}_{42}\right) & -\mathcal{N}_1(\bm{g}_{43}) & -\mathcal{N}_1(\bm{g}_{44}) & -\mathcal{N}_1(\bm{g}_{45}) & \cdots
\\[2mm]
\mathcal{N}_1(\bm{g}_{51}) & \mathcal{N}_1\left(\bm{g}_{52}\right) & \mathcal{N}_1(\bm{g}_{53}) & \mathcal{N}_1(\bm{g}_{54}) & \mathcal{N}_1(\bm{g}_{55}) & \cdots
\\[0mm]
\scalebox{0.7}{$\vdots$} & \scalebox{0.7}{$\vdots$} & \scalebox{0.7}{$\vdots$} & \scalebox{0.7}{$\vdots$} & \scalebox{0.7}{$\vdots$} & \scalebox{0.7}{$\ddots$}
\end{psmallmatrix}
=
\begin{psmallmatrix}
k_{11} & k_{12} & k_{13} & k_{14} & k_{15} & \cdots
\\[2mm]
-k_{21} & -k_{22} & -k_{23} & -k_{24} & -k_{25} & \cdots
\\[2mm]
k_{31} & k_{32} & k_{33} & k_{34} & k_{35} & \cdots
\\[2mm]
-k_{41} & -k_{42} & -k_{43} & -k_{44} & -k_{45} & \cdots
\\[2mm]
k_{51} & k_{52} & k_{53} & k_{54} & k_{55} & \cdots
\\[0mm]
\scalebox{0.7}{$\vdots$} & \scalebox{0.7}{$\vdots$} & \scalebox{0.7}{$\vdots$} & \scalebox{0.7}{$\vdots$} & \scalebox{0.7}{$\vdots$} & \scalebox{0.7}{$\ddots$}
\end{psmallmatrix}
\\[2mm]
&=
\bar{k}
\in
\hom_{\Pi\mathcal{C}}^0
\left(
(\Pi(\beta_1)\comp\Pi(\pi_1))_0(\bm{L},\bm{\varepsilon}),
(\Pi(\beta_2)\comp\Pi(\pi_2))_0(\bm{L}',\bm{\varepsilon}')
\right),
\end{aligned}
$}
$$
and
$
(\Pi\mathcal{N})_{k\ge2}:=0
$
(Definition \ref{defn:SplitClosurePreNaturalTransform}).

Therefore,
the strict $\AI$-functor $\mathcal{F}$ in
(\ref{eqn:SplitCommutingFunctor})
maps the object
$
(\bm{L},\bm{\varepsilon})
\in
\Pi\left(
\mathcal{B}_1
\underset{\mathcal{C}}{\times}
\mathcal{B}_2
\right)
$
to the object
$\mathcal{F}\left((\bm{L},\bm{\varepsilon})\right)$
in (\ref{eqn:MappingObjects}),
and
maps
the morphism
$
\bm{g}
\in
\hom_{
\Pi\left(
\mathcal{B}_1
\underset{\mathcal{C}}{\times}
\mathcal{B}_2
\right)
}
^{\bullet}
((\bm{L},\bm{\varepsilon}),(\bm{L}',\bm{\varepsilon}'))
$
to a morphism
\begin{align*}
\mathcal{F}(\bm{g})
&=
\left((\Pi\beta_1)(\bm{g}),(\Pi\beta_2)(\bm{g}),(\Pi\mathcal{N})_1(\bm{g})\right)
\\[1mm]
&=
\left(\beta_1(\bm{g}),\beta_2(\bm{g}),(\mathcal{N}[\mathbb{Z}])_1(\bm{g})\right)
\quad(\because\text{ $\beta_1$, $\beta_2$ are strict $\AI$-functors})
\\[1mm]
&=
\left(g_1,g_2,\bar{k}\right)
\in
\hom_{
\Pi\mathcal{B}_1
\underset{\Pi\mathcal{C}}{\times}
\Pi\mathcal{B}_2
}^{\bullet}
\left(
\big((L_1,\varepsilon_1),(L_2,\varepsilon_2),\triangle(\varphi)-\bar{\eta}\big),
\big((L_1',\varepsilon_1'),(L_2',\varepsilon_2'),\triangle(\varphi')-\bar{\eta'}\big)
\right).
\end{align*}
\end{proof}

Note that
$\mathcal{F}\left((\bm{L},\bm{\varepsilon})\right)$
projects down to
$(L_i,\varepsilon_i)$ in $\Pi\mathcal{B}_i$,
and then again projects down under $\Pi\pi_i$
to
$(\mathbb{L}_i,\delta_i)$
in $\Pi\mathcal{C}$,
where
$
\mathbb{L}_i
:=
\pi_i(L_i),
$
and
$
\delta_i
:=
\left(\delta_i^{-k}
\in
\operatorname{end}_{\mathcal{C}}(\mathbb{L}_i)\right)_{k\ge0}
$
is an idempotent up to homotopy of
$\mathbb{L}_i$ in $\mathcal{C}$
determined by
$
\widetilde{\delta_i}
:=
\sum_{m\ge1}(\pi_i)_m(\widetilde{\varepsilon_i},\dots,\widetilde{\varepsilon_i})
$
in the matrix form.
Between them,
there is a quasi-isomorphism
$
\triangle(\varphi)-\bar{\eta}
\in
\hom_{\Pi\mathcal{C}}^0
((\mathbb{L}_1,\delta_1),(\mathbb{L}_2,\delta_2)).
$
Under the equivalence
$
H^0(\Pi\mathcal{C})
\simeq
\bm{\Pi}H^0(\mathcal{C})
$
(Definition \ref{defn:ExplicitFunctors}),
this translates into
an isomorphism
in
$\bm{\Pi}H^0(\mathcal{C})$
given by
$$
[\delta_1^0]
\comp
[\delta_1\ast (\triangle(\varphi)-\bar{\eta})]
\comp
[\delta_2^0]
=
[\delta_1^0]
\comp
[\varphi]
\comp
[\delta_2^0]
\in
\Hom_{\bm{\Pi}H^0\mathcal{C}}
\left(
(\mathbb{L}_1,[\delta_1^0]),
(\mathbb{L}_2,[\delta_2^0])
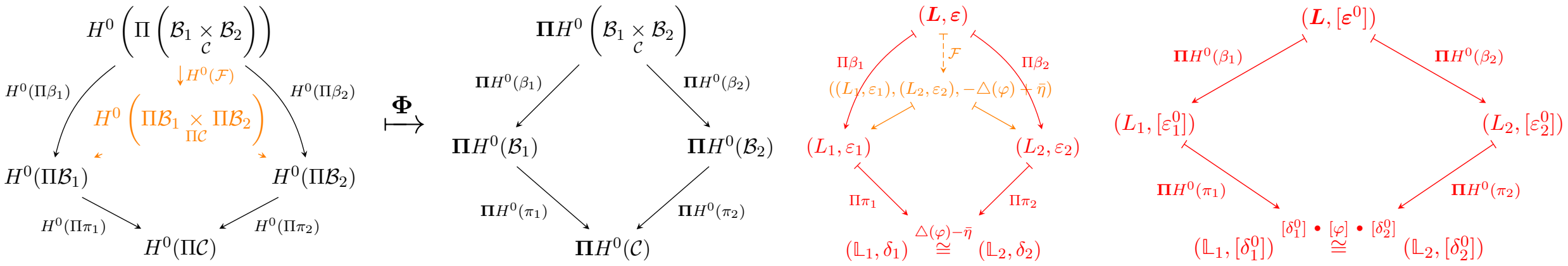
\right).
$$
$$
\adjustbox{max width=\linewidth}{$\displaystyle
\adjustbox{height=15mm}{
\begin{tikzcd}[arrow style=tikz,>=stealth,row sep=1.5em,column sep=-1em]
&
H^0\left(\Pi
\left(
\mathcal{B}_1
\underset{\mathcal{C}}{\times}
\mathcal{B}_2
\right)
\right)
  \arrow[ldd, bend right=20, swap, "H^0(\Pi\beta_1)"]
  \arrow[rdd, bend left=20, "H^0(\Pi\beta_2)"]
  \arrow[d, color=orange, "H^0(\mathcal{F})"]
&
\\[-2mm]
&
\color{orange}
H^0\left(
\Pi\mathcal{B}_1
\underset{\Pi\mathcal{C}}{\times}
\Pi\mathcal{B}_2
\right)
  \arrow[ld, color=orange, swap, ""]
  \arrow[rd, color=orange, ""]
&
\\[-5mm]
H^0(\Pi\mathcal{B}_1)
  \arrow[rd, swap, "H^0(\Pi\pi_1)"]
&
&
H^0(\Pi\mathcal{B}_2)
  \arrow[ld, "H^0(\Pi\pi_2)"]
\\[0mm]
&
H^0(\Pi\mathcal{C})
&
\end{tikzcd}
}
\xmapsto{\bm{\Phi}}
\adjustbox{height=15mm}{
\begin{tikzcd}[arrow style=tikz,>=stealth,row sep=3em,column sep=-1em]
&
\bm{\Pi}H^0\left(
\mathcal{B}_1
\underset{\mathcal{C}}{\times}
\mathcal{B}_2
\right)
  \arrow[ld, swap, "\bm{\Pi}H^0(\beta_1)"]
  \arrow[rd, "\bm{\Pi}H^0(\beta_2)"]
&
\\
\bm{\Pi}H^0(\mathcal{B}_1)
  \arrow[rd, swap, "\bm{\Pi}H^0(\pi_1)"]
&
&
\bm{\Pi}H^0(\mathcal{B}_2)
  \arrow[ld, "\bm{\Pi}H^0(\pi_2)"]
\\
&
\bm{\Pi}H^0(\mathcal{C})
&
\end{tikzcd}
}
\color{red}
\adjustbox{height=15mm}{
\begin{tikzcd}[arrow style=tikz,>=stealth,row sep=2.5em,column sep=-3em]
&
(\bm{L},\bm{\varepsilon})
  \arrow[ldd, mapsto, bend right=20, swap, "\Pi\beta_1"]
  \arrow[rdd, mapsto, bend left=20, "\Pi\beta_2"]
  \arrow[d, mapsto, color=orange, dashed, "\mathcal{F}"]
&
\\[-2mm]
&
\color{orange}
\text{\Small
$\left((L_1,\varepsilon_1),(L_2,\varepsilon_2),-\triangle(\varphi)+\bar{\eta}\right)$
}
  \arrow[ld, mapsto, color=orange, swap, ""]
  \arrow[rd, mapsto, color=orange, ""]
&
\\[-5mm]
(L_1,\varepsilon_1)
  \arrow[rd, mapsto, swap, "\Pi\pi_1"]
&
&
(L_2,\varepsilon_2)
  \arrow[ld, mapsto, "\Pi\pi_2"]
\\[0mm]
&
(\mathbb{L}_1,\delta_1)
\overset{\triangle(\varphi)-\bar{\eta}}{\cong}
(\mathbb{L}_2,\delta_2)
&
\end{tikzcd}
}
\adjustbox{height=15mm}{
\begin{tikzcd}[arrow style=tikz,>=stealth,row sep=3em,column sep=-1em]
&
(\bm{L},[\bm{\varepsilon}^0])
  \arrow[ld, mapsto, swap, "\bm{\Pi}H^0(\beta_1)"]
  \arrow[rd, mapsto, "\bm{\Pi}H^0(\beta_2)"]
&
\\
(L_1,[\varepsilon_1^0])
  \arrow[rd, mapsto, swap, "\bm{\Pi}H^0(\pi_1)"]
&
&
(L_2,[\varepsilon_2^0])
  \arrow[ld, mapsto, "\bm{\Pi}H^0(\pi_2)"]
\\
&
(\mathbb{L}_1,[\delta_1^0])\overset{[\delta_1^0]\comp[\varphi]\comp[\delta_2^0]}{\cong}
(\mathbb{L}_2,[\delta_2^0])
&
\end{tikzcd}
}
$}
$$

\begin{prop}
Let
$\mathcal{B}_1$, $\mathcal{B}_2$, $\mathcal{C}$
be strictly unital $\AI$-categories,
and
$\pi_1:\mathcal{B}_1\rightarrow\mathcal{C}$,
$\pi_2:\mathcal{B}_2\rightarrow\mathcal{C}$
are strictly unital $\AI$-functors.
Then the induced strict $\AI$-functor
$$
\mathcal{F}:
\Pi\left(
\mathcal{B}_1
\underset{\mathcal{C}}{\times}
\mathcal{B}_2
\right)
\ \xhookrightarrow{} \
\Pi\mathcal{B}_1
\underset{\Pi\mathcal{C}}{\times}
\Pi\mathcal{B}_2
$$
is cohomologically fully faithful.
\end{prop}
\begin{proof}
Note that $\mathcal{F}$ defines an isomorphism of $\mathbb{Z}$-graded $\field$-vector spaces
$$
\adjustbox{max width=\linewidth}{$\displaystyle
\mathcal{F}:
\hom_{
\Pi\left(
\mathcal{B}_1
\underset{\mathcal{C}}{\times}
\mathcal{B}_2
\right)
}
^{\bullet}
((\bm{L},\bm{\varepsilon}),(\bm{L}',\bm{\varepsilon}'))
\xrightarrow{\cong}
\hom_{
\Pi\mathcal{B}_1
\underset{\Pi\mathcal{C}}{\times}
\Pi\mathcal{B}_2
}^{\bullet}
\left(
\big((L_1,\varepsilon_1),(L_2,\varepsilon_2),\triangle(\varphi)-\bar{\eta}\big),
\big((L_1',\varepsilon_1'),(L_2',\varepsilon_2'),\triangle(\varphi')-\bar{\eta'}\big)
\right)
$}
$$
$$
\hspace{-70mm}
\bm{g}
=
\left(\bm{g}_{ij}
=
((g_{ij})_1,(g_{ij})_2,k_{ij})
\right)_{1\le i,j<\infty}
\mapsto
(g_1,g_2,\bar{k})
$$
where the target is by definition given by
$$
\hom_{\Pi\mathcal{B}_1}^{\bullet}
\left((L_1,\varepsilon_1),(L_1',\varepsilon_1')\right)
\times
\hom_{\Pi\mathcal{B}_2}^{\bullet}
\left((L_2,\varepsilon_2),(L_2',\varepsilon_2')\right)
\times
\hom_{\Pi\mathcal{C}}^{\bullet-1}
\left((\mathbb{L}_1,\delta_1),(\mathbb{L}_2',\delta_2')\right).
$$
It is straightforward(!) to check
$$
\mathcal{F}\bigg(
\operatorm_1^{
\Pi\left(\mathcal{B}_1\underset{\mathcal{C}}{\times}\mathcal{B}_2\right)
}
(\bm{g})
\bigg)
=
\operatorm_1^{
\Pi\mathcal{B}_1\underset{\Pi\mathcal{C}}{\times}\Pi\mathcal{B}_2}
(\mathcal{F}(\bm{g})),
$$
implying that
$\mathcal{F}$ is a cochain map,
and hence is an isomorphism of cochain complexes.
\end{proof}

\begin{thm}\label{thm:FiberProductSplitClosureCompatible}
Let
$\mathcal{B}_1$, $\mathcal{B}_2$, $\mathcal{C}$
be additive dg-categories\footnote{
We follow the
left-to-right composition
$
\hom(L_0,L_1)\otimes \hom(L_1,L_2)\rightarrow\hom(L_0,L_2),
$
$f\otimes g \mapsto f\comp g$.
For an $\AI$-category $\mathcal{A}$ with $\operatorm_{k\ge3}=0$,
by the following sign change
$$
df:=(-1)^{|f|}\operatorm_1(f)
\quad\text{and}\quad
f\comp g:=(-1)^{|f|(|g|+1)}\operatorm_2(f,g),
$$
it becomes a dg-category,
satisfying
$$
d(df)=0,
\quad
d(f\comp g)
=
df\comp g + (-1)^{|f|}f\comp dg,
\quad
(f\comp g)\comp h
=
f\comp (g\comp h).
$$
},
and
$\pi_1:\mathcal{B}_1\rightarrow\mathcal{C}$,
$\pi_2:\mathcal{B}_2\rightarrow\mathcal{C}$
are additive dg-functors
(i.e., strict $\AI$-functors)
that are essentially surjective.
Then the induced dg-embedding
$$
\mathcal{F}:
\Pi\left(
\mathcal{B}_1
\underset{\mathcal{C}}{\times}
\mathcal{B}_2
\right)
\xhookrightarrow{}
\Pi\mathcal{B}_1
\underset{\Pi\mathcal{C}}{\times}
\Pi\mathcal{B}_2
$$
is essentially surjective.
In particular,
it is a quasi-equivalence of dg-categories.
\end{thm}
\begin{remark}
By Corollary \ref{cor:FiberProductPreserving}
and the fact that any cohomologically unital $\AI$-category
over a field $\field$ is quasi-isomorphic to a dg-category in a natural way,
Theorem \ref{thm:FiberProductSplitClosureCompatible} holds true
for any additive cohomologically unital $\AI$-categories and additive cohomologically unital $\AI$-functors.
Here we work with dg-categories for simplicity of the proof.
\end{remark}
\begin{proof}
Suppose that
$
(M_1,M_2,\varphi)
$
is an object of
$
\Pi\mathcal{B}_1
\underset{\Pi\mathcal{C}}{\times}
\Pi\mathcal{B}_2.
$
Here,
for each $i\in\left\{1,2\right\}$,
$
M_i
=
(L_i,\varepsilon_i)
$
is an object of
$
\Pi\mathcal{B}_i,
$
given by
an object $L_i$ of $\mathcal{B}_i$
and an
idempotent up to homotopy
$
\varepsilon_i
=
\left(\varepsilon_i^{-k}\in\operatorname{end}_{\mathcal{B}_i}^{-k}(L_i)\right)_{k\ge0}
$
of $L_i$
in
$\mathcal{B}_i$
(Definition \ref{defn:SplitClosure}).
Under
$
\Pi\pi_i
:
\Pi\mathcal{B}_i\rightarrow\Pi\mathcal{C}
$
(Definition \ref{defn:SplitClosureFunctor}),
it projects down
to an object
$
\mathbb{M}_i
=
(\mathbb{L}_i,\delta_i)
:=
(\Pi\pi_i)(M_i)
$
in
$\Pi\mathcal{C}$,
where
$
\mathbb{L}_i
:=
(\pi_i)_0(L_i)
$
is an object of
$
\mathcal{C}
$
and
$
\delta_i
=
\left(\delta_i^{-k}\in\operatorname{end}_{\mathcal{C}}^{-k}(\mathbb{L}_i)\right)_{k\ge0}
$
is an idempotent up to homotopy
of $\mathbb{L}_i$
in $\mathcal{C}$
given by
$
\delta_i^{-k}
:=
\pi_i(\varepsilon_i^{-k})
\footnote{
When $\pi_i$ is not strict,
we have
$
\widetilde{\delta_i}
:=
\sum_{m\ge1}(\pi_i)_m(\widetilde{\varepsilon_i},\dots,\widetilde{\varepsilon_i})
$
in the matrix form.
}.
$
Finally,
$
\varphi
\in
\hom_{\Pi\mathcal{C}}^0
(\mathbb{M}_1,\mathbb{M}_2)
$
is a quasi-isomorphism
with a quasi-inverse
$
\psi
\in
\hom_{\Pi\mathcal{C}}^0
(\mathbb{M}_2,\mathbb{M}_1).
$

Under the equivalence
$
\bm{\Phi}_{\mathcal{B}_i}
:
H^0(\Pi\mathcal{B}_i)
\xrightarrow{\simeq}
\bm{\Pi}H^0(\mathcal{B}_i)
$
(Definition \ref{defn:ExplicitFunctors}.(1)),
the object
$
M_i
=(L_i,\varepsilon_i)
\in
H^0(\Pi\mathcal{B}_i)
$
is mapped to an object
$
(L_i,[\varepsilon_i^0])
\in
\bm{\Pi}H^0(\mathcal{B}_i).
$
Under
$
\bm{\Pi} H^0(\pi_i):
\bm{\Pi} H^0(\mathcal{B}_i)\rightarrow\bm{\Pi} H^0(\mathcal{C})
$
(Definition \ref{defn:IdempotentCompletionFunctor}),
it projects down to
$
(\mathbb{L}_i,[\delta_i^0])
\in
\bm{\Pi}H^0(\mathcal{C}),
$
where
$
\delta_i^0
=
\pi_i(\varepsilon_i^0)
\in\operatorname{end}_{\mathcal{C}}^0(\mathbb{L}_i).
$
Under the equivalence
$
\bm{\Phi}_{\mathcal{C}}
:
H^0(\Pi\mathcal{C})
\xrightarrow{\simeq}
\bm{\Pi}H^0(\mathcal{C}),
$
the isomorphisms
$$
[\varphi]
\in
\Hom_{H^0(\Pi\mathcal{C})}
(\mathbb{M}_1,\mathbb{M}_2)
\quad\text{and}\quad
[\psi]
\in
\Hom_{H^0(\Pi\mathcal{C})}
(\mathbb{M}_2,\mathbb{M}_1)
$$
are respectively mapped to
isomorphisms
\begin{align*}
&
[\delta_1^0]
\comp
[\tilde{\varphi}]
\comp
[\delta_2^0]
\in
\Hom_{\bm{\Pi}H^0(\mathcal{C})}
\left(
(\mathbb{L}_1,[\delta_1^0]),
(\mathbb{L}_2,[\delta_2^0])
\right)
\quad\text{and}
\\
&
[\delta_2^0]
\comp
[\tilde{\psi}]
\comp
[\delta_1^0]
\in
\Hom_{\bm{\Pi}H^0(\mathcal{C})}
\left(
(\mathbb{L}_2,[\delta_2^0]),
(\mathbb{L}_1,[\delta_1^0])
\right),
\end{align*}
where
$
\tilde{\varphi}:=\delta_1\ast\varphi
\in
\hom_{\mathcal{C}}(\mathbb{L}_1,\mathbb{L}_2)
$
and
$
\tilde{\psi}:=\delta_2\ast\psi
\in
\hom_{\mathcal{C}}(\mathbb{L}_2,\mathbb{L}_1)
$
(Definition \ref{defn:ExplicitFunctors}.(1)).

As $\pi_1$ and $\pi_2$ are essentially surjective,
without loss of generality,
we can assume that there is an object $L_2'$ in $\mathcal{B}_1$
and $L_1'$ in $\mathcal{B}_2$
such that
$
\pi_1(L_2')
=
\mathbb{L}_2
$
and
$
\pi_2(L_1')
=
\mathbb{L}_1
$
in $\mathcal{C}$,
which results in
$
\pi_1(L_1\oplus L_2')
=
\mathbb{L}_1\oplus\mathbb{L}_2
=
\pi_2(L_1'\oplus L_2).
$
Consider an endomorphism
of $\mathbb{L}_1\oplus\mathbb{L}_2$
in $\mathcal{C}$
given by
$$
\Phi
:=
\begin{psmallmatrix}
e_{\mathbb{L}_1}
-
\delta_1^0
&
\
\delta_1^0\comp\tilde{\varphi}\comp\delta_2^0
\\[2mm]
\delta_2^0\comp\tilde{\psi}\comp\delta_1^0
&
\
e_{\mathbb{L}_2}
-
\delta_2^0
\end{psmallmatrix}
\in
\operatorname{end}_{\mathcal{C}}^0
(\mathbb{L}_1\oplus \mathbb{L}_2).
$$
Using
$[\delta_i^0]\comp[\delta_i^0]=[\delta_i^0]$,
it is straightforward to check that
$$
[\Phi]
=
\begin{psmallmatrix}
[e_{\mathbb{L}_1}]
-
[\delta_1^0]
&
\
[\delta_1^0]\comp[\tilde{\varphi}]\comp[\delta_2^0]
\\[2mm]
[\delta_2^0]\comp[\tilde{\psi}]\comp[\delta_1^0]
&
\
[e_{\mathbb{L}_2}]
-
[\delta_2^0]
\end{psmallmatrix}
\in
\operatorname{End}_{H^0(\mathcal{C})}
(\mathbb{L}_1\oplus \mathbb{L}_2)
$$
satisfies
$[\Phi]^2=
\begin{psmallmatrix}
[e_{\mathbb{L}_1}] & 0
\\[2mm]
0 & [e_{\mathbb{L}_2}]
\end{psmallmatrix},
$
implying that
$[\Phi]$
is an isomorphism in
$H^0(\mathcal{C})$,
and hence $\Phi$ is a quasi-isomorphism in
$\mathcal{C}$.
This defines an object
$$
\bm{L}
:=
(L_1\oplus L_2',\ L_1'\oplus L_2,\ \Phi)
\in
\mathcal{B}_1
\underset{\mathcal{C}}{\times}
\mathcal{B}_2.
$$

Consider its endomorphisms
$\bm{\mathcal{E}}^{-k}
:=
\left(\mathcal{E}_1^{-k},\ \mathcal{E}_2^{-k},\ \mathcal{H}^{-k-1}\right)
\in
\operatorname{end}_{\mathcal{B}_1\underset{\mathcal{C}}{\times}\mathcal{B}_2}^{-k}
(\bm{L})
$
($k\ge0)$,
where
$$
\mathcal{E}_1^{-k}
:=
\begin{psmallmatrix}
\varepsilon_1^{-k} & 0
\\[2mm]
0 & 0
\end{psmallmatrix}
\in
\operatorname{end}_{\mathcal{B}_1}^{-k}(L_1\oplus L_2'),
\quad
\mathcal{E}_2^{-k}
:=
\begin{psmallmatrix}
0 & 0
\\[2mm]
0 & \varepsilon_2^{-k}
\end{psmallmatrix}
\in
\operatorname{end}_{\mathcal{B}_2}^{-k}(L_1'\oplus L_2),
$$
$$
\text{and}\quad
\mathcal{H}^{-k-1}
:=
\begin{psmallmatrix}
(-1)^{k+1}\delta_1^{-k-1}
&
\quad
\text{$
\displaystyle
\sum_{l=0}^{k+1}
(-1)^{(k+1)l+1}
\delta_1^{-l}\comp\tilde{\varphi}\comp\delta_2^{-k-1+l}
$}
\\[2mm]
0
&
\quad
\delta_2^{-k-1}
\end{psmallmatrix}
\in
\operatorname{end}_{\mathcal{C}}^{-k-1}(\mathbb{L}_1\oplus \mathbb{L}_2).
$$
We claim that
the following pair
is an idempotent up to homotopy in
$
\mathcal{B}_1
\underset{\mathcal{C}}{\times}
\mathcal{B}_2:
$
$$
\left(
\bm{L},
\bm{\mathcal{E}}
:=
\left(\bm{\mathcal{E}}^{-k}\in\operatorname{end}_{\mathcal{B}_1\underset{\mathcal{C}}{\times}\mathcal{B}_2}^{-k}(\bm{L})\right)_{k\ge0}
\right)
\in
\Pi\left(\mathcal{B}_1\underset{\mathcal{C}}{\times}\mathcal{B}_2\right)
$$
Note that an idempotent up to homotopy
$\left(L,\varepsilon
:=
\left(\varepsilon^{-k}\in\operatorname{end}_{\mathcal{A}}^{-k}(L)\right)_{k\ge0}
\right)$
in a dg-category $\mathcal{A}$
satisfy
$$
d\varepsilon^0=0
\quad\text{and}\quad
(-1)^{k+1}
d\varepsilon^{-k-1}
+
\sum_{j=0}^k
(-1)^{jk}
\varepsilon^{-j}
\comp
\varepsilon^{-k+j}
=
\delta_{2|k}
\varepsilon^{-k}
\quad
(k\ge0),
$$
where $\delta_{2|k}$ is $1$ if $k$ is even and $0$ if $k$ is odd
(\text{Definition \ref{defn:IdempotentUpToHomotopy}}).
Using these equations for
$(\varepsilon_1^{-k})_{k\ge0}$,
$(\varepsilon_2^{-k})_{k\ge0}$,
$(\delta_1^{-k})_{k\ge0}$,
$(\delta_2^{-k})_{k\ge0}$
and equations
\begin{align*}
d\bm{\mathcal{E}}^{-k-1}
&=
\left(
d\mathcal{E}_1^{-k-1},\
d\mathcal{E}_2^{-k-1},\
(-1)^{-k-1}
\Phi\comp\pi_2(\mathcal{E}_2^{-k-1})
-
(-1)^{-k-1}
\pi_1(\mathcal{E}_1^{-k-1})\comp\Phi
+
d\mathcal{H}^{-k-2}
\right),
\\
\bm{\mathcal{E}}^{-j}\comp\bm{\mathcal{E}}^{-k+j}
&=
\left(
\mathcal{E}_1^{-j}\comp\mathcal{E}_1^{-k+j},\
\mathcal{E}_2^{-j}\comp\mathcal{E}_2^{-k+j},\
\pi_1(\mathcal{E}_1^{-j})\comp\mathcal{H}^{-k+j-1}
+
(-1)^{-k+j}\mathcal{H}^{-j-1}\comp\pi_2(\mathcal{E}_2^{-k+j})
\right)
\end{align*}
from (\ref{eqn:FiberProductAIOperations}),
a straightforward computation shows
$$
d\bm{\mathcal{E}}^0=0
\quad\text{and}\quad
(-1)^{k+1}
d\bm{\mathcal{E}}^{-k-1}
+
\sum_{j=0}^k
(-1)^{jk}
\bm{\mathcal{E}}^{-j}
\comp
\bm{\mathcal{E}}^{-k+j}
=
\delta_{2|k}
\bm{\mathcal{E}}^{-k}
\quad
(k\ge0),
$$
establishing the claim.

The object
$
(\bm{L},\bm{\mathcal{E}})
\in
\Pi\left(\mathcal{B}_1\underset{\mathcal{C}}{\times}\mathcal{B}_2\right)
$
is mapped
under the $\AI$-functor $\mathcal{F}$,
by (\ref{eqn:MappingObjects}),
 to
$$
\mathcal{F}\left((\bm{L},\bm{\mathcal{E}})\right)=
\left((L_1\oplus L_2',\mathcal{E}_1),(L_1'\oplus L_2,\mathcal{E}_2),\triangle(\Phi)-\tilde{\mathcal{H}}\right)
\in
\Pi\mathcal{B}_1
\underset{\Pi\mathcal{C}}{\times}
\Pi\mathcal{B}_2.
$$
It projects down to
$
(L_1\oplus L_2',\mathcal{E}_1)
\in
\Pi\mathcal{B}_1
$
and
$
(L_1\oplus L_2',\mathcal{E}_2)
\in
\Pi\mathcal{B}_2,
$
each of which projects down to
$$
\left(
\mathbb{L}_1\oplus\mathbb{L}_2,
\mathcal{D}_1
:=
\left(
\mathcal{D}_1^{-k}
:=
\begin{psmallmatrix}
\delta_1^{-k} & 0
\\[2mm]
0 & 0
\end{psmallmatrix}
\right)_{k\ge0}
\right)
\quad\text{and}\quad
\left(
\mathbb{L}_1\oplus\mathbb{L}_2,
\mathcal{D}_2
:=
\left(
\mathcal{D}_2^{-k}
:=
\begin{psmallmatrix}
0 & 0
\\[2mm]
0 & \delta_2^{-k}
\end{psmallmatrix}
\right)_{k\ge0}
\right)
$$
in $\Pi\mathcal{C}$
under $\Pi\pi_1$ and $\Pi\pi_2$,
respectively.
(Recall that
$
\delta_i^{-k}
:=
\pi_i(\varepsilon_i^{-k}).
$)

It remains to show that
$
\mathcal{F}
\left(
(\bm{L},\bm{\mathcal{E}})\right)
\cong
(M_1,M_2,\varphi)
=
\left(
(L_1,\varepsilon_1),(L_2,\varepsilon_2),\varphi
\right)
$
in
$
\Pi\mathcal{B}_1
\underset{\Pi\mathcal{C}}{\times}
\Pi\mathcal{B}_2.
$
By Proposition \ref{prop:QuasiIsomorphismOfObjects},
it is enough to find isomorphisms
$$
[g_1]
\in
\Hom_{H^0(\Pi\mathcal{B}_1)}
\left(
(L_1\oplus L_2',\mathcal{E}_1),
(L_1,\varepsilon_1)
\right)
\quad\text{and}\quad
[g_2]
\in
\Hom_{H^0(\Pi\mathcal{B}_2)}
\left(
(L_1'\oplus L_2,\mathcal{E}_2),
(L_2,\varepsilon_2)
\right)
$$
such that
$$
[\triangle(\Phi)-\tilde{\mathcal{H}}]\comp[\pi_2(g_2)]
=
[\pi_1(g_1)]\comp[\varphi]
\quad\text{in }H^0(\Pi\mathcal{C}).
$$
By the equivalences
$
H^0(\Pi\mathcal{B}_i)
\simeq
\bm{\Pi}H^0(\mathcal{B}_i)
$
and
$
H^0(\Pi\mathcal{C})
\simeq
\bm{\Pi}H^0(\mathcal{C})
$
(Definition \ref{defn:ExplicitFunctors}),
it is equivalent to find
isomorphisms
\begin{align*}
[\mathcal{E}_1^0]\comp[f_1]\comp[\varepsilon_1^0]
&\in
\Hom_{\bm{\Pi}H^0(\mathcal{B}_1)}
\left(
(L_1\oplus L_2',[\mathcal{E}_1^0]),
(L_1,[\varepsilon_1^0])
\right),
\\[2mm]
[\mathcal{E}_2^0]\comp[f_2]\comp[\varepsilon_2^0]
&\in
\Hom_{\bm{\Pi}H^0(\mathcal{B}_2)}
\left(
(L_1'\oplus L_2,[\mathcal{E}_2^0]),
(L_2,[\varepsilon_2^0])
\right)
\end{align*}
such that the induced isomorphisms
\begin{align*}
[\mathcal{D}_i^0]\comp[\pi_i(f_i)]\comp[\delta_i^0]
&\in
\Hom_{\bm{\Pi}H^0(\mathcal{C})}
\left(
(\mathbb{L}_1\oplus \mathbb{L}_2,[\mathcal{D}_i^0]),
(\mathbb{L}_i,[\delta_i^0])
\right)
\end{align*}
($i\in\left\{1,2\right\}$)
commute the following right diagram:
$$
\adjustbox{max width=\linewidth}{$\displaystyle
\setlength{\arraycolsep}{5pt}
\begin{matrix}
\begin{tikzcd}[arrow style=tikz,>=stealth,row sep=3em,column sep=6em]
(\mathbb{L}_1\oplus \mathbb{L}_2,\mathcal{D}_1)
  \arrow[r, "[\triangle(\Phi)-\tilde{\mathcal{H}}\textnormal{]}", "\cong"']
  \arrow[d, swap, "[\pi_1(g_1)\textnormal{]}", "\rotatebox{90}{$\cong$}"']
&
(\mathbb{L}_1\oplus \mathbb{L}_2,\mathcal{D}_2)
  \arrow[d, "[\pi_2(g_2)\textnormal{]}", "\rotatebox{90}{$\cong$}"']
\\
(\mathbb{L}_1,\delta_1)
  \arrow[r, "[\varphi\textnormal{]}", "\cong"']
&
(\mathbb{L}_2,\delta_2)
\end{tikzcd}
&
\begin{tikzcd}[arrow style=tikz,>=stealth,row sep=3em,column sep=9.3em]
(\mathbb{L}_1\oplus \mathbb{L}_2,[\mathcal{D}_1^0])
  \arrow[r, "[\mathcal{D}_1^0\textnormal{]}\comp[\Phi\textnormal{]}\comp[\mathcal{D}_2^0\textnormal{]}", "\cong"']
  \arrow[d, shift right, swap, "[\mathcal{D}_1^0\textnormal{]}\comp[\pi_1(f_1)\textnormal{]}\comp[\delta_1^0\textnormal{]}"]
&
(\mathbb{L}_1 \oplus \mathbb{L}_2,[\mathcal{D}_2^0])
  \arrow[d, shift right, "[\mathcal{D}_2^0\textnormal{]}\comp[\pi_2(f_2)\textnormal{]}\comp[\delta_2^0\textnormal{]}"']
\\
(\mathbb{L}_1,[\delta_1^0])
  \arrow[r, "[\delta_1^0\textnormal{]}
\comp
[\tilde{\varphi}\textnormal{]}
\comp
[\delta_2^0\textnormal{]}", "\cong"']
  \arrow[u, shift right, swap, "[\delta_1^0\textnormal{]}\comp[\pi_1(f_1')\textnormal{]}\comp[\mathcal{D}_1^0\textnormal{]}"]
&
(\mathbb{L}_2,[\delta_2^0])
  \arrow[u, shift right, "[\delta_2^0\textnormal{]}\comp[\pi_2(f_2')\textnormal{]}\comp[\mathcal{D}_2^0\textnormal{]}"']
\end{tikzcd}
\\[14mm]
\text{in }H^0(\Pi\mathcal{D})
&
\text{in }\Pi H^0(\mathcal{D})
\end{matrix}
$}
$$
where
$$
[\mathcal{D}_1^0]\comp[\Phi]\comp[\mathcal{D}_2^0]
=
\begin{psmallmatrix}
[\delta_1^0] & 0
\\[2mm]
0 & 0
\end{psmallmatrix}
\comp
\begin{psmallmatrix}
[e_{\mathbb{L}_1}]
-
[\delta_1^0]
&
\
[\delta_1^0]\comp[\tilde{\varphi}]\comp[\delta_2^0]
\\[2mm]
[\delta_2^0]\comp[\tilde{\psi}]\comp[\delta_1^0]
&
\
[e_{\mathbb{L}_2}]
-
[\delta_2^0]
\end{psmallmatrix}
\comp
\begin{psmallmatrix}
0 & 0
\\[2mm]
0 & [\delta_2^0]
\end{psmallmatrix}
=
\begin{psmallmatrix}
0 & [\delta_1^0]\comp[\tilde{\varphi}]\comp[\delta_2^0]
\\[2mm]
0 & 0
\end{psmallmatrix}.
$$

We set
\begin{align*}
f_1
:=
\begin{psmallmatrix}
e_{L_1}
\\[2mm]
0
\end{psmallmatrix}
\in\hom_{\mathcal{B}_1}^0(L_1\oplus L_2',L_1),
\quad
f_1'
:=
\begin{psmallmatrix}
e_{L_1}
&
0
\end{psmallmatrix}
\in\hom_{\mathcal{B}_1}^0(L_1,L_1\oplus L_2'),
\\[2mm]
f_2
:=
\begin{psmallmatrix}
0
\\[2mm]
e_{L_2}
\end{psmallmatrix}
\in\hom_{\mathcal{B}_2}^0(L_1'\oplus L_2,L_2),
\quad
f_2'
:=
\begin{psmallmatrix}
0
&
e_{L_2}
\end{psmallmatrix}
\in\hom_{\mathcal{B}_2}^0(L_2,L_1'\oplus L_2).
\end{align*}
Then they induce isomorphisms that commute the diagram:
\begin{align*}
[\mathcal{D}_1^0]\comp[\pi_1(f_1)]\comp[\delta_1^0]
&=
\begin{psmallmatrix}
[\delta_1^0]
\\[2mm]
0
\end{psmallmatrix},
\quad
[\delta_1^0]\comp[\pi_1(f_1')]\comp[\mathcal{D}_1^0]
=
\begin{psmallmatrix}
[\delta_1^0]
&
0
\end{psmallmatrix},
\\[1mm]
[\mathcal{D}_2^0]\comp[\pi_2(f_2)]\comp[\delta_2^0]
&=
\begin{psmallmatrix}
0
\\[2mm]
[\delta_2^0]
\end{psmallmatrix},
\quad
[\delta_2^0]\comp[\pi_2(f_2')]\comp[\mathcal{D}_2^0]
=
\begin{psmallmatrix}
0
&
[\delta_2^0]
\end{psmallmatrix}.
\end{align*}
Therefore,
we have
$
\mathcal{F}
\left(
(\bm{L},\bm{\mathcal{E}})\right)
\cong
(M_1,M_2,\varphi),
$
establishing that $\mathcal{F}$ is essentially surjective.
\end{proof}

In the dg-setting,
Canonaco, Neeman, and Stellari \cite[Theorem 7.4]{CanonacoNeemanStellari}
give a criterion for a square of localization functors to be a homotopy pullback.
Here we formulate the gluing theorem directly in terms of the fiber product and localization of $\AI$-categories
defined explicitly above,
and construct the gluing functor $\mathcal{G}$
by first applying $\Pi\mathcal{E}$
and then $\mathcal{F}$ constructed in this section.

\begin{thm}\label{thm:MayerVietoris}
Let $\mathcal{A}$ be a pre-triangulated $\AI$-category
and
$\mathfrak{t}_1$, $\mathfrak{t}_2\subset\mathcal{A}$
its full $\AI$-subcategories
such that $\left<\mathfrak{t}_1,\mathfrak{t}_2\right>$
is small,
and
$\Hom_{H^*(\mathcal{A})}(\mathfrak{t}_1,\mathfrak{t}_2)=0$,
$\Hom_{H^*(\mathcal{A})}(\mathfrak{t}_2,\mathfrak{t}_1)=0$.
Then there is a quasi-equivalence of $\AI$-categories
$$
\mathcal{G}\ :\
\Pi\mathcal{A}
\ \xrightarrow{\simeq} \
\Pi(\mathcal{A}\left/\mathfrak{t}_1\right.)\hspace{-3mm}\overset{\textnormal{h}}{\underset{\Pi(\mathcal{A}\left/\left<\mathfrak{t}_1,\mathfrak{t}_2\right>\right.)}{\begin{matrix}\times\end{matrix}}}\hspace{-3mm}\Pi(\mathcal{A}\left/\mathfrak{t}_2\right.).
$$
\end{thm}

\begin{proof}
By Corollary \ref{cor:MayerVietoris},
we have a quasi-equivalence of $\AI$-categories
$$
\mathcal{E}:
\mathcal{A}
\ \xrightarrow{\simeq} \
\mathcal{A}\left/\mathfrak{t}_1\right.\hspace{-3mm}\overset{\textnormal{h}}{\underset{\mathcal{A}\left/\left<\mathfrak{t}_1,\mathfrak{t}_2\right>\right.}{\begin{matrix}\times\end{matrix}}}\hspace{-3mm}\mathcal{A}\left/\mathfrak{t}_2\right..
$$
As
$\mathcal{A}/\mathfrak{t}_1$,
$\mathcal{A}/\mathfrak{t}_2$
and
$\mathcal{A}/\left<\mathfrak{t}_1,\mathfrak{t}_2\right>$
are pre-triangulated (hence additive) $\AI$-categories
and
the $\AI$-functors
$\mathcal{A}/\mathfrak{t}_1\rightarrow\mathcal{A}/\left<\mathfrak{t}_1,\mathfrak{t}_2\right>$
and
$\mathcal{A}/\mathfrak{t}_2\rightarrow\mathcal{A}/\left<\mathfrak{t}_1,\mathfrak{t}_2\right>$
are additive and essentially surjective,
we can apply
Theorem \ref{thm:FiberProductSplitClosureCompatible}
to obtain a quasi-equivalence
$$
\mathcal{F}
\ :\
\Pi\left(
\mathcal{A}\left/\mathfrak{t}_1\right.\hspace{-3mm}\overset{\textnormal{h}}{\underset{\mathcal{A}\left/\left<\mathfrak{t}_1,\mathfrak{t}_2\right>\right.}{\begin{matrix}\times\end{matrix}}}\hspace{-3mm}\mathcal{A}\left/\mathfrak{t}_2\right.
\right)
\ \xrightarrow{\simeq} \
\Pi(\mathcal{A}\left/\mathfrak{t}_1\right.)\hspace{-3mm}\overset{\textnormal{h}}{\underset{\Pi(\mathcal{A}\left/\left<\mathfrak{t}_1,\mathfrak{t}_2\right>\right.)}{\begin{matrix}\times\end{matrix}}}\hspace{-3mm}\Pi(\mathcal{A}\left/\mathfrak{t}_2\right.).
$$
The composition of $\Pi\mathcal{E}$ and $\mathcal{F}$
yields the desired quasi-equivalence.
\end{proof}

\noindent
\textbf{Acknowledgements.}
The author is grateful to Si-Yang Liu
for many helpful discussions
and for drawing attention to several relevant references.
He also thanks Cheol-Hyun Cho, Igor Burban and Sibylle Schroll
for valuable discussions, suggestions, and continued encouragement.
An early formulation of the mirror condition and sketch of the construction of the mirror functor
was presented in
the author's poster
\emph{HMS: A mirror condition and a mirror functor}
at the 2025 KMPB School on
\emph{D-branes in Physics \& Mathematics} in Berlin
in September 2025.
The author used the
\href{https://sites.google.com/view/kyungminrho/a-lab}{\emph{Fukaya Category Calculator}},
developed by himself,
to compute $\AI$-operations
in Sections~\ref{sec:NodalCurves} and~\ref{sec:EllipticCurves}.
The software was developed with the aid of OpenAI Codex
and does not use a large language model at runtime.
He also used OpenAI ChatGPT and Google Gemini
to search the literature
and improve the exposition.

This work was partially funded by
the Deutsche Forschungsgemeinschaft
(DFG, German Research Foundation)
-- Project-ID~491392403 -- TRR~358.
The author also thanks
the Max Planck Institute for Mathematics in Bonn
for its hospitality and financial support.

\input{HMSviaTT.bbl}

\enlargethispage{1.5\baselineskip}

\end{document}

%% file: HMSviaTT.bbl
\newcommand{\etalchar}[1]{$^{#1}$}
\providecommand{\bysame}{\leavevmode\hbox to3em{\hrulefill}\thinspace}
\providecommand{\MR}{\relax\ifhmode\unskip\space\fi MR }
\providecommand{\MRhref}[2]{%
  \href{http://www.ams.org/mathscinet-getitem?mr=#1}{#2}
}
\providecommand{\href}[2]{#2}